\documentclass{amsart}

\usepackage[letterpaper, margin=1.4in]{geometry}

\usepackage[backend=biber,style=alphabetic,sorting=nyt,minalphanames=10,maxalphanames=10,maxnames=15, doi=false,isbn=false,url=false,giveninits=true]{biblatex}
\renewbibmacro{in:}{} 
\usepackage{amssymb}
\usepackage{amssymb, latexsym, MnSymbol}
\usepackage{color, xcolor}
\usepackage{amscd, graphicx, psfrag, tikz}
\usepackage[mathscr]{euscript}
\usepackage[all]{xy}
\usepackage{mathtools}

\usepackage{enumitem}
\usepackage{stmaryrd}
\usepackage{url,hyperref}

\hypersetup{
    hidelinks,
    colorlinks=false,
    linkcolor=black,
    citecolor=black,
    urlcolor=black
}

\usepackage{comment}

\def\orange { \textcolor{orange} }

\newcommand{\Ga}{\Gamma}
\newcommand{\Si}{ {\Sigma} }

\newcommand{\si}{ {\sigma} }
\newcommand{\ep}{ {\epsilon} }

\newcommand{\bC}{ {\mathbb{C}} }
\newcommand{\bD}{\mathbb{D}}
\newcommand{\bE}{\mathbb{E}}
\newcommand{\bF}{\mathbb{F}}

\newcommand{\bK}{\mathbb{K}}
\newcommand{\bL}{\mathbb{L}}
\newcommand{\bM}{\mathbb{M}}
\newcommand{\bP}{\mathbb{P}}
\newcommand{\bQ}{\mathbb{Q}}
\newcommand{\bR}{\mathbb{R}}
\newcommand{\bS}{\mathbb{S}}
\newcommand{\bT}{\mathbb{T}}
\newcommand{\bU}{\mathbb{U}}

\newcommand{\bZ}{\mathbb{Z}}

\newcommand{\cA}{\mathcal{A}}
\newcommand{\cB}{\mathcal{B}}

\newcommand{\cD}{\mathcal{D}}
\newcommand{\cE}{\mathcal{E}}
\newcommand{\cF}{\mathcal{F}}

\newcommand{\cI}{\mathcal{I}}

\newcommand{\cL}{\mathcal{L}}
\newcommand{\cM}{\mathcal{M}}
\newcommand{\cO}{\mathcal{O}}

\newcommand{\cR}{\mathcal{R}}
\newcommand{\cS}{\mathcal{S}}
\newcommand{\cT}{\mathcal{T}}
\newcommand{\cX}{\mathcal{X}}
\newcommand{\cU}{\mathcal{U}}
\newcommand{\cV}{\mathcal{V}}

\newcommand{\age}{\mathrm{age}}
\newcommand{\Aut}{\mathrm{Aut}}
\newcommand{\CR}{ {\mathrm{CR}} }
\newcommand{\orb}{\mathrm{orb}}

\newcommand{\Hom}{\mathrm{Hom}}
\newcommand{\End}{\mathrm{End}}

\newcommand{\Ker}{\mathrm{Ker}}
\newcommand{\Res}{\mathrm{Res}}
\newcommand{\Spec}{\mathrm{Spec}}
\newcommand{\Pic}{\mathrm{Pic}}
\renewcommand{\Re}{\mathrm{Re}}
\renewcommand{\Im}{\mathrm{Im}}
\newcommand{\can}{ {\mathrm{can}} }
\newcommand{\eff}{ {\mathrm{eff}} }
\newcommand{\ext}{ {\mathrm{ext}} }
\newcommand{\ev}{\mathrm{ev}}
\newcommand{\val}{ {\mathrm{val}} }
\newcommand{\vir}{ {\mathrm{vir}} }

\newcommand{\inv}{\mathrm{inv}}
\newcommand{\Int}{\mathrm{Int}}
\newcommand{\pt}{\mathrm{pt}}

\newcommand{\Nef}{{\mathrm{Nef}}}
\newcommand{\NE}{{\mathrm{NE}}}

\newcommand{\diag}{\mathrm{diag}}
\newcommand{\FM}{\mathrm{FM}}
\newcommand{\MB}{\mathrm{MB}}
\newcommand{\GM}{\mathrm{GM}}
\newcommand{\OP}{\mathrm{OP}}

\newcommand{\nar}{ {\mathrm{nar}} }

\newcommand{\ex}{ {\mathrm{ex}} }

\renewcommand{\Box}{\mathrm{Box}}

\newcommand{\temp}{{\mathrm{temp}}}

\newcommand{\Hol}{{\mathrm{Hol}}}
\newcommand{\sgn}{ {\mathrm{sgn}}}
\newcommand{\aff}{ {\mathrm{aff}}}
\renewcommand{\temp}{ {\mathrm{temp}}}

\newcommand{\mir}{\mathrm{mir}}
\newcommand{\Coh}{\mathrm{Coh}}

\newcommand{\bfS}{\mathbf{S}}

\newcommand{\bff}{\mathbf{f}}

\newcommand{\bu}{\mathbf{u}}

\newcommand{\one}{\mathbf{1}}
\newcommand{\bmu}{\boldsymbol{\mu}}
\newcommand{\btau}{\boldsymbol{\tau}}
\newcommand{\bsi}{{\boldsymbol{\si}}}
\newcommand{\brho}{{\boldsymbol{\rho}}}

\newcommand{\bfeta}{{\boldsymbol{\eta}}}
\newcommand{\bSi}{\mathbf{\Si}}

\newcommand{\fg}{\mathfrak{g}}
\newcommand{\fl}{\mathfrak{l}}
\newcommand{\fm}{\mathfrak{m}}

\newcommand{\fn}{\mathfrak{n}}
\newcommand{\fp}{\mathfrak{p}}
\newcommand{\fr}{\mathfrak{r}}
\newcommand{\fs}{\mathfrak{s}}

\newcommand{\w}{\mathsf{w}}
\newcommand{\su}{\mathsf{u}}
\newcommand{\sv}{\mathsf{v}}
\newcommand{\sw}{\mathsf{w}}

\newcommand{\sfa}{\mathsf{a}}
\newcommand{\sfb}{\mathsf{b}}
\newcommand{\sff}{\mathsf{f}}

\newcommand{\Crit}{\mathsf{Crit}}

\newcommand{\sR}{\mathsf{R}}

\newcommand{\hX}{\hat{X}}

\newcommand{\hx}{\hat{x}}
\newcommand{\hy}{\hat{y}}

\newcommand{\hGa}{\hat{\Gamma}}
\newcommand{\hpsi}{\hat{\psi}}

\newcommand{\hubsi}{\hat{\underline {\boldsymbol{\sigma}}}}

\newcommand{\tPhi}{\widetilde{\Phi}}

\newcommand{\tkappa}{\widetilde{\kappa}}
\newcommand{\tomega}{\widetilde{\omega}}

\newcommand{\tA}{\widetilde{A}}
\newcommand{\tB}{\widetilde{B}}
\newcommand{\tC}{\widetilde{C}}

\newcommand{\tF}{\widetilde{F}}

\newcommand{\tL}{\widetilde{L}}
\newcommand{\tM}{\widetilde{M}}
\newcommand{\tN}{\widetilde{N}}
\newcommand{\tP}{\widetilde{P}}
\newcommand{\tQ}{\widetilde{Q}}

\newcommand{\tS}{\widetilde{S}}

\newcommand{\tX}{\widetilde{X}}

\newcommand{\tZ}{\widetilde{Z}}

\newcommand{\tb}{\widetilde{b}}

\newcommand{\tmu}{\widetilde{\mu}}

\newcommand{\tPsi}{\widetilde{\Psi}}

\newcommand{\tbT}{\widetilde{\bT}}

\newcommand{\tch}{\widetilde{\mathrm{ch}} }

\newcommand{\tNef}{\widetilde{\Nef}}
\newcommand{\tNE}{\widetilde{\NE}}

\newcommand{\tcX}{\widetilde{\cX}}

\newcommand{\tsR}{\widetilde{\sR}}

\newcommand{\vGa}{\vec{\Gamma}}
\newcommand{\bGa}{\mathbf{\Gamma}}
\newcommand{\Mbar}{\overline{\cM}}

\newcommand{\spa}{ {\ \ \,} }

\newcommand{\Abar}{\bar{A}}

\newcommand{\Cbar}{\bar{C}}
\newcommand{\Dbar}{\bar{D}}
\newcommand{\Hbar}{\bar{H}}

\newcommand{\etabar}{\bar{\eta}}

\newcommand{\eps}{\varepsilon}

\newcommand{\ST}{ {S_{\bT'}} }

\newcommand{\bST}{ {\bar{S}_{\bT'}} }
\newcommand{\bSTQ}{ \bST[\![ \tQ,\tau'' ]\!] }

\newcommand{\nov}{\Lambda_{\mathrm{nov}}}
\newcommand{\novT}{\bar{\Lambda}^{\bT'}_{\mathrm{nov}} }

\newcommand{\XX}{X_{\bff}}
\newcommand{\YY}{Y_{\bff}}
\newcommand{\lra}{\longrightarrow}

\newcommand{\chF}{\check{F}}
\newcommand{\chP}{\check{P}}

\newcommand{\chZ}{\check{Z}}

\newcommand{\inner}[1]{\langle  #1 \rangle}
\newcommand{\ceil}[1]{\lceil  #1 \rceil}

\newcommand{\formal}[1]{\left\llbracket #1  \right\rrbracket}
\newcommand{\laurent}[1]{(\!( #1 )\!)}
\newcommand{\double}[1]{\left\llangle #1 \right\rrangle}

\newtheorem{dummy}{dummy}[section]
\newtheorem{lemma}[dummy]{Lemma}
\newtheorem{theorem}[dummy]{Theorem}

\newtheorem{corollary}[dummy]{Corollary}
\newtheorem{proposition}[dummy]{Proposition}
\newtheorem{remark}[dummy]{Remark}
\newtheorem{definition}[dummy]{Definition}

\newtheorem{convention}[dummy]{Convention}

\newtheorem{assumption}[dummy]{Assumption}

\begin{document}
\title[TR, CTC, and HAE]{Topological recursion, crepant transformation conjecture, and holomorphic anomaly equations}

\author{Bohan Fang}
\address{Bohan Fang, Beijing International Center for Mathematical Research, Peking University, 5 Yiheyuan Road, Beijing 100871, China}
\email{bohanfang@gmail.com}

\author{Chiu-Chu Melissa Liu}
\address{Chiu-Chu Melissa Liu, Department of Mathematics, Columbia University, 2990 Broadway, New York, NY 10027}
\email{ccliu@math.columbia.edu}

\author{Song Yu}
\address{Song Yu, Department of Mathematics, California Institute of Technology, 1200 E California Blvd, Pasadena, CA 91125}
\email{songyu@caltech.edu}

\author{Zhengyu Zong}
\address{Zhengyu Zong, Department of Mathematical Sciences, Tsinghua University, Haidian District, Beijing 100084, China}
\email{zyzong@mail.tsinghua.edu.cn}

\begin{abstract}
We prove two structural results on the higher-genus Gromov-Witten theory of toric Calabi-Yau 3-orbifolds: the all-genus Crepant Transformation Conjecture and the Bershadsky-Cecotti-Ooguri-Vafa holomorphic anomaly equations. We establish both results for the closed theory, the primary theory, the equivariant descendant theory with integral structures, and the open theory relative to Aganagic-Vafa branes. Our proofs are based on the all-genus mirror symmetry for the different types of Gromov-Witten theories via the higher-genus B-model provided by the Chekhov-Eynard-Orantin topological recursion on the mirror curve. Along the way, we formulate and prove the all-genus primary mirror theorem that relates the Gromov-Witten potentials with primary insertions to period integrals of the topological recursion invariants.
\end{abstract}

\maketitle

\setcounter{tocdepth}{1}

\tableofcontents


\section{Introduction}

\subsection{Background and motivation}
\emph{Gromov-Witten theory} was established in the 1990s as a mathematical formulation of the A-model topological closed string theory in physics. It encodes the information of the geometry of target spaces by the enumeration of curves in them. The curve counts are organized by various delicate structures and transform in a structured way as the target undergoes birational modifications. The theory has also been extended to the open string setting which concerns the enumeration of bordered curves subject to Lagrangian boundary conditions in the target. The understanding of and computations in Gromov-Witten theory have long been guided by the principle of \emph{mirror symmetry}, starting with the groundbreaking physical predictions by Candelas-de la Ossa-Green-Parkes \cite{CdGP91} and Bershadsky-Cecotti-Ooguri-Vafa \cite{BCOV93,BCOV94} for Calabi-Yau 3-folds. The A-model theory on a target space is conjecturally equivalent to the B-model topological strings provided by the complex geometry of the mirror space.

A fundamental mathematical goal is to understand Gromov-Witten theory and mirror symmetry in \emph{higher genus}, which has turned out to be much more involved than the genus-zero situation. For the mirror formulas of \cite{CdGP91,BCOV93,BCOV94} for the quintic 3-fold, as an example, there were years of gap between the proofs in genus zero \cite{Givental96,Givental98,LLY97,LLY99}, one \cite{Zinger09,KL18,CGLZ20}, and two \cite{GJR17,CGL26} and major foundational advances were required at each stage. Many aspects of Gromov-Witten theory that are relatively well-established in genus zero, such as the formulation of the mirror B-model and compatibility with birational transformations, still call for further investigation in higher genus.


The goal of this paper is to contribute to the understanding of the higher-genus Gromov-Witten theory and mirror symmetry of Calabi-Yau 3-folds by focusing on the toric case. We establish two structural results for general toric Calabi-Yau 3-orbifolds: the all-genus \emph{Crepant Transformation Conjecture} and the \emph{holomorphic anomaly equations}.

\subsubsection{Crepant Transformation Conjecture}\label{sec:CTCBackground}
The Crepant Transformation Conjecture (CTC), originally proposed by Ruan \cite{Ruan02,Ruan06}, relates the Gromov-Witten theory of $K$-equivalent manifolds or Gorenstein orbifolds. The conjecture initiated the study of connections between Gromov-Witten theory and birational geometry and was subsequently refined and extended by \cite{BryanGraber-crepant,CoatesIritaniTseng-crepant,CoatesRuan13-crepant}. In genus zero, for instance, the Bryan-Graber \cite{BryanGraber-crepant} formulation of the conjecture states that the Gromov-Witten potentials $F_0$ of a $K$-equivalent pair are identified under analytic continuation in the quantum variables. The genus-zero CTC has been extensively studied and verified in many cases under various formalisms; see, e.g., \cite{BG09a,BG09b,BGP08,Coates09,CCIT09,CIJ18,GW24,LLW10,LLW16a,LLW16b,LLQW16c} and the references therein. In particular, the toric case culminates in the work of Coates-Iritani-Jiang \cite{CIJ18} which proved the genus-zero CTC for general $K$-equivalent semi-projective toric orbifolds and the compatibility of CTC with Fourier-Mukai transforms under the Gamma integral structure \cite{Iritani09,KKP08}. More recently, there has also been major progress on the structural behavior of Gromov-Witten theory under \emph{discrepant} transformations, which has led to new applications in birational geometry; see, e.g., \cite{AS18,GYY25,Iritani20,Iritani23,LLW21} and the references therein.

In higher genus, the Crepant Transformation Conjecture has been much more challenging to formulate and study. The identification of the genus-$g$ Gromov-Witten potentials $F_g$ for each individual $g$ does not hold in general and, as suggested by \cite{BryanGraber-crepant}, may require the so-called hard Lefschetz condition. Zhou \cite{Zhou08} proved the all-genus CTC for the crepant resolution $\cA_n \times \bC \to [\bC^2/\bZ_{n+1}] \times \bC$, which was generalized by Ross \cite{Ross15} to crepant resolutions of toric Calabi-Yau 3-orbifolds with transverse $A$-type singularities. The proof relies on the computation of all-genus Gromov-Witten theory by the topological vertex \cite{AKMV05,LLLZ09} or equivalently the Gromov-Witten/Donaldson-Thomas correspondence \cite{MNOP06,MNOP06b,MOOP11,Pardon23} for the transverse $A$-type case \cite{BCY12,RZ13,RZ15,Ross14,Zong15}, which is not yet developed for general toric Calabi-Yau 3-orbifolds.

An alternative approach to the higher-genus CTC is based on applying Givental quantization \cite{Givental01,Givental01b,Givental04,Teleman12,Zong15} to the genus-zero CTC, e.g., in the formalism of \cite{CoatesIritaniTseng-crepant,CoatesRuan13-crepant} in terms of symplectic transformations identifying the Givental Lagrangian cones. Obtaining explicit formulas relating the Gromov-Witten potentials $F_g$ then requires unpacking the quantized operator. Iwao-Lee-Lin-Wang \cite{ILLW12} carried out this approach for the all-genus CTC of ancestor potentials of simple flops of smooth projective varieties. Coates-Iritani \cite{CI18} developed a Fock sheaf formalism for Givental quantization and proved the all-genus CTC for compact weak-Fano toric orbifolds. Later in  \cite{CI21}, they extended the approach to the crepant resolution $K_{\bP^2} \to [\bC^3/\bZ_3]$ of toric Calabi-Yau 3-orbifolds. This example was established by Lho-Pandharipande \cite{LP19} under a different formulation via the polynomiality of the Gromov-Witten potentials (cf. Section \ref{sec:HAEBackground}). Iritani \cite{Iritani20} carried out the quantization approach to obtain a decomposition of the all-genus ancestor potentials for discrepant transformations of semi-projective toric orbifolds.
Recently, Brini-Ma \cite{BM26} applied the quantization approach to obtain the all-genus CTC for the $D$-type orbifold $[\bC^2/B\!D_{4n}]$ and the Gromov-Witten/Donaldson-Thomas correspondence for $[\bC^2/B\!D_{4n}] \times \bC$ in the form of \cite{BCY12}.

The Crepant Transformation Conjecture has also been considered in the context of open Gromov-Witten theory. In this context, the conjecture relates the open Gromov-Witten theory of a $K$-equivalent pair where the boundary conditions for open strings are given by Lagrangians that transform naturally with the ambient spaces. For toric Calabi-Yau 3-orbifolds, a class of such Lagrangian suborbifolds are given by the \emph{Aganagic-Vafa branes} \cite{AV00}. In the case of \emph{disks}, i.e., genus-zero curves with one boundary component, Brini-Cavalieri-Ross \cite{CR12,BCR19,BC18} proved the open CTC for the examples of the crepant resolutions of $[\bC^2/\bZ_{n+1}] \times \bC$, $[\bC^3/\bZ_2 \times \bZ_2]$, and $K_{\bP(n,1,1)}$ using the notion of winding neutral disk potentials. For the first two examples, they were further able to prove an all-genus version of the conjecture by quantizing the winding neutral disk potentials. Ke-Zhou \cite{KZ15} proved additional examples of the disk CTC. The third author \cite{Yu-ctc} proved the general case of the disk CTC for toric Calabi-Yau 3-orbifolds relative to Aganagic-Vafa branes. The disk CTC has also been considered for compact toric orbifolds relative to Lagrangian torus moment map fibers \cite{CCLT14}.

In this paper, we will prove the all-genus CTC for general toric Calabi-Yau 3-orbifolds, in both the closed and open string sectors, in the form of explicit formulas relating the Gromov-Witten potentials of the $K$-equivalent pair. Our results in the closed sector will also address the Gromov-Witten theory with primary insertions and the equivariant descendant theory with integral structures.

\subsubsection{Holomorphic anomaly equations}\label{sec:HAEBackground}

The holomorphic anomaly equations (HAE) were introduced by Bershadsky-Cecotti-Ooguri-Vafa (BCOV) \cite{BCOV93,BCOV94} as a set of governing equations of the structure of the higher-genus B-model. They characterize the anti-holomorphic dependence of the non-holomorphic B-model potentials $\tF_g$ and provide a \emph{Feynman rule} which determines $\tF_g$ from the lower-genus potentials $\tF_{h<g}$ up to finite ambiguity. The B-model free energy $\chF_g$ is obtained in the holomorphic limit of $\tF_g$, which then produces the A-model Gromov-Witten potential $F_g$ upon passing through mirror symmetry. The mathematical theory of the higher-genus B-model of general compact Calabi-Yau 3-folds, in particular the definition of the B-model potentials $\chF_g$ and their anti-holomorphic completions $\tF_g$, has been challenging. Costello-Li \cite{Li11, CL12} provided a mathematical formulation of BCOV theory for elliptic curves. 
Recently, Li-Wang \cite{LiWang2612} developed the local quantization of BCOV theory on
the flat space $\bC^N$ and the corresponding higher-genus B-model in the framework developed by Costello-Li \cite{CL12}.
In a forthcoming paper \cite{LiWang}, they will globalize the local theory to compact Calabi-Yau manifolds and derive the HAE. Shen-Tu \cite{ST26} and Tu \cite{Tu26} provided a formulation for compact Calabi-Yau 3-folds via the theory of categorical enumerative invariants \cite{Costello09,CCT20,CT24} and derived the BCOV HAE.

Based on the HAE and their implications on the A-model, Yamaguchi-Yau \cite{YY04} conjectured that, for the quintic, all the $F_g$'s lie in a ring of polynomials in five generators and satisfy a set of partial differential equations, which we refer to as the \emph{anomaly equations}. Huang-Klemm-Quackenbush \cite{HKQ09} combined these predictions and boundary conditions to derive mirror formulas for $F_g$ up to $g \le 51$. The Yamaguchi-Yau polynomiality and anomaly equations for the quintic were proved by Guo-Janda-Ruan \cite{GJR18}, pending certain foundations in logarithmic geometry, and independently by Chang-Guo-Li \cite{CGL21,CGL26} who also proved the Feynman rule for $F_g$. Lei \cite{Lei24a,Lei24b} generalized these results to other one-parameter Calabi-Yau 3-folds that are smooth hypersurfaces in weighted $\bP^4$. Lho-Pandharipande \cite{LP19-formal} proved the Yamaguchi-Yau anomaly equations for the formal quintic.

The BCOV holomorphic anomaly equations and Yamaguchi-Yau conjectures have also been extensively studied for non-compact Calabi-Yau 3-folds \cite{HK07,ABK08,HKR08,HKQ09,KM10,ASYZ14}. Mathematical proofs are so far only available for local examples. The Yamaguchi-Yau anomaly equations were proved for $K_{\bP^2}$ and $[\bC^3/\bZ_3]$ by \cite{LP18,LP19} and $K_{\bP^1 \times \bP^1}$ by \cite{Lho21,Wang23}. Coates-Iritani \cite{CI21} proved the HAE for $K_{\bP^2}$ and $[\bC^3/\bZ_3]$ via the Fock sheaf formalism for Givental quantization.

The holomorphic anomaly equations have also been considered in the context of open Gromov-Witten theory. For the open theory of the quintic relative to the real quintic, Walcher \cite{Walcher09} proposed the \emph{extended} HAE which govern the structure of the higher-genus non-holomorphic B-model open potentials. The Feynman rule and Yamaguchi-Yau-type structures for the extended equations were provided in \cite{AL07,COY07,KM07}. On the other hand, 
the mathematical formulation of the higher-genus open B-model of compact Calabi-Yau 3-folds remains challenging.

In this paper, we will prove the HAE for general toric Calabi-Yau 3-orbifolds, in both the closed and open string sectors, based on a higher-genus B-model on the mirror curve. In particular, we lay out a rigorous foundation for the B-model geometry required by the HAE in the toric case and construct anti-holomorphic completions and holomorphic limits in general orbifold phases. The methodology has been carried out in local examples in \cite{FRZZ19,RZZ23}.

\subsection{Topological recursion and all-genus mirror symmetry}\label{sec:TRBackground}
For toric Calabi-Yau 3-orbifolds, Chekhov-Eynard-Orantin \emph{topological recursion} \cite{EO07} on the mirror curve provides a comprehensive all-genus mirror symmetry framework that enables an effective study of both CTC and HAE. The procedure may be viewed as a B-model analogue of Givental quantization \cite{DOSS14}. The \emph{mirror curve} $C_q$ of a semi-projective toric Calabi-Yau 3-orbifold $\cX$ is a family of affine curves parameterized by the B-model moduli parameter $q$. In genus zero, it provides a mirror B-model equivalent to the Hori-Vafa mirror 3-fold of $\cX$ \cite{HV00} via dimensional reduction. Topological recursion produces a family of meromorphic differentials $\omega_{g,n}$ on $C_q$ as well as the B-model free energies $\chF_g = \omega_{g,0}$. Based on the work of Eynard-Orantin \cite{EO07} and Mari\~{n}o \cite{Marino08}, Bouchard-Klemm-Mari\~{n}o-Pasquetti \cite{BKMP09, BKMP10} proposed an all-genus open-closed mirror correspondence between $\omega_{g,n}$ and the Gromov-Witten potentials of $\cX$, known as the \emph{Remodeling Conjecture}. The conjecture was proved for $\cX = \bC^3$ by \cite{BCMS13,Zhu15,Chen18,Zhou09a,Zhou09b} and has now been proved in general \cite{EO15,flz2020affine,flz2020remodeling,FLYZ-multi} and extended to the equivariant descendant case \cite{FLYZ-descendant}.

Below, we list the different types of Gromov-Witten theories covered by this all-genus mirror symmetry framework. We note that the mirror symmetry uses a particular choice of the \emph{fundamental bidifferential of the second kind} $B(p,p') = \omega_{0,2}(p,p')$ on the \emph{compactified} mirror curve $\Cbar_q$ as input to topological recursion. Specifically, $B(p,p')$ is normalized by a choice of 1-cycles $A = \{A_1, \dots, A_\fg\}$ on $\Cbar_q$ determined by genus-zero mirror symmetry, where $\fg$ is the genus of $\Cbar_q$. The collection $A$ is extended to a symplectic basis of $H_1(\Cbar_q;\bC)$ after adding 1-cycles $B = \{B_1, \dots, B_\fg\}$. See Section \ref{sec:CycleConvention}.

\begin{itemize}[leftmargin=2em,labelsep=0.5em]
    \item (Closed potentials \cite{EO15,flz2020remodeling}) For $g \in \bZ_{\ge 0}$, the genus-$g$ Gromov-Witten potential $F_g$ of $\cX$ and free energy $\chF_g$ from topological recursion are related by 
    $$
        F_g = (-1)^{g-1} \chF_g
    $$ 
    (up to leading orders for $g =0, 1$) under the closed mirror map relating the A-/B-model moduli parameters. See Theorem \ref{thm:ClosedMirror}.

    \item (Open potentials \cite{EO15,flz2020remodeling,FLYZ-multi}) 
    An \emph{open phase} in $\cX$ is a pair $\bfeta = (\cL, \nabla)$ of an Aganagic-Vafa brane $\cL$ together with a flat $U(1)$-connection $\nabla$ on it (see Section \ref{sec:av-branes}). It determines a connected local region on the mirror curve $C_q$. For $g \in \bZ_{\ge 0}$, $n \in \bZ_{\ge 1}$, and $n$ open phases, the A-model open potential $F_{g,n}$ is a generating function of genus-$g$ open Gromov-Witten invariants with $n$ boundary conditions specified by the open phases (see Section \ref{sec:OpenGW}). The B-model open potential $\chF_{g,n}$ is obtained by a \emph{local expansion} of $\omega_{g,n}$ on the corresponding region in $C_q^n$ (see Section \ref{sec:BmodelFgn}). We have
    $$
        F_{g,n} = (-1)^{g-1+n} \chF_{g,n}
    $$
    under the closed mirror map and the open mirror map relating the A-/B-model open moduli parameters. See Theorem \ref{thm:OpenMirror}.

    \item (Equivariant descendant potentials with integral structures \cite{FLYZ-descendant}) Let $\bT'$ be the Calabi-Yau torus of $\cX$. For $g \in \bZ_{\ge 0}$, $n \in \bZ_{\ge 1}$, the A-model descendant potential $Z_{g,n}(\cE_1, \dots, \cE_n)$ is a generating function of $\bT'$-equivariant descendant Gromov-Witten invariants with the $i$-th insertion framed by a $K$-theory element $\cE_i \in K^+_{\bT'}(\cX)$ which provides the A-model integral structure (see Section \ref{sec:AmodelZgn}). The B-model descendant potential $\chZ_{g,n}(\gamma_1, \dots, \gamma_n)$ is the \emph{oscillatory integral} of $\omega_{g,n}$ along integral cycles $\gamma_i \in H_1(\tC_q,  \Re (\hx) \gg 0; \bZ)$ on the $\bT'$-equivariant mirror curve $\tC_q$ with a superpotential $\hx$ (see Section \ref{sec:BmodelZgn}). We have
    $$
        Z_{g,n} = (-1)^{g-1+n} \chZ_{g,n}
    $$
    under the closed mirror map and an isomorphism $K^+_{\bT'}(\cX) \cong H_1(\tC_q,  \Re (\hx) \gg 0; \bZ)$ identifying the integral structures. See Theorem \ref{thm:DescendantMirror}.

    \item (Primary potentials) For $g \in \bZ_{\ge 0}$, $n \in \bZ_{\ge 1}$ with $2g-2+n>0$, the A-model primary potential $P_{g,n}(\alpha_1, \dots, \alpha_n)$ is a generating function of Gromov-Witten invariants with primary insertions $\alpha_i \in H_{\CR}^2(\cX;\bC)$ in the second Chen-Ruan cohomology (see Section \ref{sec:ClosedGW}). The B-model primary potential $\chP_{g,n}(\gamma_1, \dots, \gamma_n)$ is the \emph{period integral} of $\omega_{g,n}$ along $\gamma_i$ in a group $R_1(C_q;\bC)$ of 1-cycles on $C_q$ (see Section \ref{sec:BmodelPgn}). We state the mirror correspondence in a theorem below since it is a new result of this paper. The proof is based on the \emph{special geometry} property of topological recursion.

\end{itemize}

\begin{theorem}[={\bf Theorem \ref{thm:PrimaryMirror}}) (All-genus primary mirror theorem]\label{thm:IntroPrimaryMirror}
There is an injective homomorphism
$$
    \mir_B \colon H^2_{\CR}(\cX; \bC) \longrightarrow R_1(C_q;\bC),
$$
with image equal to the subgroup of \emph{B-cycles}, such that 
$$
    P_{g,n}(\alpha_1, \dots, \alpha_n) = (-1)^{g-1}  \chP_{g,n}(\mir_B(\alpha_1), \dots, \mir_{B}(\alpha_n) ) 
$$
under the closed mirror map.
\end{theorem}

The above all-genus mirror symmetry framework allows us to study CTC and HAE for the different types of Gromov-Witten theories from the B-model point of view. The higher-genus B-model provided by topological recursion is \emph{global} and \emph{analytic}, which realizes the CTC as analytic continuation among different limit points in the B-model moduli space corresponding to different $K$-equivalent toric Calabi-Yau 3-orbifolds. The global perspective is also required in the geometric setup of the HAE and in the construction of anti-holomorphic completions in general orbifold phases. We now state the main results on the two fronts and discuss the proofs in more detail.

\subsection{Main results: Crepant Transformation Conjecture}\label{sec:IntroCTC}
Let $\cX_+$ and $\cX_-$ be a pair of $K$-equivalent semi-projective toric Calabi-Yau 3-orbifolds and, as a basic step, suppose they differ by a single wall-crossing in the secondary fan which gives the wall-and-chamber structure of GIT stability conditions. Then $\cX_\pm$ differ by either a flop or a crepant partial resolution. The two adjacent chambers correspond to two local charts $\cM_\pm$ on the secondary variety, with local coordinates $q_\pm$ respectively, containing the limit points $P_\pm$ defined by $q_\pm = 0$. The two charts glue to a \emph{global B-model moduli space} $\cM$ under a change of coordinates between $q_\pm$, explicitly given in \eqref{eqn:qChange}. The mirror curves $C_{q_\pm}$ of $\cX_\pm$ glue to a global family $C_q$ of curves over $\cM$ whose generic fiber is smooth. The topological recursion invariants $\omega_{g,n}^\pm$ on $C_{q_\pm}$ turn into global families of differentials on $C_q$. 

The key ingredient in our results on the CTC is the computation of the analytic continuation of topological recursion, along a path in $\cM$ from the limit point $P_-$ to $P_+$. We take the particular path used by \cite{CIJ18} in their proof of the genus-zero CTC in the closed sector. Analytic continuation along this path gives rise to a symplectic transformation $\bU_{\bT'}$ on (a localized version of) the $\bT'$-equivariant Givental spaces $H^*_{\CR, \bT'}(\cX_\pm; \bC)\laurent{z^{-1}}$ that is compatible with the Fourier-Mukai transform on the $K$-groups and is explicitly computed. The transformation $\bU_{\bT'}$ and its non-equivariant limit $\bU$ also controls the Gauss-Manin parallel transport of cycles on $C_q$ along the path via genus-zero mirror symmetry.

We first determine the analytic continuation of the fundamental bidifferential $B_\pm(p,p') = \omega_{0,2}^\pm(p,p')$. Let $A_\pm = \{A_{\pm, 1}, \dots, A_{\pm, \fg}\}$, $B_\pm = \{B_{\pm, 1}, \dots, B_{\pm, \fg}\}$ be the preferred symplectic basis of $H_1(\Cbar_{q_\pm};\bC)$. The parallel transport of $A_-, B_-$ along the path above differs from $A_+, B_+$ by a symplectic, or modular, transformation that can be computed from $\bU$. We have
$$
	B_{+}(p,p') = B_{-}(p,p')+ \frac{1}{2\pi\sqrt{-1}} \omega^-(p')^T\kappa \omega^-(p)
$$
under analytic continuation, where $\kappa$ is a symmetric $\fg \times \fg$ matrix determined by the modular change of cycles and $\omega^- = [\omega_i^-]$ is the column vector of holomorphic 1-forms normalized by $A_-$ (see Section \ref{sec:ACofTR}). Based on this computation, we further analyze the graph sum formula of \cite{DOSS14} for $\omega_{g,n}^\pm$, in which $B_\pm(p,p')$ controls the edge factors, and obtain the following graph sum formula for the analytic continuation of topological recursion.

\begin{theorem}[={\bf Theorems \ref{thm:BCTC}, \ref{thm:ACofFg}}) (Analytic continuation of topological recursion]\label{thm:IntroACofTR}
For $g \in \bZ_{\ge 0}$, $n \in \bZ_{\ge 1}$ with $2g-2+n>0$, we have
$$
	\omega_{g,n}^+= \sum_{I\sqcup J=\{1,\dots,n\}} \sum_{\vGa\in\bGa_{g,I,J}} \frac{1}{|\Aut(\vGa)|} 
	\prod_{v \in V(\Ga)} \omega_{g(v),I(v)}^-
	\prod_{e \in E(\Ga)}\frac{(\partial^{v_2(e)}_{t^-_c})^T\kappa \partial^{v_1(e)}_{t^-_c}}{-2\pi\sqrt{-1}}
	\prod_{j\in J} \frac{\omega^-(p_j)^T\kappa\partial^{v(l_j)}_{t^-_c}}{2\pi\sqrt{-1}}
$$
under analytic continuation. For $g \in \bZ_{\ge 2}$, we have
$$	
    \chF_g^+ = \sum_{\vGa \in \bGa_g} \frac{1}{|\Aut(\vGa)|} 
	\prod_{v \in V(\Ga)} \chF_{g(v)}^-
	\prod_{e \in E(\Ga)}\frac{(\partial^{v_2(e)}_{t^-_c})^T\kappa \partial^{v_1(e)}_{t^-_c}}{-2\pi\sqrt{-1}}
$$
under analytic continuation.
\end{theorem}

Here, $\bGa_{g,I,J}$ is a set of genus-$g$ decorated graphs with $n$ leaves split into two types, indexed by the sets $I$ and $J$, and $\bGa_g$ is a set of genus-$g$ decorated graphs without leaves. For a vertex $v \in V(\Ga)$, $\omega_{g(v),I(v)}^-$ is a copy of $\omega_{g',n'}^-$ for some $g' \le g$, $n' \le n$ defined on the factors of $(C_{q_+})^n$ indexed by $I(v) \subseteq I$. Moreover, $\partial_{t^-_c} = [\partial_{t^-_i}]$ is a column vector of differential operators with respect to the \emph{flat coordinates} $t^-_i$ given by the periods of the cycles $A_-$, and the superscript records the vertex associated to a half edge or leaf on which the operators act. In short, the graph sum formula expresses the difference between $\omega_{g,n}^+$ and $\omega_{g,n}^-$ in terms of derivatives of lower $\omega_{g',n'}^-$ and leaf terms. See Sections \ref{sec:ACofTR}, \ref{sec:ACofFg} for additional details and discussions.

We derive the all-genus CTC as a consequence of Theorem \ref{thm:IntroACofTR}. Specifically, we extract the different types of B-model potentials from the two sides of the graph sum formulas, with special care taken for the leaf terms. We then apply the mirror symmetry framework discussed in Section \ref{sec:TRBackground} to obtain relations on the A-model potentials. Our results in the closed sector are as follows.

\begin{theorem}[={\bf Theorem \ref{thm:ClosedCTC}}) (All-genus closed CTC]\label{thm:IntroClosedCTC}
For $g \in \bZ_{\ge 2}$, we have
$$
    F_g^+ = \sum_{\vGa \in \bGa_g} \frac{1}{|\Aut(\vGa)|} 
    \prod_{v \in V(\Ga)} F_{g(v)}^-
    \prod_{e \in E(\Ga)}\frac{(\partial^{v_2(e)}_{t^-_c})^T\kappa \partial^{v_1(e)}_{t^-_c}}{2\pi\sqrt{-1}}
$$
under the closed mirror map and analytic continuation.
\end{theorem}

Similar to the B-model setting, the graph sum formula expresses the difference between $F_g^+$ and $F_g^-$ in terms of derivatives of lower $F_{g'}^-$. The phenomenon will also appear in all the other CTC statements below. Theorem \ref{thm:IntroClosedCTC} agrees with the formula predicted by Aganagic-Bouchard-Klemm \cite{ABK08} and was proved for the example of $K_{\bP^2} \to [\bC^3/\bZ_3]$ by Coates-Iritani \cite{CI21}.

\begin{theorem}[={\bf Theorem \ref{thm:PrimaryCTC}}) (All-genus primary CTC]\label{thm:IntroPrimaryCTC}
Let $g \in \bZ_{\ge 0}$, $n \in \bZ_{\ge 1}$ with $2g-2+n>0$. Let $\alpha_{\pm,i} \in H_{\CR}^2(\cX_\pm;\bC)$ be corresponding elements under $\bU$ and $\gamma_{-, i} = \mir_B(\alpha_{-, i})$. We have
\begin{align*}
    P^+_{g,n}(\alpha_{+,1}, \dots, \alpha_{+,n}) = \sum_{I\sqcup J=\{1,\dots,n\}} \sum_{\vGa\in\bGa_{g,I,J}} 
    & \frac{1}{|\Aut(\vGa)|} 
    \prod_{v \in V(\Ga)} P^-_{g(v),I(v)} \left(\alpha_{-,i}: i \in I(v) \right)\\
    & \prod_{e \in E(\Ga)}\frac{(\partial^{v_2(e)}_{t^-_c})^T\kappa \partial^{v_1(e)}_{t^-_c}}{2\pi\sqrt{-1}}
    \prod_{j\in J} \frac{ (\partial_{t^-_c} \chP^-_{0,1}(\gamma_{-,j}))^T \kappa\partial^{v(l_j)}_{t^-_c}}{2\pi\sqrt{-1}}
\end{align*}
under the closed mirror map and analytic continuation.
\end{theorem}

Any $P^-_{g(v),I(v)}$ with $I(v) = \emptyset$ in the formula is understood as the closed potential $F^-_{g(v)}$. We note that a B-model factor $\partial_{t^-_c} \chP^-_{0,1}$ is kept in the leaf term since primary mirror symmetry only holds in the stable range. See \eqref{eqn:P01Derivative} for details.

\begin{theorem}[={\bf Theorem \ref{thm:DescendantCTC}}) (All-genus descendant CTC]\label{thm:IntroDescendantCTC}
Let $g \in \bZ_{\ge 0}$, $n \in \bZ_{\ge 1}$, and take corresponding elements $\cE_{\pm,i} \in K^+_{\bT'}(\cX_\pm)$ under the Fourier-Mukai transform. We have
$$
    Z^+_{0,1}(\cE_{+,1}) = Z^-_{0,1}(\cE_{-,1}), \quad
    Z^+_{0,2}(\cE_{+,1},\cE_{+,2})
    = Z^-_{0,2}(\cE_{-,1},\cE_{-,2}) - \frac{1}{2\pi\sqrt{-1}}(\partial_{t^-_c} Z^-_{0,1}(\cE_{-,2}))^T \kappa \partial_{t^-_c} Z^-_{0,1}(\cE_{-,1}),
$$
and for $2g-2+n>0$
\begin{align*}
    Z^+_{g,n}(\cE_{+,1}, \dots, \cE_{+,n}) = \sum_{I\sqcup J=\{1,\dots,n\}} \sum_{\vGa\in\bGa_{g,I,J}} 
    & \frac{(-1)^{|J|}}{|\Aut(\vGa)|} 
    \prod_{v \in V(\Ga)} Z^-_{g(v),I(v)}(\cE_{-,i}: i \in I(v))\\
    & \prod_{e \in E(\Ga)}\frac{(\partial^{v_2(e)}_{t^-_c})^T\kappa \partial^{v_1(e)}_{t^-_c}}{2\pi\sqrt{-1}}
    \prod_{j\in J} \frac{ (\partial_{t^-_c} Z^-_{0,1}(\cE_{-,j}))^T \kappa\partial^{v(l_j)}_{t^-_c}}{2\pi\sqrt{-1}}
\end{align*}
under the closed mirror map and analytic continuation.
\end{theorem}

Any $Z^-_{g(v),I(v)}$ with $I(v) = \emptyset$ in the formula is understood as the closed potential $F^-_{g(v)}$. Theorem \ref{thm:IntroDescendantCTC} demonstrates the compatibility of the CTC and the integral structures provided by the equivariant $K$-group in the higher-genus setting, which is based on the compatibility of the Fourier-Mukai transform and parallel transport of \emph{integral} cycles.

In the open sector, we need to track how Aganagic-Vafa branes in $\cX_\pm$ transform with the crepant transformation and thereby determine the correspondence of open phases. The correspondence is natural when the brane is disjoint from the exceptional locus of the crepant transformation. A more interesting scenario is when an orbifold brane gets resolved into two branes under a partial resolution between $\cX_\pm$, as already considered in \cite{Yu-ctc}, in which case the correspondence of open phases is determined by the parallel transport of their corresponding regions on the mirror curve (see Section \ref{sec:OpenGM}). Indeed, the formulation via open phases comes in handy here since each phase gives rise to a \emph{connected} region. The change of open moduli parameters under the above correspondence of open phases is explicitly given in \eqref{eqn:hXchange}. Our result on the open CTC is as follows.

\begin{theorem}[={\bf Theorem \ref{thm:OpenCTC}}) (All-genus open CTC]\label{thm:IntroOpenCTC}
Let $g \in \bZ_{\ge 0}$, $n \in \bZ_{\ge 1}$, and take corresponding open phases $\bfeta_{\pm,i}$ in $\cX_\pm$ with open moduli parameters $\tX_{\pm,i}$. We have
$$
    F^+_{0,1}(\tX_{+,1}) = F^-_{0,1}(\tX_{-,1}), \quad
    F^+_{0,2}(\tX_{+,1},\tX_{+,2})
		= F^-_{0,2}(\tX_{-,1},\tX_{-,2}) - \frac{1}{2\pi\sqrt{-1}}(\partial_{t^-_c} F^-_{0,1}(\tX_{-,2}))^T \kappa \partial_{t^-_c} F^-_{0,1}(\tX_{-,1}),
$$
and for $2g-2+n>0$
\begin{align*}
    F^+_{g,n}(\tX_{+,1}, \dots, \tX_{+,n}) = \sum_{I\sqcup J=\{1,\dots,n\}} \sum_{\vGa\in\bGa_{g,I,J}} 
    & \frac{(-1)^{|J|}}{|\Aut(\vGa)|} 
    \prod_{v \in V(\Ga)} F^-_{g(v),I(v)} \left(\tX_{-,i}: i \in I(v) \right)\\
    & \prod_{e \in E(\Ga)}\frac{(\partial^{v_2(e)}_{t^-_c})^T\kappa \partial^{v_1(e)}_{t^-_c}}{2\pi\sqrt{-1}}
    \prod_{j\in J} \frac{ (\partial_{t^-_c} F^-_{0,1}(\tX_{-,j}))^T \kappa\partial^{v(l_j)}_{t^-_c}}{2\pi\sqrt{-1}}
\end{align*}
under the open-closed mirror map and analytic continuation.
\end{theorem}

Any $F^-_{g(v),I(v)}$ with $I(v) = \emptyset$ in the formula is understood as the closed potential $F^-_{g(v)}$.

\subsection{Main results: holomorphic anomaly equations}\label{sec:IntroHAE}
Let $\cX$ be a semi-projective toric Calabi-Yau 3-orbifold and consider the higher-genus B-model given by topological recursion on the mirror curve. We construct the anti-holomorphic completion $\tF_g$ of the B-model potential $\chF_g$, and analogously $\tF_{g,n}$, $\tZ_{g,n}$, $\tP_{g,n}$, required by the HAE.

The construction begins with the anti-holomorphic completion of the differentials $\omega_{g,n}$. First suppose $\cX$ is \emph{smooth}. Under this assumption, the preferred symplectic basis $A$, $B$ of $H_1(\Cbar_q;\bC)$ can be taken to be \emph{geometric} cycles, i.e., contained in $H_1(\Cbar_q;\bZ)$. In this case, we may modify $A$, $B$ into another symplectic basis $\tA$, $\tB$ of $H_1(\Cbar_q;\bC)$ such that the fundamental bidifferential $B(p,p')$ turns into the non-holomorphic \emph{Schiffer kernel} $\tB(p,p')$, as in \cite{EO07}. The bidifferential $\tB(p,p')$ is independent of modular changes of the original cycles $A,B$ and is thus globally defined over the B-model moduli space. The original bidifferential $B(p,p')$ appears in the holomorphic limit of $\tB(p,p')$. The topological recursion invariants $\tomega_{g,n}$ defined from $\tB(p,p')$ are then anti-holomorphic completions of $\omega_{g,n}$.

When $\cX$ is in general an \emph{orbifold}, it may not be possible to choose the cycles $A$, $B$ to be geometric and thus the above modification process cannot be applied directly. We again adopt the global perspective on the B-model and consider a smooth toric Calabi-Yau 3-fold $\cX_0$ that is $K$-equivalent to $\cX$. Such $\cX_0$ may be obtained by a crepant resolution. The global, modular invariant bidifferential $\tB(p,p')$ constructed from $\cX_0$ and the resulting $\tomega_{g,n}$ may then be used in the orbifold phase $\cX$ as the anti-holomorphic completions of $B(p,p')$, $\omega_{g,n}$ respectively. We give an explicit description of a limit on $\tB(p,p')$ in which $B(p,p)$ appears and refer to it still as the holomorphic limit. See Definition \ref{sec:HolLim} for additional details on this limit.

We derive a graph sum formula, analogous to Theorem \ref{thm:IntroACofTR}, that computes the anti-holomorphic completion. The starting point of the formula is the relation
$$
	\tB(p,p') = B(p,p')+ \frac{1}{2\pi\sqrt{-1}} \omega(p')^T \eta \omega(p)
$$
between the bidifferentials, where $\eta$ is a symmetric $\fg \times \fg$ matrix determined in the process of the construction above and $\omega = [\omega_i]$ is the column vector of holomorphic 1-forms normalized by $A$ (see Section \ref{sec:completion}).

\begin{theorem}[={\bf Theorems \ref{thm:CompletionGraphSum}, \ref{thm:CompletionGraphSumFg}}) (Graph sum formula for anti-holomorphic completion]\label{thm:IntroCompletionGraphSum}
For $g \in \bZ_{\ge 0}$, $n \in \bZ_{\ge 1}$ with $2g-2+n>0$, we have
$$
	\tomega_{g,n} = \sum_{I\sqcup J=\{1,\dots,n\}} \sum_{\vGa\in\bGa_{g,I,J}} \frac{1}{|\Aut(\vGa)|} 
	\prod_{v \in V(\Ga)} \omega_{g(v),I(v)}
	\prod_{e \in E(\Ga)}\frac{(\partial^{v_2(e)}_{t_c})^T \eta \partial^{v_1(e)}_{t_c}}{-2\pi\sqrt{-1}}
	\prod_{j\in J} \frac{\omega(p_j)^T \eta \partial^{v(l_j)}_{t_c}}{2\pi\sqrt{-1}}.
$$
For $g \in \bZ_{\ge 2}$, we have
$$	
	\tF_g = \sum_{\vGa \in \bGa_g} \frac{1}{|\Aut(\vGa)|} 
	\prod_{v \in V(\Ga)} \chF_{g(v)}
	\prod_{e \in E(\Ga)}\frac{(\partial^{v_2(e)}_{t_c})^T\eta \partial^{v_1(e)}_{t_c}}{-2\pi\sqrt{-1}}.
$$
\end{theorem}

The formula for $\tF_g$ again agrees with the prediction by \cite{ABK08}. 

Let $\tF_{g,n}$, $\tZ_{g,n}$, $\tP_{g,n}$ be the B-model potentials defined from $\tomega_{g,n}$ in the respective ways, which serve as the anti-holomorphic completions of $\chF_{g,n}$, $\chZ_{g,n}$, $\chP_{g,n}$ respectively. With the above construction and computation of the anti-holomorphic completion and holomorphic limit in general orbifold phases, we obtain the following alternative formulation of the CTC.

\begin{theorem}[={\bf Theorems \ref{thm:ClosedCTCbyCompletion}-\ref{thm:OpenCTCbyCompletion}}) (All-genus CTC via anti-holomorphic completion]\label{thm:IntroCTCbyCompletion}
Let $\cX_\pm$ be $K$-equivalent semi-projective toric Calabi-Yau 3-orbifolds. For $g,n \in \bZ_{\ge 0}$ with $2g-2+n \ge 0$, the Gromov-Witten potentials $F_g^+$, $F_{g,n}^+$, $Z_{g,n}^+$, $P_{g,n}^+$ of $\cX_+$ are respectively obtained from their counterparts for $\cX_-$ by taking the anti-holomorphic completion, analytic continuation, and the holomorphic limit in the $\cX_+$ phase, under the mirror map.
\end{theorem}

We now come to the HAE. For the topological recursion invariants of a general family of spectral curves, the anti-holomorphic dependence of the non-holomorphic invariants arising from the Schiffer kernel was studied by Eynard-Orantin-Mari\~no \cite{EOM07} in connection to matrix models. In order to adapt their study to the case of mirror curves of toric Calabi-Yau 3-orbifolds, we first establish the following B-model geometric setup. Recall that the mirror curve $C_q$ of $\cX$ is defined over the secondary variety which serves as the global B-model moduli space. 
The compactified mirror curve $\Cbar_q$ is a hypersurface
in a projective toric surface $\bS_P$.
Let $\cM_0$ be the locus of the $B$-model moduli space where (1) $\Cbar_q$ is smooth and intersects
$\partial \bS_P=\bP_P\setminus (\bC^*)^2$ transversally at $\fn$ points, and (2) the ramification divisor $R_q\subset C_q$ of $\hx$ is reduced. Let $V_{6g-4+2n}$ be the holomorphic vector bundle over $\cM_0$ whose fiber over $q\in \cM_0$ is
$$
H^0(\Cbar_q, \Omega_{\Cbar_q}((6g-4+2n)R_q)). 
$$
Then $V_{6g-4+2n}^{\otimes n}$ is a holomorphic vector bundle over $\cM_0$
whose fiber over $q\in \cM_0$ is
$$
H^0(\Cbar_q, \Omega_{\Cbar_q}((6g-4+2n)R_q))^{\otimes n}
\cong H^0\left(\Cbar_q^n, \Omega_{\Cbar_q}((6g-4+2n)R_q)^{\boxtimes n}\right).
$$
The anti-holomorphic completion $\tomega_{g,n}$ is a $C^\infty$ section 
of $V_{6g-4+2n}^{\otimes n}$. 
In Sections \ref{sec:B-model-D-modules}, \ref{sec:HAEResults}, we provide a detailed construction of the connection on this vector bundle and covariant derivatives of the sections with respect to coordinates on $\cM_0$.
The computation of \cite{EOM07} then implies the HAE
$$
    \partial_{\bar{k}}\tomega_{g,n}(p_1,\dots,p_n) = \frac{1}{2}C^{ij}_{\bar{k}}\left(D_iD_j\tomega_{g-1,n}+\sum^{'}_{
    \substack{g_1+g_2=g \\ I\sqcup J=\{1,\dots,n\}}}D_i\tomega_{g_1,|I|}(p_I)D_j\tomega_{g_2,|J|}(p_J)\right)
$$
for $g,n \in \bZ_{\ge 0}$ with $2g-2+n > 0$, where the tensor $C^{ij}_{\bar{k}}$ 
and the covariant derivative $D$
are defined in Section \ref{sec:HAEResults}, and 
the sum $\sum^{'}$ excludes the cases $(g_1,|I|)=(0,0),(g_2,|J|)=(0,0)$. 
We derive the HAE for the different types of B-model potentials based on the above equation. To make sense of the action of $D$ on the potentials, we observe that $\tF_g$ is a global section of the trivial line bundle $\cO_{\cM_0}$ while $\tP_{g,n}$ and $\tZ_{g,n}$ are sections of the trivial line bundle over a simply-connected open region $U \subset \cM_0$. As for the open potentials $\tF_{g,n}$, they are sections of the trivial line bundle over an extension of the base $U$ that incorporates the open moduli parameters. We obtain the following results.

\begin{theorem}[={\bf Theorems \ref{thm:ClosedHAE}-\ref{thm:OpenEHAE}}]\label{thm:IntroHAE}
For $g,n \in \bZ_{\ge 0}$ with $2g-2+n > 0$, the following statements hold:
\begin{itemize}
    \item \emph{(Closed HAE \cite{EOM07})}
    $$
        \partial_{\bar{k}}\tF_g=\frac{1}{2}C^{ij}_{\bar{k}}\left(D_iD_j\tF_{g-1}+\sum_{\substack{g_1+g_2=g\\g_1,g_2\geq 1}}D_i\tF_{g_1}D_j\tF_{g_2}\right).
    $$

    \item \emph{(HAE with primary insertions)}
    $$
        \partial_{\bar{k}}\tP_{g,n} = \frac{1}{2}C^{ij}_{\bar{k}}\left(D_iD_j\tP_{g-1,n} + \sum^{'}_{\substack{g_1+g_2=g \\ I\sqcup J=\{1,\dots,n\}}} D_i\tP_{g_1,|I|} D_j\tP_{g_2,|J|}\right).
    $$

    \item \emph{(HAE with equivariant descendant insertions)}
    $$
    	\partial_{\bar{k}}\tZ_{g,n} = \frac{1}{2}C^{ij}_{\bar{k}}\left(D_iD_j\tZ_{g-1,n} + \sum^{'}_{\substack{g_1+g_2=g\\ I\sqcup J=\{1,\dots,n\}}} D_i\tZ_{g_1,|I|} D_j\tZ_{g_2,|J|}\right).
    $$

    \item \emph{(Extended HAE for open potentials)}
    $$
	    \partial_{\bar{k}}\tF_{g,n}=\frac{1}{2}C^{ij}_{\bar{k}}\left(D_iD_j\tF_{g-1,n}+\sum^{'}_{\substack{g_1+g_2=g\\ I\sqcup J=\{1,\dots,n\}}}D_i\tF_{g_1,|I|}D_j\tF_{g_2,|J|}\right).
    $$
\end{itemize}

\end{theorem}

\begin{remark}\rm{
In the BCOV theory \cite{BCOV93,BCOV94} for compact Calabi-Yau 3-folds, the non-holomorphic $\tF_g$ is a section of $\cL^{2-2g}$ over the B-model moduli space $\cM$ where $\cL$ is the vacuum line bundle in the physics literature.
The fiber of $\cL^\vee =\cL^{-1}$ over $q \in \cM$ is $H^0(\check{\cX}_q, \Omega^3_{\check{\cX}_q})$ (see, e.g., \cite{Liu21, ST26}).  
By contrast, the Hori-Vafa mirror of 
a toric Calabi-Yau 3-fold is a family of non-compact Calabi-Yau 3-folds
$\check{\cX}_q$ parametrized by $q\in \cM$, 
$H^0(\check{\cX}_q,\Omega^3_{\check{\cX}_q})$ is an infinite-dimensional complex vector space, and the non-holomorphic $\tF_g$'s are sections of the trivial line bundle.
}
\end{remark}

\begin{remark}\rm{
For the open geometries on compact Calabi-Yau 3-folds studied by \cite{Walcher09,AL07}, the open potentials do not involve additional open moduli parameters and the non-holomorphic $\tF_{g,n}$ is predicted to be a section of $\cL^{2-2g-n}$. By contrast, in the non-compact, toric case, the consideration of Aganagic-Vafa branes introduces additional open moduli parameters and $\tF_{g,n}$ is a section of the trivial line bundle over an extended base. We also note that the extended HAE in the compact and the toric cases are different in terms of how the disk potentials enter the equations.
}\end{remark}


\subsection{Outline of the paper}

In Section \ref{sec:Geometry}, we review the geometry of semi-projective toric Calabi-Yau 3-orbifolds and crepant transformations arising from wall-crossings in the secondary fan. In Section \ref{sec:AModel}, we recall the basics of Gromov-Witten theory and define the different types of A-model potentials. In Section \ref{sec:BModel}, we study the higher-genus B-model given by topological recursion and define the B-model potentials. In Section \ref{sec:MirrorSymmetry}, we discuss the all-genus mirror symmetry framework in Section \ref{sec:TRBackground} and in particular prove the primary mirror theorem (Theorem \ref{thm:IntroPrimaryMirror}). In Section \ref{sec:Global}, we study the global B-model moduli space and the analytic continuation of topological recursion (Theorem \ref{thm:IntroACofTR}). In Section \ref{sec:CTC}, we prove the main results on the all-genus CTC discussed in Section \ref{sec:IntroCTC}. In Section \ref{sec:HAE}, we prove the main results on the HAE discussed in Section \ref{sec:IntroHAE}.

\subsection{Acknowledgments}
The authors would like to thank the Simons Collaboration on Homological Mirror Symmetry and the University of Miami (Homological Mirror Symmetry and Topological Recursion in 2020), Simons Center for Geometry and Physics (2023 Simons Math Summer Workshop and Recent Developments in Higher Genus Curve Counting in 2025), and Les Houches School of Physics (Quantum Geometry in 2024) for their support and hospitality, where important progress of this work was made during these programs.

The work of the first author is partially supported by National Key R\&D Program of China 2023YFA1009803, NSFC 12125101, NSFC 11890661 and NSFC 11831017. The work of the fourth author is partially supported by NSFC grant No. 12571067 and the Natural Science Foundation of Beijing, China grant No. 1252008.

\subsection*{AI disclaimer} 
No generative AI was used in the mathematical work or the writing of this paper.


\section{Geometry of toric Calabi-Yau 3-orbifolds and crepant transformations} \label{sec:Geometry}

In this section, we review the geometry of semi-projective toric Calabi-Yau 3-orbifolds and their crepant transformations. We work over $\bC$ throughout.

\subsection{Toric Calabi-Yau 3-orbifolds}\label{sec:Basics}
We refer to \cite{Fulton93, CLS11} for the theory of toric varieties and \cite{BCS05,FMN10} for the theory of smooth toric Deligne-Mumford (DM) stacks. Let $N \cong \bZ^3$. A toric 3-orbifold $\cX$, i.e., a 3-dimensional smooth toric DM stack with trivial generic stabilizer, is determined by a finite simplicial fan $\Sigma = \Sigma(\cX)$ in $N_\bR \coloneqq N \otimes \bR$. Specifically, $\cX$ is defined by the \emph{stacky fan} $\bSi^{\can} = (N, \Sigma, \beta^{\can})$ which is the canonical stacky fan associated to $\Sigma$. The coarse moduli space $X$ of $\cX$ is the 3-dimensional simplicial toric variety $X$ defined by the fan $\Sigma$, which contains the torus $\bT \coloneqq N \otimes \bC^*$ as a dense open subset. We denote by $\Sigma(d)$ the set of $d$-dimensional cones in $\Sigma$. If
$$
	\Sigma(1) = \{ \rho_1, \dots, \rho_{3+\fp'}\}
$$
is a listing of 1-dimensional cones, then $\beta$ is given by
$$
	\beta^{\can} = (b_1, \dots, b_{3+\fp'})
$$
where $b_i \in N$ is characterized by $\rho_i \cap N = \bZ_{\ge 0} b_i$. In this paper, we make the following assumptions:
\begin{enumerate}[label=(\roman*)]
\item \label{item:CYcondition} $X$ is \emph{Calabi-Yau}: the canonical divisor of $X$ is trivial;

\item \label{item:semiprojcondition} $X$ is \emph{semi-projective}: the $\bT$-action on $X$ has at least one fixed point, and $X$ is projective over its affinization $X_\aff \coloneqq \Spec(H^0(X, \cO_{X}))$.
\end{enumerate}

Let $M \coloneqq \Hom(N, \bZ)$ which is canonically identified with the character lattice $\Hom(\bT, \bC^*)$ of $\bT$. The Calabi-Yau condition \ref{item:CYcondition} implies that there exists $e_3^\vee \in M$ such that $\inner{e_3^\vee,b_i} = 1$ for $i = 1, \dots, 3+\fp'$. We complete this into a $\bZ$-basis $\{e_1^\vee, e_2^\vee, e_3^\vee\}$ of $M$, and let $\{e_1, e_2, e_3\}$ be the dual $\bZ$-basis of $N$. Under this basis, we have coordinates
$$
b_i = (m_i, n_i, 1) \quad \mbox{for } i = 1, \dots, 3+\fp'.
$$
We define $N'\coloneqq \ker (e_3^\vee) \subset N$, and $\bT' \coloneqq N \otimes \bC^*$ is the Calabi-Yau subtorus of $\bT$. 
Let $P \subset N'_\bR\coloneqq N' \otimes \bR$ be the convex hull of $\{(m_i, n_i) : i = 1, \dots, 3+\fp'\}$. The semi-projectivity condition \ref{item:semiprojcondition} implies that the support of the fan $\Sigma$ is the cone over $P \times \{1\}$ in $N_\bR$. The fan $\Sigma$ induces a \emph{regular triangulation} of $P$.

We will also use the characterization of $\cX$ by the \emph{extended stacky fan} \cite{Jiang08} $\bSi^\ext = (N, \Sigma, \beta^\ext)$, where
$$
	\beta^\ext = (b_1, \dots, b_{3+\fp'}, \dots, b_{3+\fp})
$$
is a complete list of lattice points in the polytope $(P \times 1) \cap N$. We denote by
$$
	b_i = (m_i, n_i, 1) \quad \mbox{for } i = 4+\fp', \dots, 3+\fp
$$
the coordinates under the basis $\{e_1, e_2, e_3\}$. We introduce the index sets 
$$
	I_K = I_K(\cX) \coloneqq \{1, \dots, 3+\fp'\}, \qquad I_\orb = I_\orb(\cX)\coloneqq \{1, \dots, 3+\fp\} \setminus I_K,
$$
where $I_K$ indexes $\Sigma(1)$. The list $\beta^\ext$ induces a surjective group homomorphism
$$
	\phi \colon \tN\coloneqq \bigoplus_{i = 1}^{3+\fp} \bZ \tb_i \longrightarrow N, \qquad \tb_i \longmapsto b_i.
$$
Let $\bL \coloneqq \ker (\phi) \cong \bZ^\fp$. We have a short exact sequence of lattices
\begin{equation}\label{eqn:StackyFanSeq}
	\xymatrix{
		0 \ar[r] &\bL \ar[r]^\psi &\tN \ar[r]^\phi & N \ar[r] & 0.
	}
\end{equation}

Applying $- \otimes \bC^*$ to (\ref{eqn:StackyFanSeq}), we obtain a short exact sequence of tori
\begin{equation}\label{eqn:ToriSeq}
	\xymatrix{
		1 \ar[r] & G \ar[r] & \tbT \ar[r] & \bT \ar[r] & 1.
	}
\end{equation}
The inclusion $G \hookrightarrow \tbT = \tN \otimes \bC^*$ induces a $G$-action on $\bC^{3+\fp} = \tN \otimes \bC = \Spec(\bC[Z_1, \dots, Z_{3+\fp}])$. The fan $\Sigma$ determines a dense, open, $\tbT$-invariant subset $U_\Sigma \subseteq \bC^{3+\fp}$ such that we have the quotient presentations $X = U_\Sigma /G$ and $\cX = [U_\Sigma/G]$. The semi-projectivity condition \ref{item:semiprojcondition} implies that the above are GIT quotients.

\subsection{Torus invariant closed substacks and stabilizers}\label{sec:TorusOrbit}
A $d$-dimensional cone $\sigma \in \Sigma(d)$ corresponds to a codimension-$d$ $\bT$-invariant closed subvariety $V(\sigma)$ of $X$ and closed substack $\cV(\sigma)$ of $\cX$. We introduce the notation
$$
	I'_\sigma = \{ i \in \{1, \dots, 3+\fp\} : \rho_i \subset \sigma \}, \qquad I_\sigma = \{1, \dots, 3+\fp\} \setminus I'_\sigma.
$$
We have $|I'_\sigma|= d$ and $|I_\sigma| = 3+\fp - d$. Observe that $I'_\sigma \subseteq I_K$ and $I_\sigma \supseteq I_\orb$. If $\sigma \in \Sigma(3)$, we denote the corresponding $\bT$-fixed point by $p_\sigma \coloneqq V(\sigma)$, $\fp_\sigma \coloneqq \cV(\sigma)$; if $\sigma \in \Sigma(2)$, we denote the corresponding $\bT$-invariant line by $l_\sigma \coloneqq V(\sigma)$, $\fl_\sigma \coloneqq \cV(\sigma)$; if $\sigma = \rho_i \in \Sigma(1)$, we denote the corresponding $\bT$-divisor by $\cD_i \coloneqq \cV(\sigma)$. Let $\iota_\sigma$ denote the ($\bT$-equivariant) inclusions $V(\sigma) \to X$, $\cV(\sigma) \to \cX$. Note that the $\bT'$-action on $X$ or $\cX$ has the same $0$- and $1$-dimensional orbits as the $\bT$-action.

Let $G_\sigma$ denote the generic stabilizer group of $\cV(\sigma)$, which is a finite subgroup of $G$. Let $G_\sigma^* \coloneqq \Hom(G_\sigma, \bC^*)$ be the dual group. There is a canonical identification of finite abelian groups
\begin{equation}\label{eqn:StabId}
	G_\sigma \cong \left. \left( N \cap \sum_{i \in I'_\sigma} \bR b_i \right)  \middle/ \sum_{i \in I'_\sigma} \bZ b_i \right. .
\end{equation}
Define
$$
	\Box(\sigma) \coloneqq \left\{ v \in N: v = \sum_{i \in I'_\sigma} c_ib_i \mbox{ for some } 0 \le c_i<1 \right\}.
$$
Under the identification (\ref{eqn:StabId}), $\Box(\sigma)$ is a set of representatives for $G_\sigma$. For each $v = \sum_{i \in I'_\sigma} c_i(v)b_i \in \Box(\sigma)$, define
$$
	\age(v) = \sum_{i \in I'_\sigma} c_i(v) \quad \in \{0, 1, 2\}.
$$
For $\tau \subseteq \sigma$, the stabilizer group $G_\tau$ is a subgroup of $G_\sigma$, and we have $\Box(\tau) \subseteq \Box(\sigma)$.

Let $\Sigma^c$ be the subset of cones in $\Sigma$ whose interior is contained in the interior of the support of $\Sigma$. A cone $\sigma \in \Sigma$ is in $\Sigma^c$ if and only if $\cV(\sigma)$ is compact. The closed substack
$$
	\cX^c \coloneq \bigcup_{\sigma \in \Sigma^c} \cV(\sigma)
$$
is known as the \emph{core} of $\cX$. It is the preimage of the origin of the affinization $X_\aff$, i.e., the unique $\bT$-fixed point $X_\aff$, under the projection $\cX \to X \to X_\aff$.

\subsection{Character lattices and line bundles}\label{sec:CharLattice}
Applying $\Hom(-, \bZ)$ to (\ref{eqn:StackyFanSeq}) gives a short exact sequence of lattices
$$
	\xymatrix{
		0 \ar[r] & M \ar[r]^{\phi^\vee} & \tM \ar[r]^{\psi^\vee} & \bL^\vee \ar[r] & 0
	}
$$
which are canonically identified with the character lattices of the tori in \eqref{eqn:ToriSeq} respectively. We have
$$
	\tM \cong H^2_{\tbT}(\bC^{3+\fp}; \bZ), \qquad
	\bL^\vee \cong H^2_G(\bC^{3+\fp}; \bZ).
$$
For $i = 1, \dots, 3 + \fp$, let $D_i^{\bT} \in \tM$ (resp. $D_i \in \bL^\vee$) be the $\tbT$-equivariant (resp. $G$-equivariant) Poincar\'e dual of the hyperplane $\{Z_i = 0\}$ in $\bC^{3+\fp}$. Then $\{D_1^\bT, \dots, D_{3+\fp}^\bT\}$ is the $\bZ$-basis of $\tM$ dual to $\{\tb_1, \dots, \tb_{3+\fp}\}$, and $\psi^\vee(D_i^{\bT}) = D_i$ for all $i$. The inclusion $U_\Sigma \subseteq \bC^{3+\fp}$ induces surjective group homomorphisms
\begin{equation}\label{eqn:MapKappa}
	\begin{split}
		&\kappa_\bT\colon \tM \cong H^2_{\tbT}(\bC^{3+\fp};\bZ) \longrightarrow H^2_{\tbT}(U_\Sigma;\bZ) \cong H^2_\bT(\cX;\bZ),\\
		&\kappa\colon \bL^\vee \cong H^2_G(\bC^{3+\fp};\bZ) \longrightarrow H^2_G(U_\Sigma;\bZ) \cong H^2(\cX;\bZ).
	\end{split}
\end{equation}
We have
$$
	\ker(\kappa_\bT) = \bigoplus_{i \in I_\orb} \bZ D_i^\bT, \qquad \ker(\kappa) = \bigoplus_{i \in I_\orb} \bZ D_i.
$$
For each $i \in I_K$, define
$$
	\Dbar_i^\bT\coloneqq \kappa_\bT(D_i^\bT) \in H^2_\bT(\cX;\bZ), \qquad \Dbar_i\coloneqq \kappa(D_i) \in H^2(\cX;\bZ).
$$
Then $\Dbar_i$ is the Poincar\'e dual of the divisor $\cD_i \subset \cX$, and $\Dbar_i^\bT$ is the $\bT$-equivariant Poincar\'e dual. 

Passing to the $\bT'$-equivariant case, we have $H^2_{\bT'}(\cX;\bZ) \cong H^2_\bT(\cX;\bZ) / \bZ(\sum_{i \in I_K} \Dbar_i^\bT)$. Let $\Dbar_i^{\bT'} \in H^2_{\bT'}(\cX;\bZ)$ be the image of $\Dbar_i^\bT$ for $i \in I_K$. Moreover, we have $H^2(\cX;\bZ) \cong H^2_{\bT'}(\cX;\bZ) / M'$ where $M' \coloneqq \Hom(N',\bZ)$ is the character lattice of $\bT'$. The first Chern class homomorphisms
$$
	c_1^{\bT'} \colon \Pic_{\bT'}(\cX) \longrightarrow H^2_{\bT'}(\cX;\bZ), \qquad 
	c_1 \colon \Pic(\cX) \longrightarrow H^2(\cX;\bZ)
$$
are isomorphisms, where $c_1^{\bT'}$ identifies the $\bT'$-equivariant line bundle $\cO_{\cX}(\cD_i)$ with $\Dbar_i^{\bT'}$ for $i \in I_K$. For any cone $\sigma \in \Sigma$, the restriction gives surjective homomorphisms
$$
	\Pic_{\bT'}(\cX) \longrightarrow \Pic_{\bT'}(\cV(\sigma)), \qquad
	\Pic(\cX) \longrightarrow \Pic(\cV(\sigma)).
$$
In particular, if $\sigma \in \Sigma(3)$, the restriction of $\cO_{\cX}(\cD_i)$ to the fixed point $\fp_\sigma$ corresponds to the (rational) $\bT'$-character 
$$
	\sw_{i, \sigma} \coloneqq \Dbar_i^{\bT'} |_{\fp_\sigma} \in M'_{\bQ} \coloneqq M' \otimes \bQ
$$
which is nonzero if and only if $i \in I_\sigma'$.

\subsection{Extended nef, K\"ahler, and Mori cones}\label{sec:NefCones}
For a maximal cone $\sigma \in \Sigma(3)$, define
$
	\bK_\sigma^\vee\coloneqq \bigoplus_{i \in I_\sigma}\bZ D_i
$
which is a sublattice of $\bL^\vee$ of finite index. Define the \emph{extended $\sigma$-nef cone} to be
$$
	\tNef_\sigma \coloneqq \sum_{i \in I_\sigma} \bR_{\ge 0} D_i.
$$
The \emph{extended nef cone} of $\cX$ is defined as
$$
	\tNef(\cX) \coloneqq \bigcap_{\sigma \in \Sigma(3)} \tNef_\sigma
$$
which is a top-dimensional simplicial cone in $\bL_\bR^\vee \coloneqq \bL^\vee \otimes \bR$. Its interior $\tC(\cX)$ is the \emph{extended K\"ahler cone} of $\cX$. Under the map $\kappa\colon \bL_\bR^\vee \to H^2(\cX;\bR) = H^2(X; \bR)$ induced by (\ref{eqn:MapKappa}), the image $C(\cX) = \kappa(\tC(\cX))$ is the \emph{K\"ahler cone} of $\cX$.

For $\sigma \in \Sigma(3)$, let $\bK_\sigma$ be the dual lattice of $\bK_\sigma^\vee$, which is an overlattice of $\bL$ in  $\bL_\bQ\coloneqq \bL \otimes \bQ$:
$$
	\bK_\sigma = \{ \beta \in \bL_\bQ : \inner{D,\beta} \in \bZ \mbox{ for all } D \in \bK_\sigma^\vee \}.
$$
Here, $\inner{-,-}$ is the natural pairing between $\bL_\bQ^\vee$ and $\bL_\bQ$. The quotient group $\bK_\sigma/\bL$ can be identified with the generic stabilizer group $G_\sigma$ of the $\bT$-fixed point $\fp_\sigma$. We define
$$
	\bK\coloneqq \bigcup_{\sigma \in \Sigma(3)} \bK_\sigma
$$
which is a subset of $\bL_\bQ$ that contains $\bL$.

For $\sigma \in \Sigma(3)$, the \emph{extended $\sigma$-Mori cone} $\tNE_\sigma \subseteq \bL_\bR\coloneqq \bL \otimes \bR$ is the dual cone of $\tNef_\sigma \in \bL_\bR^\vee$:
$$
	\tNE_\sigma = \{ \beta \in \bL_\bR : \inner{D, \beta} \ge 0 \mbox{ for all } D \in \tNef_\sigma\}.
$$
The \emph{extended Mori cone} of $\cX$ is
$$
	\tNE(\cX) \coloneqq \bigcup_{\sigma \in \Sigma(3)} \tNE_\sigma.
$$
We further define
$$
	\bK_{\eff, \sigma}\coloneqq \bK_\sigma \cap \tNE_\sigma, \qquad \bK_\eff \coloneqq \bK \cap \tNE(\cX) = \bigcup_{\sigma \in \Sigma(3)} \bK_{\eff, \sigma}.
$$

Let $G_\bR$ be the maximal compact subtorus of $G$. Then $\bL_\bR^\vee$ can be canonically identified with the dual of the Lie algebra of $G_\bR$. The action of $G$ on $\bC^{3+\fp}$ induces a Hamiltonian action of $G_\bR$ on the symplectic manifold $(\bC^{3+\fp}, \sqrt{-1}\sum_{i =1}^{3+\fp} dZ_i \wedge d\bar{Z}_i)$ with moment map $\tmu\colon \bC^{3+\fp} \to \bL_\bR^\vee$.
As a complex orbifold, $\cX$ is isomorphic to the symplectic quotient $[\tmu^{-1}(\zeta)/G_\bR]$, where $\zeta$ is a point in the extended K\"ahler cone $\tC(\cX) \subset \bL_\bR^\vee$. The K\"ahler form $\omega(\zeta)$ on $\cX$ depends on $\zeta$ and its K\"ahler class can be identified with the image $\kappa(\zeta) \in H^2(\cX;\bR)$.

Let $\bT_\bR$ (resp. $\bT_\bR'$) be the maximal compact subtorus of $\bT$ (resp. $\bT'$). Then $M_\bR\coloneqq M \otimes \bR$ (resp. $M_\bR'\coloneqq M' \otimes \bR$) can be canonically identified with the dual of the Lie algebra of $\bT_\bR$ (resp. $\bT_\bR'$). The $\bT$-action on $\cX$ restricts to a Hamiltonian $\bT_\bR$-action on the K\"ahler orbifold $(\cX, \omega(\zeta))$, which further restricts to a Hamiltonian $\bT_\bR'$-action. Let $\mu_{\bT_\bR'} \colon \cX \to M_{\bR}'$ be the moment map for the $\bT_\bR'$-action. The \emph{toric graph} of $(\cX, \omega(\zeta))$ is the image of the union of all the $\bT$-fixed points and $1$-dimensional $\bT$-orbits of $\cX$ under $\mu_{\bT_\bR'}$. The vertices (resp. edges) of the toric graph correspond to $3$-dimensional (resp. $2$-dimensional) cones of $\Sigma$.

\subsection{Inertia stack and Chen-Ruan cohomology}\label{sec:ChenRuan}
The inertia components of the toric orbifold $\cX$ are indexed by
$$
	\Box(\cX) \coloneqq \bigcup_{\sigma \in \Sigma} \Box(\sigma) = \bigcup_{\sigma \in \Sigma(3)} \Box(\sigma).
$$
(See Section \ref{sec:TorusOrbit}.) The inertia stack of $\cX$ is
$$
	\cI\cX = \bigsqcup_{v \in \Box(\cX)} \cX_v.
$$
Here, for $v \in \Box(\cX)$, the corresponding inertia component $\cX_v$ is given by $\cV(\sigma_v)$, where $\sigma_v \in \Sigma$ is the minimal cone containing $v$. The dimension of $\cX_v$ is
$$
	\dim \cX_v = 3 - |\{ i \in I_K : c_i(v) \neq 0\}|.
$$
Let
$$
	\inv \colon \cI\cX \longrightarrow \cI\cX, \qquad
	\inv \colon \Box(\cX) \longrightarrow \Box(\cX)
$$
denote the natural involutions.

The Chen-Ruan orbifold cohomology group \cite{CR04} of $\cX$ with coefficients in $\bF = \bQ, \bR$, or $\bC$ is defined to be
$$
	H^*_\CR(\cX;\bF) \coloneqq \bigoplus_{v \in \Box(\cX)} H^*(\cX_v;\bF)[2\age(v)]
$$
where $[2\age(v)]$ is the degree shift by $2\age(v)$. We denote the Chen-Ruan orbifold cup product by $\star_\cX$. For each $v \in \Box(\cX)$, denote by $\one_v \in H^{2\age(v)}_{\CR}(\cX;\bF)$ the unit for the component $\cX_v$. 


Over $\bF$, the Chen-Ruan orbifold cohomology group of $\cX$ \emph{with compact support} is defined to be
$$
	H^*_{\CR,c}(\cX;\bF) \coloneqq \bigoplus_{v \in \Box(\cX)} H^*_c(\cX_v;\bF)[2\age(v)].
$$
There is a perfect pairing
$$
	(-,-)_{\cX} \colon H^*_{\CR,c}(\cX;\bF) \times H^{6-*}_{\CR}(\cX;\bF) \longrightarrow \bF
$$
and a natural degree-preserving map $H^*_{\CR,c}(\cX;\bF) \to H^*_{\CR}(\cX;\bF)$ whose image is denoted by $H^*_{\CR,\nar}(\cX;\bF)$ following \cite{Shoemaker21}. The map $H^2_{\CR,c}(\cX;\bF) \to H^2_{\CR}(\cX;\bF)$ is injective and identifies $H^2_{\CR,c}(\cX;\bF)$ with the subspace of $H^2_{\CR}(\cX;\bF)$ spanned by 
$$
\{ \Dbar_i : \rho_i \in \Sigma^c\} \cup 
\{ \one_{b_i} : i \in I^c_\orb\} 
$$ 
where 
$$
I^c_\orb = \{ i\in I_{\orb}:
\text{ $b_i$ lies in the interior of the support of $\Sigma$} \}\\
= \{ i\in I_{\orb}: \cX_{b_i}\text{ is compact}\}.
$$
The map $H^4_{\CR,c}(\cX;\bF) \to H^4_{\CR}(\cX;\bF)$ is surjective. We have
$$
	H^*_{\CR,\nar}(\cX;\bF) = H^2_{\CR,c}(\cX;\bF) \oplus H^4_{\CR}(\cX;\bF).
$$

Let $\fg\coloneqq |\Int(P) \cap N'|$ be the number of interior lattice points of the polytope $P$ defined in Section \ref{sec:Basics}, and $\fn\coloneqq |\partial P \cap N'|$ be the number of boundary lattice points. Note that $\{b_i: \rho_i \in \Sigma^c \mbox{ or } i \in I_\orb\}$ gives all the interior lattice points of $P$ (or $P \times \{1\}$). We have
\begin{eqnarray*}
	\dim_\bF H^2(\cX;\bF) & = & \fp'  =  |\Sigma(1)| -3,\\
	\dim_\bF H^4_{\CR,c}(\cX; \bF) = \dim_\bF H^2_\CR(\cX;\bF) & = & \fp  =  |P \cap N'| -3 = \fg + \fn -3,\\
	\dim_\bF H^2_{\CR,c}(\cX; \bF) = \dim_\bF H^4_\CR(\cX;\bF) & = & \fg = |\Sigma^c \cap \Sigma(1)| + |I^c_\orb|,\\
	\dim_\bF H^*_\CR(\cX;\bF) & = & 2\mathrm{Area}(P) = 1 + \fp + \fg = 2\fg - 2 + \fn.
\end{eqnarray*}


Let $R_{\bT'}\coloneqq H^*_{\bT'}(\pt;\bC)$ and $S_{\bT'}$ be the field of fractions of $R_{\bT'}$. We have
$$
	R_{\bT'} = \bC[\su_1, \su_2], \qquad S_{\bT'} = \bC(\su_1, \su_2)
$$
where $\su_1, \su_2$ are the characters of $\bT'$ corresponding to the images of $e_1^\vee, e_2^\vee$ under the projection $M \to M'$. As an $R_{\bT'}$-module, the $\bT'$-equivariant Chen-Ruan orbifold cohomology (with $\bC$-coefficients) is defined to be
$$
	H^*_{\CR, {\bT'}}(\cX;\bC) \coloneqq \bigoplus_{v \in \Box(\cX)} H^*_{\bT'}(\cX_v;\bC)[2\age(v)].
$$
We abuse notation and use $\star_\cX$ to also denote the $\bT'$-equivariant Chen-Ruan orbifold cup product. The $\bT'$-equivariant Poincar\'e pairing $(-,-)_{\cX, {\bT'}}$ on $H^*_{\CR, {\bT'}}(\cX;\bC)$ is defined over $S_{\bT'}$ by localization and is perfect. Over a certain extension $\bST$ of $S_{\bT'}$, the group $H^*_{\CR, {\bT'}}(\cX;\bC)$ together with the product $\star_{\cX}$ and the pairing $(-,-)_{\cX, {\bT'}}$ is a semisimple Frobenius algebra; see, e.g., \cite[Section 2.9]{FLYZ-descendant}.

\subsection{Flags and coordinates}
Let
$$
	F(\Sigma) \coloneqq \{\bff = (\tau, \sigma) : \sigma \in \Sigma(3), \tau \in \Sigma(2), \tau \subset \sigma\}
$$
be the set of \emph{flags} in $\Sigma$. A flag $\bff = (\tau, \sigma)$ corresponds to the inclusion of the $\bT$-fixed point $\fp_\sigma$ (resp. $p_\sigma$) in the $\bT$-invariant line $\fl_\tau$ (resp. $l_\tau$), and the stabilizer groups fit into a short exact sequence
$$
    \xymatrix{
           1 \ar[r] & G_\tau \ar[r] & G_\sigma \ar[r] & \bmu_{\fr_{(\tau,\si)}} \ar[r] & 1
    }
$$
where $G_\tau$ is a cyclic subgroup of order $\fm_\tau \coloneqq |G_\tau|$ and the quotient is a cyclic group of order $\fr_{\bff} \coloneqq \frac{|G_\sigma|}{|G_\tau|}$.
Moreover, $\bff$ determines an ordered triple of indices $(i_1 = i_1^\bff, i_2 = i_2^\bff, i_3 = i_3^\bff)$ in $I_K$ which are characterized by $I_\si' = \{ i_1, i_2, i_3\}$, $I_\tau'=\{ i_2, i_3\}$, and
$b_{i_1}, b_{i_2}, b_{i_3}$ are vertices of a triangle in $P \times \{1\}$ in the counterclockwise order.
This further determines a $\bZ$-basis $\{e_1^{\bff}, e_2^{\bff}, e_3^{\bff}\}$ of $N$ such that
$$
	b_{i_1} = \fr_{\bff} e_1^{\bff}   -\fs_{\bff}e_2^{\bff}  + e_3^{\bff} ,\qquad
	b_{i_2} = \fm_\tau e_2^{\bff}   + e_3^{\bff},\qquad
	b_{i_3} = e_3^{\bff}
$$
for a unique $\fs_{\bff} \in \{0,1,\ldots, \fr_{\bff}-1\}$. We have
$\bZ e_1^{\bff} \oplus \bZ e_2^{\bff} = \bZ e_1\oplus \bZ e_2 = N'$ and $e_1^{\bff}\wedge
e_2^{\bff} = e_1\wedge e_2$. 
For $i = 1, \dots, 3+\fp$, we denote the coordinates of $b_i$ under this basis as $(m_i^{\bff}, n_i^{\bff}, 1)$, where
$$
    m_{i_1}^{\bff} = \fr_{\bff}, \quad n_{i_1}^{\bff} = -\fs_{\bff}, \quad m_{i_2}^{\bff} = \fm_\tau, \quad n_{i_2}^{\bff} = m_{i_3}^{\bff} = n_{i_3}^{\bff} = 0.
$$
Let $\{e_1^{\bff\vee}, e_2^{\bff\vee}, e_3^{\vee}\}$ denote the dual $\bZ$-basis of $M$ and $\su_1^{\bff}, \su_2^{\bff} \in M'$ denote the characters of $\bT'$ corresponding to the images of $e_1^{\bff\vee}, e_2^{\bff\vee}$ under the projection $M \to M'$. We have the changes of bases
$$
    e_1^{\bff} = a_{\bff} e_1 + b_{\bff} e_2, \qquad e_2^{\bff} = c_{\bff} e_1 + d_{\bff} e_2,
$$
$$
    e_1^{\bff\vee} = d_{\bff}e_1^\vee - c_{\bff}e_2^{\vee}, \qquad e_2^{\bff\vee} = -b_{\bff}e_1^\vee + a_{\bff}e_2^{\vee}
$$
for $a_{\bff}, b_{\bff}, c_{\bff}, d_{\bff} \in \bZ$ with $a_{\bff}d_{\bff} - b_{\bff}c_{\bff} = 1$.

For $j = 1,2,3$, let $\sw_{\bff, j} \in M'_{\bQ}$ denote the tangent $\bT'$-weight at $\fp_\sigma$ along the $\bT$-invariant line corresponding to the $2$-cone whose index set is $\{i_1, i_2, i_3\} \setminus \{i_j\}$. Then
$$
    \sw_{\bff, 1} = \frac{1}{\fr_{\bff}} \su_1^{\bff}, \qquad 
	\sw_{\bff,2} = \frac{\fs_{\bff}}{\fr_{\bff}\fm_\tau}\su_1^{\bff} + \frac{1}{\fm_\tau}\su_2^{\bff}, \qquad 
	\sw_{\bff,3} = - \frac{\fs_{\bff} + \fm_\tau}{\fr_{\bff}\fm_\tau}\su_1^{\bff} - \frac{1}{\fm_\tau}\su_2^{\bff}.
$$

We say that a 2-cone $\tau$ is \emph{inner} if it belongs to the subset $\Sigma(2)_c \coloneqq \Sigma^c \cap \Sigma(2)$. In this case, $\fl_\tau$ is compact and $\tau$ is contained in two different $3$-cones $\sigma, \sigma' \in \Sigma(3)$, and we denote the two reference flags by $\bff = (\tau, \sigma)$, $\bff' = (\tau, \sigma')$.\footnote{In \cite{FLYZ-multi}, the two reference flags are denoted by $\bff_\pm = (\tau, \sigma_\pm)$. In this paper, we will use ``$\pm$'' for the two phases of a crepant transformation.} Otherwise, we say that $\tau$ is \emph{outer}. In this case, $\tau$ is contained in a unique 3-cone $\sigma \in \Sigma(3)$ and we use $\bff = (\tau, \sigma)$ as the reference flag.

\subsection{Aganagic-Vafa branes}
\label{sec:av-branes}
For $\tau \in \Sigma(2)$, let $\cL_\tau$ be an associated \emph{Aganagic-Vafa brane}, which is a Lagrangian suborbifold of the K\"ahler orbifold $(\cX, \omega(\zeta))$ such that the unique $\bT$-invariant line it intersects is $\cL_\tau$. Under the symplectic quotient presentation $\cX \cong [\tmu^{-1}(\zeta)/G_{\bR}]$ given in Section \ref{sec:NefCones}, $\cL_\tau$ takes form $[\tL_\tau/G_\bR]$ where
$$
	 \tL = \left\{ (Z_1, \dots, Z_{3+\fp}) \in \tmu^{-1}(\zeta) : \sum_{i=1}^{3+\fp} l_i^1|Z_i|^2 = c_1, \sum_{i=1}^{3+\fp} l_i^2|Z_i|^2 = c_2, \arg(\prod_{i=1}^{3+\fp} Z_i) = c_3 \right\}
$$
for some $l^1, l^2 \in \bZ^{3+\fp}$ satisfying that $\sum_{i=1}^{3+\fp} l_i^1 = \sum_{i=1}^{3+\fp} l_i^2 = 0$ and constants $c_1, c_2, c_3 \in \bR$ chosen so that $\mu_{\bT_\bR'}(\cL)$ is a point in the interior of the edge corresponding to $\tau$ in the toric graph of $\cX$. Let $L_\tau \subset X$ denote the coarse moduli space of $\cL_\tau$. We say that $\cL_\tau$ is inner (resp. outer) if $\tau$ is inner (resp. outer). 

The group of generic stabilizers of $\cL_\tau$ is $G_\tau \cong \bmu_{\fm_\tau}$ and we have $\pi_1(\cL_\tau) \cong \bZ \times G_\tau$. We say that $\cL_\tau$ is \emph{effective} (resp. \emph{ineffective}) if $\fm_\tau = 1$ (resp. $\fm_\tau > 1$). Flat $U(1)$-connections on $\cL_\tau$ are parameterized by
$$
	\Hom(\pi_1(\cL_\tau), U(1)) \cong U(1) \times G_\tau^*.
$$
We introduce the index set of \emph{open phases}
$$
	J_\Sigma \coloneqq \{\bfeta = (\tau, \eta) : \tau \in \Sigma(2), \eta \in G_\tau^*\}.
$$
For $\bfeta = (\tau, \eta) \in J_\Sigma$, we fix a pair $\cL_{\bfeta} = (\cL_\tau, \nabla)$ where $\nabla$ is a flat $U(1)$-connection on $\cL_\tau$ of type $\eta$.

For $\bff = (\tau, \sigma) \in F(\Sigma)$, let $\alpha_{\bff}$ denote the disk in $l_\tau \subset X$ that is bounded by $L_\tau$ and centered at $p_\sigma$. When $\tau$ is inner, we have the relation
$$
    [\alpha_{\bff}] + [\alpha_{\bff'}] = [l_\tau]
$$
in $H_2(X, L; \bZ)$. Let $\sim$ denote this relation. Then
$$
    H_2(X, L; \bZ) \cong H_2(X; \bZ) \oplus \bigoplus_{\bff \in F(\Sigma)} \bZ [\alpha_{\bff}] \bigg/ \sim.
$$
The description passes to the the semigroups $E(\cX)$, $E(\cX, \cL)$ of effective curve classes as
$$
    E(\cX, \cL) \cong E(\cX) \oplus \bigoplus_{\bff \in F(\Sigma)} \bZ_{\ge 0}[\alpha_{\bff}] \bigg/ \sim.
$$

\subsection{Framing}
Let 
$$\sv \in N'$$ be a nonzero primitive cocharacter of $\bT'$ (and of $\bT$). Under the basis in Section \ref{sec:Basics}, we may write $\sv = \sfa e_1 + \sfb e_2$ for coprime integers $\sfa, \sfb \in \bZ$ such that $\sfa > 0$, and thus the choice of $\sv$ is equivalent to the choice of $\sff = \frac{\sfb}{\sfa} \in \bQ$. The choice determines a 1-subtorus $\bT_{\sff} \coloneqq \bZ \sv \otimes \bC^*$ of $\bT'$ which we call the \emph{framing subtorus}. Let $M_{\sff} \coloneqq \Hom(\bT_{\sff}, \bC^*) \cong \bZ \su$ be the character lattice of $\bT_{\sff}$, where $\su$ is the generator dual to $\sv$. We denote the restriction from $\bT'$-weights to $\bT_{\sff}$-weights as
$$
    |_{\bT_{\sff}} = \inner{-, \sv} \su\colon M' \longrightarrow M_{\sff}, \qquad \su_1 \longmapsto \sfa \su, \quad \su_2 \longmapsto \sfb \su.
$$
For $\bff = (\tau, \sigma) \in F(\Sigma)$, we have
$$
    \su_1^{\bff} |_{\bT_{\sff}} = (\sfa d_{\bff} - \sfb c_{\bff})\su, \qquad \su_2^{\bff} |_{\bT_{\sff}} = (-\sfa b_{\bff} + \sfb a_{\bff}) \su
$$
and we write
$$
    \sfa_{\bff} \coloneqq \sfa d_{\bff} - \sfb c_{\bff} = \inner{\su_1^{\bff}, \sv}, \qquad \sfb_{\bff} \coloneqq -\sfa b_{\bff} + \sfb a_{\bff} = \inner{\su_2^{\bff}, \sv}.
$$

\begin{assumption}\label{assump:GenericFraming}\rm{
We assume $\sv \in N'$ (or equivalently $\sff \in \bQ$) is generic such that $\sfa_{\bff} \neq 0$ for any flag $\bff \in F(\Sigma)$.
}
\end{assumption}

This means that
$$
    \sw_{\bff, 1} |_{\bT_{\sff}} = \frac{1}{\text{$\fr_{\bff}$}} \su_1^{\bff} |_{\bT_{\sff}}  =  \frac{\sfa_{\bff}}{\fr_{\bff}} \su  \neq 0.
$$
We define the \emph{framing} of a flag $\bff \in F(\Sigma)$ to be
$$
    \sff_{\bff} \coloneqq \frac{\su_2^{\bff}}{\su_1^{\bff}} \bigg|_{\bT_{\sff}} = \frac{\sfb_{\bff}}{\sfa_{\bff}} \quad \in \bQ
$$
and the \emph{sign} $\sgn(\bff) \in \{\pm 1\}$ of the flag to be the sign of the nonzero integer $\sfa_{\bff}$. 
For $\tau \in \Sigma(2)$, let
$$
    \sfa_\tau \coloneqq \sgn(\bff) \sfa_{\bff} = |\sfa_{\bff}|
$$
for some choice of $\bff = (\tau, \sigma)$. Note that for an inner $\tau \in \Sigma(2)_c$, the definition of $\sfa_\tau$ does not depend on the choice of $\bff$ between the two possibilities, and we set $\bff$ (resp. $\bff'$) to be the flag whose sign is $+1$ (resp. $-1$).

For $\bff \in F(\Sigma)$ and $j = 1, 2, 3$, let
$
    w_j^{\bff} \coloneqq \frac{\sw_{\bff, j}}{\su_1^{\bff}}|_{\bT_{\sff}}
$, that is,
$$
    w_1^{\bff} = \frac{1}{\fr_{\bff}}, \qquad  w_2^{\bff} = \frac{\fs_{\bff} + \fr_{\bff}\sff_{\bff}}{\fr_{\bff}\fm_\tau}, \qquad w_3^{\bff} = - \frac{\fs_{\bff} + \fm_\tau + \fr_{\bff}\sff_{\bff}}{\fr_{\bff}\fm_\tau}.
$$

\subsection{$K$-groups}\label{sec:KGroup}
Let $D(\cX) \coloneqq D^b(\Coh(\cX))$ ($D_{\bT'}(\cX) \coloneqq D^b(\Coh_{\bT'}(\cX))$) denote the bounded derived category of ($\bT'$-equivariant) coherent sheaves on $\cX$ and
$$
    K(\cX) \coloneqq K_0(D(\cX)), \qquad K_{\bT'}(\cX) \coloneqq K_0(D_{\bT'}(\cX))
$$
denote the Grothendieck groups. 
Recall the definition of $\cX^c$ from Section \ref{sec:TorusOrbit}. Let $D^c(\cX)$ and $D^c_{\bT'}(\cX)$ denote the full subcategories of $D(\cX)$ and $D_{\bT'}(\cX)$ respectively that consist of complexes of sheaves whose cohomology sheaves are supported on $\cX^c$, and
$$
    K^c(\cX) \coloneqq K_0(D^c(\cX)), \qquad K^c_{\bT'}(\cX) \coloneqq K_0(D^c_{\bT'}(\cX))
$$
denote the Grothendieck groups. The group $K^c(\cX)$ (resp. $K^c_{\bT'}(\cX)$) is a module over the ring $K(\cX)$ (resp. $K_{\bT'}(\cX)$). The non-equivariant version $K^c(\cX)$ is studied in detail in \cite{BH15} and interpreted as a $K$-group with \emph{compact support}. 

The $K$-groups of $\cX$ with \emph{bounded below/above support} with respect to the primitive cocharacter $\sv$ are introduced in \cite{FLYZ-descendant}. Let $\bT_{\sff, \bR} \cong U(1)$ be the maximal compact subtorus of $\bT_{\sff}$ and
$\mu_{\bT_{\sff, \bR}}: \cX \to \bR$
denote the moment map, where we use the identification of the dual Lie algebra of $\bT_{\sff, \bR}$ with $\bR$ provided by $\sv$. Under Assumption \ref{assump:GenericFraming}, the image of any $\fl_\tau$ under $\mu_{\bT_{\sff, \bR}}$ is nonconstant. Let $\Sigma^+$ (resp. $\Sigma^-$) denote the subset of cones $\sigma \in \Sigma$ such that $\mu_{\bT_{\sff, \bR}}(\cV(\sigma))$ is a bounded below (resp. above) subset of $\bR$. Let
$$
    \cX^\pm \coloneqq \bigcup_{\sigma \in \Sigma^\pm} \cV(\sigma).
$$
We have $\cX^+ \cap \cX^- = \cX^c$. 
Let $D^\pm(\cX)$ and $D^\pm_{\bT'}(\cX)$ denote the full subcategories of $D(\cX)$ and $D_{\bT'}(\cX)$ respectively that consist of complexes of sheaves whose cohomology sheaves are supported on $\cX^\pm$, and
$$
    K^\pm(\cX) \coloneqq K_0(D^\pm(\cX)), \qquad K^\pm_{\bT'}(\cX) \coloneqq K_0(D^\pm_{\bT'}(\cX))
$$
denote the Grothendieck groups. The groups $K^\pm(\cX)$ (resp. $K^\pm_{\bT'}(\cX)$) are also modules over the ring $K(\cX)$ (resp. $K_{\bT'}(\cX)$). The inclusion of categories induces natural maps
$$
    K^c(\cX) \longrightarrow K^\pm(\cX) \longrightarrow K(\cX), \qquad K^c_{\bT'}(\cX) \longrightarrow K^\pm_{\bT'}(\cX) \longrightarrow K_{\bT'}(\cX)
$$
which are $K(\cX)$-, $K_{\bT'}(\cX)$-linear respectively. Moreover, the maps among the $\bT'$-equivariant $K$-groups are injective \cite[Lemma A.13]{FLYZ-descendant}.

\subsection{Crepant transformations and VGIT wall-crossings}\label{sec:Wallcross}
Recall from Section \ref{sec:Basics} that the toric Calabi-Yau 3-orbifold $\cX$ can be viewed as the GIT quotient stack $[\bC^{3+\fp} \sslash_\zeta G] = [U_\Sigma / G]$. In this situation, $G$-linearizations on $\bC^{3+\fp}$ are determined by characters of $G$, and the wall-and-chamber structure in $\bL_\bR^\vee$ governing the different phases of the GIT quotient \cite{DH98, Thaddeus96, FJR18} is given by the secondary fan. The chamber corresponding to $\cX$ is the extended K\"ahler cone $\tC(\cX)$ and the extended K\"ahler class $\zeta \in \tC(\cX)$ can be viewed as an ample $G$-linearization, with semistable locus $U_\Sigma$.

If we take $\zeta'$ from another chamber in the secondary fan, the resulting quotient $\cX' = [\bC^{3+\fp} \sslash_{\zeta'} G]$ is a semi-projective toric Calabi-Yau 3-orbifold that is birational to $\cX$ and contains the same algebraic torus $\bT$ and Calabi-Yau subtorus $\bT'$. The Calabi-Yau condition implies that $\cX$ and $\cX'$ are $D$-equivalent and $K$-equivalent \cite{Wang98,Kawamata02}. Moreover, all semi-projective toric Calabi-Yau 3-orbifolds that are $D$-/$K$-equivalent to $\cX$ arise in this variation of GIT quotients. Combinatorially, the simplicial fan $\Sigma' \subset N_{\bR}$ of $\cX'$ has the same support as $\Sigma$ but induces a different regular triangulation of the convex polytope $P$. There is a one-to-one correspondence between chambers in the secondary fan and regular triangulations of $P$.

Now, consider a pair of toric Calabi-Yau 3-orbifolds $\cX_+$ and $\cX_-$ that are related by a single wall-crossing in the secondary fan. That is, the extended nef cones $\tNef(\cX_+)$ and $\tNef(\cX_-)$ have a common codimension-1 face $W$. The birational morphism $\varphi\colon \cX_+ \dasharrow \cX_-$ fits into a diagram
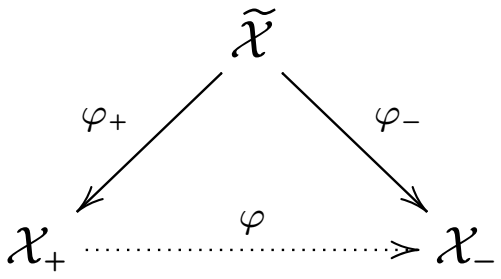
\begin{equation}\label{eqn:Kequiv}
	\xymatrix{
		& \tcX  \ar[dl]_{\varphi_+} \ar[dr]^{\varphi_-} & \\
		\cX_+ \ar@{..>}[rr]^\varphi && \cX_-
	}
\end{equation}
where $\tcX$ is a smooth toric DM stack and $\varphi_\pm\colon \tcX \to \cX_\pm$ are projective birational morphisms. 
Wall-crossings of general smooth toric DM stacks are classified and studied by \cite{CIJ18}. In the case of toric Calabi-Yau 3-orbifolds, $\cX_+$ and $\cX_-$ are related by one of the following two transformations:
\begin{itemize}
  \item A \emph{flop}: $\varphi$ restricts to an isomorphism between Zariski open subsets $U_\pm$ in $\cX_\pm$, and the exceptional locus $\cX_\pm \setminus U_\pm$ is a torus-invariant curve $\fl_{\tau_\pm^\ex}$ for some $\tau_\pm^\ex \in \Sigma(\cX_\pm)(2)$. In this case, $I_K(\cX_+) = I_K(\cX_-)$, and in the two corresponding triangulations of $P$, the segments corresponding to $\tau_\pm^\ex$ are the two diagonals of a common quadrilateral.

  \item A \emph{(partial) resolution}: $\varphi$ is a surjective morphism that contracts a torus-invariant divisor $\cD_{i^\ex}$ for some $i^\ex \in I_K(\cX_+)$ and restricts to an isomorphism from $U_+ = \cX_+ \setminus \cD_{i^\ex}$ to $U_- = \varphi(U_+)$. In this case, $I_K(\cX_+) = I_K(\cX_-) \sqcup \{i^\ex\}$ as a subset of $\{1, \dots, 3+\fp\}$, and the triangulation of $P$ corresponding to $\cX_+$ refines that corresponding to $\cX_-$ by a star subdivision centered at $b_{i^\ex}$.
\end{itemize}
In the notation of \eqref{eqn:Kequiv}, the \emph{Fourier-Mukai transform} 
$$	
	\cE \longmapsto \left( \varphi_{+,*} \circ \varphi_-^* (\cE^\vee) \right)^\vee
$$
defines equivalences of categories 
$$
	\FM \colon D(\cX_-) \longrightarrow D(\cX_+), \qquad 
	\FM \colon D_{\bT'}(\cX_-) \longrightarrow D_{\bT'}(\cX_+).
$$
(Here, the pushforward, pullback, and dual are taken in the derived sense.) Moreover, as observed in \cite[Section 7]{BH15} in the compact support case, the Fourier-Mukai transform preserves the support conditions considered in Section \ref{sec:KGroup} and restricts to equivalences between subcategories
$$
	\FM \colon D^\star(\cX_-) \longrightarrow D^\star(\cX_+), \qquad 
	\FM \colon D^\star_{\bT'}(\cX_-) \longrightarrow D^\star_{\bT'}(\cX_+)
$$
for $\star \in \{c, +, -\}$. Here, in defining the bounded below/above support condition, we choose the cocharacter $\sv$ such that the genericity Assumption \ref{assump:GenericFraming} is satisfied for both $\cX_\pm$. It follows that the Fourier-Mukai transform defines isomorphisms
$$
	\FM \colon K^\star(\cX_-) \longrightarrow K^\star(\cX_+), \qquad 
	\FM \colon K^\star_{\bT'}(\cX_-) \longrightarrow K^\star_{\bT'}(\cX_+)
$$
of $K$-groups for $\star \in \{\emptyset, c, +, -\}$.

\subsection{Aganagic-Vafa branes under wall-crossings}\label{sec:AVbranesWallcross}
We now describe how Aganagic-Vafa branes in the toric Calabi-Yau 3-orbifolds $\cX_\pm$ transform under the crepant transformation $\varphi$. Let $\tau_- \in \Sigma(\cX_-)(2)$ and consider the corresponding brane $\cL_{\tau_-}$. Consider the reference flag $\bff_- = (\tau_-, \sigma_-)$, and the second reference flag $\bff'_- = (\tau_-, \sigma'_-)$ when $\tau_-$ is inner. There are four cases:
\begin{itemize}[wide,leftmargin=*]
\item \emph{Case I: $\Sigma(\cX_+)$ contains $\tau_-$, $\sigma_-$ (and $\sigma'_-$).} In this case, $\cL_{\tau_-}$ is contained in $U_-$ and corresponds via the isomorphism $\varphi|_{U_+}$ to the Aganagic-Vafa brane $\cL_{\tau_+}$ in $\cX_+$, where we denote $\tau_+ = \tau_-$, $\sigma_+ = \sigma_-$ (and $\sigma'_+ = \sigma'_-$). See Figure \ref{fig:WallCrossCaseI}.
 

\begin{figure}[htb]
$$  
	\begin{tikzpicture}[scale=0.8]
		\draw (0,1) -- (1,1) -- (2,0) -- (1,0) -- (0,0) -- (0,1) -- (1,0) -- (1,1);
		\draw[dashed, ->] (2.8,0.5) -- (3.8,0.5);
		\draw (6,0) -- (5,0) -- (5,1) -- (6,1) -- (7,0) -- (6,0) -- (5,1) -- (7,0);
		\draw[ultra thick] (-0.2, 0.4) -- (0.2, 0.4);
		\node at (-0.6, 0.5) {$\tau_+$};
		\draw[ultra thick] (4.8, 0.4) -- (5.2, 0.4);
		\node at (4.4, 0.5) {$\tau_-$};
	\end{tikzpicture} \qquad \qquad
	\begin{tikzpicture}[scale=0.8]
		\draw (0,1) -- (2,1) -- (1,0) -- (0,0) -- (0,1) -- (1,0) -- (1,1);
		\draw[dashed, ->] (2.8,0.5) -- (3.8,0.5);
		\draw (6,0) -- (5,0) -- (5,1) -- (7,1) -- (6,0) -- (5,1);
		\node[above] at (1,1) {$i^{\ex}$};
		\draw[ultra thick] (-0.2, 0.4) -- (0.2, 0.4);
		\node at (-0.6, 0.5) {$\tau_+$};
		\draw[ultra thick] (4.8, 0.4) -- (5.2, 0.4);
		\node at (4.4, 0.5) {$\tau_-$};
	\end{tikzpicture}
$$
\caption{Illustration of Case I.}
\label{fig:WallCrossCaseI}
\end{figure}

\item \emph{Case II: $\Sigma(\cX_+)$ contains $\tau_-$ but not $\sigma_-$.} Geometrically, there are two subcases:
\begin{itemize}
\item Case IIa: $\varphi$ is a flop, and $\tau_-^\ex$ is a face of $\sigma_-$ other than $\tau_-$.

\item Case IIb: $\varphi$ (partially) resolves the singularity at $\fp_{\sigma_-}$ in $\cX_-$ by a star subdivision centered at some $b_{i^\ex}$ for $i^\ex \in |\sigma_-| \setminus |\tau_-|$.
\end{itemize}
In either subcase, $\cL_{\tau_-}$ is contained in $U_-$ and corresponds via the isomorphism $\varphi|_{U_+}$ to the Aganagic-Vafa brane $\cL_{\tau_+}$ in $\cX_+$, where we denote $\tau_+ = \tau_-$. 
Let $\sigma_+ \in \Sigma(\cX_+)(3)$ be the cone spanned by $\tau_+, \tau_+^\ex$ in Case IIa and by $\tau_+, \rho_{i^\ex}$ in Case IIb. When $\tau_-$ is inner, $\Sigma(\cX_+)$ also contains $\sigma'_-$ and we denote $\sigma'_+ = \sigma'_-$. See Figure \ref{fig:WallCrossCaseII}.

\item \emph{Case II': $\tau_-$ is inner, $\Sigma(\cX_+)$ contains $\tau_-$ and $\sigma_-$ but not $\sigma'_-$.} This case is symmetric to Case II and can be treated analogously.

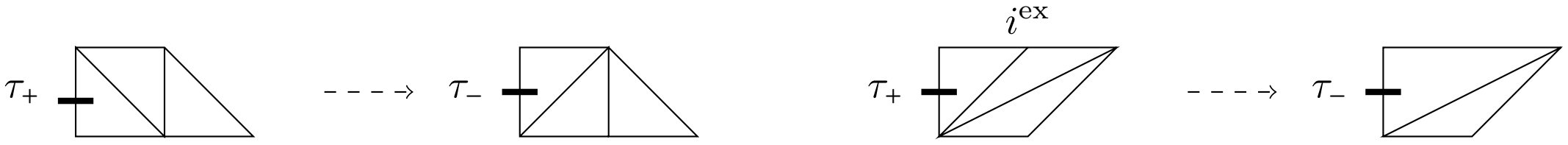
\begin{figure}[htb]
  $$  
	\begin{tikzpicture}[scale=0.8]
		\draw (0,1) -- (1,1) -- (2,0) -- (1,0) -- (0,0) -- (0,1) -- (1,0) -- (1,1);
		\draw[dashed, ->] (2.8,0.5) -- (3.8,0.5);
		\draw (6,0) -- (5,0) -- (5,1) -- (6,1) -- (7,0) -- (6,0) -- (6,1) -- (5,0);
		\draw[ultra thick] (-0.2, 0.4) -- (0.2, 0.4);
		\node at (-0.6, 0.5) {$\tau_+$};
		\draw[ultra thick] (4.8, 0.5) -- (5.2, 0.5);
		\node at (4.4, 0.5) {$\tau_-$};
	\end{tikzpicture} \qquad \qquad
	\begin{tikzpicture}[scale=0.8]
		\draw (2,1) -- (1,0) -- (0,0) -- (0,1) -- (2,1) -- (0,0) -- (1,1);
		\draw[dashed, ->] (2.8,0.5) -- (3.8,0.5);
		\draw (5,0) -- (5,1) -- (7,1) -- (6,0) -- (5,0) -- (7,1);
		\node[above] at (1,1) {$i^{\ex}$};
		\draw[ultra thick] (-0.2, 0.5) -- (0.2, 0.5);
		\node at (-0.6, 0.5) {$\tau_+$};
		\draw[ultra thick] (4.8, 0.5) -- (5.2, 0.5);
		\node at (4.4, 0.5) {$\tau_-$};
	\end{tikzpicture}
  $$
\caption{Illustration of Cases IIa and IIb.}
\label{fig:WallCrossCaseII}
\end{figure}

\item \emph{Case III: $\Sigma(\cX_+)$ does not contain $\tau_-$ and $\varphi$ is a (partial) resolution.} In this case, $\cL_{\tau_-}$ is ineffective and $\varphi$ (partially) resolves $\fl_{\tau_-}$ by a star subdivision centered at some $b_{i^\ex}$ with $i^\ex \in I'_{\tau_-}$. The ray $\rho_{i^\ex}$ subdivides $\tau_-$ into two cones $\tau_+, \tau_{+,2} \in \Sigma(\cX_+)(2)$, and the preimage of $\cL_{\tau_-}$ under $\varphi$ consists of the two Aganagic-Vafa branes $\cL_{\tau_+}$ and $\cL_{\tau_{+,2}}$. 
We have $\fm_{\tau_-} = \fm_{\tau_+} + \fm_{\tau_{+,2}}$.
The ray $\rho_{i^\ex}$ also subdivides $\sigma_-$ (resp. $\sigma'_-$ when $\tau_-$ is inner) into two cones $\sigma_+, \sigma_{+,2}$ (resp. $\sigma_+', \sigma_{+,2}'$) in $\Sigma(\cX_+)(3)$ that contain $\tau_+, \tau_{+,2}$ respectively. Here, we assume $i_3^{(\tau_-,\sigma_-)} \in I'_{\tau_+}$. See Figure \ref{fig:WallCrossCaseIII}.

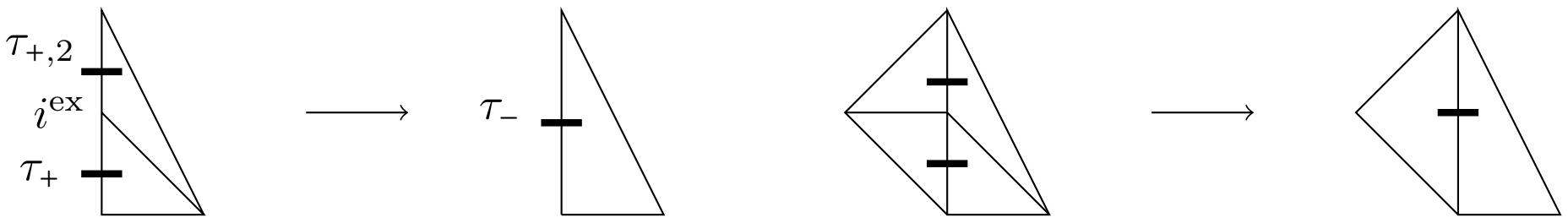
\begin{figure}[htb]
$$
	\begin{tikzpicture}[scale=0.8]
		\draw (1,1) -- (2,0) -- (1,0) -- (1,2) -- (2,0);
		\draw[->] (3,1) -- (4,1);
		\draw (5.5,0) -- (5.5,2) -- (6.5,0) -- (5.5,0);
		\draw[ultra thick] (0.8, 1.4) -- (1.2, 1.4);
		\node at (0.4, 1.6) {$\tau_{+,2}$};
		\draw[ultra thick] (0.8, 0.4) -- (1.2, 0.4);
		\node at (0.4, 0.4) {$\tau_+$};
		\node[left] at (1,1) {$i^{\ex}$};
		\draw[ultra thick] (5.3, 0.9) -- (5.7, 0.9);
		\node at (4.9, 1) {$\tau_-$};
	\end{tikzpicture}\qquad \qquad
	\begin{tikzpicture}[scale=0.8]
		\draw (1,0) -- (1,2) -- (2,0) -- (1,0) -- (0,1) -- (1,2);
		\draw (0,1) -- (1,1) -- (2,0);
		\draw[->] (3,1) -- (4,1);
		\draw (6,0) -- (6,2) -- (7,0) -- (6,0) -- (5,1) -- (6,2);
		\draw[ultra thick] (0.8, 1.3) -- (1.2, 1.3);
		\draw[ultra thick] (0.8, 0.5) -- (1.2, 0.5);
		\draw[ultra thick] (5.8, 1) -- (6.2, 1);
	\end{tikzpicture}
$$
\caption{Illustration of Case III.}
\label{fig:WallCrossCaseIII}
\end{figure}

\item \emph{Case IV: $\varphi$ is a flop and $\tau_- = \tau_-^{\ex}$ (which is inner).} In this case, $\cL_{\tau_-}$ does not naturally induce any Aganagic-Vafa brane(s) in $\cX_+$. We will thus not consider this case in the paper. See Figure \ref{fig:WallCrossCaseIV}.

\begin{figure}[htb]
$$
	\begin{tikzpicture}[scale=0.8]
		\draw (0,1) -- (1,0) --  (2,0) -- (1,2) -- (0,1) -- (2,0);
		\draw[dashed, ->] (3,1) -- (4,1);
		\draw (6,0) -- (6,2) -- (7,0) -- (6,0) -- (5,1) -- (6,2);
		\draw[ultra thick] (5.8, 1) -- (6.2, 1);
		\node at (5.5, 1) {$\tau_-$};
	\end{tikzpicture}
$$
\caption{Illustration of Case IV.}
\label{fig:WallCrossCaseIV}
\end{figure}
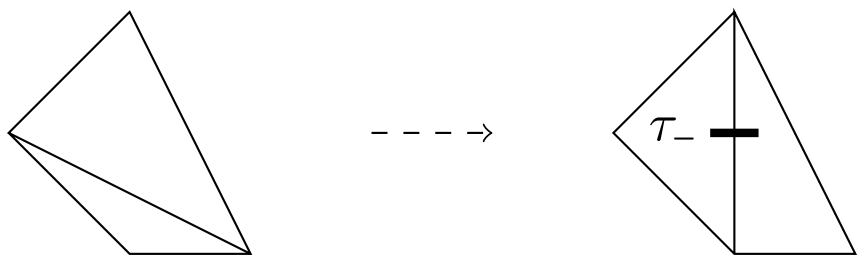

\end{itemize}

We denote $\bff_+ = (\tau_+, \sigma_+)$ (and $\bff'_+ = (\tau_+, \sigma'_+)$). In Case III, we denote $\bff_{+,2} = (\tau_{+,2}, \sigma_{+,2})$ (and $\bff'_{+,2} = (\tau_{+,2}, \sigma'_{+,2})$).

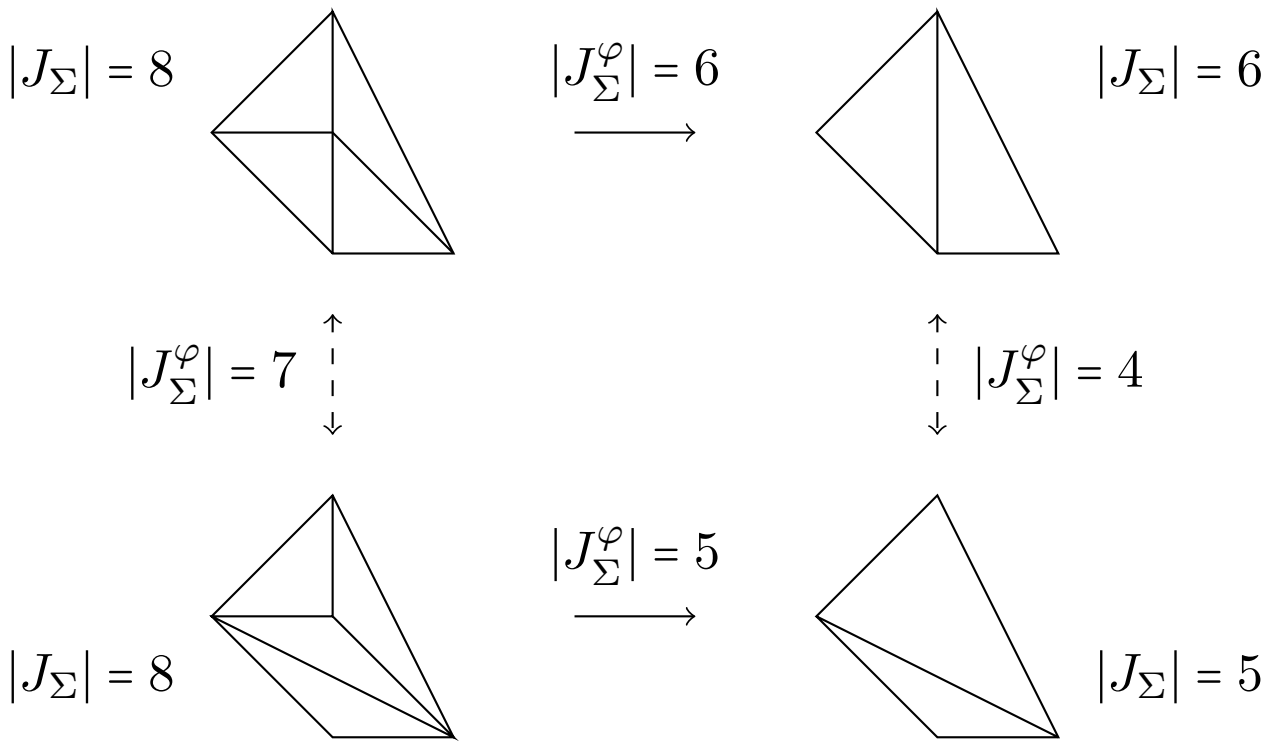
\begin{figure}[htb]
$$
	\begin{tikzpicture}[scale=0.8]
		\draw (1,0) -- (1,2) -- (2,0) -- (1,0) -- (0,1) -- (1,2);
		\draw (0,1) -- (1,1) -- (2,0);
		\node at (-1,1.5) {$|J_\Sigma| = 8$};
		\draw[->] (3,1) -- (4,1);
		\node at (3.5,1.5) {$|J^\varphi_\Sigma| = 6$};
		\draw[dashed, <->] (1,-0.5) -- (1,-1.5);
		\node at (0,-1) {$|J^\varphi_\Sigma| = 7$};
		\draw (6,0) -- (6,2) -- (7,0) -- (6,0) -- (5,1) -- (6,2);
		\node at (8,1.5) {$|J_\Sigma| = 6$};
		\draw (5,-3) -- (6,-4) --  (7,-4) -- (6,-2) -- (5,-3) -- (7,-4);
		\node at (8,-3.5) {$|J_\Sigma| = 5$};
		\draw[dashed, <->] (6,-0.5) -- (6,-1.5);
		\node at (7,-1) {$|J^\varphi_\Sigma| = 4$};
		\draw (1,-3) -- (0,-3) -- (1,-4) --  (2,-4) -- (1,-2) -- (0,-3) -- (2,-4) -- (1,-3) -- (1,-2);
		\node at (-1,-3.5) {$|J_\Sigma| = 8$};
		\draw[->] (3,-3) -- (4,-3);
		\node at (3.5, -2.5) {$|J^\varphi_\Sigma| = 5$};
	\end{tikzpicture}
$$
\caption{Example of four $K$-equivalent toric Calabi-Yau 3-orbifolds (each labeled with the number of open phases) and secondary wall-crossings (each labeled with the number of corresponding open phases).}
\label{fig:JphiExample}
\end{figure}

In Case I or II, there is a canonical identification $G_{\tau_-} \cong G_{\tau_+}$, and an open phase $(\tau_-, \eta)$ in $J_{\Sigma(\cX_-)}$ is also an open phase in $J_{\Sigma(\cX_+)}$. In Case III, the $\fm_{\tau_-}$ open phases in $J_{\Sigma(\cX_-)}$ associated to $\tau_-$ correspond to the $\fm_{\tau_+} + \fm_{\tau_{+,2}}$ open phases in $J_{\Sigma(\cX_+)}$ associated to $\tau_+$ or $\tau_{+,2}$; we will fix a bijection between the two sets via parallel transports on the mirror curves in Section \ref{sec:OpenGM} below. Let $J_{\Sigma(\cX_\pm)}^\varphi \subseteq J_{\Sigma(\cX_\pm)}$ denote the subset of open phases that arise in Cases I-III above. Then $|J_{\Sigma(\cX_+)}^\varphi| = |J_{\Sigma(\cX_-)}^\varphi|$. See Figure \ref{fig:JphiExample} for an example.

Moreover, we use the same cocharacter $\sv \in N'$ satisfying Assumption \ref{assump:GenericFraming} for both $\cX_\pm$ to introduce framings for Aganagic-Vafa branes in the two toric Calabi-Yau 3-orbifolds. We have
$$
	\sfa_{\tau_+} = \sfa_{\tau_-}
$$
in Case I or II, and
$$
	\sfa_{\tau_+} = \sfa_{\tau_{+,2}} = \sfa_{\tau_-}
$$
in Case III.


\section{A-model topological strings}\label{sec:AModel}


In this section, we review the Gromov-Witten theory of a semi-projective toric Calabi-Yau 3-orbifold $\cX$ and define its closed, open, and descendant Gromov-Witten potentials.

\subsection{Bases of second cohomology}\label{sec:basis}

We choose $H_1,\ldots, H_\fp \in \bL^\vee\cap \tNef(\cX)$ (where
$H_a$ corresponds to the symbol $p_a$ in \cite{Iritani09,Yu-ctc}) such that
\begin{itemize}
    \item $\{H_1,\ldots,H_\fp\}$ is a $\bQ$-basis of $\bL_\bQ^\vee$.

    \item The image $\{\Hbar_1,\ldots, \Hbar_{\fp'}\}$ of $\{H_1,\ldots,H_{\fp'}\}$ under the map $\kappa$ in \eqref{eqn:MapKappa} is a $\bQ$-basis of $H^2(\cX;\bQ)=H^2(X;\bQ)$.

    \item $H_a= D_{3+a}$ for $a= \fp'+1,\dots,\fp$.

    \item For any $a = 1, \dots, \fp'$, $i = 4+\fp', \dots, 3+\fp$, we have $H_a - D_i \not \in \tNef(\cX)$.


    \item Given any $\si\in \Si(3)$, in the (unique) expression
    \begin{equation}\label{eqn:s}
        H_a =\sum_{i \in I_\si} s^\si_{ai} D_i
    \end{equation}
    with $s^\si_{ai} \in \bQ_{\ge 0}$, we require that $s_{ai}^\si \in \bZ_{\ge 0}$ for
    all $a$ and $i$.
\end{itemize}
We denote 
$$
    A_K = A_K(\cX) \coloneqq  \{1, \dots, \fp'\}, \qquad 
    A_{\orb} = A_{\orb}(\cX) \coloneqq  \{\fp'+1, \dots, \fp\}.
$$

To fix coordinates, we pick a reference flag $\bff_0 = (\tau_0, \sigma_0) \in F(\Sigma)$. For $a \in A_K$, let $\Hbar_a^{\bT'}\in H^2_{\bT'}(\cX;\bQ)$ be the $\bT'$-equivariant lift of $\Hbar_a$ such that $\Hbar_a^{\bT'}|_{\fp_{\si_0}}=0$. In other words, $\Hbar_a^{\bT'}$ lies in the span of $\{\Dbar_i^{\bT'} : i \in I_{\sigma_0}\}$. Then
$$
    H_{\CR,\bT'}^2(\cX;\bQ) \cong \bigoplus_{i=1}^{3+\fp} \bQ \Dbar_i^{\bT'}
    \cong  \bQ \su_1 \oplus \bQ \su_2 \oplus  \bigoplus_{a \in A_K} \bQ \Hbar_a^{\bT'} \oplus \bigoplus_{a \in A_{\orb}} \bQ \one_{b_{3+a}}.
$$
Any $\btau \in H^2_{\CR,\bT'}(\cX;\bC)$ can be written as
$$
    \btau = \btau_0 +\sum_{a \in A_K} \tau_a \Hbar^{\bT'}_a + \sum_{a \in A_{\orb}} \tau_a \one_{b_{3+a}}
$$
where $\btau_0 \in \bC u_1\oplus \bC u_2$ and $\tau_1,\ldots,\tau_\fp\in \bC$.
We write $\btau=\btau'+\btau''$, where
$$
  \btau' = \sum_{a \in A_K} \tau_a \Hbar^{\bT'}_a, \qquad 
  \btau'' = \btau_0 + \sum_{a \in A_{\orb}} \tau_a \one_{b_{3+a}}.
$$

\subsection{A-model moduli parameters}\label{sec:AmodelParameter}
For an effective curve class $\beta \in E(\cX)$, we introduce the corresponding Novikov variable
$$
 Q^\beta = e^{-\int_\beta \omega}  
$$
with respect to the symplectic form $\omega = \omega(\zeta)$ on $\cX$. Let $\btau' \in H^2_{\bT'}(\cX; \bC)$ be a parameter that lies in the span of $\{\Hbar_a^{\bT'} : a \in A_K\}$ as above. We introduce the variable
$$
\tQ^\beta = e^{\int_\beta \btau'} Q^\beta.
$$

Now consider an open phase $\bfeta = (\tau, \eta) \in J_\Sigma$, with $\nabla$ a flat $U(1)$-connection on $\cL_\tau$ of type $\eta$. We introduce the open moduli parameter
$$
    \tX_{\bfeta} =  e^{\int_{\alpha_{\bff}} (\btau'-\omega)} \Hol_{\nabla}(\partial \alpha_{\bff}) 
$$
where $\bff$ is the reference flag of $\tau$ in either the outer or inner case.

\subsection{Equivariant Gromov-Witten invariants and their generating functions}
For $g, n \in \bZ_{\ge 0}$ and an effective curve class $\beta \in E(\cX)$, let $\Mbar_{g,n}(\cX, \beta)$ to be the
moduli stack of genus-$g$, $n$-pointed, degree-$\beta$ twisted stable maps to $\cX$, and $\Mbar_{g,n}(X, \beta)$ be the moduli stack of genus-$g$, $n$-pointed, degree-$\beta$ stable maps to the coarse moduli $X$ of $\cX$. There is a forgetful map $p\colon \Mbar_{g,n}(\cX, \beta)\to \Mbar_{g,n}(X, \beta)$ which is
$\bT'$-equivariant.

Consider the universal curve $\pi\colon \Mbar_{g,n+1}(X, \beta)\to \Mbar_{g,n}(X, \beta)$ and let $\omega_\pi$
be the relative dualizing sheaf. For $i=1,\dots,n$, let $s_i\colon \Mbar_{g,n}(X, \beta)\to
\Mbar_{g,n+1}(X, \beta)$ be the section associated to
the $i$-th marked point. Then
$$
\bL_i \coloneqq s_i^*\omega_\pi
$$
is the line bundle over $\Mbar_{g,n}(X, \beta)$ formed
by the cotangent line at the $i$-th marked point.
The descendant classes on $\Mbar_{g,n}(X, \beta)$ are defined by
$$
    \psi_i\coloneqq  c_1(\bL_i)\in H^2(\Mbar_{g,n}(X, \beta);\bQ), \quad i=1,\ldots,n.
$$
We choose a $\bT'$-equivariant
lift $\psi_i^{\bT'}\in H^2_{\bT'}(\Mbar_{g.n}(X, \beta);\bQ)$
of $\psi_i\in H^2(\Mbar_{g,n}(X, \beta);\bQ)$ as in \cite[Section 5.1]{Liu13}. By using the forgetful map $p$, we define
$$
    \hat{\psi}_i \coloneqq  p^*(\psi_i)  \in H^2(\Mbar_{g,n}(\cX, \beta);\bQ)
$$
and take the $\bT'$-equivariant lift 
$$
    \hat{\psi}_i^{\bT'}\coloneqq p^*(\psi_i^{\bT'}) \in H^2_{\bT'}(\Mbar_{g,n}(\cX, \beta);\bQ).
$$

Although the moduli stack $\Mbar_{g,n}(\cX, \beta)$ is not proper in general, the $\bT'$-fixed substack $\Mbar_{g,n}(\cX, \beta)^{\bT'}$ is. For any $a_1,\ldots, a_n\in \bZ_{\ge 0}$ and
$\alpha_1,\ldots,\alpha_n\in H^*_{\CR,\bT'}(\cX;\bQ)$, we define
$\bT'$-equivariant genus-$g$, degree-$\beta$ Gromov-Witten invariant
$$
    \langle \alpha_1\hat{\psi}^{a_1}, \dots,\alpha_n\hat{\psi}^{a_n}\rangle^{\cX,\bT'}_{g,n, \beta}
    \coloneqq \int_{[\Mbar_{g,n}(\cX, \beta)^{\bT'}]^{w,\bT'}} \frac{\iota^*\big(\prod_{i=1}^n \ev_i^*(\alpha_i)(\hat{\psi}_i^{\bT'})^{a_i}\big)}{e_{\bT'}(N^\vir)}
    \in \bQ(\su_1,\su_2)
$$
of $\cX$, where $\ev_i \colon \Mbar_{g,n}(\cX, \beta) \to \cX$ are the evaluation maps, $[\Mbar_{g,n}(\cX, \beta)^{\bT'}]^{w,\bT'}$ is the weighted virtual fundamental class, $N^\vir$ is the virtual normal bundle of $\Mbar_{g,n}(\cX, \beta)^{\bT'}$ in $\Mbar_{g,n}(\cX, \beta)$, and $\iota\colon  \Mbar_{g,n}(\cX, \beta)^{\bT'}\hookrightarrow \Mbar_{g,n}(\cX, \beta)$ is the inclusion map.

We define the Novikov ring $\nov$ of $\cX$ to be the completion of the
semigroup ring $\bC[E(\cX)]$:
$$
    \nov\coloneqq \widehat{\bC[E(\cX)]}
= \left\{ \sum_{\beta \in E(\cX)} c_\beta Q^\beta : c_\beta\in \bC\right\}.
$$
For any $a_1,\ldots, a_n\in \bZ_{\ge 0}$,
$\alpha_1,\ldots,\alpha_n\in H^*_{\CR,\bT'}(\cX)$, we define
the following double correlator
\begin{eqnarray*}
\llangle \alpha_1\hat{\psi}^{a_1},  \dots, \alpha_n\hat{\psi}^{a_n} \rrangle^{\cX,\bT'}_{g,n}
\coloneqq \sum_{m=0}^\infty \sum_{\beta \in E(\cX)}\frac{Q^\beta}{m!}\langle
\alpha_1\hat{\psi}^{a_1}, \dots, \alpha_n\hat{\psi}^{a_n}, t^m \rangle^{\cX,\bT'}_{g,n+m, \beta}
\end{eqnarray*}
parameterized by $t\in H^*_{\CR,\bT'}(\cX;\bC)$. The divisor equation implies that the correlator has a well-defined restriction to $Q = 1$; see, e.g., \cite[Remark 3.2]{flz2020remodeling}, \cite[Section 3.1]{FLYZ-descendant}.

The genus-zero $\bT'$-equivariant Gromov-Witten correlators of $\cX$ define the $\bT'$-equivariant quantum cohomology which is also semisimple over the same extension $\bST$ of $S_{\bT'}$ as in Section \ref{sec:ChenRuan}; see \cite[Sections 3.2, 3.3]{FLYZ-descendant}. For $i=1,\dots,n$, introduce formal variables
$$
    \bu_i =\bu_i(z)= \sum_{a\ge 0}(u_i)_a z^a,
$$
where $(u_i)_a \in H^*_{\CR,\bT'}(\cX;\bC)$, and define
$$
	\left\llangle \bu_1,\dots, \bu_n  \right\rrangle_{g,n}^{\cX,\bT'} =
	\left\llangle \bu_1(\hat{\psi}),\dots, \bu_n(\hat{\psi})  \right\rrangle_{g,n}^{\cX,\bT'}
	=\sum_{a_1,\dots,a_n \in \bZ_{\ge 0}}
	\left\llangle (u_1)_{a_1}\hat{\psi}^{a_1}, \dots, (u_n)_{a_n}\hat{\psi}^{a_n} \right\rrangle_{g,n}^{\cX,\bT'}.
$$
Based on the semisimplicity, Givental \cite{Givental01b,Givental01,Givental04} and the fourth author \cite{Zong15} provide a graph sum formula for the above correlator; see, e.g., \cite[Section 3.5]{FLYZ-descendant}.

Let $z_1,\dots,z_n$ be formal variables and $\alpha_1,\dots,\alpha_n\in H^*_{\CR,\bT'}(\cX) $. Define
$$
    \left\llangle \frac{\alpha_1}{z_1-\hat{\psi}},\dots, \frac{\alpha_n}{z_n-\hat{\psi}} \right\rrangle^{\cX,\bT'}_{g,n}
=\sum_{a_1,\dots,a_n\in \bZ_{\ge 0}}
\left\llangle \alpha_1 \hat{\psi}^{a_1}, \dots, \alpha_n \hat{\psi}^{a_n} \right\rrangle^{\cX,\bT'}_{g,n}\prod_{i=1}^n z_i^{-a_i-1}.
$$
For simplicity, we adopt the following convention for the unstable terms (corresponding to $g = 0$, $\beta = 0$ and $m = 0$):
$$
	\left\langle \frac{b}{z-\hat{\psi}} \right\rangle^{\cX,\bT'}_{0,1,0} = z(\one,b)_{\cX,\bT'}, \quad \left\langle a,\frac{b}{z-\hat{\psi}} \right\rangle^{\cX,\bT'}_{0,2,0} = (a,b)_{\cX,\bT'}, \quad
	\left\langle \frac{a}{z_1-\hat{\psi}},\frac{b}{z_2-\hat{\psi}} \right\rangle^{\cX,\bT'}_{0,2,0} = \frac{(a,b)_{\cX,\bT'}}{z_1 + z_2}.
$$

\begin{convention}\rm{
For the rest of the paper, for any correlator $\llangle \rrangle^{\cX,\bT'}_{g,n}$, we take the restriction $Q = 1$ and $t = \btau \in H^2_{\CR,\bT'}(\cX;\bC)$.
}
\end{convention}

\subsection{Genus-zero mirror theorem and closed mirror map}\label{sec:MirrorThm}
The $\bT'$-equivariant \emph{small $J$-function} of $\cX$ is 
$$
	J^{\cX}_{\bT'}(\btau,z) \coloneqq \sum_{i} \double{\one, \frac{\phi_i}{z - \hpsi}}^{\cX, \bT'}_{0,2}  \phi^i = \sum_{i} \double{\frac{\phi_i}{z(z - \hpsi)}}^{\cX, \bT'}_{0,1} \phi^i
$$
where $\{\phi_i\}$ is any basis of $H^*_{\CR, \bT'}(\cX;\bC)$ and $\{\phi^i\}$ is the dual basis under the $\bT'$-equivariant Poincar\'e pairing. On the other hand, introduce variables $q = (q_1, \dots, q_{\fp})$ and set $q_K = (q_a)_{a \in A_K}$ and $q_{\orb} = (q_a)_{a \in A_{\orb}}$. For $\beta \in \bK$, set $q^\beta \coloneqq \prod_{a = 1}^{\fp} q_a^{\inner{H_a, \beta}}$, which is a monomial in $q$ when $\beta \in \bK_{\eff}$. Following \cite{Givental98,Iritani09,CCIT15}, the $\bT'$-equivariant \emph{small $I$-function} of $\cX$ is
\begin{align*}
	I^{\cX}_{\bT'}(q,z) \coloneqq & e^{(\sum_{a \in A_K} \bar{H}_a^{\bT'}\log q_a)/z}\\
	& \sum_{\beta \in \bK_{\eff}} q^\beta \prod_{i \in I_K} \frac{\prod_{m = \ceil{\inner{D_i, \beta}}}^\infty (\bar{D}_i^{\bT'} + (\inner{D_i, \beta}-m)z)}{\prod_{m = 0}^\infty (\bar{D}_i^{\bT'} + (\inner{D_i, \beta}-m)z)} \prod_{i \in I_{\orb}} \frac{\prod_{m = \ceil{\inner{D_i, \beta}}}^\infty ((\inner{D_i, \beta}-m)z)}{\prod_{m = 0}^\infty ((\inner{D_i, \beta}-m)z)} \one_{v(\beta)}.
\end{align*}
The following theorem follows from \cite{Givental98,CCK15,CCIT15}.

\begin{theorem}\label{thm:ToricMirror}
We have
$$
    J^{\cX}_{\bT'}(\btau, z) = I^{\cX}_{\bT'}(q,z)
$$
under the $\bT'$-equivariant mirror map $\btau = \btau(q)$ given by the first-order term in the asymptotics expansion
$$
	I^{\cX}_{\bT'}(q,z) = \one + z^{-1}\btau(q) + o(z^{-1}).
$$
\end{theorem}

The mirror map can be explicitly described by the following computation of the $z^{-1}$-term. With the reference 3-cone $\sigma_0$, for $i \in I_K$, set
$$
    \lambda_i = \Dbar_i^{\bT'} |_{\fp_{\sigma_0}} \in H^2_{\bT'}(\pt; \bQ)
$$
which is nonzero only if $i \in I'_{\sigma_0}$. For $i \in I_K$, let
$$
    \Omega_i \coloneqq \{\beta \in \bK_{\eff} : v(\beta) = 0, \inner{D_i, \beta} <0, \inner{D_j, \beta} \text{ for } j \in \{1, \dots, 3+\fp\} \setminus \{i\} \}
$$
and
$$
    A_i(q) \coloneqq \sum_{\beta \in \Omega_i}  q^\beta \frac{(-1)^{-\inner{D_i, \beta} -1}(-\inner{D_i, \beta} - 1)!}{\prod_{j \in \{1, \dots, 3 + \fp\} \setminus \{i\}} \inner{D_j, \beta}!}.
$$
For $i \in I_{\orb}$, let
$$
    \Omega_i \coloneqq \{\beta \in \bK_{\eff} : v(\beta) = b_i,  \inner{D_j, \beta} \not \in \bZ_{<0} \text{ for } j \in \{1, \dots, 3+\fp\} \}
$$
and
$$
    A_i(q) \coloneqq \sum_{\beta \in \Omega_i}  q^\beta \prod_{j = 1}^{3+\fp} \frac{\Gamma\left(1 - \{-\inner{D_j, \beta}\} \right)}{\Gamma\left(1 + \inner{D_j, \beta} \right)}.
$$
Then, if we write
$$
    \btau = \btau_0 + \sum_{a \in A_K} \tau_a \Hbar_a^{\bT'} + \sum_{a \in A_{\orb}} \tau_a \one_{b_{3+a}},
$$
we have
$$
    \btau_0(q) = \sum_{i \in I_K} \lambda_i A_i(q), \qquad
    \tau_a(q) = \begin{cases}
        \log q_a + \sum_{i \in I_K} m_i^{(a)} A_i(q) & \text{if } a \in A_K,\\
        A_{3+a}(q) & \text{if } a \in A_{\orb}.
    \end{cases}
$$
Note each $A_{i}(q)$ and thus $\tau_a(q)$ does not any equivariant parameters. Under the mirror map, the limit $q\to 0$ corresponds to the A-model large radius/orbifold
mixed-type limit $\tQ\to 0, \btau''\to 0$. In particular, the limit $q_K \to 0$ is the large complex structure limit which corresponds to the large radius limit $\tQ\to 0$ while preserving the twisted classes.




\subsection{Equivariant GKZ system and $K$-theoretic framing}\label{sec:EqGKZ}
By \cite[Lemma 4.19]{Iritani09} and its proof, components of the $\bT'$-equivariant $I$-function form a basis of the solution space of a Gelfand-Kapranov-Zelevinsky (GKZ) type system of differential equations \cite{GKZ89}; see also \cite[Lemma 3.7]{FLYZ-descendant}. The $\bT'$-equivariant GKZ system is defined as follows. With the basis chosen in Section \ref{sec:basis}, we define coefficients $m_i^{(a)} \in \bQ$ by
$$
  D_i = \sum_{a = 1}^{\fp} m_i^{(a)} H_a, \qquad i = 1, \dots, 3 + \fp.
$$
We denote
$$
  \partial_a \coloneqq q_a\frac{\partial}{\partial q_a}, \quad  a = 1, \dots, \fp, \qquad \partial_i \coloneqq \sum_{a = 1}^{\fp} m_i^{(a)} \partial_a, \quad i = 1, \dots, 3+\fp.
$$
With respect to the reference flag $\bff_0 = (\tau_0, \sigma_0)$, set $i_j = i_j^{\bff_0}$ for $j = 1, 2, 3$ and $\fr = \fr_{\bff_0}$, $\fs = \fs_{\bff_0}$, $\fm = \fm_{\bff_0}$. Moreover, set
$$
  w^{i_1} = \frac{1}{\fr}u_1, \qquad 
  w^{i_2} = \frac{\fs}{\fr \fm} u_1 + \frac{1}{\fm} u_2 ,\qquad
  w^{i_3} =  -\frac{\fs + \fm}{\fr \fm} u_1 - \frac{1}{\fm} u_2,
$$
and $w^i = 0$ for $i \in I_{\sigma_0}$. For $\beta \in \bL$, define the differential operator
$$
  \bD_\beta^{\bT'} \coloneqq q^\beta \prod_{i: \inner{D_i, \beta}<0} \prod_{m=0}^{-\inner{D_i, \beta} -1} \left(\partial_i - m - \frac{w^i}{z} \right) - \prod_{i: \inner{D_i, \beta}>0} \prod_{m=0}^{\inner{D_i, \beta} -1} \left(\partial_i - m - \frac{w^i}{z} \right).
$$
Moreover, define the differential operator
$$
	\bE \coloneqq z\frac{\partial}{\partial z} + u_1\frac{\partial}{\partial u_1} + u_2\frac{\partial}{\partial u_2}.
$$
Let $\bfS_{\bT'}$ denote the space of functions $f$, depending on $q, u_1, u_2, z$, that satisfy the system
$$	
  \bD_\beta^{\bT'} f = 0, \quad \text{for all }\beta \in \bL, \qquad \bE f = 0.
$$
The equation $\bE f = 0$ requires that solutions are homogeneous of degree 0 in the variables whose degrees are given by $\deg(z) = \deg(u_1) = \deg(u_2) = 2$ and $\deg(q^\beta) = 0$ for all $\beta$.

The $\bT'$-equivariant $K$-group $K_{\bT'}(\cX)$ provides an integral structure in the solution space $\bfS_{\bT'}$ via the \emph{quantum cohomology central charge} \cite{Hosono06,KKP08,Iritani09, FLZ17, Fang20, FLYZ-descendant}. Let
$$
    \tch_{z, \bT'}\colon K_{\bT'}(\cX) \longrightarrow H^*_{\CR, \bT'}(\cX; \bC) \otimes_{R_{\bT'}} R_{\bT'}\formal{z^{-1}}
$$
be the $\bT'$-equivariant \emph{twisted Chern character}, which is the map determined by the following properties:
\begin{itemize}
    \item $\tch_{z, \bT'}$ is an additive homomorphism, i.e.
    $$
        \tch_{z, \bT'}(\cE_1 \oplus \cE_2) = \tch_{z, \bT'}(\cE_1) + \tch_{z, \bT'}(\cE_2).
    $$

    \item For any $\bT'$-equivariant line bundle $\cL$ on $X$, we have
    $$
        \tch_{z, \bT'}(\cL) = \bigoplus_{v \in \Box(\cX)} \one_v \exp 2\pi\sqrt{-1}\left(-\frac{(c_1)_{\bT'}(\cL)}{z} + \age_v(\cL)\right).
    $$
\end{itemize}
Moreover, we define
$$
    \hGa_{\cX}^z \coloneqq \bigoplus_{v \in \Box(\cX)} z^{3-\age(v)} \one_v \prod_{i \in I_K} \Gamma\left(1 + \frac{\Dbar_i^{\bT'}}{z} - c_i(v) \right)
$$
where the Gamma function is expanded at $1 - c_i(v) > 0$. Then, for any $\cE \in K_{\bT'}(\cX)$, the $\bT'$-equivariant \emph{$K$-theoretic framing} of $\cE$ is defined as
$$
    \kappa_z^{\bT'}(\cE) \coloneqq \hGa_{\cX}^z \tch_{z, \bT'}(\cE).
$$
For any $\cE \in K_{\bT'}(\cX)$, we have
$$
    Z_{\bT'}(\cE) \coloneqq \double{\frac{\kappa_{z}^{\bT'}(\cE)}{z(z + \hpsi)}}^{\cX, \bT'}_{0,1} = \left(\kappa_z^{\bT'}(\cE), J^{\cX}_{\bT'}(\btau, z)\right)_{\cX, \bT'} = \left(\kappa_z^{\bT'}(\cE), I^{\cX}_{\bT'}(q, -z)\right)_{\cX, \bT'} \in \bfS_{\bT'}
$$
under the closed mirror map $\btau = \btau(q)$. The assignment 
$
    \cE \mapsto Z_{\bT'}(\cE)
$
defines a homomorphism $K_{\bT'}(\cX) \to \bfS_{\bT'}$ which is injective \cite[Lemma 4.3]{FLYZ-descendant}. It further restricts to an injective homomorphism $K^+_{\bT'}(\cX) \to \bfS_{\bT'}$.

\subsection{Non-equivariant GKZ system}\label{sec:NonEqGKZ}

In the non-equivariant setting, the \emph{small $I$-function} of $\cX$ is defined to be
\begin{align*}
	I^{\cX}(q,z) \coloneqq & e^{(\sum_{a \in A_K} \bar{H}_a \log q_a)/z} \\
    & \sum_{\beta \in \bK_{\eff}} q^\beta \prod_{i \in I_K} \frac{\prod_{m = \ceil{\inner{D_i, \beta}}}^\infty (\bar{D}_i + (\inner{D_i, \beta}-m)z)}{\prod_{m = 0}^\infty (\bar{D}_i + (\inner{D_i, \beta}-m)z)} \prod_{i \in I_{\orb}} \frac{\prod_{m = \ceil{\inner{D_i, \beta}}}^\infty ((\inner{D_i, \beta}-m)z)}{\prod_{m = 0}^\infty ((\inner{D_i, \beta}-m)z)} \one_{v(\beta)}\\
     = & \one + z^{-1}\left( \sum_{a \in A_K} \tau_a(q) \Hbar_a + \sum_{a \in A_{\orb}} \tau_a(q) \one_{b_{3+a}} \right) + o(z^{-1}).
\end{align*}
Components of the non-equivariant small $I$-function of $\cX$ \cite{Givental98,Iritani09} form a basis of the solution space of the non-equivariant GKZ system \cite{Givental98,Iritani09}, also known as the \emph{Picard-Fuchs system}. The system is defined as follows. For $\beta \in \bL$, define the differential operator
$$
  \bD_\beta \coloneqq q^\beta \prod_{i: \inner{D_i, \beta}<0} \prod_{m=0}^{-\inner{D_i, \beta} -1} \left(\partial_i - m \right) - \prod_{i: \inner{D_i, \beta}>0} \prod_{m=0}^{\inner{D_i, \beta} -1} \left(\partial_i - m \right).
$$
Let $\bfS$ denote the space of functions $f$ in $q$ that satisfy the system
$$
	\bD_\beta f = 0, \quad \text{for all }\beta \in \bL.
$$

Now suppose $b$ ranges through a homogeneous $\bC$-basis of $H^*_{\CR, c}(\cX; \bC)$. Then a $\bC$-basis of $\bfS$ can be given by
$$
	[z^{-\frac{6-\deg(b)}{2}}] \left(b, I^{\cX}(q, -z) \right)_{\cX}
$$
where the notation $[z^{-k}]$ stands for taking the coefficient of $z^{-k}$ in the expansion in $z^{-1}$. In particular, we have
$$
    \tau_a(q) \in \bfS, \qquad a = 1, \dots, \fp.
$$

For $\cE \in K^c(\cX)$, we may consider 
$$
    Z^c(\cE) \coloneqq \double{\frac{\kappa_{z}^{\bT'}(\cE_{\bT'})}{z(z + \hpsi)}}^{\cX, \bT'}_{0,1} \bigg|_{u_1 = u_2 = 0} \in \bfS
$$
where $\cE_{\bT'} \in K_{\bT'}(\cX)$ is an $\bT'$-equivariant lift of $\cE$. The non-equivariant limit is defined and does not depend on the choice of lift. The assignment $\cE \mapsto Z^c(\cE)$ defines an injective homomorphism $K^c(\cX) \to \bfS$ which is an isomorphism after tensoring the domain with $\bC$ \cite[Section 5]{Hosono06} \cite[Lemma 4.4]{FLYZ-descendant}. In particular, $K^c(\cX)$ provides an integral structure in $\bfS$.

\subsection{Closed Gromov-Witten potentials}\label{sec:ClosedGW}

For $g \in \bZ_{\ge 0}$, we define the generating function
\begin{equation}\label{eqn:AmodelFg}
    F_g \coloneqq \double{}_{g,0}^{\cX, \bT'} \big|_{\bT_{\sff}}
\end{equation}
of closed Gromov-Witten invariants of $\cX$.

\begin{remark}\label{rem:AmodelFgNonEq}
\rm{
When $\cX$ is a smooth toric Calabi-Yau 3-fold, the algorithm of the topological vertex \cite{AKMV05,LLLZ09} or equivalently the Gromov-Witten/Donaldson-Thomas correspondence \cite{MNOP06,MNOP06b,MOOP11} implies that the instanton part of $F_g$ (contribution from non-constant maps) does not depend on the choice of framing $\sff$ or the choice of reference cone $\sigma_0$ that determines the $\bT'$-equivariant lifts in $\btau'$. 
The same also holds when $\cX$ is a toric Calabi-Yau 3-orbifold with transverse $A$-type singularities by the generalization of the algorithm in \cite{RZ13,RZ15,Ross14,Zong15}.
}
\end{remark}

Let $n \in \bZ_{\ge 1}$ and $\alpha_1, \dots, \alpha_n \in H_{\CR}^2(\cX;\bC)$. Let $\alpha_i^{\bT'}$ be the unique $\bT'$-equivariant lift in the linear subspace of $H^2_{\CR, \bT'}(\cX;\bC)$ spanned by $\Hbar_a^{\bT'}$, $a \in A_K$, and $\one_{b_{3+a}}$, $a \in A_{\orb}$. We define the generating function
$$
    P_{g,n}(\alpha_1, \dots, \alpha_n) \coloneqq \double{\alpha_1, \dots, \alpha_n}_{g,n}^{\cX, \bT'} \big|_{\bT_{\sff}}
$$
of primary Gromov-Witten invariants of $\cX$. 

\begin{remark}\label{rem:AmodelPrimaryCompact}
\rm{
Since $\cX$ is semi-projective, the evaluation maps on the moduli spaces of twisted stable maps to $\cX$ are proper. If at least one of the $\alpha_i$'s lie in $H_{\CR,c}^2(\cX;\bC)$, then $P_{g,n}(\alpha_1, \dots, \alpha_n)$ may be defined non-equivariantly and without using localization, and in particular does not depend on the choice of framing $\sff$ or the choice of reference cone $\sigma_0$ that determines the $\bT'$-equivariant lifts of the $\alpha_i$'s. 
}
\end{remark}

Suppose $\{e_1, \dots, e_\fp\}$ is a basis of $H_{\CR}^2(\cX;\bQ)$ with $\bT'$-equivariant lifts $\{e_i^{\bT'}\}$ as above. Write
$$
    \btau = \btau_0 + \sum_{i = 1}^{\fp} t_i e_i^{\bT'}.
$$
Then for $i_1, \dots, i_n \in \{1, \dots, \fp\}$, we have
\begin{equation}\label{eqn:AmodelPrimaryDerivative}
    P_{g,n}(e_{i_1}, \dots, e_{i_n}) = \frac{\partial^n F_g}{\partial_{t_{i_1}} \cdots \partial_{t_{i_n}}}.
\end{equation}

\subsection{Equivariant descendant Gromov-Witten potentials}\label{sec:AmodelZgn}
Let $g \in \bZ_{\ge 0}$ and $n \in \bZ_{\ge 1}$. For $\cE_1, \dots, \cE_n \in K_{\bT'}(\cX)$, we define the generating function
$$
    Z_{g,n}(\cE_1, \dots, \cE_n) \coloneqq \double{\frac{\kappa_{z_1}^{\bT'}(\cE_1)}{z_1(z_1 + \hpsi)},\dots,\frac{\kappa_{z_n}^{\bT'}(\cE_n)}{z_n(z_n + \hpsi)} }^{\cX, \bT'}_{g,n}
$$
of equivariant descendant invariants, where the $i$-th insertion is framed by the $K$-group element $\cE_i$. Specifically, we have
$
    Z_{0,1}(\cE) =  Z_{\bT'}(\cE).
$
We will often specialize to the case $\cE_1, \dots, \cE_n \in K^+_{\bT'}(\cX)$.\footnote{The bounded-below support condition is emphasized in \cite{FLYZ-descendant} by an additional superscript ``$+$'' to $Z_{g,n}$ and its B-model counterpart. In this paper, we drop the superscript since we use ``$\pm$'' for the two phases of a crepant transformation.}

\subsection{Open Gromov-Witten potentials}\label{sec:OpenGW}
Let $g \in \bZ_{\ge 0}$, $n \in \bZ_{\ge 1}$, and $\bfeta_1, \dots, \bfeta_n \in J_\Sigma$ be open phases. For a topological type specified by an effective class $\beta \in E(\cX)$, boundary winding numbers $\mu_i \in \bZ_{\neq 0}$, and monodromy $\lambda_i \in G_{\tau_i}$, the \emph{open} Gromov-Witten invariant
$$
    \inner{(\btau)^l}_{g, \beta, (\mu_1, \lambda_1), \dots, (\mu_n, \lambda_n)} \in \bC
$$
with $l \in \bZ_{\ge 0}$ interior insertions of $\btau$ is defined and computed in \cite[Section 3]{FLT22} via $\bT'_{\bR}$-localization on the moduli space of open stable maps and weight restriction to $\bT_{\sff}$. If $\tau_i$ is outer, the winding number $\mu_i$ is required to be positive.

We define generating functions of the open invariants following \cite[Section 3]{FLYZ-multi}. For $i = 1, \dots, n$, let $\tX_i$ denote a copy of the open moduli variable $\tX_{\bfeta_i}$ (defined in Section \ref{sec:AmodelParameter}). We define
\begin{equation}\label{eqn:AmodelFgn}
    \begin{aligned}
        F_{g,n}(\tX_1, \dots, \tX_n) \coloneqq & \sum_{\beta \in E(\cX)} \sum_{\mu_i \in \bZ_{\neq 0}} \sum_{\lambda_i \in G_{\tau_i}} \sum_{l \in \bZ_{\ge 0}} \frac{\inner{(\btau)^l}_{g, \beta, (\mu_1, \lambda_1), \dots, (\mu_n, \lambda_n)}}{l!} \\
        & \prod_{\mu_i > 0} (\eps_{\eta_i}^{\bff_{i}}(\mu_i, \lambda_i) \tX_i^{\mu_i})
        \prod_{\mu_i < 0} (\eps_{\eta_i}^{\bff_{i}'}(-\mu_i, \lambda_i)  e^{-\mu_i\int_{l_{\tau_i}}\btau'} \tX_i^{\mu_i}),
    \end{aligned}  
\end{equation} 
where $\eps_{\eta_i}^{\bff_{i}} \in \bC$ is a twisting factor defined in \cite[Section 3.4.2]{FLYZ-multi}. The open potential $F_{g,n}$ is a formal Laurent series in $\tX_1, \dots, \tX_n$ (whose coefficients are $\bC$-valued formal functions in $\btau$) where in each term the power of each $\tX_i$ is nonzero. When $\tau_i$ is outer, the power of $\tX_i$ is always positive. When $\tau_i$ is inner, any negative power $\tX_i^{-1}$ comes together with a factor of $e^{\int_{l_{\tau_i}}\btau'}$.


\section{Mirror curves and B-model topological strings}


\label{sec:BModel}

In this section, we review the topological recursion on the mirror curve and define the different types of B-model potentials.
We also provide detailed descriptions of covariant derivatives of the topological recursion invariants and the special geometry property.

\subsection{The mirror curve and its compactification} \label{sec:mirror-curve}
We start by defining the mirror curve of $\cX$, which is a family of affine curves in $(\bC^*)^2 = M' \otimes \bC^*$ parameterized by the variables $q = (q_1, \dots, q_{\fp})$ now viewed as B-model moduli parameters. Given any 3-cone $\si\in \Si(3)$ and $i \in  \{1,\ldots, 3+\fp\}$, we define the monomial 
$$
    a_i^\si(q)\coloneqq 
    \begin{cases}
      1, & i\in I'_\si,\\
      \prod_{a=1}^{\fp} q_a^{s^\si_{ai}}, & i\in I_\si
    \end{cases}
$$
where $s^\si_{ai}$ are nonnegative integers defined by \eqref{eqn:s}. 
Given a flag $\bff = (\tau,\si)$, let $\XX, \YY$ be coordinates on $(\bC^*)^2$ and define the laurent polynomial
$$
  H_{\bff} (\XX , \YY, q):= \sum_{i=1}^{3+\fp} a_i^\si(q) \XX ^{m_i^{\bff}} \YY^{n_i^{\bff}}
$$
in $\XX, \YY$ parameterized by $q$. The \emph{mirror curve} is
$$
    C_q \coloneqq \{(\XX,\YY)\in (\bC^*)^2: H_{\bff}(\XX,\YY,q)=0\}.
$$
The definition is independent of $\bff$. Indeed, fix a reference flag $\bff_0 = (\tau_0, \sigma_0)$ (as in Section \ref{sec:basis}) and assume that the bases $\{e_1^\vee, e_2^\vee, e_3^\vee\}$, $\{e_1, e_2, e_3\}$ in Section \ref{sec:Basics} are chosen with respect to $\bff_0$. Denote $X = X_{\bff_0}$, $Y = Y_{\bff_0}$, $a_i(q) = a_i^{\si_0}(q)$, and
$$
    H(X, Y, q)  = H_{\bff_0}(X, Y, q) =  \sum_{i=1}^{3+\fp} a_i(q) X^{m_i} Y^{n_i}.
$$
Then for any $\bff = (\tau, \sigma) \in F(\Sigma)$, under the change of variables
$$
    X_{\bff} = X^{a_{\bff}} Y^{b_{\bff}} a_{i_1^{\bff}}(q)^{\frac{1}{\fr_\bff}} a_{i_2^{\bff}}(q)^{\frac{\fs_\bff}{\fr_\bff \fm_\tau}} a_{i_3^{\bff}}(q)^{-\frac{\fm_\tau + \fs_\bff}{\fr_\bff \fm_\tau}},  \quad Y_{\bff} = X^{c_{\bff}} Y^{d_{\bff}} \left(\frac{a_{i_2^{\bff}}(q)}{a_{i_3^{\bff}}(q)}\right)^\frac{1}{\fm_\tau},
$$
we have
$$
    H(X,Y,q) = a_{i_3^{\bff}}(q) X^{m_{i_3}^{\bff}} Y^{m_{i_3}^{\bff}}H_{\bff} (\XX , \YY, q).
$$

The polytope $P$ determines a toric surface
$\bS_P$ with a polarization $L_P$, and $H(X,Y,q)$
extends to a section $s_q\in H^0(\bS_P,L_P)$. The compactified
mirror curve $\Cbar_q\subset \bS_P$ is the zero locus of $s_q$.
For generic $q\in \bC^{\fp}$, $\Cbar_q$ is a compact
Riemann surface of genus $\fg$ and $\Cbar_q$ intersects
the anti-canonical divisor $\partial \bS_P=\bS_P\setminus (\bC^*)^2$ transversally
at $\fn$ points, where $\fg$ and $\fn$ are the number of lattice
points in the interior and the boundary of $P$, respectively.

Moreover, consider the exponential covering $p \colon \bC^2_{x,y} \to (\bC^*)^2_{X, Y}$ where
$$
  x = -\log X, \qquad y = -\log Y.
$$
The fiber of the covering is $M' \cong \bZ^2$. The \emph{equivariant mirror curve} is defined by
$$
  \tC_q \coloneqq C_q\times_{(\bC^*)^2} \bC^2,
$$
where the induced projection
$
    p\colon \tC_q \to C_q
$
is a regular covering.

For $\ep >0$, we define
$$
  U_\ep\coloneqq  \{ q=(q_1,\ldots, q_{\fp}) \in (\bC^*)^{\fp'}\times \bC^{\fp-\fp'}:  |q_a|<\ep \}.
$$
We choose $\ep$ small enough such that $C_q$ and $\Cbar_q$ are smooth for all $q \in U_\ep$.

\subsection{Cycles on the mirror curve}\label{sec:HV}
Let $q \in U_\ep$. The inclusions $I\colon C_q\to (\bC^*)^2$,  $J: C_q\to \Cbar_q$ induce surjective homomorphisms
$$
  I_*\colon H_1(C_q;\bZ)\cong \bZ^{2\fg+\fn-1} \longrightarrow H_1( (\bC^*)^2;\bZ)=\bZ^2, \qquad
  J_*\colon H_1(C_q;\bZ) \longrightarrow H_1(\Cbar_q;\bZ)\cong \bZ^{2\fg}
$$
(see \cite[Lemma 5.10]{Yu25} for the surjectivity of $I_*$). Let $K_1(C_q;\bZ)\cong \bZ^{2\fg+\fn-3}$ and $J_1(C_q;\bZ)\cong \bZ^{\fn-1}$ denote the kernel of $I_*$ and $J_*$ respectively. We have the following diagram in which the row and the column are exact:
$$
  \begin{CD}
  & & & &  0 \\
  & & & & @VVV \\
  & & & & K_1(C_q;\bZ) \\
  & & & & @VVV \\
  0 @>>> J_1(C_q;\bZ) @>>> H_1(C_q;\bZ) @>{J_*}>> H_1(\Cbar_q;\bZ) @>>> 0. \\
  & & & & @V{I_*}VV \\
  & & & &  H_1((\bC^*)^2;\bZ) \\
  & & & & @VVV \\
  & & & & 0
  \end{CD}
$$
Here, we have $I_*(J_1(C_q;\bZ))=H_1((\bC^*)^2;\bZ)$ and thus
$K_1(C_q;\bZ)+J_1(C_q;\bZ)=H_1(C_q;\bZ)$. It follows that $J_*(K_1(C_q;\bZ))=H_1(\Cbar_q;\bZ)$ and any element of $H_1(\Cbar_q;\bZ)$ can be lifted to $K_1(C_q;\bZ)$.

Now, consider the commutative diagram of lattices
$$
    \begin{CD}
    0 @>>> H_2(\bC^2;\bZ) = 0 @>>>  H_2(\bC^2,\tC_q;\bZ) @>{\tilde \partial}>{\cong}> H_1(\tC_q;\bZ) @>>> 0\\
        &    &      @VVV           @VVV               @VV{p_*}V\\
    0@>>> H_2((\bC^*)^2;\bZ) = \bZ @>>> H_2((\bC^*)^2,C_q;\bZ) @>{\partial} >> K_1(C_q;\bZ) @>>> 0
    \end{CD}
$$
where the rows are induced by the long exact sequences of the pairs $(\bC^2, C_q)$ and $((\bC^*)^2, C_q)$ respectively and are exact, and the vertical maps are induced by the covering $p$. In particular, the homomorphism
$$
  p_*: H_1(\tC_q;\bZ)\to H_1(C_q;\bZ)
$$
is injective and has image equal to $K_1(C_q;\bZ)$. The composition
$$
    K_1(C_q;\bZ) \longrightarrow H_1(C_q;\bZ) \longrightarrow H_1(\Cbar_q;\bZ)
$$
is surjective. Moreover, $H_2((\bC^*)^2;\bZ) = \bZ[T^2]$ is generated by the class of the maximal compact subtorus $T^2 \subset (\bC^*)^2$.

Varying $q$ in $U_\ep$, the above defines local systems of lattices, which further give local systems of $\bC$-vector spaces upon tensoring with $\bC$. The local systems are equipped with the Gauss-Manin connection.



\subsection{Superpotential, Liouville form, and relative cycles}
Let $u \in \bC \setminus \{0\}$ and $u_1 = \sfa u, u_2 = \sfb u$. Define
$$
    \hx = u_1 x + u_2 y,\qquad \hy = \frac{y}{u_1}, \qquad
    \Phi \coloneqq \hy d\hx = y (dx + \sff dy).
$$
Then $\hx$ defines a holomorphic function on $\tC_q$ and a multivalued function on $C_q$. The set of critical points of $\hx$ or equivalently the zero locus of $d\hx$ depends only on the choice of $\sff$.

\begin{assumption}\label{assump:GenericFraming2}\rm{
In addition to Assumption \ref{assump:GenericFraming}, we assume that  $\sv \in N'$ (or equivalently $\sff \in \bQ$) is generic such that $\hx$ is holomorphic Morse and $d\hx$ intersects the zero section of the cotangent bundle transversely.
}
\end{assumption}

Under Assumption \ref{assump:GenericFraming2}, for sufficiently small $\ep>0$ and $q \in U_\ep$, there is a one-to-one correspondence between the set of critical points of $\hx$ in $C_q$ and the index set $I_\Sigma$ \cite[Section 4.6]{flz2020remodeling}. We denote the set by
$$
    \Crit \coloneqq \{p_{\bsi}\}_{\bsi \in I_\Sigma}.
$$

For a flag $\bff = (\tau, \sigma) \in F(\Sigma)$, define
$$
    \hx_{\bff} = u_1^{\bff} x_{\bff} + u_2^{\bff} y_{\bff},\qquad \hy_{\bff} = \frac{y_{\bff}}{u_1^{\bff}}
$$
where
$$
    u_1^{\bff} = (\sfa d_{\bff} - \sfb c_{\bff}) u = \sfa_{\bff} u, \qquad u_2^{\bff} = (-\sfa b_{\bff} + \sfb a_{\bff}) u = \sfb_{\bff} u.
$$
Then
$$
    \hx_{\bff} = \hx - c_\sigma,
$$
where
$$
    c_\sigma \coloneqq \sfa_{\bff} u \sum_{j = 1}^3 w_j^{\bff} \log a_{i_j^{\bff}}(q)
$$
is the \emph{tropical distance} between $\sigma$ and $\sigma_0$ (as defined in \cite[Section 5.2]{FLYZ-descendant}).\footnote{In \cite{FLYZ-descendant}, the symbol ``$w_j^{\bff}$'' denotes the quantity $u_1^{\bff} w_j^{\bff} = \sfa_{\bff} u w_j^{\bff}$ here. Our convention here is the same as in \cite{FLYZ-multi}.} 
It follows that $d\hx_{\bff} = d\hx$ and the set $\Crit$ does not depend on the choice of the reference flag $\bff_0$.

Moreover, consider the groups of relative 1-cycles
$$
    H_1(\tC_q, \Re(\hx) \gg 0;\bZ), \qquad H_1(C_q, \Re(\hx) \gg 0;\bZ).
$$
They are freely generated by the \emph{Lefschetz thimbles} of $\hx$ associated to the critical points (see \cite[Section 5.4]{FLYZ-descendant}). On $C_q$, the subset $\{\Re(\hx) \gg 0\}$ consists of small neighborhoods of a subset of punctures. As $q$ varies in $U_\ep$, the relative cycle groups form local systems of lattices and $\bC$-vector spaces which are equipped with the Gauss-Manin connection.


\subsection{Period and oscillatory integrals}\label{sec:Integrals}
Consider the standard holomorphic symplectic form
$$
  \omega\coloneqq dx \wedge dy =\frac{dX}{X}\wedge \frac{dY}{Y}
$$
on $(\bC^*)^2$. Note that $\omega|_{C_q}=0$ for $q \in U_\ep$, so that $\omega$ represents a class in $H^2((\bC^*)^2,C_q;\bC)$. For any flat cycle $\gamma \in H_2((\bC^*)^2,C_q;\bZ)$, we may then consider the period integral
$$
    \int_\gamma \omega.
$$
Specifically, we have
$$
   \int_{[T^2]} \omega = (2\pi\sqrt{-1})^2.
$$
In addition, for any flat cycle $\gamma \in K_1(C_q;\bZ)$, the integral
$$
    \int_{\gamma} \Phi = \int_\gamma \hy d\hx
$$
may be defined by choosing a lift to $H_1(\tC_q;\bZ)$ or $H_2((\bC^*)^2, C_q; \bZ)$, and is defined up to additive constants in $(2\pi \sqrt{-1})^2 \bZ$ \cite[Lemma 4.4]{flz2020remodeling}.

As explained in the proof of \cite[Proposition 14]{CLT13}, the results in \cite{Batyrev93,Stienstra98,KM10} imply that the period integrals of $\omega$ are solutions to the non-equivariant GKZ system defined in Section \ref{sec:NonEqGKZ}.

\begin{proposition}[\cite{Batyrev93,Stienstra98,KM10}]\label{prop:PeriodGKZ}
The assignment $\gamma \mapsto \int_\gamma \omega$ defines a homomorphism
$$
  \Pi\colon H_2((\bC^*)^2, C_q; \bZ) \longrightarrow \bfS
$$
which is an isomorphism after tensoring the domain with $\bC$.
\end{proposition}

In the $\bT'$-equivariant setting, for any flat relative cycle $\gamma \in H_1(\tC_q, \Re (\hx) \gg 0; \bZ)$, i.e., flat section of $\tsR_\bZ$, we may consider the oscillatory integral
$$
    \int_\gamma e^{- \hx/z} \Phi
$$
where $z$ is a formal variable. The oscillatory integrals are solutions to the $\bT$'-equivariant GKZ-type system defined in Section \ref{sec:EqGKZ}.

\begin{proposition}[{See \cite[Proposition 5.2]{FLYZ-descendant}}]\label{prop:EquivPeriodGKZ}
For any flat cycle $\gamma \in H_1(\tC_q, \Re (\hx) \gg 0; \bZ)$, we have 
$$
    \int_\gamma e^{- \hx/z} \Phi  \quad \in \bfS_{\bT'}.
$$
\end{proposition}

\subsection{Differential forms on the mirror curve}\label{sec:Differentials}

Consider the compactified mirror curve $\Cbar_q$ which is a Riemann surface of genus $\fg$. Let $\cap$ denote the intersection pairing on $H_1(\Cbar_q; \bZ)$, which may be extended $\bC$-linearly to $H_1(\Cbar_q; \bC)$. Given a Lagrangian subspace $L_A$ of the symplectic vector space $(H_1(\Cbar_q; \bC), \cap)$, the \emph{fundamental bidifferential of the second kind} on $\Cbar_q$ normalized by $L_A$ is the bilinear symmetric meromorphic differential $B(p,p')$ uniquely characterized by:
\begin{itemize}
  \item $B(p,p')$ is holomorphic everywhere on $\Cbar_q \times \Cbar_q$ except for a double pole along the diagonal with biresidue 1. Locally, if $z$, $z'$ are coordinates near a point on the diagonal, then
  $$
    B(z,z')= \left(\frac{1}{(z-z')^2} + f(z,z') \right)dz dz'
  $$
  where $f(z, z')$ is holomorphic and symmetric.

  \item For any $\gamma \in L_A$, we have $\int_{p\in \gamma} B(p,p') =0$.
\end{itemize}
The differential $B$ is also known as the \emph{Bergman kernel} in the literature. See \cite{BS53,Fay73,Fay77,Bertola06,EO07,EO15} for additional details.

Suppose $A_1, \dots, A_{\fg}, B_1, \dots, B_{\fg}$ is a symplectic basis of $(H_1(\Cbar_q; \bC), \cap)$ such that $L_A$ is spanned by $A_1, \dots, A_{\fg}$. For $i = 1, \dots, \fg$, let $\omega_i \in H^0(\Cbar_q, \omega_{\Cbar_q})$ be the unique holomorphic 1-form on $\Cbar_q$ normalized by
$$
  \frac{1}{2\pi\sqrt{-1}}\int_{A_j} \omega_i = \delta_{i,j}.
$$
Then $\{\omega_1,\ldots, \omega_{\fg}\}$ is a $\bC$-basis of $H^0(\Cbar,\omega_{\Cbar_q})$. Moreover, we have 
$$
  \int_{p' \in B_i} B(p,p') = \omega_i(p).
$$



We define some differentials of the second kind associated to a critical point $p_{\bsi} \in \Crit$ of $\hx$, $\bsi \in I_\Si$. 
Following \cite{Eynard11, EO15}, let
$
    \zeta_{\bsi} = \sqrt{\hx-\check{u}^{\bsi}}
$
be a local holomorphic coordinate near $p_{\bsi}$. Around $p_{\bsi}$, we have
$$
  \hx = \check{u}^{\bsi} +\zeta_\bsi^2, \qquad 
  \hy = \check{v}^{\bsi} +\sum_{k \in \bZ_{\ge 1}} h^{\bsi}_k \zeta_\bsi^k
$$
where
$$
  h_1^{\bsi} = \sqrt{ \frac{2}{\frac{d^2\hat{x}}{d\hat{y}^2}(p_{\bsi}) } }. 
$$
For $k \in \bZ_{\ge 0}$, define
$$
    \theta_{\bsi}^k(p)\coloneqq -(2k-1)!! 2^{-k}\Res_{p'\to p_{\bsi}} B(p,p')\zeta_\bsi^{-2k-1}.
$$
It is uniquely characterized by the following properties:
\begin{itemize}
  \item $\theta_{\bsi}^k$ is a meromorphic 1-form on $\Cbar_q$ with a single pole of order $2k+2$ at $p_{\bsi}$ with residue zero. It can be viewed as a section in $H^0(\Cbar_q, \omega_{\Cbar_q}((2k+2) p_{\bsi}))$.

  \item In the local coordinate $\zeta_{\bsi}$ near $p_{\bsi}$, we have
  $$
    \theta_{\bsi}^k = \left( \frac{-(2k+1)!!}{2^k \zeta_\bsi^{2k+2}} + f(\zeta_\bsi)\right) d\zeta_\bsi,
  $$
  where $f(\zeta_\bsi)$ is analytic around $p_{\bsi}$. 
  
  \item For any $\gamma \in L_A$, we have $\int_{\gamma} \theta_\bsi^k = 0$.

\end{itemize}

\subsection{Topological recursion and free energies}
For $g \in \bZ_{\ge 0}$, $n \in \bZ_{\ge 1}$, let $\omega_{g,n}$ be defined recursively by the Chekhov-Eynard-Orantin topological recursion \cite{EO07} as follows:
$$
    \omega_{0,1}= \Phi = \hy d\hx,\qquad  \omega_{0,2}=B(p_1,p_2),
$$
and when $2g-2+n>0$,
\begin{align*}
  \omega_{g,n}(p_1,\dots, p_n) = & \sum_{\bsi\in I_\Si}\Res_{p \to p_\bsi}
  \frac{\int_{\xi = p}^{\bar{p}} B(p_n,\xi)}{2(\Phi(p)-\Phi(\bar{p}))}
  \Bigl( \omega_{g-1,n+1}(p,\bar{p},p_1,\dots, p_{n-1}) \\
  & + \sum_{g_1+g_2=g}
  \sum_{ \substack{ I\cup J=\{1,..., n-1\} \\ I\cap J =\emptyset } }' \omega_{g_1,|I|+1} (p,p_I)\omega_{g_2,|J|+1}(\bar{p},p_J) \Bigr)
\end{align*}
where the summation $\sum_{g_1, g_2} \sum_{I, J}'$ excludes any term with $(g_1 = 0, I = \emptyset)$ or $(g_2 = 0, J = \emptyset)$. For $2g-2+n > 0$, $\omega_{g,n}$ is a symmetric meromorphic $n$-form on $\Cbar_q^n$ whose only poles (in any of the variables) are at $\Crit$. Specifically, we have
$$
	\omega_{g,n} \in H^0(\Cbar_q^n,\Omega_{\Cbar_q}((6g-4+2n)R_q)^{\boxtimes n})
$$
where $R_q$ is the divisor which is the sum over the points in $\Crit$. Moreover, it satisfies that for any $\gamma \in L_A$ and $i = 1, \dots, n$, we have
\begin{equation}\label{eqn:AcycleNormalization}
    \int_{p_i \in \gamma}  \omega_{g,n}(p_1,\dots, p_n) = 0.
\end{equation}


Following \cite{EO07}, for $g \in \bZ_{\ge 2}$, the genus-$g$ \emph{free energy} is defined as 
\begin{equation}\label{eqn:BmodelFg}
    \chF_{g} \coloneqq \frac{1}{2-2g} \sum_{\bsi \in I_\Si} \Res_{p \to p_\bsi} \omega_{g,1}(p) \tPhi_\bsi(p)
\end{equation}
where $\tPhi_\bsi$ is a function in an open neighborhood of $p_\bsi$ in $C_q$ such that $d\tPhi_\bsi = \Phi$. The definition does not depend on the choice of $\tPhi_\bsi$. The free energy $
\chF_g$ is a holomorphic function in $q$.

The genus-$1$ free energy is defined as
\begin{equation}\label{eqn:BmodelF1}
    \chF_{1} \coloneqq -\frac{1}{2} \log \tau_B - \frac{1}{24} \sum_{\bsi \in I_\Si} \log h_1^\bsi
\end{equation}
where $\tau_B$ is the \emph{Bergman $\tau$-function} characterized by
$$
    d \log \tau_B = \sum_{\bsi \in I_\Si} \Res_{p \to p_\bsi} \frac{B(p,\bar{p})}{d\hx(p)}d\check{u}^\bsi
$$
and defined up to a constant. The free energy $\chF_1$ is a holomorphic function in $q$ defined up to a constant. We will characterize the genus-$0$ free energy $\chF_0$ by the special geometry property in the following subsection.

To unify notation, we will sometimes denote $\chF_g$ by $\omega_{g,0}$ for $g \in \bZ_{\ge 0}$.    

\begin{remark}\label{rem:BmodelFgNonEq}
\rm{
By \cite{EO07}, the free energies $\chF_g$ for $g \ge 2$ do not depend on the choice of $\sff$ that determines $\hx$ or the choice of reference cone $\sigma_0$ that determines the specific form of the mirror curve equation $H(X,Y,q)$.
}
\end{remark}

\subsection{Universal ramification and branch divisors} \label{sec:universalMzero}
Let $\cM_0$ denote the locus of the B-model moduli space 
where the following properties are satisfied:
\begin{enumerate}[label=(\roman*)]
\item The compactified mirror curve $\Cbar_q$ is smooth and intersects $\partial \bS_P=\bS_P\setminus (\bC^*)^2$
transversally at $\fn$ points. 
\item The map $\hX: C_q \lra \bC^*$ is a simply branched covering, or equivalently, the holomorphic 1-form $d\hx = -d\hX/\hX$ has $2\fg-2+\fn$ simple zeros.
\end{enumerate}

Let $\tC_{\cM_0}$, $C_{\cM_0}$, and $\Cbar_{\cM_0}$ denote the 
holomorphic fiber bundles over $\cM_0$ whose fibers
over $q\in \cM_0$ are the equivariant mirror curve
$\tC_q$, the mirror curve $C_q$, and the compactified mirror curve
$\Cbar_q$, respectively. Let 
$\Dbar^\infty_{\cM_0} = \Cbar_{\cM_0}\setminus C_{\cM_0}$. Under our assumption (i), $\Dbar^\infty_{\cM_0}$ is a smooth divisor
in $\Cbar_{\cM_0}$, and $\Dbar^\infty_{\cM_0} \lra \cM_0$ is a degree-$\fn$ covering map whose fiber 
$\Dbar^\infty_q = \Cbar_q\setminus C_q$ over
$q\in \cM_0$ is the set of punctures in $\Cbar_q$. 

We have a commutative diagram
$$
\xymatrix{
 \tC_{\cM_0} \ar[r]^{\frac{\hx}{u}=\sfa x +\sfb y} \ar[d]_{p_{\cM_0}} & \bC\ar[d]\\
 C_{\cM_0} \ar[r]^{\hX = X^{\sfa} Y^{\sfb}} \ar[d]_\pi & \bC^* \\
 \cM_0 &
}
$$
where $\bC\lra \bC^*$ is given by $\hx\mapsto e^{-\hx}$. We observe that
$$
d\hx= -d\hX/\hX = -\sfa\frac{dX}{X} -\sfb \frac{dY}{Y} 
$$
is a holomorphic 1-form on $C_{\cM_0}$ which 
extends to a meromorphic 1-from on $\Cbar_{\cM_0}$ with
simple poles along the divisor $D^\infty_{\cM_0}\subset \Cbar_{\cM_0}$.

Let $R_{\cM_0}  \subset C_{\cM_0}$ and $B_{\cM_0}\subset \cM_0\times \bC^*$ be the ramification divisor and the branch divisor of the branched cover $C_{\cM_0}\lra \cM_0\times \bC^*$, respectively. The fiber of $R_{\cM_0}\lra \cM_0$ over $q\in \cM_0$ is the ramification divisor $R_q =\Crit \subset C_q$ of the branched cover $C_q\to \bC^*$. 

Under our assumptions (i) and (ii), $R_{\cM_0}$ and 
$B_{\cM_0}$ are smooth divisors in $C_{\cM_0}$ and $\cM_0\times\bC^*$, respectively. The branched cover
$C_{\cM_0}\lra \cM_0\times \bC^*$ maps $R_{\cM_0}$ isomorphically to $B_{\cM_0}$. The map $B_{\cM_0}\lra \cM_0$ is a degree-$(2\fg-2+\fn)$ unramified cover.

\subsection{Horizontal lift and covariant derivatives}
\label{sec:horizontal}
Given any $(q,p)\in C_{\cM_0}$, where
$q\in \cM_0$ and $p\in C_q$, define the vertical subspace
$V_{(q,p)}$ of the tangent space $T_{(q,p)}C_{\cM_0}$ by 
$$
V_{(q,p)} := \Ker\left(d\pi_{(q,p)} : T_{(q,p)}C_{\cM_0}\lra T_q \cM_0\right) = T_z C_q. 
$$
It is a fiber of a holomorphic line bundle $V$ on $C_{\cM_0}$
which is a holomorphic subbundle of the tangent bundle $TC_{\cM_0}$. We have
$$
V= T_\pi
$$
where $T_\pi$ is the relative tangent bundle $T_\pi$ of $\pi:C_{\cM_0}\to \cM_0$.

Given any $(q,p)\in C'_{\cM_0}:= C_{\cM_0}\setminus R_{\cM_0}$, where
$q\in \cM_0$ and $p\in C_q':= C_q\setminus R_q$, define
the horizontal subspace $H_{(q,p)}$ of 
the tangent space $T_{(q,p)}C'_{\cM_0}=T_{(q,p)}C_{\cM_0}$ by  
$$
H_{(q,p)} := \Ker\left( (d\hX)(q,p): T_{(q,p)}C_{\cM_0} \lra
T_{\hX(z)}\bC^* =\bC\right). 
$$
Then $T_{(q,p)}C_{\cM_0}$ is a direct sum of the horizontal
and vertical subspaces:
$$
T_{(q,p)} C_{\cM_0} = H_{(q,p)}\oplus V_{(q,p)}, 
$$
and $d\pi_{(q,p)}\big|_{H_{(q,p)}}: H_{(q,p)}\lra  T_q \cM_0$
is a $\bC$-linear isomorphism. As we vary $(q,p)$ in $C'_{\cM_0}$, $H_{(q,p)}$ form a rank $\fp$ holomorphic subbundle
$H$ of $TC'_{\cM_0}$. We have
$$
H\cong \pi^*T\cM_0\big|_{C'_{\cM_0}}, \quad
TC'_{\cM_0} = H\oplus V\big|_{C'_{\cM_0}}. 
$$

Given any holomorphic vector field
$\xi$ on $\cM_0$, we define its horizontal lift $\xi^H\in H^0(C'_{\cM_0},H)$
as follows. Given any $(q,p)\in C'_{\cM_0}$, let
$\xi^H(q,p)$ be the unique vector in $H_{(q,p)}$ such that
$$
d\pi_{(q,p)}(\xi^H(q,p)) = \xi(q)\in T_q\cM_0. 
$$

We note that the horizontal distribution 
$H =\{ H_{(q,p)} \mid (q,p)\in C'_{\cM_0}\}$ and the horizontal lift depend on the choice of the nonzero primitive cocharacter 
$v =\sfa e_1 + \sfb e_2$ of $\bT'$. 

We say a holomorphic vector field $\tilde{\xi}$ on $C'_{\cM_0}$ is {\em horizontal} if 
$\tilde{\xi}(q,p)\in H_{(q,p)}$ for all $(q,p)\in C'_{\cM_0}$. 
Since $d\hX$ is a close 
holomorphic 1-form, if
$\tilde{\xi}$ and $\tilde{\eta}$ are horizontal holomorphic vector fields, so is
$[\tilde{\xi}, \tilde{\eta}]$; in other words, the horizontal distribution is completely integrable. Therefore,  
\begin{equation} \label{eqn:H-bracket}
[\xi^H, \eta^H] = [\xi, \eta]^H
\end{equation}
for any holomorphic vector fields $\xi, \eta$ on $\cM_0$.

Let $\Omega_{\Cbar_{\cM_0}/\cM_0}$ be the relative cotangent sheaf of $\Cbar_{\cM_0}\to \cM_0$, which is also equal
to the relative dualizing sheaf $\omega_{\Cbar_{\cM_0}/\cM_0}$, and define
$$
\cF_k: = \Omega_{\Cbar_{\cM_0}/\cM_0}(kR_{\cM_0}) 
$$
which is a locally free sheaf of rank 1 on $\Cbar_{\cM_0}$. Then
$$
\cdots \subset \cF_{-1} \subset \cF_0\subset \cF_1 \subset \cdots
$$
and 
$$
\cF_k \big|_{\Cbar_q} =\Omega_{\Cbar_q}(kR_q).
$$
Define 
$$
\cF_\infty =\bigcup_{k=0}^\infty \cF_k =\Omega_{\Cbar_{\cM_0}/\cM_0}(*R_{\cM_0}). 
$$

Given any holomorphic vector field $\xi$ on $\cM_0$ and any section $\theta \in \cF_k(U)$ where $U$ is an open subset of $\Cbar_{\cM_0}$, we define the covariant derivative $D_\xi \theta$ of $\theta$ respect to $\xi$ as follows. We have
$$
\theta = f d\hx
$$
where $f\in \cO_{\Cbar}((k+1)R_{\cM_0}-\Dbar^\infty_{\cM_0})(U)$, so 
$f$ restricts to a holomorphic function on $U':=U\cap C'_{\cM_0}$. Define
\begin{equation}\label{eqn:covariant-derivative}
D_\xi\theta := \xi^H(f)d\hx
\end{equation}
then $D_\xi\theta$ is a holomorphic 1-form on $U'$.
\begin{lemma}\label{lem:Dxi}
$D_\xi\theta$ extends to a meromorphic 1-form on $U$, and 
$D_\xi\theta\in \cF_{k+2}(U)$.
\end{lemma}
\begin{proof} If $U'=U$ then there is nothing to prove. 
Suppose that $(q,p)\in U\setminus U'$. Then either
$p\in R_q$ or $p\in \Dbar_q^\infty$.

If $p\in R_q$, then $(q,p)\in C_{\cM_0}$. There exist local holomorphic
coordinates $(t=(t_1,\ldots,t_{\fp}), \zeta)$ on an open neighborhood $U_{(q,p)}$ of $(q,p)$
in $\Cbar_{\cM_0}$contained in $U\cap C_{\cM_0}$
such that $t_1,\ldots, t_\fp$ are pullbacks of local 
holomorphic coordinates on $\cM_0$ around $q$, the divisor $R_{\cM_0}$ is defined by $\zeta=0$, $C_{\cM_0}\lra \cM_0$ is given $(t,\zeta)\mapsto t$, and 
the map $\hX: U_{(q,p)}\lra \bC^*$ can be lifted to a map $\hx: U_{(q,p)}\lra \bC$ of the form $(t,\zeta) \mapsto \zeta^2 + a(t)$ where $a(t)$ is a holomorphic function of $t=(t_1,\ldots, t_{\fp})$.
In coordinates $(t,\zeta)$, $f$ is of the form
$$
f(t,\zeta) =\sum_{j=-k-1}^\infty c_j(t) \zeta^j 
$$
where $c_j(t)$ are holomorphic functions of $t$. 

The horizontal lift of $\frac{\partial}{\partial t_i}$ is of the form 
$$
\big(\frac{\partial}{\partial t_i}\big)^H = \frac{\partial}{\partial t_i} + b_i(t,\zeta)\frac{\partial}{\partial \zeta}. 
$$
The condition $\big(\frac{\partial}{\partial t_i}\big)^H \hx =0$
implies
$$
b_i(t,\zeta) =-\frac{1}{2\zeta}\frac{\partial a}{\partial t_i}(t). 
$$
Therefore, 
\begin{equation}\label{eqn:ramification}
(\frac{\partial}{\partial t_i})^H f = 
\sum_{j=-k-1}^\infty \frac{\partial c_j}{\partial t_i}(t)\zeta^j
-\frac{1}{2}\frac{\partial a}{\partial t_i}(t)
\sum_{j=-k-1}^\infty c_j(t) j \zeta^{j-2}. 
\end{equation}

If $p\in \Dbar^\infty_q$, then the holomorphic
function $\hX: C_q\to \bC^*$ extends to a meromorphic
function on $\Cbar_q$ which has a zero or a pole at $p$. There exists local holomorphic coordinates $(t=(t_1,\ldots, t_{\fp}), \zeta)$
on an open neighborhood $U_{(q,p)}$ of $(q,p)$ contained in 
$U$ such that $t_1,\ldots, t_{\fp}$ are local holomorphic coordinates on $\cM_0$ near $q$, the divisor $\Dbar^\infty_{\cM_0}$ is given by $\zeta=0$, 
$\Cbar_{\cM_0}\lra \cM_0$ is given by $(t,\zeta)\mapsto t$, and 
$\hX: C_{\cM_0}\lra \bC^*$ is given by 
$\zeta^r$ (resp. $\zeta^{-r}$) if $\hX$
has a zero (resp. pole) of order $r\in \bZ_{>0}$ at $p$. 
In coordinates $(t,\zeta)$, $f$ is of the form
$$
f(t,\zeta) =\sum_{j=1}^\infty c_j(t) \zeta^j 
$$
where $c_j(t)$ are holomorphic functions of $t$. 

The horizontal lift of $\frac{\partial}{\partial t_i}$ is of the form 
$$
\big(\frac{\partial}{\partial t_i}\big)^H = \frac{\partial}{\partial t_i} + b_i(t,\zeta)\frac{\partial}{\partial \zeta}. 
$$
The condition $\big(\frac{\partial}{\partial t_i}\big)^H\hX =0$
implies that $b_i(t,\zeta)=0$.
Therefore, 
\begin{equation}\label{eqn:puncture}
(\frac{\partial}{\partial t_i})^H f = 
\sum_{j=1}^\infty \frac{\partial c_j}{\partial t_i}(t)\zeta^j. 
\end{equation}

In both cases, $\xi= \sum_{i=1}^{\fp}\xi_i(t)\frac{\partial}{\partial t_i}$ in local holomorphic coordinates $(t_1,\ldots, t_{\fp})$ on an open neighborhood of $q$ in $\cM_0$, and 
$\xi^H =\sum_{i=1}^{\fp} \xi_i(t)\big(\frac{\partial}{\partial t_i}\big)^H$. The lemma follows from \eqref{eqn:ramification}
and \eqref{eqn:puncture}. 
\end{proof}

\subsection{B-model $D$-modules}\label{sec:B-model-D-modules}
In this subsection, we assume $k>0$. A standard reference for $D$-modules is \cite{HTT}.

We first consider the compactified
mirror curve $\Cbar_q$ for a fixed $q\in \cM_0$. By Serre duality, 
$$
H^1(\Cbar_q, \Omega_{\Cbar_q}(kR_q))
\cong H^0(\Cbar_q, \cO_{\Cbar_q}(-kR_q))^\vee =0. 
$$
By Riemann-Roch, 
$$
\dim H^0(\Cbar_q, \Omega_{\Cbar_q}(kR_q)) = (2k+1)\fg +(\fn-2)k-1.
$$
(Recall that $\fn\geq 3$.)
Since $H^j(\Cbar_q,\Omega_{\Cbar_q}(kR_q))=0$ for $j>0$, by K\"{u}nneth formula, 
\begin{equation}\label{eqn:Kunneth}
H^0\left(\Cbar^n_q, \Omega_{\Cbar_q}(kR_q)^{\boxtimes n}\right)
= H^0(\Cbar_q, \Omega_{\Cbar_q}(kR_q))^{\otimes n}.
\end{equation}

Recall that 
$$
\cF_k =\Omega_{\Cbar_{\cM_0}/\cM_0}(k R_{\cM_0}). 
$$
The map $\pi:\Cbar_\cM\lra \cM_0$
is projective, and  
$$
R^j\pi_*\cF_k =0
$$
for $j>0$, so
$$
\cV_k:=  \bar{\pi}_*\cF_k
$$
is a locally free sheaf of $\cO_{\cM_0}$-modules.  Let 
$$
V_k:= \Spec_{\cM_0}(\mathrm{Sym}^*\cV_k^\vee).
$$
Then $V_k\lra \cM_0$ is a holomorphic vector bundle whose fiber over $q\in \cM_0$ is 
$H^0(\Cbar_q, \Omega_{\Cbar_q}(kR_q))$, and 
$$
\cV_k(U) = \textup{holomorphic sections of $V_k$ over $U$.}
$$
For any $k,n>0$, 
$V_k^{\otimes n}$ is a holomorphic vector bundle
whose fiber
over $q\in \cM_0$ is 
$$
H^0\left(\Cbar_q, \Omega_{\Cbar_q}(kR_q)
\right)^{\otimes n}
\cong H^0\left(\Cbar_q^n, \Omega_{\Cbar_q}(kR_q)^{\boxtimes n}\right).
$$

We have an ascending chain of locally free sheaves
$$
\cV_1\subset \cV_2 \subset \cdots 
$$
Let 
$$
\cV_\infty :=\bigcup_{k=1}^\infty \cV_k.
$$
Then $\cV_\infty$ is a quasi-coherent sheaf
of $\cO_{\cM_0}$-modules. 

By Lemma \ref{lem:Dxi}
and Equation \eqref{eqn:H-bracket}, 
given a local holomorphic vector
field $\xi$ on $\cM_0$, we have a $\bC$-linear morphism
$$
D_\xi: \cV_\infty\lra \cV_\infty
$$
satisfying the following conditions:
\begin{enumerate}[label=(\roman*)]
\item $D_{f\xi}(s)=fD_\xi s$
($f\in \cO_{\cM_0}$, $\xi \in\cT_{\cM_0}$, 
$s\in \cV_\infty$).
\item $D_\xi (fs)= (\xi f)s+fD_\xi s$ ($f\in \cO_{\cM_0}$, $\xi\in \cT_{\cM_0}$) 
\item $D_\xi(\cV_k)\subset \cV_{k+2}$
\end{enumerate}
By \eqref{eqn:H-bracket} and
\eqref{eqn:covariant-derivative}, 
\begin{enumerate}
\item[(iv)] $D_{[\xi_1, \xi_2]}s = D_{\xi_1} D_{\xi_2} s - D_{\xi_2} D_{\xi_1}s$.
\end{enumerate}

By (i), given 
$s\in \cV_\infty$, we may define $Ds \in \Omega^1_{\cM_0}\otimes_{\cO_{\cM_0}}\cV_\infty$
by
$$
(Ds)(\xi) = D_\xi s\quad(s\in \cV_\infty, \ \xi\in \cT_{\cM_0})  
$$
By (ii),  the map 
$$
D:\cV_\infty \lra \Omega^1_{\cM_0}\otimes_{\cO_{\cM_0}}
\cV_\infty, \quad
s \mapsto  Ds
$$
is $\bC$-linear and 
satisfies the Leibniz rule
$$
D(fs)= df\otimes s + f Ds\quad (f\in \cO_{\cM_0}, \ s\in \cV_\infty),  
$$
so $D$ is a connection on the quasi-coherent sheaf $\cV_\infty$. 
By (iv), $D$ is a flat connection. 
So $\cV_\infty$ is 
a $D_{\cM_0}$-module, where
$D_{\cM_0}$ is the $\bC$-subalgebra of $\cE{nd}_{\bC_{\cM_0}}(\cO_{\cM_0})$ generated by $\cO_{\cM_0}$ (which acts on $\cO_{\cM_0}$ by multiplication) and the tangent sheaf $\cT_{\cM_0}$ (sheaf of derivations on $\cO_{\cM_0}$).

Let 
$$
\Cbar^n_{\cM_0}:= \Cbar_{\cM_0}\times_{\cM_0}\Cbar_{\cM_0}
\times_{\cM_0} \cdots \times_{\cM_0} \Cbar_{\cM_0}
$$
be the $n$-th fiber product of $\Cbar_{\cM_0}$ over $\cM_0$; it is a holomorphic fiber bundle over $\cM_0$ whose fiber over $q\in \cM_0$ is $\Cbar_q^n$.
Let $\pi_j: \Cbar^n_{\cM_0}\lra \Cbar_{\cM_0}$ be the projection to the $j$-th factor. For any
$k, n>0$, 
$$
\cF_k^{\boxtimes n}
= \pi_1^*\cF_k\otimes \cdots \otimes \pi_n^*\cF_k
$$
is a locally free sheaf of rank 1 over $\Cbar^n_{\cM_0}$.
We have
$$
\cF^{\boxtimes n}_1\subset \cF^{\boxtimes n}_2\subset \cdots
$$

Then map $\bar{\pi}^n: \Cbar^n_{\cM_0}\lra \cM_0$ is projective. 
By \eqref{eqn:Kunneth}, 
$$
(\bar{\pi}^n)_*(\cF_k^{\boxtimes n}) =\cV_k^{\otimes n} 
$$
which is a locally free sheaf of $\cO_{\cM_0}$-modules of rank 
$$
\left((2k+1)\fg + (\fn-2)k-1\right)^n.
$$
The flat connection
$D$ on $\cV_\infty$ induces
a flat connection on $\cV_\infty^{\otimes n}$
for any $n>0$, 
characterized by 
$$
D_\xi(s_1\otimes s_2)= D_\xi s_1\otimes s_2 + s_1 \otimes D_\xi s_2\quad
(\xi\in \cT_{\cM_0}, 
\ s_1\in \cV_\infty ^{\otimes n_1},
\ s_2\in \cV_\infty^{\otimes n_2}).
$$
We have
$$
D\left(\cV_k^{\otimes n} \right) \subset \cV_{k+2}^{\otimes n}.
$$

The topological recursion invariant
$\omega_{g,n}$ is a section of $\cV^{\otimes n}_{6g-4+2n}$:
$$
\omega_{g,n} \in H^0(\cM_0, \cV^{\otimes n}_{6g-4+2n}),
$$
and 
$$
\check{F}_g \in H^0(\cM_0, \cO_{\cM_0}).
$$

\subsection{B-model flat coordinates and special geometry}\label{sec:SpecialGeometry}


By Lefschetz duality, there is a perfect pairing
$$
    \cap \colon H_1(C_q;\bC) \times H_1(\Cbar_q, \Dbar_q^\infty; \bC) \longrightarrow \bC.
$$
Let $K_1(C_q;\bC)^\perp \subset H_1(\Cbar_q, \Dbar_q^\infty; \bC)$ denote the subspace of annihilators of $K_1(C_q;\bC)$. There is an induced perfect pairing
$$
    \cap \colon K_1(C_q;\bC) \times H_1(\Cbar_q, \Dbar_q^\infty; \bC)/K_1(C_q;\bC)^\perp \longrightarrow \bC.
$$
The pairing is compatible with the intersection pairing $\cap$ on $H_1(\Cbar_q; \bC)$ under the surjective map $K_1(C_q;\bC) \to H_1(\Cbar_q; \bC)$ and the inclusion $H_1(\Cbar_q; \bC) \to H_1(\Cbar_q, \Dbar_q^\infty; \bC)/K_1(C_q;\bC)^\perp$. 
We introduce the notation
$$
    R_1(C_q; \bC) \coloneqq H_1(\Cbar_q, \Dbar_q^\infty; \bC)/K_1(C_q;\bC)^\perp.
$$

Take linearly independent flat cycles $A_1, \dots, A_{\fp} \in K_1(C_q; \bC)$ and let $\Abar_1, \dots, \Abar_{\fp}$ denote their respective images in $H_1(\Cbar_q; \bC)$. Take flat cycles
$$
    B_i \in R_1(C_q;\bC), \qquad i = 1, \dots, \fp
$$
such that
$$
    A_i \cap B_j = \delta_{i, j}.
$$
If $\Abar_{\fg+1} = \cdots = \Abar_{\fp} = 0$, we may take $B_1, \dots, B_{\fg}$ to be contained in the subgroup $H_1(\Cbar_q; \bC)$ and such that $\Abar_1, \dots, \Abar_{\fg}, B_1, \dots, B_{\fg}$ is a symplectic basis of $(H_1(\Cbar_q; \bC), \cap)$. In this case, $\Abar_1, \dots, \Abar_{\fg}, B_1, \dots, B_{\fp}$ is a basis of $R_1(C_q;\bC)$.

Now, assume that $\Abar_1, \dots, \Abar_{\fp}$ span the Lagrangian subspace $L_A$. We denote
$$
    L_B \coloneqq \mathrm{Span}\{B_1, \dots, B_{\fp}\} \subseteq R_1(C_q;\bC)
$$
which gives a splitting $R_1(C_q;\bC) \cong L_A \oplus L_B$.
Let
$$
    t_i \coloneqq \frac{1}{2\pi\sqrt{-1}} \int_{A_i} \Phi, \qquad i = 1, \dots, \fp
$$
which is defined up to a constant and can be viewed as the B-model flat coordinate. Then:
\begin{itemize}
\item  
$(dt_1, \ldots, dt_{\fp})$ is a local holomorphic frame of ${T^*_{\cM_0}}$ which 
is flat with respect to the Gauss-Manin connection.

\item  The holomorphic vector fields
$\frac{\partial}{ \partial t_1},\ldots, \frac{\partial}{\partial t_{\fp}}$
form a local holomorphic frame of $T_{\cM_0}$
which is flat with respect to the Gauss-Manin connection, and 
$\frac{\partial}{\partial t_1},\ldots, \frac{\partial}{\partial t_{\fg}}$
span a rank-$\fg$ flat subbundle $T^c_{\cM_0} \subset T_{\cM_0}$.
\end{itemize}
For $i = 1, \ldots, \fp$, we have
$$
    \frac{\partial \Phi}{\partial t_i}(p)
    :=\Big(D_{\frac{\partial}{\partial t_i}}\Phi\Big)(p)
    = \int_{p' \in B_i} B(p, p'). 
$$
Let $\bE_{\cM_0}$ be the Hodge bundle on $\cM_0$, which is a rank-$\fg$ holomorphic vector bundle on $\cM_0$ whose fiber over
$q\in \cM_0$ is $H^0(\Cbar_q, \Omega^1_{\Cbar_q})=
H^0(\Cbar_q, \omega_{\Cbar_q})$. Then 
$$
\frac{\partial}{\partial t_i} \in T_q \cM_0 \longmapsto \omega_i:=\frac{\partial \Phi}{\partial t_i} \in H^0(\Cbar_q, \omega_{\Cbar_q}), \quad i=1,\ldots, \fg, 
$$
defines an isomorphism  $T^c_{\cM_0} \stackrel{\cong}{\lra} \bE_{\cM_0}$. We have
$$
\frac{1}{2\pi\sqrt{-1}}\int_{A_i}\omega_j
=\frac{1}{2\pi \sqrt{-1}}\int_{A_i}\frac{\partial \Phi}{\partial t_j}
=\frac{\partial t_i}{\partial t_j} =\delta_{i,j}.
$$

When $2g-2+n\geq 0$, we have
$$
\frac{\partial\omega_{g,n}}{\partial t_i}
:= D_{\frac{\partial}{\partial t_i}} \omega_{g,n}
\in H^0(\Cbar^n_{\cM_0}, \cV^n_{6g-2+2n})
$$
where $6g-2+2n = 2(2g-2+n)+ 2g +2\geq 2$. 
The topological recursion invariants and free energies satisfy the following \emph{special geometry} property.

\begin{proposition}[{\cite{EO07}}]\label{prop:SpecialGeometry}
For $g,n \in \bZ_{\ge 0}$, $(g,n) \neq (0,0)$, and $i = 1, \dots, \fp$, we have
$$
    \frac{\partial \omega_{g,n}}{\partial t_i}(p_1, \dots, p_n) = \int_{p_{n+1} \in B_i} \omega_{g,n+1}(p_1, \dots, p_{n+1}).
$$
For $i, j = 1, \dots, \fp$, we have
\begin{equation}\label{eqn:F0SecondDerivative}
    \frac{\partial^2 \chF_0}{\partial t_i \partial t_j} = \int_{p_1 \in B_i} \int_{p_2 \in B_j} B(p_1, p_2).
\end{equation}
\end{proposition}


As noted in \cite{EO07}, the derivatives of the genus-$0$ free energy $\chF_0$ are already studied in \cite{Krichever94,Bertola03,Bertola06}. As pointed out by \cite{Bertola06}, in \eqref{eqn:F0SecondDerivative}, when $B_i$ and $B_j$ are relative cycles that pass through common punctures (e.g., when $i=j$), in order to handle the diagonal double pole of $B(p_1, p_2)$, the integrals should be understood as \emph{regularized integrals} obtained by subtracting the poles in the local coordinates around the punctures.

\subsection{B-model graph sums}\label{sec:GraphSum}

We now state the graph sum formula of \cite{DOSS14} for the topological recursion invariants, which is the analogue of the Givental formula for higher-genus descendant Gromov-Witten theory \cite{Givental01b,Givental01,Givental04,Zong15}.

Given a connected graph $\Ga$, we introduce the following notation:
\begin{itemize}
    \item $V(\Ga)$ is the set of vertices in $\Ga$.
    \item $E(\Ga)$ is the set of edges in $\Ga$.
    \item $L(\Ga)$ is the set of leaves in $\Ga$, where each leaf is attached to a vertex.
    \item $H(\Ga)$ is the set of half edges in $\Ga$, where each half edge is either a leaf or a pair $(e,v)$ of an edge $e$ with an endpoint $v$.
\end{itemize}
Suppose the set $L(\Ga)$ of leaves is partitioned into the following two subsets:
\begin{itemize}
    \item $L^o(\Ga)$ is the set of \emph{ordinary leaves} in $\Ga$. The ordinary leaves are ordered: $L^o(\Ga)=\{l_1,\ldots,l_n\}$ where $n = |L^o(\Ga)|$.
    \item $L^1(\Ga)$ is the set of \emph{dilaton leaves} in $\Ga$. The dilaton leaves are unordered.
\end{itemize}
With the above notation, we introduce the following labels:
\begin{itemize}
    \item (genus) $g\colon  V(\Ga)\to \bZ_{\ge 0}$.
    \item (marking) $\bsi\colon  V(\Ga) \to I_\Si$. This induces
    $\bsi \colon L(\Ga)=L^o(\Ga)\cup L^1(\Ga)\to I_\Si$ as follows: 
    if $l\in L(\Ga)$ is a leaf attached to a vertex $v\in V(\Ga)$,
    define $\bsi(l)=\bsi(v)$.
    \item (height) $k\colon  H(\Ga)\to \bZ_{\ge 0}$.
\end{itemize}
Given an edge $e \in E(\Ga)$, let $v_1(e)$, $v_2(e)$ be the two endpoints of $e$ and $h_1(e)$, $h_2(e)$ be the respective associated half edges. The order of the two endpoints or half edges will not affect the graph sum formula. Given a vertex $v\in V(\Ga)$, let $H(v)$ denote the set of half edges emanating from $v$. The valency of the vertex $v$ is equal to the cardinality of the set $H(v)$: $\val(v)=|H(v)|$. A labeled graph $\vGa=(\Ga,g,\bsi,k)$ is \emph{stable} if
$$
  2g(v)-2 + \val(v) >0
$$
for all $v\in V(\Ga)$. The \emph{genus} of a stable labeled graph
$\vGa$ is defined to be
$$
  g(\vGa)\coloneqq  \sum_{v\in V(\Ga)}g(v)  + |E(\Ga)|- |V(\Ga)| + 1.
$$

Let $\bGa(\cX)$ denote the set of all stable labeled graphs
$\vGa=(\Gamma,g,\bsi,k)$ as above. For $g, n \in \bZ_{\ge 0}$, define
$$
  \bGa_{g,n}(\cX) \coloneqq \{ \vGa=(\Gamma,g,\bsi,k)\in \bGa(\cX): g(\vGa)=g, |L^o(\Ga)|=n\}.
$$
Given a labeled graph $\vGa \in \bGa_{g,n}(\cX)$ with
$L^o(\Ga)=\{l_1,\dots,l_n\}$, 
we define its \emph{B-model weight} to be
\begin{align*}
    w_B^{\bu}(\vGa) \coloneqq & (-1)^{g(\vGa)-1}\prod_{v\in V(\Gamma)} \left(\frac{h^{\bsi(v)}_1}{\sqrt{-2}}\right)^{2-2g-\val(v)} \left\langle \prod_{h\in H(v)} \tau_{k(h)} \right\rangle_{g(v)}
    \prod_{e\in E(\Gamma)} \check{B}^{\bsi(v_1(e)),\bsi(v_2(e))}_{k(h_1(e)),k(h_2(e))}  \\
    & \cdot \prod_{l\in \cL^1(\Gamma)}(\check{\cL}^1)^{\bsi(l)}_{k(l)}
    \prod_{i=1}^n (\check{\cL}^\bu)^{\bsi(l_i)}_{k(l_i)}(l_i)
\end{align*}
where:
\begin{itemize}

    \item (edge) For $\bsi,\bsi'\in I_\Sigma$, we expand
    $$
        B(p,p') =\left( \frac{\delta_{\bsi,\bsi'}}{ (\zeta_\bsi-\zeta_{\bsi'})^2}
        + \sum_{k,l\in \bZ_{\ge 0}} B^{\bsi,\bsi'}_{k,l} \zeta_\bsi^k \zeta_{\bsi'}^l \right) d\zeta_\bsi d\zeta_{\bsi'}
    $$
    near $p=p_{\bsi}$, $p'=p_{\bsi'}$ and define
    $$
      \check{B}^{\bsi,\bsi'}_{k,l} \coloneqq \frac{(2k-1)!! (2l-1)!!}{2^{k+l+1}} B^{\bsi,\bsi'}_{2k,2l}.
    $$

    \item (dilaton leaf)
    $$
        (\check{\cL}^1)^{\bsi}_k \coloneqq \frac{-1}{\sqrt{-2}}\check{h}^{\bsi}_k, \qquad \check{h}^{\bsi}_{k} \coloneqq \frac{(2k-1)!!}{2^{k-1}}h^\bsi_{2k-1}.
    $$
    
    \item (ordinary leaf)
    $$
        (\check{\cL}^\bu)^{\bsi}_k(l_i) \coloneqq  \frac{1}{\sqrt{-2}} \theta_{\bsi}^k(p_i).
    $$
\end{itemize}
We have the following graph sum formula.


\begin{theorem}[{\cite[Theorem 3.7]{DOSS14}}] \label{thm:DOSS}
For $2g-2+n>0$, we have
$$
    \omega_{g,n} = \sum_{\vGa \in \bGa_{g,n}(\cX)}\frac{w_B^{\bu}(\vGa)}{|\Aut(\vGa)|}.
$$
\end{theorem}


The $n=1$ case leads to the following graph sum formula for the free energies.

\begin{theorem}[{\cite[Proposition 6.11]{flz2020remodeling}}] \label{thm:FgGraphSum}
For $g \in \bZ_{\ge 2}$, we have
$$
    \chF_{g} = \frac{1}{2-2g} \sum_{\vGa \in \bGa_{g,1}(\cX)}\frac{w_B^{\bu}(\vGa) \big|_{(\check{\cL}^\bu)^{\bsi}_k(l_i) = (\check{\cL}^1)^{\bsi}_k}}{|\Aut(\vGa)|}.
$$
\end{theorem}

For $g = 0, 1$, we may use the special geometry properties (Proposition \ref{prop:SpecialGeometry})
$$
    \frac{\partial \chF_1}{\partial t_i} = \int_{B_i} \omega_{1,1}, \qquad
    \frac{\partial^3 \chF_0}{\partial t_i \partial t_j \partial t_k} = \int_{p_1 \in B_i} \int_{p_2 \in B_j} \int_{p_3 \in B_k} \omega_{0,3}(p_1,p_2,p_3)
$$
to obtain graph sum formulas for the derivatives in terms of that for $\omega_{1,1}, \omega_{0,3}$ respectively.

\subsection{B-model primary potentials}\label{sec:BmodelPgn}
Let $g \in \bZ_{\ge 0}$, $n \in \bZ_{\ge 1}$ with $2g-2+n>0$. For $\gamma_1, \dots, \gamma_n \in R_1(C_q;\bC)$, we define the B-model primary potential as the integral
$$
    \chP_{g,n}(\gamma_1, \dots, \gamma_n) \coloneqq \int_{p_1 \in \gamma_1} \cdots \int_{p_n \in \gamma_n} \omega_{g,n}(p_1, \dots, p_n).
$$
Note by \eqref{eqn:AcycleNormalization} that if any $\gamma_i \in L_A$, then $\chP_{g,n}(\gamma_1, \dots, \gamma_n) = 0$. For $i_1, \dots, i_n \in \{1, \dots, \fp\}$, we have by special geometry that
\begin{equation}\label{eqn:BmodelPrimaryDerivative}
    \chP_{g,n}(B_{i_1}, \dots, B_{i_n}) = \frac{\partial^n \chF_g}{\partial_{t_{i_1}} \cdots \partial_{t_{i_n}}}.
\end{equation}
Theorem \ref{thm:DOSS} leads to a graph sum formula for $\chP_{g,n}$ by component-wise integrals of the ordinary leaves.

\subsection{B-model descendant potentials}\label{sec:BmodelZgn}
Let $g \in \bZ_{\ge 0}$ and $n \in \bZ_{\ge 1}$. For $\gamma_1, \dots, \gamma_n \in H_1(\tC_q, \Re(\hx) \gg 0;\bZ)$, we define the B-model descendant potential as the oscillatory integral
$$
    \chZ_{g,n}(\gamma_1, \dots, \gamma_n) \coloneqq (2\pi\sqrt{-1})^n \int_{p_1\in\gamma_1}\cdots\int_{p_n\in\gamma_n } e^{- (\hx(p_1)/z_1+\cdots+\hx(p_n)/z_n)} \omega_{g,n}(p_1,\dots,p_n).
$$
For $2g-2+n > 0$, Theorem \ref{thm:DOSS} leads to a graph sum formula for $\chZ_{g,n}$ by component-wise oscillatory integrals of the ordinary leaves.

\subsection{B-model open potentials}\label{sec:BmodelFgn}
We now define the B-model open potentials following \cite[Section 4]{FLYZ-multi}, which are given by local expansions of the topological recursion invariants. Consider an open phase $\bfeta = (\tau, \eta) \in J_\Sigma$. When $\tau$ is outer, the region on $C_q$ defined by $|X_{\bff}|$ being sufficiently small consists of $\fm_\tau$ punctured (open) disks. When $\tau$ is inner, the region on $C_q$ defined by $|X_{\bff}|$, $|X_{\bff'}|$ both being sufficiently small consists of $\fm_\tau$ (open) annuli. The punctured disks or annuli are disjoint from $\Crit$. Their connected components are indexed by $G^*_\tau$, and let $U_{\bfeta}$ be the component indexed by $\eta$. Specifically, in the limit $q \to 0$, $X_{\bff} \to 0$, the mirror curve equation becomes
$$
	0 = H_{\bff}(0, Y_{\bff}, 0) = Y_{\bff}^{\fm_\tau} + 1.
$$
We note that in the inner case, as shown in \cite[Lemmas 4.4, 5.3]{Yu-ctc}, any negative power $X_{\bff}^{-1}$ comes together with a factor of $q_a$ for some $a$, and thus $H_{\bff}$ has polynomial dependence on $X_{\bff}$ and $q_aX_{\bff}^{-1}$. The region $U_{\bfeta}$ corresponds to the solution with limit
$$	
  \lim_{q \to 0, X_{\bff} \to 0} \log Y_{\bff} = - \frac{\pi\sqrt{-1}}{\fm_\tau} + \frac{2\pi\sqrt{-1}}{\fm_\tau} \etabar,
$$
where $\etabar \in \{0, \dots, \fm_\tau-1\}$ is such that the character $\chi_\eta \colon \bmu_{\fm_\tau} \to \bC^*$ corresponding to $\eta$ is given by $\omega \mapsto \omega^{\etabar}$.

On $U_{\bfeta}$, we introduce the local framed coordinate
$$
  \hX_{\bfeta} = \exp \left(-\frac{\pi\sqrt{-1}}{\sfa_{\bff}} \right) X_{\bff} Y_{\bff}^{\sff_{\bff}}
$$
where a local choice of a branch of $\sfa_{\bff}$-th root of $Y_{\bff}$ is specified in \cite[Section 4.9]{FLYZ-multi}. In the complex $\hX_{\bfeta}$-plane, let $A_{\bfeta}$ denote a small punctured disk centered at the origin when $\tau$ is outer, or a small annulus around the origin when $\tau$ is inner. There is an isomorphism
$$
    \rho_{\bfeta}\colon  A_{\bfeta} \longrightarrow U_{\bfeta} \subset C_q.
$$

Let $g \in \bZ_{\ge 0}$, $n \in \bZ_{\ge 1}$, and $\bfeta_1, \dots, \bfeta_n \in J_\Sigma$. For $i = 1, \dots, n$, let $\hX_i$ denote a copy of the variable $\hX_{\bfeta_i}$ and $A_i$ denote a copy of $A_{\bfeta_i}$ with the isomorphism 
$$
    \rho_i\colon  A_i \longrightarrow U_{\bfeta_i}.
$$

For $(g, n) = (0, 1)$, let $\bff_1$ be the reference flag for the cone $\tau_1$, and consider
\begin{equation}\label{eqn:DiskResFree}
        - \rho_1^* \omega_{0,1} - \Res_{\hX_1 = 0} \left(-\rho_1^* \omega_{0,1} \right) \frac{d\hX_1}{\hX_1}  
        = \rho_1^*(-\log Y_{\bff_1}) \frac{d\hX_1}{\hX_1} - \Res_{\hX_1 = 0} \left( \rho_1^*(-\log Y_{\bff_1}) \frac{d\hX_1}{\hX_1} \right) \frac{d\hX_1}{\hX_1}
\end{equation}
which is a holomorphic 1-form on $A_1$ with no residue at $\hX_1 = 0$. Here, the subtraction of residue annihilates the constant ambiguity in the choice of branch of $\log Y_{\bff_1}$, as well as the difference between $\omega_{0,1}$ and $\hy_{\bff_1}d\hx_{\bff_1}$ is also annihilated during the subtraction of residue. The B-model disk potential 
$$
    \chF_{0,1}(\hX_1)
$$
is the holomorphic function on $A_1$ defined by the following properties:
\begin{itemize}
    \item $\chF_{0,1}$ is a primitive of \eqref{eqn:DiskResFree}, i.e.
    $$
        d \chF_{0,1} = \rho_1^*(-\log Y_{\bff_1}) \frac{d\hX_1}{\hX_1} - \Res_{\hX_1 = 0} \left( \rho_1^*(-\log Y_{\bff_1}) \frac{d\hX_1}{\hX_1} \right) \frac{d\hX_1}{\hX_1}.
    $$

    \item In the Laurent series expansion of $\chF_{0,1}$ in $\hX_1$, there are no constant terms.
    
\end{itemize}

For $(g, n) = (0, 2)$, consider
\begin{equation}\label{eqn:AnnResFree}
    (\rho_1 \times \rho_2)^* \omega_{0,2} - \delta_{\bfeta_1, \bfeta_2} \frac{d\hX_1 d\hX_2}{(\hX_1 - \hX_2)^2}
\end{equation}
which is a holomorphic 2-form on $A_1 \times A_2$ with no residue at $\hX_1 = 0$ or $\hX_2 = 0$. Here, the diagonal double pole of $(\rho_1 \times \rho_2)^* \omega_{0,2}$ only appears when $\bfeta_1 = \bfeta_2$. The B-model annulus potential
$$
    \chF_{0,2}(\hX_1, \hX_2)
$$
is the holomorphic function on $A_1 \times A_2$ defined by the following properties:
\begin{itemize}
    \item $\chF_{0,2}$ is a primitive of \eqref{eqn:AnnResFree}, i.e.
    $$
        \frac{\partial^2 \chF_{0,2} }{\partial \hX_1 \partial \hX_2} d\hX_1 d\hX_2  = (\rho_1 \times \rho_2)^* \omega_{0,2} - \delta_{\bfeta_1, \bfeta_2} \frac{d\hX_1 d\hX_2}{(\hX_1 - \hX_2)^2}.
    $$

    \item In the Laurent series expansion of $\chF_{0,2}$ in $\hX_1, \hX_2$, the coefficient of the monomial $\hX_1^{d_1} \hX_2^{d_2}$ is zero whenever $d_1 = 0$ or $d_2 = 0$.
    
\end{itemize}

For $2g-2+n > 0$, $(\rho_1 \times \cdots \times \rho_n)^* \omega_{g,n}$ is a holomorphic $n$-form on $A_1 \times \cdots \times A_n$ with no residue at any $\hX_{\bfeta_i} = 0$. The B-model open potential 
$$
    \chF_{g,n}(\hX_1, \dots, \hX_n)
$$
is the holomorphic function on $A_1 \times \cdots \times A_n$ defined by the following properties:
\begin{itemize}
    \item $\chF_{g,n}$ is a primitive of $(-1)^n (\rho_1 \times \cdots \times \rho_n)^* \omega_{g,n}$, i.e.
    $$
        \frac{\partial^n \chF_{g,n} }{\partial \hX_1 \cdots \partial \hX_n} d\hX_1 \cdots d\hX_n  = (-1)^n (\rho_1 \times \cdots \times \rho_n)^* \omega_{g,n}.
    $$

    \item In the Laurent series expansion of $\chF_{g,n}$ in $\hX_1, \dots, \hX_n$, the coefficient of the monomial $\hX_1^{d_1} \cdots \hX_n^{d_n}$ is zero whenever $d_i = 0$ for some $i$.
    
\end{itemize}
Theorem \ref{thm:DOSS} leads to a graph sum formula for $\chF_{g,n}$ by component-wise local expansions of the ordinary leaves, as illustrated in \cite[Theorem 5.3]{FLYZ-multi}. In more detail, for $i = 1, \dots, n$, $\bsi \in I_\Si$, and $k \in \bZ_{\ge 0}$, $\rho_i^* \theta_{\bsi}^k$ is a holomorphic 1-form on $A_i$ with no residue at $\hX_i = 0$, and we take $\xi_{i, \bsi}^k$ to be the holomorphic function on $A_i$ such that
$$
    d\xi_{i, \bsi}^k = \rho_i^* \theta_{\bsi}^k.
$$
Then, in the graph sum formula, we substitute the ordinary leaves $\check{\cL}^\bu$ with the \emph{open leaves} 
$$
    (\check{\cL}^O)^{\bsi}_k(l_i) \coloneqq  - \frac{1}{\sqrt{-2}} \xi_{i, \bsi}^k. 
$$


\section{All-genus mirror symmetry}\label{sec:MirrorSymmetry}

In this section, we summarize the results of \cite{flz2020remodeling,FLYZ-descendant,FLYZ-multi} on the all-genus closed, descendant, and open mirror symmetry. We also prove the all-genus primary mirror symmetry.

\subsection{Cycles and normalization}\label{sec:CycleConvention}
We start by specifying the choice of cycles on the mirror curve and normalization convention for the fundamental bidifferential of the second kind, to be used for the rest of the paper. By the discussion in Sections \ref{sec:NonEqGKZ}, \ref{sec:Integrals} on the non-equivariant GKZ system, there is a unique $\bC$-linear isomorphism
$$
    H^2_{\CR, c}(\cX; \bC) \oplus z^{-1} H^4_{\CR, c}(\cX; \bC) \cong K_1(C_q; \bC)
$$
such that if $b \in H^2_{\CR, c}(\cX; \bC) \oplus z^{-1} H^4_{\CR, c}(\cX; \bC)$ corresponds to a flat cycle $\gamma$, we have
$$
    \frac{1}{2\pi\sqrt{-1}} \int_{\gamma} \Phi \in - z^2 \left(b, I^{\cX}(q, -z) \right)_{\cX} + \bC.
$$
Dually, there is a $\bC$-linear isomorphism
\begin{equation}\label{eqn:DualIso}
    H^2_{\CR}(\cX; \bC) \oplus z^{-1} H^4_{\CR}(\cX; \bC) \cong R_1(C_q;\bC).
\end{equation}

Recall the $\bQ$-basis $\{\Hbar_a : a \in A_K\} \sqcup \{\one_{b_{3+a}} : a \in A_{\orb}\}$ of $H_{\CR}^2(\cX;\bQ)$ in Section \ref{sec:basis} and let $\{e_\tau^a : a = 1, \dots, \fp\}$ be the dual basis of $H_{\CR,c}^4(\cX;\bQ)$, with associated coordinates
$$
    \tau_a(q) = -[z^{-1}] \left(e_\tau^a, I^{\cX}(q, -z) \right)_{\cX}, \qquad a = 1, \dots, \fp.
$$
Let $A^\tau_a \in K_1(C_q; \bC)$ be the flat cycle such that
$$
    \frac{1}{2\pi\sqrt{-1}} \int_{A^\tau_a} \Phi \in \tau_a(q) + \bC. 
$$
Such $A^\tau_a$'s are explicitly constructed in \cite[Section 5.9]{flz2020remodeling}. Let $L_K \subseteq K_1(C_q; \bC)$ be the linear subspace spanned by $A^\tau_1, \dots, A^\tau_\fp$ and $L_A \subseteq H_1(\Cbar_q; \bC)$ be the image of $L_K$ under $K_1(C_q; \bC) \to H_1(\Cbar_q; \bC)$. Then $L_A$ is a Lagrangian subspace of $(H_1(\Cbar_q; \bC), \cap)$. We use $L_A$ to normalize the fundamental bidifferential of the second kind $B(p, p')$.

By permuting the indices and using linear combinations of the first $\fg$ elements to modify the later elements if necessary, we may turn $\{e_\tau^1, \dots, e_\tau^\fp\}$ into a basis $\{e^1, \dots, e^\fp\}$ of $H_{\CR,c}^4(\cX;\bQ)$ such that $e^{\fg+1}, \dots, e^\fp$ projects to zero under $H_{\CR,c}^4(\cX;\bQ) \to H_{\CR}^4(\cX;\bQ)$. Let $\{e_1, \dots, e_\fp\}$ be the basis of $H_{\CR}^2(\cX;\bQ)$ dual to $\{e^i\}$. Then $e_1, \dots, e_\fg$ are contained in and form a basis of the subgroup $H_{\CR,c}^2(\cX;\bQ) \subseteq H_{\CR}^2(\cX;\bQ)$. Let
\begin{align*}
    t_i(q) \coloneqq - z \left(e^i, I^{\cX}(q, -z) \right)_{\cX}, \qquad & i = 1, \dots, \fp,\\
    w_i(q) \coloneqq - z^2 \left(e_i, I^{\cX}(q, -z) \right)_{\cX}, \qquad & i = 1, \dots, \fg.
\end{align*}
We have
$$
    I^{\cX}(q,z) =  \one + z^{-1} \sum_{i=1}^\fp t_i(q) e_i - z^{-2}\sum_{i=1}^\fg w_i(q) e^i.
$$

Let $A_1, \dots, A_\fp$ be the basis of $L_K \subseteq K_1(C_q; \bC)$ obtained from $A^\tau_1, \dots, A^\tau_\fp$ by the same change of basis from $\{e_\tau^i\}$ to $\{e^i\}$. Then
$$
    \frac{1}{2\pi\sqrt{-1}} \int_{A_i} \Phi \in t_i(q) + \bC, \qquad i = 1, \dots, \fp.
$$
On the other hand, for $i = 1, \dots, \fg$, let $B_i' \in K_1(C_q; \bC)$ be the flat cycle such that
$$
    \frac{1}{2\pi\sqrt{-1}} \int_{B_i'} \Phi \in w_i(q) + \bC.
$$

Let $\Abar_1, \dots, \Abar_\fp$ denote the respective images of $A_1, \dots, A_\fp$ in $L_A \subseteq H_1(\Cbar_q; \bC)$. For $i = \fg+1, \dots, \fp$, since $e^i$ projects to zero in $H_{\CR}^4(\cX;\bQ)$, the construction in \cite[Section 5.9]{flz2020remodeling} implies that $\Abar_i = 0$. We take flat cycles
$$
    B_i \in R_1(C_q;\bC), \qquad i = 1, \dots, \fp
$$
that satisfy the following conditions:
\begin{itemize}
    \item $A_i \cap B_j = \delta_{i, j}$.
    
    \item $B_1, \dots, B_{\fg}$ are contained in the subgroup $H_1(\Cbar_q; \bC)$.
    
    \item $\Abar_1, \dots, \Abar_{\fg}, B_1, \dots, B_{\fg}$ is a symplectic basis of $(H_1(\Cbar_q; \bC), \cap)$.
    
    \item $\Abar_1, \dots, \Abar_{\fg}, B_1, \dots, B_{\fp}$ is a basis of $R_1(C_q;\bC)$.
    
    \item For $i = 1, \dots, \fg$, $B_i$ is the image of $B_i'$ defined above under $K_1(C_q; \bC) \to H_1(\Cbar_q; \bC)$. 
\end{itemize}
As discussed in Section \ref{sec:SpecialGeometry}, the first four conditions can always be achieved and ensure special geometry (Proposition \ref{prop:SpecialGeometry}). We show in the following lemma that the last condition can also be achieved.

\begin{lemma}\label{lem:symplectic}
Let $B_1, \dots, B_\fg$ be the respective images of $B_1', \dots, B_\fg'$ in $H_1(\Cbar_q; \bC)$. Then $\Abar_1, \dots, \Abar_{\fg}, B_1, \dots, B_{\fg}$ is a symplectic basis of $(H_1(\Cbar_q; \bC), \cap)$.
\end{lemma}

\begin{proof}
Take $B^{\temp}_i \in R_1(C_q;\bC)$, $i = 1, \dots, \fp$, that satisfy the first three conditions above. For $i = 1, \dots, \fg$, take a lift $B'^{\temp}_i \in K_1(C_q;\bC)$ of $B^{\temp}_i$. By special geometry, for $j, k = 1, \dots, \fp$, we have
$$
    \frac{\partial^2}{\partial t_j \partial t_k} \int_{B'^{\temp}_i} \Phi = \int_{B'^{\temp}_i} \int_{B'^{\temp}_j} \int_{B'^{\temp}_k} \omega_{0,3} = \frac{\partial^3 \chF_0}{\partial t_j \partial t_k \partial t_i}.
$$
By mirror symmetry for the genus-0 free energy \cite[Theorem 7.10]{flz2020remodeling}, stated in Theorem \ref{thm:ClosedMirror} below, we have
$$
    \frac{\partial^3 \chF_0}{\partial t_j \partial t_k \partial t_i} = - \frac{\partial^3 F_0}{\partial t_j \partial t_k \partial t_i}.
$$
On the other hand, by (the non-equivariant version of) Theorem \ref{thm:ToricMirror}, we have 
$$
    w_i(q) = -[z^{-2}] \left(e_i, J^{\cX}(\btau, -z) \right)_{\cX} = - \frac{\partial F_0}{\partial t_i}
$$
It follows that
$$
    \int_{B'^{\temp}_i} \Phi \in \int_{B'_i} \Phi + \sum_{j = 1}^{\fp} c_{ij} t_j(q) + \bC
$$
for some constants $c_{ij} \in \bC$, which leads to the relations
$$
    B'^{\temp}_i = B'_i + \sum_{j = 1}^{\fp} c_{ij} A_j, \qquad B^{\temp}_i = B_i + \sum_{j = 1}^{\fg} c_{ij} \Abar_j.
$$
When $j = 1, \dots, \fg$, we have
$$
    \int_{B'^{\temp}_i} \int_{B'^{\temp}_j} \omega_{0,2} = \frac{\partial}{\partial t_j}\int_{B'^{\temp}_i} \Phi = - \frac{\partial^2 F_0}{\partial t_j \partial t_i} + c_{ij},
$$
$$
    \int_{B'^{\temp}_j} \int_{B'^{\temp}_i} \omega_{0,2} = \frac{\partial}{\partial t_i}\int_{B'^{\temp}_j} \Phi = - \frac{\partial^2 F_0}{\partial t_i \partial t_j} + c_{ji}
$$
and thus $c_{ij} = c_{ji}$. It follows that the change of basis from $\Abar_1, \dots, \Abar_{\fg}, B^{\temp}_1, \dots, B^{\temp}_{\fg}$ to $\Abar_1, \dots, \Abar_{\fg}, B_1, \dots, B_{\fg}$ is symplectic.
\end{proof}

By an abuse of notation, for $i = 1, \dots \fg$, we also use $A_i$ to denote its image $\Abar_i$ in $H_1(\Cbar_q; \bC)$. Then the isomorphism \eqref{eqn:DualIso} identifies the basis $A_1, \dots, A_{\fg}$, $B_1, \dots, B_{\fp}$ with $z^{-1}e^1, \dots, z^{-1}e^{\fg}$, $e_1, \dots, e_{\fp}$ (where by an abuse of notation, $e^i$ also denotes its projection from $H^4_{\CR,c}(\cX;\bC)$). We introduce the following notation
$$
    \mir_B \colon H^2_{\CR}(\cX; \bC) \longrightarrow L_B \subseteq R_1(C_q;\bC), \qquad e_i \longmapsto B_i.
$$
Moreover, Lemma \ref{lem:symplectic} implies that \eqref{eqn:DualIso} restricts to a $\bC$-linear symplectic isomorphism
\begin{equation}\label{eqn:DualSympIso}
    H^2_{\CR,c}(\cX; \bC) \oplus z^{-1} H^4_{\CR}(\cX; \bC) \cong H_1(\Cbar_q; \bC)
\end{equation}
where the left-hand side is equipped with the symplectic form
$$
	\Omega(a + z^{-1}b, c+z^{-1}d) = (a,d)_{\cX} - (b,c)_{\cX}.
$$

\begin{remark}\label{rem:GeometricCycles}
\rm{
When $\cX$ is a smooth toric Calabi-Yau 3-fold, we have $A_{\orb} = \emptyset$ and $H_1,\ldots,H_\fp$ can be taken to be primitive elements in $\bL^\vee$. The construction in \cite[Section 5.9.3]{flz2020remodeling} ensures that $A^\tau_1, \dots, A^\tau_\fp$ are \emph{geometric} cycles representing primitive elements in $K_1(C_q; \bZ)$. The process in this subsection produces geometric cycles $A_1, \dots, A_{\fg}, B_1, \dots, B_{\fg}$ which form a symplectic $\bZ$-basis of $H_1(\Cbar_q; \bZ)$.
}
\end{remark}

\subsection{All-genus closed mirror symmetry}

We have the following all-genus closed mirror symmetry statement.

\begin{theorem}[see {\cite[Theorems 7.6, 7.9, 7.10]{flz2020remodeling}}]\label{thm:ClosedMirror}
The following statements hold under the closed mirror map $\btau = \btau(q)$:
\begin{itemize}
    \item For $g = 0$ and any $i,j,k \in \{1, \dots, \fp\}$, we have
    $$
        \frac{\partial^3 F_{0}}{\partial t_i \partial t_j \partial t_k} = - \frac{\partial^3 \chF_{0}}{\partial t_i \partial t_j \partial t_k}.
    $$

    \item For $g = 1$, we have
    $$
        d F_{1} = d \chF_{1}.
    $$

    \item For $g \in \bZ_{\ge 2}$, we have
    $$
        F_{g} = (-1)^{g-1} \chF_{g}.
    $$

\end{itemize}
\end{theorem}

\begin{remark}\label{rem:MirrorFgNonEq}
\rm{
For $g \in \bZ_{\ge 2}$, by Theorem \ref{thm:ClosedMirror} and Remark \ref{rem:BmodelFgNonEq}, the A-model closed potential $F_g$ does not depend on the choice of framing $\sff$ or the choice of reference cone $\sigma_0$ that determines the $\bT'$-equivariant lifts. This extends the discussion of Remark \ref{rem:AmodelFgNonEq} to general toric Calabi-Yau 3-orbifolds.
}
\end{remark}

We now use Theorem \ref{thm:ClosedMirror} to deduce the following all-genus primary mirror symmetry statement.

\begin{theorem}\label{thm:PrimaryMirror}
For any $g \in \bZ_{\ge 0}$, $n \in \bZ_{\ge 1}$ with $2g-2+n>0$ and $\alpha_1, \dots, \alpha_n \in H_{\CR}^2(\cX;\bC)$, we have
$$
    P_{g,n}(\alpha_1, \dots, \alpha_n) = (-1)^{g-1}  \chP_{g,n}(\mir_B(\alpha_1), \dots, \mir_{B}(\alpha_n) ) 
$$
under the closed mirror map $\btau = \btau(q)$.
\end{theorem}

\begin{proof}
The theorem follows from Theorem \ref{thm:ClosedMirror} and the representations \eqref{eqn:AmodelPrimaryDerivative}, \eqref{eqn:BmodelPrimaryDerivative} of the A- and B-model primary potentials as derivatives of the closed potentials.
\end{proof}

\begin{remark}\label{rem:MirrorPrimaryCompact}
\rm{
By Theorem \ref{thm:PrimaryMirror} and Remark \ref{rem:AmodelPrimaryCompact}, for $\gamma_1, \dots, \gamma_n \in R_1(C_q;\bC)$ such that at least one of the $\gamma_i$'s lie in $H_1(\Cbar_q; \bC)$, the B-model primary potential $\chP_{g,n}(\gamma_1, \dots, \gamma_n)$ does not depend on the choice of framing $\sff$ or the equivariant parameters $u_1, u_2$.
}
\end{remark}

\subsection{All-genus descendant mirror symmetry}
We have the following all-genus descendant mirror symmetry statement.

\begin{theorem}[{\cite[Theorem 1.2]{FLYZ-descendant}}]\label{thm:DescendantMirror}
There is an isomorphism
$$
    \mir^+_{\bT'}: K^+_{\bT'}(\cX) \to H_1(\tC_q,  \Re (\hx) \gg 0; \bZ)
$$
such that for any $g \in \bZ_{\ge 0}$, $n \in \bZ_{\ge 1}$, and $\cE_1, \dots, \cE_n \in K^+ _{\bT'}(\cX)$, we have
$$
    Z_{g,n}(\cE_1, \dots, \cE_n) = (-1)^{g-1+n}  \chZ_{g,n}\left(\mir^+_{\bT'}(\cE_1), \dots, \mir^+_{\bT'}(\cE_n) \right) 
$$
under the closed mirror map $\btau = \btau(q)$.
\end{theorem}

In particular, the case $(g,n) = (0,1)$ identifies two integral structures in $\bfS_{\bT'}$. We also have the following counterpart in the non-equivariant case, which has lead to a proof of Hosono's conjecture.

\begin{theorem}[{\cite[Corollary 6.7]{FLYZ-descendant}}]\label{thm:NonEqDescendantMirror}
There is an isomorphism
$$
    \mir^c_2: K^c(\cX) \to H_2((\bC^*)^2, C_q; \bZ)
$$
such that for any $\cE \in K^c(\cX)$, we have
$$
    Z^c(\cE) = -2\pi\sqrt{-1} \int_{\mir^c_2} \omega. 
$$
under the closed mirror map $\btau = \btau(q)$.
\end{theorem}

\subsection{All-genus open mirror symmetry}
Let $\bfeta \in J_\Sigma$ be an open phase and $\bff$ be the reference flag of $\tau$. The \emph{open mirror map} is defined by
$$
    \log \tX_{\bfeta} = \log \hX_{\bfeta} + \sum_{j = 1}^{3} w_j^{\bff} A_{i_j^{\bff}}(q). 
$$
Note that the definition is independent of $\eta$ and the power series part only depends on $q$. We have the following all-genus open mirror symmetry statement.

\begin{theorem}[{\cite[Theorem 1.1]{FLYZ-multi}}]\label{thm:OpenMirror}
For any $g \in \bZ_{\ge 0}$, $n \in \bZ_{\ge 1}$, and $\bfeta_1, \dots, \bfeta_n \in J_\Sigma$, we have
$$
    F_{g,n}(\tX_1, \dots, \tX_n) = (-1)^{g-1+n} \chF_{g,n}(\hX_1, \dots, \hX_n) 
$$
under the open-closed mirror map $\btau = \btau(q)$, $\tX_i = \tX_i(q, \hX_i)$.
\end{theorem}


\section{Global mirror curves, analytic continuations, and symplectic transformations}\label{sec:Global}

In this section, we study the global B-model moduli space and the global mirror curve. We discuss the compatibilities among analytic continuation, parallel transport of cycles, and the Fourier-Mukai transform. We also prove the graph sum formula for the analytic continuation of topological recursion. Let $\cX_\pm$ be a pair of $K$-equivalent toric Calabi-Yau 3-orbifolds that differ by a single wall-crossing in the secondary fan, as given in Section \ref{sec:Wallcross}.

\subsection{Global B-model moduli space}\label{sec:BmodelModuli}
Recall that $W = \tNef(\cX_+) \cap \tNef(\cX_-)$. We choose $H_2, \dots, H_{\fp} \in \bL^\vee \cap W$ and $H_1^\pm \in \bL^\vee \cap (\tNef(\cX_\pm) \setminus W)$, so that $\{H_1^\pm, H_2, \dots, H_{\fp}\}$ satisfies the conditions in Section \ref{sec:basis} for $\cX_\pm$. We can write $H_1^+$ in the basis $\{H_1^-, H_2, \dots, H_{\fp}\}$ as
\begin{equation}\label{eqn:HOnePlus}
H_1^+ = -c_1H_1^- + c_2H_2 + \cdots + c_\fp H_\fp
\end{equation}
for some $c_1 \in \bQ_{>0}$, $c_2, \dots, c_\fp \in \bQ$.
Based on the choice of $\{H_1^\pm, H_2, \dots, H_{\fp}\}$, we introduce variables $q_\pm = (q_{\pm, 1}, \dots, q_{\pm, \fp})$ as in Section \ref{sec:MirrorThm}. By \eqref{eqn:HOnePlus}, we have the relation
\begin{equation}\label{eqn:qChange}
	q_{-,1} = q_{+,1}^{-c_1}, \qquad q_{-,a} = q_{+,a}q_{+,1}^{c_a} \quad \text{for $a = 2, \dots, \fp$}.
\end{equation}

We define charts $\cM_\pm \coloneqq  \Spec (\bC[q_{\pm,1}, \dots, q_{\pm,\fp}]) \cong \bC^\fp$ and let $P_\pm \in \cM_\pm$ be the point given by $q_\pm = 0$, which can be viewed as the large complex structure/orbifold mixed-type limit point of $\cX_\pm$. We glue the two charts $\cM_\pm$ together using the relation (\ref{eqn:qChange}) on the common open subset $\{q_{\pm,1} \neq 0\}$ to obtain a $\fp$-dimensional space $\cM$, which we call the \emph{global B-model moduli space}. Let $\cB_\pm \coloneqq  \{q_{\pm,2} = \cdots = q_{\pm, \fp} = 0\} \subset \cM$ be the coordinate axis in the direction of $q_{\pm,1}$. Then $\cB \coloneqq  \cB_+ \cup \cB_- \subset \cM$ is a weighted projective line and $\cM$ is isomorphic to the total space of a rank-$(\fp-1)$ vector bundle over $\cB$.

\subsection{Mellin-Barnes analytic continuation and Fourier-Mukai transform}\label{sec:MBandFM}
As studied in \cite{BH06b,Iritani09,CIJ18}, the (non-equivariant or $\bT'$-equivariant) GKZ systems corresponding to $\cX_\pm$ respectively are compatible and define a global system of differential equations on $\cM$. The spaces $\bfS_{\pm}$ (or $\bfS_{\bT', \pm}$) of local solutions near the limit points $P_\pm$ are identified under analytic continuation. In terms of the hypergeometric solutions given by components of the $I$-functions, the analytic continuation can be computed by the Mellin-Barnes method. 

\begin{convention}\label{conv:Path}\rm{
In this paper, we take the analytic continuation (and later, parallel transport of cycles) along the specific path in $\cB \subset \cM$ from $P_-$ to $P_+$ chosen in \cite[Section 6.1]{CIJ18}.
}\end{convention}

Mellin-Barnes analytic continuation along the path above gives isomorphisms
$$
	\MB \colon \bfS_- \longrightarrow \bfS_+, \qquad \MB \colon \bfS_{\bT',-} \longrightarrow \bfS_{\bT',+}.
$$

In addition, analytic continuation of solutions is compatible with the Fourier-Mukai transform defined in Section \ref{sec:Wallcross} via the $K$-theoretic framing defined in Section \ref{sec:EqGKZ}. Specifically, we have the following statement.

\begin{theorem}[{\cite[Theorem 6.1]{CIJ18}}]\label{thm:EquivU}
There is a commutative diagram
\begin{equation}\label{eqn:EquivU}
	\xymatrix{
		K_{\bT'}(\cX_-) \ar[r]^{\FM} \ar[d]_{\kappa_z^{\bT'}} & K_{\bT'}(\cX_+) \ar[d]_{\kappa_z^{\bT'}}\\
		H^*_{\CR, \bT'}(\cX_-; \bC) \otimes_{R_{\bT'}} R_{\bT'}\laurent{z^{-1}} \ar[r]^{\bU_{\bT'}}  & H^*_{\CR, \bT'}(\cX_+; \bC) \otimes_{R_{\bT'}} R_{\bT'}\laurent{z^{-1}}
	}
\end{equation}
where the map $\bU_{\bT'}$ satisfies the following properties:
\begin{itemize}
	\item $\bU_{\bT'}$ is degree-preserving and $R_{\bT'}\laurent{z^{-1}}$-linear.
	
	\item $\bU_{\bT'}$ is symplectic with respect to the following symplectic forms on the Givental space $H^*_{\CR, \bT'}(\cX_\pm; \bC) \otimes_{R_{\bT'}} R_{\bT'}\laurent{z^{-1}}$:
	$$
		\Omega(f, g) = -\Res_{z = \infty} (f(z),g(-z))_{\cX_\pm, {\bT'}}.
	$$

	\item $\bU_{\bT'}(I^{\cX_-}_{\bT'}(q_-,z)) = I^{\cX_+}_{\bT'}(q_+,z)$ after analytic continuation.

\end{itemize}
\end{theorem}

\begin{remark}\rm{
We clarify the difference in notation between the statements of \cite[Theorem 6.1]{CIJ18} and Theorem \ref{thm:EquivU}. Specializing \cite[Theorem 6.1]{CIJ18} from the $\bT$-equivariant to the $\bT'$-equivariant setting, we obtain a commutative diagram
$$
	\xymatrix{
		K_{\bT'}(\cX_-) \ar[r]^{\FM_{\mathrm{CIJ}}} \ar[d]_{\tPsi} & K_{\bT'}(\cX_+) \ar[d]_{\tPsi}\\
		z^{\frac{1}{2}}H^*_{\CR, \bT'}(\cX_-; \bC) \otimes_{R_{\bT'}} R_{\bT'}\laurent{z^{-1}} \ar[r]^{\bU_{\bT'}}  & z^{\frac{1}{2}}H^*_{\CR, \bT'}(\cX_+; \bC) \otimes_{R_{\bT'}} R_{\bT'}\laurent{z^{-1}}
	}
$$
where $\FM_{\mathrm{CIJ}} \coloneqq \varphi_{+,*} \circ \varphi_-^*$, the map $\tPsi$ satisfies that
$$
	\kappa_z^{\bT'}(\cE) = z^{\frac{3}{2}}\tPsi(\cE^\vee), \qquad \cE \in  K_{\bT'}(\cX_\pm),
$$
and $\bU_{\bT'}$ satisfies the properties stated in Theorem \ref{thm:EquivU}. The commutativity of \eqref{eqn:EquivU} then follows.
}
\end{remark}

Theorem \ref{thm:EquivU} has the following direct corollary.

\begin{corollary}\label{cor:EquivFMMB}
For any $\cE \in K_{\bT'}(\cX_-)$, we have
$$
	Z_{\bT'}(\FM(\cE)) = Z_{\bT'}(\cE)
$$
under the closed mirror maps $\btau_\pm = \btau_\pm(q_\pm)$ and analytic continuation. In particular, we have the commutative diagram
$$
	\xymatrix{
		K_{\bT'}(\cX_-) \ar[r]^{\FM} \ar[d]_{Z_{\bT'}} & K_{\bT'}(\cX_+) \ar[d]_{Z_{\bT'}}\\
		\bfS_{\bT',-} \ar[r]^{\MB}  & \bfS_{\bT',+}.
	}
$$
\end{corollary}

In the non-equivariant setting, Corollary \ref{cor:EquivFMMB} implies the following statement which recovers \cite[Theorem 5.4]{BH06b}.

\begin{corollary}[{\cite[Theorem 5.4]{BH06b}}]\label{cor:NonEqFMMB}
For any $\cE \in K^c(\cX_-)$, we have
$$
	Z^c(\FM(\cE)) = Z^c(\cE)
$$
under the closed mirror maps $\btau_\pm = \btau_\pm(q_\pm)$ and analytic continuation. In particular, we have the commutative diagram
$$
	\xymatrix{
		K^c(\cX_-) \ar[r]^{\FM} \ar[d]_{Z^c} & K^c(\cX_+) \ar[d]_{Z^c}\\
		\bfS_{-} \ar[r]^{\MB}  & \bfS_{+}.
	}
$$
\end{corollary}

Let
$$
	\bU \colon H^*_{\CR}(\cX_-; \bC)\laurent{z^{-1}} \longrightarrow H^*_{\CR}(\cX_+; \bC)\laurent{z^{-1}}
$$
be the non-equivariant limit of the map $\bU_{\bT'}$ in \eqref{eqn:EquivU}, which is degree-preserving, $\bC\laurent{z^{-1}}$-linear, and satisfies that
$$
	\bU(I^{\cX_-}(q_-,z)) = I^{\cX_+}(q_+,z)
$$
after analytic continuation. In view of the asymptotics $I^{\cX_\pm} = \one + O(z^{-1})$, the above implies that $\bU$ restricts to a $\bC$-linear isomorphism
$$
	\bU' \colon  H^2_{\CR}(\cX_-;\bC) \oplus z^{-1} H^4_{\CR}(\cX_-;\bC) \longrightarrow H^2_{\CR}(\cX_+;\bC) \oplus z^{-1} H^4_{\CR}(\cX_+;\bC).
$$
Let 
$$
	\bU_B \colon  H^2_{\CR}(\cX_-;\bC) \longrightarrow H^2_{\CR}(\cX_+;\bC)
$$
denote the composition of $\bU'$ with the projection to $H^2_{\CR}(\cX_+;\bC)$. Furthermore, since the maps in \eqref{eqn:EquivU} preserve the compact support condition, $\bU'$ restricts to a $\bC$-linear symplectic isomorphism
$$
	\bU_{\nar} \colon  H^2_{\CR,c}(\cX_-;\bC) \oplus z^{-1} H^4_{\CR}(\cX_-;\bC) \longrightarrow H^2_{\CR,c}(\cX_+;\bC) \oplus z^{-1} H^4_{\CR}(\cX_+;\bC)
$$
(cf. \cite[Conjecture 6.4]{LPS16}).

\subsection{Global mirror curve and Gauss-Manin parallel transport}\label{sec:GM}
The mirror curve $C_{q_\pm}$ of $\cX_\pm$ is a family defined over the chart $\cM_\pm$. By \cite[Proposition 4.9]{Yu-ctc}, there is a term-by-term identification
\begin{equation} \label{eqn:Hidentify}
	H_+(X_+, Y_+, q_+) = H_-(X_-, Y_-, q_-)
\end{equation}
of the defining equations of $C_{q_+}$ and $C_{q_-}$ under the relation \eqref{eqn:qChange} between $q_\pm$ and a change of variables between $X_\pm, Y_\pm$. Thus, the two families fit into a global family $C_q$ of affine curves over the entire B-model moduli space $\cM$. The compactified mirror curve $\Cbar_{q_\pm}$ also fit into a global family of projective curves $\Cbar_q$ over $\cM$.

Let $\cM_0 \subset \cM$ be the set of $q$ such that the compactified mirror curve $\Cbar_q$ is smooth and intersects $\partial\bS_P$ transversely at $\fn$ points. The local systems of lattices and $\bC$-vector spaces defined in Section \ref{sec:BModel} are defined over $\cM_0$ and equipped with the Gauss-Manin connection. 


Consider the Gauss-Manin parallel transport of cycles along the path in Convention \ref{conv:Path}, denoted by $\GM$ below. Since the forms $\omega$ and $e^{-\hx/z}\Phi$ are global, taking period and oscillatory integrals gives the following commutative diagrams:
$$
	\xymatrix{
		H_2((\bC^*)^2, C_{q_-};\bZ) \ar[r]^{\GM} \ar[d]_{\int \omega} & H_2((\bC^*)^2, C_{q_+};\bZ) \ar[d]_{\int \omega}\\
		\bfS_{-} \ar[r]^{\MB}  & \bfS_{+},
	}
	\quad
	\xymatrix{
		H_1(\tC_{q_-}, \Re(\hx) \gg 0;\bZ) \ar[r]^{\GM} \ar[d]_{\int e^{-\hx/z}\Phi} & H_1(\tC_{q_+}, \Re(\hx) \gg 0;\bZ) \ar[d]_{\int e^{-\hx/z}\Phi}\\
		\bfS_{\bT',-} \ar[r]^{\MB}  & \bfS_{\bT',+}.
	}
$$
This combined with Theorems \ref{thm:DescendantMirror}, \ref{thm:NonEqDescendantMirror} and Corollaries \ref{cor:EquivFMMB}, \ref{cor:NonEqFMMB} implies the compatibility of the Fourier-Mukai transform and the Gauss-Manin parallel transport under the mirror isomorphisms.

\begin{theorem}\label{thm:FMGM}
We have the commutative diagrams
$$
	\xymatrix{
		K^c(\cX_-) \ar[r]^{\FM} \ar[d]_{\mir^c_2} & K^c(\cX_+) \ar[d]_{\mir^c_2}\\
		H_2((\bC^*)^2, C_{q_-};\bZ) \ar[r]^{\GM} & H_2((\bC^*)^2, C_{q_+};\bZ),
	}
	\quad
	\xymatrix{
		K^+_{\bT'}(\cX_-) \ar[r]^{\FM} \ar[d]_{\mir^+_{\bT'}} & K^+_{\bT'}(\cX_+) \ar[d]_{\mir^+_{\bT'}}\\
		H_1(\tC_{q_-}, \Re(\hx) \gg 0;\bZ) \ar[r]^{\GM} & H_1(\tC_{q_+}, \Re(\hx) \gg 0;\bZ).
	}
$$
\end{theorem}

In addition, consider the Gauss-Manin parallel transports
\begin{equation}\label{eqn:GMRelH1}
	\GM \colon R_1(C_{q_-};\bC) \longrightarrow R_1(C_{q_+};\bC),
\end{equation}
\begin{equation}\label{eqn:GMCompactH1}
	\GM \colon H_1(\Cbar_{q_-};\bC) \longrightarrow H_1(\Cbar_{q_+};\bC).
\end{equation}
The compatibility of $\bU$ with $\MB$ implies that under the isomorphism \eqref{eqn:DualIso} (resp. \eqref{eqn:DualSympIso}), the parallel transport \eqref{eqn:GMRelH1} (resp. \eqref{eqn:GMCompactH1}) is identified with $\bU'$ (resp. $\bU_{\nar}$) in the previous subsection. Let $A_{\pm, 1}, \dots, A_{\pm, \fg}$, $B_{\pm, 1}, \dots, B_{\pm, \fp}$ be the basis of $H_1(\Cbar_{q_\pm}, \Dbar_{q_\pm}^\infty; \bC)/K_1(C_{q_\pm};\bC)^\perp$ chosen in Section \ref{sec:CycleConvention}, and let $L_A^\pm$, $L_B^\pm$ denote the respective spans. Let
$$
	\GM_B \colon L_B^- \longrightarrow L_B^+
$$
denote the composition of $\GM$ \eqref{eqn:GMRelH1} with the projection. Then we have the commutative diagram
\begin{equation}\label{eqn:UGMB}
	\xymatrix{
		H^2_{\CR}(\cX_-;\bC) \ar[r]^{\bU_B} \ar[d]_{\mir_B} & H^2_{\CR}(\cX_-;\bC) \ar[d]_{\mir_B}\\
		L_B^-  \ar[r]^{\GM_B} & L_B^+.
	}
\end{equation}

The matrix of $\GM$ \eqref{eqn:GMRelH1} with respect to the bases above can be written in the block form
$$
	\bM = \begin{bmatrix}
		M_{11} & M_{12} & M_{13}\\
		M_{21} & M_{22} & M_{23}\\
		0 & 0 & M_{33}
	\end{bmatrix}
$$
where each of $M_{11}, M_{12}, M_{21}, M_{22}$ is a $\fg \times \fg$ block and $M_{33}$ is a $(\fp-\fg) \times (\fp-\fg)$ block. In particular, the $2\fg \times 2\fg$ submatrix
$$
	\bM_\nar = \begin{bmatrix}
		M_{11} & M_{12}\\
		M_{21} & M_{22}
	\end{bmatrix}
$$
is the matrix of $\GM$ \eqref{eqn:GMCompactH1} and is symplectic. The $\fp \times \fp$ submatrix 
$$
	\bM_B = \begin{bmatrix}
		M_{22} & M_{23}\\
		0 & M_{33}
	\end{bmatrix}
$$
is the matrix of $\GM_B$. With respect to the corresponding bases $z^{-1}e_\pm^1, \dots, z^{-1}e_\pm^{\fg}$, $e^\pm_1, \dots, e^\pm_{\fp}$ of $H^2_{\CR}(\cX_\pm; \bC) \oplus z^{-1} H^4_{\CR}(\cX_\pm; \bC)$ in Section \ref{sec:CycleConvention}, the matrices $\bM$, $\bM_\nar$, $\bM_B$ represent $\bU'$, $\bU_\nar$, $\bU_B$ respectively.

\subsection{Analytic continuation of topological recursion invariants}\label{sec:ACofTR}
In this subsection, we study the analytic continuation of the topological recursion invariants.
Consider the symplectic basis $A_\pm = \{A_{\pm, 1}, \dots, A_{\pm, \fg}\}$, $B_\pm = \{B_{\pm, 1}, \dots, B_{\pm, \fg}\}$ of $H_1(\Cbar_{q_\pm};\bC)$. Recall that the fundamental bidifferential of the second kind $B_{\pm}(p,p')$ on $\Cbar_{q_\pm}$ is normalized by $L_A^\pm$. By an abuse of notation, we use $A_-$, $B_-$ to denote their respective Gauss-Manin parallel transports along the path in Convention \ref{conv:Path}, and $B_-(p,p')$ to denote its analytic continuation. 
Writing $A_\pm, B_\pm$ as column vectors, we have
\begin{align*}
	& A_+ = M_{11} A_- + M_{12} B_-,\\
	& B_+ = M_{21} A_- + M_{22} B_-.
\end{align*}

On $\Cbar_{q_+}$, let $\omega^\pm_i$, $i = 1,\dots,\fg$, be the holomorphic 1-form normalized by
$$
	\frac{1}{2\pi\sqrt{-1}} \int_{A_{\pm,j}} \omega^\pm_i = \delta_{i,j}.
$$
We define the column vectors
$$
	\omega^\pm = \begin{bmatrix}
		\omega^\pm_1 \\
		\vdots \\
		\omega^\pm_{\fg}
	\end{bmatrix}.
$$
Define the $\fg\times\fg$ matrix $\tau=(\tau_{ij})$ by
$$
	\tau_{ij} \coloneqq \frac{1}{2\pi\sqrt{-1}} \int_{B_{-,j}}\omega^-_i.
$$
In addition, define
$$
	\kappa \coloneqq -M^T_{12}(M^T_{11}+\tau M^T_{12})^{-1}
$$
which is a symmetric $\fg\times\fg$ matrix. Then we have
\begin{equation}\label{eqn:Berg-diff}
	B_{+}(p,p') = B_{-}(p,p')+ \frac{1}{2\pi\sqrt{-1}} \omega^-(p')^T\kappa \omega^-(p).
\end{equation}

For $g \in \bZ_{\ge 0}$, $n \in \bZ_{\ge 1}$, let $\omega^\pm_{g,n}$ denote the topological recursion invariant on $C_{q_\pm}$ and $\chF^\pm_g$ denote the free energy. By an abuse of notation, we use $\omega^-_{g,n}$ and $\chF^-_g$ to denote their analytic continuations along the path in Convention \ref{conv:Path}. We now give a graph sum formula that expresses $\omega^+_{g,n}$, for $2g-2+n>0$, in terms of $\omega^-_{g',n'}$ with $g' \le g$, $n' \le n$ and their derivatives. 
Consider connected graphs $\Gamma$ following the notation in Section \ref{sec:GraphSum}. Suppose now the leaves of $\Gamma$ are ordered: $L(\Ga) = \{l_1, \dots, l_n\}$ where $n = |L(\Ga)|$. In addition, suppose $L(\Ga)$ is partitioned into the following two subsets:
\begin{itemize}
    \item $L^o(\Ga)$ is the set of ordinary leaves in $\Ga$, indexed by $I \subseteq \{1, \dots, n\}$.
    \item $L^t(\Ga)$ is the set of \emph{transformation leaves} in $\Ga$, indexed by $J \subseteq \{1, \dots, n\}$
\end{itemize}
Then $I \sqcup J = \{1, \dots, n\}$. Given a vertex $v \in V(\Ga)$, let
$$
	I(v) \coloneqq \{i \in I : v(l_i) = v\} \subseteq I, \qquad n(v) \coloneqq |I(v)|.
$$
Introduce the genus label $g\colon V(\Ga)\to \bZ_{\ge 0}$. A labeled graph $\vGa=(\Ga,g)$ is stable if
$$
	2g(v)-2 + \val(v) >0
$$
for all $v\in V(\Ga)$. The genus of $\vGa$ is defined to be
$$
	g(\vGa)\coloneqq  \sum_{v\in V(\Ga)}g(v)  + |E(\Ga)|- |V(\Ga)| + 1.
$$
Let $\bGa$ denote the set of all stable labeled graphs $\vGa = (\Gamma, g)$ as above. For $g, n \in \bZ_{\ge 0}$ and a partition $\{1, \dots, n\} = I \sqcup J$, define
$$
	\bGa_{g,I,J} \coloneqq \{ \vGa=(\Gamma,g)\in \bGa: \text{$g(\vGa)=g$, $|L(\Ga)|=n$, $I$ indexes $L^o(\Ga)$, $J$ indexes $L^t(\Ga)$}\}.
$$

\begin{theorem}\label{thm:BCTC}
For $g \in \bZ_{\ge 0}$, $n \in \bZ_{\ge 1}$ with $2g-2+n>0$, we have
\begin{equation}\label{eqn:BCTC}
	\omega_{g,n}^+= \sum_{I\sqcup J=\{1,\dots,n\}} \sum_{\vGa\in\bGa_{g,I,J}} \frac{1}{|\Aut(\vGa)|} 
	\prod_{v \in V(\Ga)} \omega_{g(v),I(v)}^-
	\prod_{e \in E(\Ga)}\frac{(\partial^{v_2(e)}_{t^-_c})^T\kappa \partial^{v_1(e)}_{t^-_c}}{-2\pi\sqrt{-1}}
	\prod_{j\in J} \frac{\omega^-(p_j)^T\kappa\partial^{v(l_j)}_{t^-_c}}{2\pi\sqrt{-1}}.
\end{equation}
\end{theorem}


Here, for $v \in V(\Ga)$, $\omega_{g(v),I(v)}^-$ denotes $\omega_{g(v),n(v)}^-$ defined on the factors of $(C_{q_+})^n$ indexed by $I(v)$. When $I(v) = \emptyset$, $\omega_{g(v),I(v)}^-$ is understood as the free energy $\chF^-_{g(v)}$. Moreover, $t^-_1,\dots,t^-_\fg$ are the flat coordinates defined by $A_{-,1}, \dots, A_{-, \fg}$ respectively and $\partial_{t^-_c}^v$ is the column vector of differential operators
$$
	\partial_{t^-_c} \coloneqq \begin{bmatrix}
	\partial_{t^-_1} \\
	\vdots \\
	\partial_{t^-_\fg}
	\end{bmatrix}
$$
that acts on $\omega_{g(v),I(v)}^-$.

\begin{remark}\label{rem:UnstableVertex}
\rm{
For $\vGa\in\bGa_{g,I,J}$, the contribution of a vertex $v \in V(\Ga)$ to \eqref{eqn:BCTC} is a sum of terms of form
\begin{equation}\label{eqn:VertexDerivative}
	\left( \prod_{h \in H(v) \setminus L^o(\Ga)} \partial_{t^-_{i_h}} \right) \omega_{g(v),I(v)}^-	
\end{equation}
where $i_h \in \{1, \dots, \fg\}$. By special geometry (Proposition \ref{prop:SpecialGeometry}), the above can be rewritten as the integral
\begin{equation}\label{eqn:VertexIntegral}
	\int_{\substack{p_h \in B_{-, i_h} \\ h \in H(v) \setminus L^o(\Ga)}} \omega_{g(v),H(v)}^-.
\end{equation}
Note that it always holds that $\val(v) >0$ and $2g(v)-2 + \val(v) >0$, and in particular the graph sum formula in Theorem \ref{thm:DOSS} is applicable to \eqref{eqn:VertexIntegral}. When $n(v) = 0$ or $2g(v)-2 + n(v) \le 0$, we interpret the term \eqref{eqn:VertexDerivative} as the integral \eqref{eqn:VertexIntegral}. In particular, only the third (resp. first) or higher derivatives of $\chF^-_0$ (resp. $\chF^-_1$) enter the formula.
}
\end{remark}

\begin{remark}\label{rem:LeadingTerm}
\rm{
In \eqref{eqn:BCTC}, for $I = \{1, \dots, n\}$, $J = \emptyset$, the graph $\vGa$ consisting of a single vertex with genus $g$, no edges, and $n$ ordinary leaves contributes the term $\omega_{g,n}^-$ to the graph sum. For any $\omega_{g(v),I(v)}^-$ appearing in the other terms, either $g(v)<g$ or $n(v)<n$.
}
\end{remark}

\begin{proof}
We consider the difference between $\omega_{g,n}^+$ and $\omega_{g,n}^-$ (see Remark \ref{rem:LeadingTerm}). Applying the graph sum formula in Theorem \ref{thm:DOSS} to both terms, we find that the difference appears in the edge factor and the ordinary leaf factor. Here, the ordinary leaf is defined by the differentials
$$
    \theta_{\pm,\bsi}^k(p)\coloneqq -(2k-1)!! 2^{-k}\Res_{p'\to p_{\bsi}} B_\pm(p,p')\zeta_\bsi^{-2k-1}
$$
on $\Cbar_{q_+}$, for $\bsi \in I_{\Sigma(\cX_+)}$, $k \in \bZ_{\ge 0}$.

We first consider the edge factor. Recall the local holomorphic coordinate $\zeta_{\bsi}$ near the critical point $p_{\bsi}$ on $C_{q_+}$, $\bsi \in I_{\Sigma(\cX_+)}$, in Section \ref{sec:Differentials}. Consider the local expansion
$$
	B_\pm(p,p') = \left( \frac{\delta_{\bsi,\bsi'}}{ (\zeta_\bsi-\zeta_{\bsi'})^2}
    + \sum_{k,l\in \bZ_{\ge 0}} B^{\bsi,\bsi'}_{\pm,k,l} \zeta_\bsi^k \zeta_{\bsi'}^l \right) d\zeta_\bsi d\zeta_{\bsi'}
$$
near $p=p_{\bsi}$, $p'=p_{\bsi'}$ and set
$$
	\check{B}^{\bsi,\bsi'}_{\pm,k,l} = \frac{(2k-1)!! (2l-1)!!}{2^{k+l+1}} B^{\bsi,\bsi'}_{\pm,2k,2l}.
$$
Moreover, for $i = 1,\dots,\fg$, consider the local expansion
$$
	\omega^-_i(p) =\sum_{k \in \bZ_{\ge 0}} (\omega_i)_k^{\bsi} \zeta_{\bsi}^k d \zeta_{\bsi}
$$
near $p=p_{\bsi}$. For $\bsi \in I_{\Sigma(\cX_+)}$, $k \in \bZ_{\ge 0}$, define the column vector
$$
	\omega^{\bsi}_k\coloneqq \begin{bmatrix}
	\displaystyle{(\omega_1)_k^{\bsi}} \\
	\displaystyle{\vdots} \\
	\displaystyle{(\omega_\fg)_k^{\bsi}}
	\end{bmatrix}
$$
Then \eqref{eqn:Berg-diff} implies that
\begin{equation}\label{eqn:BCheck-transform}
	\check{B}^{\bsi,\bsi'}_{+,k,l} = \check{B}^{\bsi,\bsi'}_{-,k,l}+\frac{(2k-1)!! (2l-1)!!}{2^{k+l+1} \cdot 2\pi\sqrt{-1}} (\omega^{\bsi'}_{2l})^T\kappa\omega^{\bsi}_{2k}.
\end{equation}

Now for $\vGa\in\bGa_{g,I,J}$ and $v \in V(\Ga)$, as discussed in Remark \ref{rem:UnstableVertex}, the effect of the operator $\partial_{t^-_i}$ associated to a half edge $h \in H(v)$ on $\omega_{g(v),I(v)}^-$ in \eqref{eqn:BCTC} is equivalent to the integration $\int_{p_h \in B_{-,i}}$ on $\omega_{g(v),H(v)}^-$. By the graph sum formula in Theorem \ref{thm:DOSS} applied to $\omega_{g(v),H(v)}^-$, the integration $\int_{p_h \in B_{-,i}}$ only operates on the ordinary leaf factor $\frac{1}{\sqrt{-2}}\theta^k_{-, \bsi(v)}(p_h)$.
On the other hand, we have
\begin{align*}
  \int_{p\in B_{-,i}} \frac{\theta^k_{-,\bsi}(p)}{\sqrt{-2}} 
  	&= -\frac{(2k-1)!! 2^{-k}}{\sqrt{-2}} \Res_{p'\to p_{\bsi}} \int_{p\in B_{-,i}}B_-(p,p')\zeta_{\bsi}(p')^{-2k-1}  \\
	&= -\frac{(2k-1)!! 2^{-k}}{\sqrt{-2}} \Res_{p'\to p_{\bsi}} \omega^-_i(p' )\zeta_{\bsi}(p')^{-2k-1} \\
	&= -\frac{(2k-1)!! 2^{-k}}{\sqrt{-2}} (\omega_i)_{2k}^{\bsi}.
\end{align*}
Therefore, the edge factor in \eqref{eqn:BCTC} makes up for the difference in \eqref{eqn:BCheck-transform}.

We now consider the ordinary leaf factor. By \eqref{eqn:Berg-diff}, we have
\begin{equation}\label{eqn:OrdLeaf-transform}
	\frac{\theta_{+,\bsi}^k(p)}{\sqrt{-2}} = \frac{\theta_{-,\bsi}^k(p)}{\sqrt{-2}} - \frac{(2k-1)!! 2^{-k}}{2\pi\sqrt{-1} \cdot \sqrt{-2}} \omega^-(p)^T \kappa \omega_{2k}^{\bsi}.
\end{equation}
Similar to the case of the edge factor, the operator $\partial_{t^-_i}$ associated to a transformation leaf on $\omega_{g(v),I(v)}^-$ produces the factor $(\omega_i)_{2k}^{\bsi}$. Therefore, the transformation leaf factor in \eqref{eqn:BCTC} makes up for the difference in \eqref{eqn:OrdLeaf-transform}.
\end{proof}


\subsection{Analytic continuation of free energies}\label{sec:ACofFg}
In this subsection, we give a graph sum formula that expresses the free energy $\chF^+_g$, for $g \ge 2$, in terms of $\chF^-_g$ and derivatives of $\chF^-_{g'}$ with $g' < g$. Considered the set of stable labeled graphs
$$
	\bGa_{g} \coloneqq \{ \vGa=(\Gamma,g)\in \bGa: \text{$g(\vGa)=g$, $|L(\Ga)|=0$}\}.
$$

\begin{theorem}\label{thm:ACofFg}
For $g \in \bZ_{\ge 2}$, we have
\begin{equation}\label{eqn:ACofFg}
	\chF_g^+ = \sum_{\vGa \in \bGa_g} \frac{1}{|\Aut(\vGa)|} 
	\prod_{v \in V(\Ga)} \chF_{g(v)}^-
	\prod_{e \in E(\Ga)}\frac{(\partial^{v_2(e)}_{t^-_c})^T\kappa \partial^{v_1(e)}_{t^-_c}}{-2\pi\sqrt{-1}}.
\end{equation}
\end{theorem}


\begin{remark}\label{rem:UnstableVertexFg}
\rm{
Similar to Remark \ref{rem:UnstableVertex}, only the third (resp. first) or higher derivatives of $\chF^-_0$ (resp. $\chF^-_1$) enter the formula \eqref{eqn:ACofFg}.
}
\end{remark}

\begin{remark}\label{rem:LeadingTermFg}
\rm{
Similar to Remark \ref{rem:LeadingTerm}, in \eqref{eqn:ACofFg}, the graph $\vGa$ consisting of a single vertex with genus $g$ and no edges contributes the term $\chF_g^-$ to the graph sum. For any $\chF_{g(v)}^-$ appearing in the other terms, we have $g(v)<g$.
}
\end{remark}

\begin{proof}
We consider the difference between $\omega_{g,n}^+$ and $\omega_{g,n}^-$ (see Remark \ref{rem:LeadingTermFg}). Applying the graph sum formula in Theorem \ref{thm:FgGraphSum} to both terms, we find that the difference appears only in the edge factor. We may then proceed as in the proof of Theorem \ref{thm:BCTC}.
\end{proof}

\subsection{Correspondence of open phases}\label{sec:OpenGM}
In this subsection, we describe the correspondence of open phases in $\cX_\pm$. As in Section \ref{sec:AVbranesWallcross}, let $\tau_- \in \Sigma(\cX_-)(2)$ and consider the corresponding brane $\cL_{\tau_-}$, with reference flag $\bff_- = (\tau_-, \sigma_-)$. Write $\fm = \fm_{\tau_-}$, $X_- = X_{\bff_-}$ and $Y_- = Y_{\bff_-}$. As discussed in Section \ref{sec:BmodelFgn}, in the limit $q_- \to 0$, $X_- \to 0$, the mirror curve equation becomes
$$
	0 = H_-(0, Y_-, 0) = Y_-^\fm + 1.
$$
We note that in the inner case, as shown in \cite[Lemmas 4.4, 5.3]{Yu-ctc}, any negative power $X_-^{-1}$ comes together with a factor of $q_{-,a}$ for some $a \neq 1$. For $\bfeta_- = (\tau_-, \eta_-) \in J_{\Sigma(\cX_-)}$, the region $U_{\bfeta_-} \subset C_{q_-}$ corresponds to the solution to the mirror curve equation with limit
\begin{equation}\label{eqn:Y-SolnLimit}
	\lim_{q_- \to 0, X_- \to 0} \log Y_- = - \frac{\pi\sqrt{-1}}{\fm} + \frac{2\pi\sqrt{-1}}{\fm} \etabar_-.
\end{equation}

For $\cX_+$, write $X_+ = X_{\bff_+}$ and $Y_+ = Y_{\bff_+}$. In Case III, write $\fm_1 = \fm_{\tau_+}$ and $\fm_2 = \fm_{\tau_{+,2}}$. The change of variables leading to the identification \eqref{eqn:Hidentify} is
\begin{equation}\label{eqn:XYpmChange}
	X_- = \begin{cases}
		X_+ & \text{in Case I,}\\
		X_+Y_+^b q_{+,1}^{c/\fr_{\bff_+}} & \text{in Case II,}\\
		X_+q_{+,1}^{c_1\fs_{\bff_+}/(\fm_1\fr_{\bff_+})} & \text{in Case III,}
	\end{cases}
	\qquad
	Y_- = \begin{cases}
		Y_+ & \text{in Case I or II,}\\
		Y_+q_{+,1}^{c_1/\fm_1} & \text{in Case III,}
	\end{cases}
\end{equation}
where in Case III, $c_1 \in \bQ_{>0}$ is defined in \eqref{eqn:qChange}, and in Case II, $b \in \bZ$ is such that $e_1^{\bff_-} = e_1^{\bff_+} + b e_2^{\bff_+}$, and $c \in \bZ_{\ge 0}$ denotes the coefficient of $D_{i_1^{\bff_-}}$ in the expression of $H_1^+$ as a linear combination of basis vectors in $\{D_i: i \in I_{\sigma_+}\}$ (which is $s_{1i_1^{\bff_-}}^{\sigma_+}$ in the notation in Section \ref{sec:basis}). The framings are related by
$$
	\sff_- = \begin{cases}
		\sff_+ & \text{in Case I or III,}\\
		\sff_+ - b & \text{in Case II.}
	\end{cases}
$$
In particular, we have $\sfa_{\sff_-} = \sfa_{\sff_+}$ in all cases.

Recall that the path for analytic continuation (see Convention \ref{conv:Path}) is contained in $\cB = \{q_{\pm,2} = \cdots = q_{\pm, \fp} = 0\}$. First, consider Case I or II, and write $Y_+ = Y_- =: Y$. In the limit $q_{\pm,2}, \dots, q_{\pm, \fp} \to 0$, $X_\pm \to 0$, the mirror curve equation becomes
$$
	0 = H_\pm(0, Y, (q_{\pm,1}, 0, \dots, 0)) = Y^\fm + 1
$$
for any $q_{\pm, 1}$. For $\eta \in G^*_{\tau_-} \cong G^*_{\tau_+}$, the solution \eqref{eqn:Y-SolnLimit} pertains the same limit under $q_+ \to 0$, $X_+ \to 0$ after analytic continuation (in general along any path in $\cB$). Therefore, the region $U_{(\tau_-, \eta)} \subset C_{q_-}$ corresponds to the region $U_{(\tau_+, \eta)} \subset C_{q_+}$ under analytic continuation.

Now consider Case III. In the limit $q_{+,2}, \dots, q_{+,\fp} \to 0$, $X_+ \to 0$, the mirror curve equation becomes
\begin{equation}\label{eqn:MC+CaseIII}
	0 = H_+(0, Y_+, (q_{+,1}, 0, \dots, 0)) = q_{+,1}^{c_1\fm/\fm_1}Y_+^\fm + Y_+^{\fm_1} + 1.
\end{equation}
As analyzed in \cite{Yu-ctc}, the $\fm$ solutions given in \eqref{eqn:Y-SolnLimit} correspond to the $\fm$ solutions to \eqref{eqn:MC+CaseIII} near $P_+$ under analytic continuation. There are two types of solutions near $P_+$. For the first type, an element $\eta_+ \in G^*_{\tau_+}$ gives a solution with limit
$$
	\lim_{q_+ \to 0, X_+ \to 0} \log Y_+ = - \frac{\pi\sqrt{-1}}{\fm_1} + \frac{2\pi\sqrt{-1}}{\fm_1} \etabar_+,
$$
which corresponds to the region $U_{(\tau_+, \eta_+)} \subset C_{q_+}$. There are $\fm_1$ such solutions. For the second type, consider the mirror curve equation written with respect to the flag $\bff_{+,2} = (\tau_{+,2}, \sigma_{+,2})$, in the variables
\begin{equation}\label{eqn:XYp2Change}
	X_{\bff_{+,2}} = X_+Y_+^{b_2} q_{+,1}^{c_1\fm(\fm_1+\fs_{\bff_+}+b_2\fr_{\bff_+})/(\fm_1\fm_2\fr_{\bff_+})},
	\qquad
	Y_{\bff_{+,2}} = Y_+q_{+,1}^{c_1\fm/\fm_1\fm_2},
\end{equation}
where $b_2 \in \bZ$ is such that $e_1^{\bff_{+,2}} = e_1^{\bff_+} + b_2 e_2^{\bff_+}$. The framings are related by $\sff_{+,2} = \sff_+ - b_2$ and in particular $\sfa_{\sff_{+,2}} = \sfa_{\sff_+}$. In the limit $q_+ \to 0$, $X_{\bff_{+,2}} \to 0$, the mirror curve equation becomes
$$
	0 = H_+(0, Y_{\bff_{+,2}}, 0) = Y_{\bff_{+,2}}^{\fm_2} + 1.
$$
An element $\eta_{+,2} \in G^*_{\tau_{+,2}}$ gives a solution with limit
$$
	\lim_{q_+ \to 0, X_{\bff_{+,2}} \to 0} \log Y_{\bff_{+,2}} = - \frac{\pi\sqrt{-1}}{\fm_2} + \frac{2\pi\sqrt{-1}}{\fm_2} \etabar_{+,2},
$$
which corresponds to a solution to \eqref{eqn:MC+CaseIII} with asymptotics
$$
	\log Y_+ \sim - \frac{\pi\sqrt{-1}}{\fm_2} + \frac{2\pi\sqrt{-1}}{\fm_2} \etabar_{+,2} - \frac{c_1\fm}{\fm_1\fm_2} \log q_{+,1}.
$$
This solution has a pole at $P_+$ and corresponds to the region $U_{(\tau_{+,2}, \eta_{+,2})} \subset C_{q_+}$. There are $\fm_2$ such solutions. Therefore, analytic continuation along the path in Convention \ref{conv:Path} determines a bijection between the set of open phases associated to $\tau_-$ and the set of open phases associated to $\tau_+$ or $\tau_{+,2}$.

Combining the bijections in Case III with the identity maps in Cases I and II, we obtain a bijection
$$
	\OP \colon J_{\Sigma(\cX_-)}^\varphi \longrightarrow J_{\Sigma(\cX_+)}^\varphi.
$$
If $\bfeta_\pm \in J_{\Sigma(\cX_\pm)}^\varphi$ are corresponding open phases under $\OP$, the relations \eqref{eqn:XYpmChange}, \eqref{eqn:XYp2Change} imply that the change of variables between the open moduli parameters is
\begin{equation}\label{eqn:hXchange}
	\hX_{\bfeta_-} = \begin{cases}
		\hX_{\bfeta_+} & \text{in Case I,}\\
		\hX_{\bfeta_+} q_{+,1}^{c/\fr_{\bff_+}} & \text{in Case II,}\\
		\hX_{\bfeta_+} q_{+,1}^{c_1\fs_{\bff_+}/(\fm_1\fr_{\bff_+}) + c_1\sff_+/\fm_1} & \text{in Case III, $\bfeta_+$ is associated to $\tau_+$,}\\
		\hX_{\bfeta_+} q_{+,1}^{c_1(\frac{1}{\fm_1} - \frac{\fm}{\fm_1\fm_2})(\frac{\fs_{\bff_+}}{\fr_{\bff_+}} + \sff_+) - \frac{c_1\fm}{\fm_2\fr_{\bff_+}}} & \text{in Case III, $\bfeta_+$ is associated to $\tau_{+,2}$.}
	\end{cases}
\end{equation}
The analytic continuation of solutions to the mirror curve equation leads to the Crepant Transformation Conjecture for disk potentials, which is the $(g,n) = (0,1)$ case of Theorem \ref{thm:OpenCTC}.


\section{Crepant Transformation Conjecture}\label{sec:CTC}

In this section, we state and prove the main results on the all-genus Crepant Transformation Conjecture. Let $\cX_\pm$ be a pair of $K$-equivalent toric Calabi-Yau 3-orbifolds that differ by a single wall-crossing in the secondary fan, as given in Section \ref{sec:Wallcross}.

\subsection{Crepant Transformation Conjecture for closed potentials}
In this subsection, we state and prove the Crepant Transformation Conjecture for all-genus closed and primary potentials. For the closed potentials, Theorems \ref{thm:ClosedMirror}, \ref{thm:ACofFg} lead to the following result.

\begin{theorem}\label{thm:ClosedCTC}
For $g \in \bZ_{\ge 2}$, we have
$$
	F_g^+ = \sum_{\vGa \in \bGa_g} \frac{1}{|\Aut(\vGa)|} 
	\prod_{v \in V(\Ga)} F_{g(v)}^-
	\prod_{e \in E(\Ga)}\frac{(\partial^{v_2(e)}_{t^-_c})^T\kappa \partial^{v_1(e)}_{t^-_c}}{2\pi\sqrt{-1}}
$$
under the closed mirror map, the change of variables \eqref{eqn:qChange}, and analytic continuation.
\end{theorem}


For the primary potentials, let $g \in \bZ_{\ge 0}$, $n \in \bZ_{\ge 1}$ with $2g-2+n>0$. Take $\alpha_{-,1}, \dots, \alpha_{-,n} \in H_{\CR}^2(\cX_-;\bC)$ and let $\alpha_{+,i} = \bU_B(\alpha_{-,i}) \in H_{\CR}^2(\cX_+;\bC)$. Let
$$
    P^\pm_{g,n}(\alpha_{\pm,1}, \dots, \alpha_{\pm,n})
$$
be the A-model primary potentials of $\cX_\pm$ respectively. On the other hand, take 
$$
	\gamma_{\pm, i} = \mir_B(\alpha_{\pm, i}) \in L_B^\pm \subseteq R_1(C_{q_\pm};\bC).
$$
The diagram \eqref{eqn:UGMB} implies that $\gamma_{+,i} = \GM_B(\gamma_{-,i})$. Let 
$$
    \chP^\pm_{g,n}(\gamma_{\pm,1}, \dots, \gamma_{\pm,n}) 
$$
be the B-model primary potentials. Note that \eqref{eqn:AcycleNormalization} implies that
$$
	\chP^+_{g,n}(\gamma_{+,1}, \dots, \gamma_{+,n}) = \chP^+_{g,n}(\GM(\gamma_{-,1}), \dots, \GM(\gamma_{-,n})).
$$

\begin{theorem}\label{thm:PrimaryCTC}
We have
\begin{align*}
	P^+_{g,n}(\alpha_{+,1}, \dots, \alpha_{+,n}) = \sum_{I\sqcup J=\{1,\dots,n\}} \sum_{\vGa\in\bGa_{g,I,J}} 
	& \frac{1}{|\Aut(\vGa)|} 
	\prod_{v \in V(\Ga)} P^-_{g(v),I(v)} \left(\alpha_{-,i}: i \in I(v) \right)\\
	& \prod_{e \in E(\Ga)}\frac{(\partial^{v_2(e)}_{t^-_c})^T\kappa \partial^{v_1(e)}_{t^-_c}}{2\pi\sqrt{-1}}
	\prod_{j\in J} \frac{ (\partial_{t^-_c} \chP^-_{0,1}(\gamma_{-,j}))^T \kappa\partial^{v(l_j)}_{t^-_c}}{2\pi\sqrt{-1}}
\end{align*}
under the closed mirror map, the change of variables \eqref{eqn:qChange}, and analytic continuation.
\end{theorem}

Here, any $P^-_{g(v),I(v)}$ with $I(v) = \emptyset$ is understood as the free energy $F^-_{g(v)}$. When $g(v) = 0$ (resp. $g(v) = 1$), only the third (resp. first) or higher derivatives of $F^-_{g(v)}$ enter the formula; see Remark \ref{rem:UnstableVertex}. Moreover, for $i = 1, \dots, \fg$, the symbol $\partial_{t^-_i} \chP^-_{0,1}(\gamma_{-,j})$ denotes the quantity
\begin{equation}\label{eqn:P01Derivative}
	\int_{\gamma_{-,j}} \omega^-_i = \int_{\gamma_{-,j}} \frac{\partial \Phi}{\partial t^-_i} = \int_{B_{-,i}} \int_{\gamma_{-,j}} B_-(p,p')
\end{equation}
in view of special geometry.

\begin{proof}
We apply the primary mirror theorem (Theorem \ref{thm:PrimaryMirror}) to replace $P^\pm_{g,n}$ with $(-1)^{g-1} \chP^\pm_{g,n}$. For any $P^-_{g(v),I(v)}$ with $I(v) = \emptyset$, we apply the closed mirror theorem (Theorem \ref{thm:ClosedMirror}). This leads us to prove the B-model counterpart
\begin{align*}
	\chP^+_{g,n}(\gamma_{+,1}, \dots, \gamma_{+,n}) = \sum_{I\sqcup J=\{1,\dots,n\}} \sum_{\vGa\in\bGa_{g,I,J}} 
	& \frac{(-1)^{|E(\Ga)|}}{|\Aut(\vGa)|} 
	\prod_{v \in V(\Ga)} \chP^-_{g(v),I(v)}(\gamma_{-,i}: i \in I(v))\\
	& \prod_{e \in E(\Ga)}\frac{(\partial^{v_2(e)}_{t^-_c})^T\kappa \partial^{v_1(e)}_{t^-_c}}{2\pi\sqrt{-1}}
	\prod_{j\in J} \frac{(\partial_{t^-_c} \chP^-_{0,1}(\gamma_{-,j}))^T \kappa\partial^{v(l_j)}_{t^-_c}}{2\pi\sqrt{-1}}
\end{align*}
which follows directly from taking the integral of the two sides of \eqref{eqn:BCTC} in Theorem \ref{thm:BCTC} along $\gamma_{+,1} \times \cdots \times \gamma_{+,n}$. 
\end{proof}

\subsection{Crepant Transformation Conjecture for descendant potentials}
In this subsection, we state and prove the Crepant Transformation Conjecture for all-genus equivariant descendant potentials. Let $g \in \bZ_{\ge 0}$ and $n \in \bZ_{\ge 1}$. Take $\cE_{-,1}, \dots, \cE_{-,n} \in K^+ _{\bT'}(\cX_-)$ and let $\cE_{+,i} = \FM(\cE_{-,i}) \in K^+ _{\bT'}(\cX_+)$. Let
$$
    Z^\pm_{g,n}(\cE_{\pm,1}, \dots, \cE_{\pm,n})
$$
be the A-model descendant potentials of $\cX_\pm$ respectively. On the other hand, take 
$$
	\gamma_{\pm, i} = \mir^+_{\bT'}(\cE_{\pm, i}) \in H_1(\tC_{q_\pm}, \Re(\hx) \gg 0;\bZ).
$$
Theorem \ref{thm:FMGM} implies that $\gamma_{+,i} = \GM(\gamma_{-,i})$. Let 
$$
    \chZ^\pm_{g,n}(\gamma_{\pm,1}, \dots, \gamma_{\pm,n}) 
$$
be the B-model descendant potentials.

\begin{theorem}\label{thm:DescendantCTC}
The following statements hold under the closed mirror map, the change of variables \eqref{eqn:qChange}, and analytic continuation:
\begin{itemize}
	\item $((g,n) = (0,1))$
	$$
		Z^+_{0,1}(\cE_{+,1}) = Z^-_{0,1}(\cE_{-,1}).
	$$

	\item $((g,n) = (0,2))$
	$$	
		Z^+_{0,2}(\cE_{+,1},\cE_{+,2})
		= Z^-_{0,2}(\cE_{-,1},\cE_{-,2}) - \frac{1}{2\pi\sqrt{-1}}(\partial_{t^-_c} Z^-_{0,1}(\cE_{-,2}))^T \kappa \partial_{t^-_c} Z^-_{0,1}(\cE_{-,1}).
	$$

	\item $(2g-2+n>0)$
	\begin{align*}
		Z^+_{g,n}(\cE_{+,1}, \dots, \cE_{+,n}) = \sum_{I\sqcup J=\{1,\dots,n\}} \sum_{\vGa\in\bGa_{g,I,J}} 
		& \frac{(-1)^{|J|}}{|\Aut(\vGa)|} 
		\prod_{v \in V(\Ga)} Z^-_{g(v),I(v)}(\cE_{-,i}: i \in I(v))\\
		& \prod_{e \in E(\Ga)}\frac{(\partial^{v_2(e)}_{t^-_c})^T\kappa \partial^{v_1(e)}_{t^-_c}}{2\pi\sqrt{-1}}
		\prod_{j\in J} \frac{ (\partial_{t^-_c} Z^-_{0,1}(\cE_{-,j}))^T \kappa\partial^{v(l_j)}_{t^-_c}}{2\pi\sqrt{-1}}.
	\end{align*}
\end{itemize}
\end{theorem}

In the last formula, any $Z^-_{g(v),I(v)}$ with $I(v) = \emptyset$ is understood as the free energy $F^-_{g(v)}$. When $g(v) = 0$ (resp. $g(v) = 1$), only the third (resp. first) or higher derivatives of $F^-_{g(v)}$ enter the formula; see Remark \ref{rem:UnstableVertex}.

\begin{proof}
We pass through the equivariant descendant mirror theorem (Theorem \ref{thm:DescendantMirror}) and prove the B-model counterparts of the statements, upon replacing $Z^\pm_{g,n}$ with $(-1)^{g-1+n} \chZ^\pm_{g,n}$. For any $Z^-_{g(v),I(v)}$ with $I(v) = \emptyset$, we apply the closed mirror theorem (Theorem \ref{thm:ClosedMirror}).

For $(g,n) = (0,1)$, the equality
$$
	\chZ^+_{0,1}(\gamma_{+,1}) = \chZ^-_{0,1}(\gamma_{-,1})
$$
follows from that $e^{-\hx/z}\Phi$ is global, as discussed in Section \ref{sec:GM}.

For $(g,n) = (0,2)$, the equality
$$	
	\chZ^+_{0,2}(\gamma_{+,1},\gamma_{+,2})
	= \chZ^-_{0,2}(\gamma_{-,1},\gamma_{-,2}) + \frac{1}{2\pi\sqrt{-1}} (\partial_{t^-_c} \chZ^-_{0,1}(\gamma_{-,2}))^T \kappa \partial_{t^-_c} \chZ^-_{0,1}(\gamma_{-,1})
$$
follows directly from taking the oscillatory integral of the two sides of \eqref{eqn:Berg-diff} along $\gamma_{+,1} \times \gamma_{+,2}$. Here, for $i = 1, \dots, \fg$, since
$$
	\frac{\partial \Phi}{\partial t^-_i} = \omega^-_i,
$$
the oscillatory integral of $\omega^-_i$ is the derivative $\dfrac{\partial \chZ^-_{0,1}(\gamma)}{\partial t^-_i}$ (for $\gamma = \gamma_{-,1}$ or $\gamma_{-,2}$).

For $2g-2+n>0$, the equality 
\begin{align*}
	\chZ^+_{g,n}(\gamma_{+,1}, \dots, \gamma_{+,n}) = \sum_{I\sqcup J=\{1,\dots,n\}} \sum_{\vGa\in\bGa_{g,I,J}} 
	& \frac{(-1)^{|E(\Ga)|}}{|\Aut(\vGa)|} 
	\prod_{v \in V(\Ga)} \chZ^-_{g(v),I(v)} \left(\gamma_{-,i}: i \in I(v) \right)\\
	& \prod_{e \in E(\Ga)}\frac{(\partial^{v_2(e)}_{t^-_c})^T\kappa \partial^{v_1(e)}_{t^-_c}}{2\pi\sqrt{-1}}
	\prod_{j\in J} \frac{(\partial_{t^-_c} \chZ^-_{0,1}(\gamma_{-,j}))^T \kappa\partial^{v(l_j)}_{t^-_c}}{2\pi\sqrt{-1}}
\end{align*}
follows directly from taking the oscillatory integral of the two sides of \eqref{eqn:BCTC} in Theorem \ref{thm:BCTC} along $\gamma_{+,1} \times \cdots \times \gamma_{+,n}$. The transformation leaf factor is handled in a way similar to the $(g,n) = (0,2)$ case.
\end{proof}

\subsection{Crepant Transformation Conjecture for open potentials}
In this subsection, we state and prove the Crepant Transformation Conjecture for all-genus open potentials. Let $g \in \bZ_{\ge 0}$ and $n \in \bZ_{\ge 1}$. Take open phases $\bfeta_{-,1}, \dots, \bfeta_{-,n} \in J_{\Sigma(\cX_-)}^\varphi$ and let $\bfeta_{+,i} = \OP(\bfeta_{-,i}) \in J_{\Sigma(\cX_+)}^\varphi$ denote the corresponding open phases under the bijection $\OP$ in Section \ref{sec:OpenGM}. Let $\tX_{\pm,i}, \hX_{\pm,i}$ be the corresponding A- and B-model open moduli parameters and 
$$
	F^\pm_{g,n}(\tX_{\pm,1}, \dots, \tX_{\pm,n}), \qquad \chF^\pm_{g,n}(\hX_{\pm,1}, \dots, \hX_{\pm,n})
$$
be the A- and B-model open potentials of $\cX_\pm$ respectively.


\begin{theorem}\label{thm:OpenCTC}
The following statements hold under the open-closed mirror map, the change of variables \eqref{eqn:qChange}, \eqref{eqn:hXchange}, and analytic continuation:
\begin{itemize}
	\item $((g,n) = (0,1))$
	$$
		F^+_{0,1}(\tX_{+,1}) = F^-_{0,1}(\tX_{-,1}).
	$$

	\item $((g,n) = (0,2))$
	$$	
		F^+_{0,2}(\tX_{+,1},\tX_{+,2})
		= F^-_{0,2}(\tX_{-,1},\tX_{-,2}) - \frac{1}{2\pi\sqrt{-1}}(\partial_{t^-_c} F^-_{0,1}(\tX_{-,2}))^T \kappa \partial_{t^-_c} F^-_{0,1}(\tX_{-,1}).
	$$

	\item $(2g-2+n>0)$
	\begin{align*}
		F^+_{g,n}(\tX_{+,1}, \dots, \tX_{+,n}) = \sum_{I\sqcup J=\{1,\dots,n\}} \sum_{\vGa\in\bGa_{g,I,J}} 
		& \frac{(-1)^{|J|}}{|\Aut(\vGa)|} 
		\prod_{v \in V(\Ga)} F^-_{g(v),I(v)} \left(\tX_{-,i}: i \in I(v) \right)\\
		& \prod_{e \in E(\Ga)}\frac{(\partial^{v_2(e)}_{t^-_c})^T\kappa \partial^{v_1(e)}_{t^-_c}}{2\pi\sqrt{-1}}
		\prod_{j\in J} \frac{ (\partial_{t^-_c} F^-_{0,1}(\tX_{-,j}))^T \kappa\partial^{v(l_j)}_{t^-_c}}{2\pi\sqrt{-1}}.
	\end{align*}
\end{itemize}
\end{theorem}

In the last formula, any $F^-_{g(v),I(v)}$ with $I(v) = \emptyset$ is understood as the free energy $F^-_{g(v)}$. When $g(v) = 0$ (resp. $g(v) = 1$), only the third (resp. first) or higher derivatives of $F^-_{g(v)}$ enter the formula; see Remark \ref{rem:UnstableVertex}.

\begin{proof}
We pass through the open mirror theorem (Theorem \ref{thm:OpenMirror}) and prove the B-model counterparts of the statements, upon replacing $F^\pm_{g,n}$ with $(-1)^{g-1+n} \chF^\pm_{g,n}$. For any $F^-_{g(v),I(v)}$ with $I(v) = \emptyset$, we apply the closed mirror theorem (Theorem \ref{thm:ClosedMirror}).

For $(g,n) = (0,1)$, the equality
$$
	\chF^+_{0,1}(\hX_{+,1}) = \chF^-_{0,1}(\hX_{-,1})
$$
is \cite[Theorem 3.4]{Yu-ctc}, as discussed in Section \ref{sec:OpenGM}.

For $(g,n) = (0,2)$, the equality
$$	
	\chF^+_{0,2}(\hX_{+,1},\hX_{+,2})
	= \chF^-_{0,2}(\hX_{-,1},\hX_{-,2}) + \frac{1}{2\pi\sqrt{-1}} (\partial_{t^-_c} \chF^-_{0,1}(\hX_{-,2}))^T \kappa \partial_{t^-_c} \chF^-_{0,1}(\hX_{-,1})
$$
follows directly from pulling back the two sides of \eqref{eqn:Berg-diff} under $\rho_{+,1} \times \rho_{+,2}$ and considering the definition of the annulus potentials. Note that when $\bfeta_{\pm,1} = \bfeta_{\pm,2}$, the diagonal double pole of the pullback of $B_+$ cancels with that of the pullback of $B_-$. Moreover, for $i = 1, \dots, \fg$, since
$$
	\frac{\partial \Phi}{\partial t^-_i} = \omega^-_i,
$$
the derivative $\dfrac{\partial \chF^-_{0,1}(\hX)}{\partial t^-_i}$ (for $\hX = \hX_{-,1}$ or $\hX_{-,2}$) is a primitive of the pullback of $\omega^-_i$ without constant terms.

For $2g-2+n>0$, the equality 
\begin{align*}
	\chF^+_{g,n}(\hX_{+,1}, \dots, \hX_{+,n}) = \sum_{I\sqcup J=\{1,\dots,n\}} \sum_{\vGa\in\bGa_{g,I,J}} 
	& \frac{(-1)^{|E(\Ga)|}}{|\Aut(\vGa)|} 
	\prod_{v \in V(\Ga)} \chF^-_{g(v),I(v)} \left(\hX_{-,i}: i \in I(v) \right)\\
	& \prod_{e \in E(\Ga)}\frac{(\partial^{v_2(e)}_{t^-_c})^T\kappa \partial^{v_1(e)}_{t^-_c}}{2\pi\sqrt{-1}}
	\prod_{j\in J} \frac{(\partial_{t^-_c} \chF^-_{0,1}(\hX_{-,j}))^T \kappa\partial^{v(l_j)}_{t^-_c}}{2\pi\sqrt{-1}}
\end{align*}
follows directly from pulling back the two sides of \eqref{eqn:BCTC} in Theorem \ref{thm:BCTC} under $\rho_{+,1} \times \cdots \times \rho_{+,n}$ and considering the definition of the open potentials. The transformation leaf factor is handled in a way similar to the $(g,n) = (0,2)$ case.
\end{proof}

\section{Anti-holomorphic completion}\label{sec:HAE}
In this section, we study the anti-holomorphic completion of topological recursion and define the holomorphic limit in general orbifold phases. We then state and prove the main results on the holomorphic anomaly equations.


\subsection{Modified cycles and modular invariance}\label{sec:Modular}
Let $\cX_0$ be a \emph{smooth} toric Calabi-Yau 3-fold and let $C$ denote its mirror curve. Let $A_0 = \{A_{0,1}, \dots, A_{0,\fg}\}$, $B_0 = \{B_{0,1}, \dots, B_{0,\fg}\}$ be the symplectic basis of $H_1(\Cbar;\bC)$ chosen in Section \ref{sec:CycleConvention}. By Remark \ref{rem:GeometricCycles}, the cycles $A_{0,i}, B_{0,i}$ are geometric, that is, they are elements in $H_1(\Cbar;\bZ)$. Let $\omega^0_i$, $i = 1,\dots,\fg$, be the holomorphic 1-form on $\Cbar$ normalized by
$$
	\frac{1}{2\pi\sqrt{-1}} \int_{A_{0,j}} \omega^0_i = \delta_{i,j}.
$$
Define the $\fg\times\fg$ matrix $\tau^0=(\tau^0_{ij})$ by
$$
	\tau^0_{ij} \coloneqq \frac{1}{2\pi\sqrt{-1}} \int_{B_{0,j}}\omega^0_i.
$$
The Riemann bilinear relations imply that $\tau^0$ is symmetric and $\Im(\tau^0)$ is positive definite. We may then define
$$
	\tkappa \coloneqq (\bar{\tau}^0-\tau^0)^{-1}
$$


As in \cite{EO07}, consider the modified cycles
\begin{align*}
	& \tA_i = A_{0,i} - \sum_{j=1}^\fg \tkappa_{ij}(B_{0,j} - \sum_{l=1}^\fg \tau^0_{jl}A_{0,l}),\\
	& \tB_i = B_{0,i} - \sum_{j=1}^\fg \tau^0_{ij} A_{0,j}
\end{align*}
where $(\tkappa_{ij}) = \tkappa$. Then $\tA = \{\tA_1, \dots, \tA_\fg\}$, $\tB = \{\tB_1, \dots, \tB_\fg\}$ is also a symplectic basis of $H_1(\Cbar;\bC)$ and
$$
	\frac{1}{2\pi\sqrt{-1}} \int_{\tA_j} \omega^0_i = \delta_{i,j}, \qquad 
	\frac{1}{2\pi\sqrt{-1}} \int_{\tB_j} \omega^0_i = 0.
$$

Let $B_0(p,p')$ (resp. $\tB(p,p')$) be the fundamental bidifferential of the second kind on $\Cbar$ normalized by $A_0$ (resp. $\tA$). We have the relation
$$
	\tB(p,p') = B_0(p,p')+ \frac{1}{2\pi\sqrt{-1}} \omega^0(p')^T \tkappa \omega^0(p)
$$
where 
$$
	\omega^0 = \begin{bmatrix}
		\omega^0_1 \\
		\vdots \\
		\omega^0_{\fg}
	\end{bmatrix}.
$$
In particular, we have
\begin{equation}\label{eqn:X0HolLim}
	\tB(p,p') \longrightarrow B_0(p,p') \quad \text{when } \Im(\tau^0)=\frac{1}{2\sqrt{-1}}(\tau^0-\bar{\tau}^0) \longrightarrow \infty.
\end{equation}
The differential $\tB(p,p')$ is known as the \emph{Schiffer kernel} \cite{BS53,Fay77,EO07} and is invariant under modular transformations of $\Cbar$. Therefore, on the global B-model moduli space encompassing all phases of toric Calabi-Yau 3-orbifolds that are $K$-equivalent to $\cX_0$, $\tB(p,p')$ is globally defined over the locus where the mirror curve is smooth.


\subsection{Modular invariant topological amplitudes}\label{sec:completion}
Let $\cX$ be a toric Calabi-Yau 3-orbifold and let $C_q$ denote its mirror curve. Let $A = \{A_1, \dots, A_\fg\}$, $B = \{B_1, \dots, B_\fg\}$ be the symplectic basis of $H_1(\Cbar_q;\bC)$ chosen in Section \ref{sec:CycleConvention}, and $B(p,p')$ be the fundamental bidifferential of the second kind on $\Cbar_q$ normalized by $A$. In general, the cycles $A_i, B_i$ may not be geometric. To define the global differentials, we take a smooth toric Calabi-Yau 3-fold $\cX_0$ that is $K$-equivalent to $\cX$ and perform the construction in Section \ref{sec:Modular}. Therefore, we obtain the modular invariant differential $\tB(p,p')$ on $\Cbar_q$.

By an abuse of notation, we use $A_0$, $B_0$ to denote their respective Gauss-Manin parallel transports to the mirror curve $\Cbar_q$ corresponding to the phase $\cX$, and let $B_0(p,p')$ denote denote its analytic continuation. Let
$$
	\bM_\nar = \begin{bmatrix}
		M_{11} & M_{12}\\
		M_{21} & M_{22}
	\end{bmatrix}
$$
be the matrix of the change of cycles, i.e.,
\begin{align*}
	& A = M_{11} A_0 + M_{12} B_0,\\
	& B = M_{21} A_0 + M_{22} B_0.
\end{align*}
Similar to Section \ref{sec:ACofTR}, define the symmetric $\fg\times\fg$ matrix
$$
	\kappa \coloneqq -M^T_{12}(M^T_{11}+\tau^0 M^T_{12})^{-1}.
$$
Then we have
$$
	B(p,p') = B_0(p,p')+ \frac{1}{2\pi\sqrt{-1}} \omega^0(p')^T \kappa \omega^0(p)
$$
and thus
$$
	\tB(p,p') = B(p,p')+ \frac{1}{2\pi\sqrt{-1}} \omega^0(p')^T (\tkappa - \kappa) \omega^0(p).
$$
Let $\omega_i$, $i = 1,\dots,\fg$, be the holomorphic 1-form on $\Cbar_q$ normalized by
$$
	\frac{1}{2\pi\sqrt{-1}} \int_{A_j} \omega_i = \delta_{i,j}
$$
(see Section \ref{sec:SpecialGeometry})
and define
$$
	\omega = \begin{bmatrix}
		\omega_1 \\
		\vdots \\
		\omega_{\fg}
	\end{bmatrix}.
$$
Then
$$
	\omega^0 = N \omega, \qquad N = M_{11}^T+\tau^0 M_{12}^T.
$$
The above relation between $B(p,p')$ and the modular invariant differential $\tB(p,p')$ can be rewritten as
$$
	\tB(p,p') = B(p,p')+ \frac{1}{2\pi\sqrt{-1}} \omega(p')^T N^T (\tkappa - \kappa) N \omega(p).
$$
We introduce the notation
$$
	\eta \coloneqq N^T(\tkappa-\kappa) N.
$$

For $g \in \bZ_{\ge 0}$, $n \in \bZ_{\ge 1}$, let $\omega_{g,n}$ (resp. $\tomega_{g,n}$) denote the topological recursion invariant on $C_q$ defined by $B(p,p')$ (resp. $\tB(p,p')$) and $\chF_g$ (resp. $\tF_g$) denote the free energy. The modular invariance of $\tB(p,p')$ implies that $\tomega_{g,n}$ for $2g-2+n > 0$ and $\tF_g$ for $g \ge 2$ are also modular invariant (cf. \cite[Theorem 6.3]{EO07}). Arguing as in the proof of Theorem \ref{thm:BCTC}, we obtain the following graph sum formula that expresses $\tomega_{g,n}$, for $2g-2+n>0$, in terms of $\omega_{g',n'}$ with $g' \le g$, $n' \le n$ and their derivatives.

\begin{theorem}\label{thm:CompletionGraphSum}
For $g \in \bZ_{\ge 0}$, $n \in \bZ_{\ge 1}$ with $2g-2+n>0$, we have
$$
	\tomega_{g,n} = \sum_{I\sqcup J=\{1,\dots,n\}} \sum_{\vGa\in\bGa_{g,I,J}} \frac{1}{|\Aut(\vGa)|} 
	\prod_{v \in V(\Ga)} \omega_{g(v),I(v)}
	\prod_{e \in E(\Ga)}\frac{(\partial^{v_2(e)}_{t_c})^T \eta \partial^{v_1(e)}_{t_c}}{-2\pi\sqrt{-1}}
	\prod_{j\in J} \frac{\omega(p_j)^T \eta \partial^{v(l_j)}_{t_c}}{2\pi\sqrt{-1}}.
$$
\end{theorem}

Here, any $\omega_{g(v),I(v)}$ with $I(v) = \emptyset$ is understood as the free energy $\chF_{g(v)}$. Moreover, $t_1,\dots,t_\fg$ are the flat coordinates defined by $A_1, \dots, A_\fg$ respectively and $\partial_{t_c}^v$ is the column vector of differential operators
$$
	\partial_{t_c} \coloneqq \begin{bmatrix}
	\partial_{t_1} \\
	\vdots \\
	\partial_{t_\fg}
	\end{bmatrix}
$$
that acts on $\omega_{g(v),I(v)}$. Analogues of Remarks \ref{rem:UnstableVertex}, \ref{rem:LeadingTerm} also apply.

In addition, arguing as in the proof of Theorem \ref{thm:ACofFg}, we obtain the following graph sum formula that expresses $\tF_g$, for $g \ge 2$, in terms of $\chF_g$ and derivatives of $\chF_{g'}$ with $g' < g$. 

\begin{theorem}\label{thm:CompletionGraphSumFg}
For $g \in \bZ_{\ge 2}$, we have
$$	
	\tF_g = \sum_{\vGa \in \bGa_g} \frac{1}{|\Aut(\vGa)|} 
	\prod_{v \in V(\Ga)} \chF_{g(v)}
	\prod_{e \in E(\Ga)}\frac{(\partial^{v_2(e)}_{t_c})^T\eta \partial^{v_1(e)}_{t_c}}{-2\pi\sqrt{-1}}.
$$
\end{theorem}


Analogues of Remarks \ref{rem:UnstableVertexFg}, \ref{rem:LeadingTermFg} also apply.

\subsection{Holomorphic limit}\label{sec:HolLim}

Now we study the limit $\eta \to 0$, under which
$$
	\tB(p,p') \longrightarrow B(p,p'), \qquad 
	\tomega_{g,n} \longrightarrow \omega_{g,n} \text{ for $2g-2+n>0$}, \qquad
	\tF_g \longrightarrow \chF_g \text{ for $g \ge 2$}.
$$
Notice that the limit $\eta \to 0$ is equivalent to $(\tkappa-\kappa)\to 0$. When $\cX$ is smooth, taking $\cX_0 = \cX$ and $\kappa = 0$, the limit is $\Im(\tau^0) \to \infty$, as in \eqref{eqn:X0HolLim}. If $\kappa$ were invertible, which is not the case in general, 
the limit $\eta \to 0$ is equivalent to 
$$
	\Im(\tau^0) \longrightarrow -\frac{\kappa^{-1}}{2\sqrt{-1}}.
$$
In general, since the matrix $\kappa$ is symmetric, there exists an invertible matrix $P$ and a diagonal matrix $D=\diag(\lambda_1,\dots,\lambda_k,0,\dots,0)$ with $\lambda_i\neq 0,i=1,\dots,k$, such that
$$
	\kappa = P^{-1}DP.
$$
Let $\epsilon$ be a small positive number and consider the small perturbation
$$
	D_{\epsilon}=\diag(\lambda_1,\dots,\lambda_k,\epsilon,\dots,\epsilon),\qquad 
	\kappa_{\epsilon} = P^{-1}D_{\epsilon}P.
$$
Then $\kappa_{\epsilon}$ is invertible and
$$
\kappa_{\epsilon}^{-1}=P^{-1}D_{\epsilon}^{-1}P.
$$
Notice that the entries of $\kappa_{\epsilon}^{-1}$ are polynomials in $\epsilon^{-1}$ of degree at most 1. Thus when taking the limit $\epsilon\to 0$, some entries of $-\frac{\kappa_{\epsilon}^{-1}}{2\sqrt{-1}}$ turn to $\infty$ while the limits of other entries exist. Therefore, the limit $\eta \to 0$ is given by letting the corresponding entries of $\Im(\tau^0)$ go to $\infty$ or to the corresponding limits.

\begin{definition}\label{def:HolLim}
\rm{
We call the limit defined above the \emph{holomorphic limit} in the phase of the toric Calabi-Yau 3-orbifold $\cX$ and denote it by $\eta\to 0$.
}
\end{definition}

In this sense, the modular invariant objects $\tB(p,p')$, $\tomega_{g,n}$, $\tF_g$ may be viewed as the anti-holomorphic completions of $B(p,p')$, $\omega_{g,n}$, $\chF_g$ respectively. Theorem \ref{thm:CompletionGraphSum} may be viewed as a graph sum formula for the completion.


In the rest of this subsection, we express $\eta$ in terms of the matrix $\tau = (\tau_{ij})$ defined by
$$
	\tau_{ij} \coloneqq \frac{1}{2\pi\sqrt{-1}} \int_{B_j}\omega_i.
$$
Let
$$
	\bM_\nar^{-1} = \begin{bmatrix}
		M^{11} & M^{12}\\
		M^{21} & M^{22}
	\end{bmatrix}
	= \begin{bmatrix}
		M_{22}^T & -M_{12}^T\\
		-M_{21}^T & M_{11}^T
	\end{bmatrix}.
$$
We have
$$
	N=\left((M^{11})^T + \tau (M^{12})^T \right)^{-1} = \left( M_{22}-\tau M_{12} \right)^{-1},
$$
$$
	\tau^0 = (M^{21} + M^{22}\tau)N^T = (-M_{21}^T+M_{11}^T\tau)N^T.
$$
Therefore, we have
$$
	\kappa = -M^T_{12}(M_{22} - \tau M_{12}),
$$
$$
	\tkappa = \left((-\bar{M}_{21}^T+\bar{M}_{11}^T\bar{\tau} )\bar{N}^T-(-M_{21}^T+M_{11}^T \tau )N^T\right)^{-1}.
$$
This leads to an expression of $\eta=N^T(\tkappa-\kappa) N$ in terms of $\tau$. The holomorphic limit $\eta \to 0$ is given by letting $\Im(\tau^0) = \Im\left((-M_{21}^T+M_{11}^T\tau )N^T\right)$ turn to a certain limit that is also expressible in terms of $\tau$.

\subsection{Application to Crepant Transformation Conjecture}
We apply the results in Sections \ref{sec:completion}, \ref{sec:HolLim} to obtain an alternative formulation of the Crepant Transformation Conjecture, complementing the results in Section \ref{sec:CTC}. Let $\cX_\pm$ be a pair of $K$-equivalent toric Calabi-Yau 3-orbifolds that differ by a single wall-crossing in the secondary fan, as given in Section \ref{sec:Wallcross}. Let $\cX_0$ be a smooth toric Calabi-Yau 3-fold that is $K$-equivalent to $\cX_\pm$. Define the modular invariant objects $\tB(p,p')$, $\tomega_{g,n}$, $\tF_g$ with respect to $\cX_0$ as in Section \ref{sec:completion}, which are globally defined over the locus of B-model moduli space $\cM$ (in Section \ref{sec:BmodelModuli}) where the mirror curve is smooth. Let $\eta^\pm \to 0$ denote the holomorphic limit in the phase $\cX_\pm$, under which
$$
	\tB(p,p') \big|_{\cM_\pm} \longrightarrow B_\pm(p,p'), \qquad 
	\tomega_{g,n} \big|_{\cM_\pm} \longrightarrow \omega^\pm_{g,n} \text{ for $2g-2+n>0$}, \qquad
	\tF_g \big|_{\cM_\pm} \longrightarrow \chF^\pm_g \text{ for $g \ge 2$}.
$$

\begin{theorem}\label{thm:ClosedCTCbyCompletion}
For $g \in \bZ_{\ge 2}$, $F^+_g$ is obtained from $F^-_g$ by taking the anti-holomorphic completion, analytic continuation, and the holomorphic limit $\eta^+ \to 0$, under the closed mirror map and the change of variables \eqref{eqn:qChange}.
\end{theorem}

For the primary potentials, let $g \in \bZ_{\ge 0}$, $n \in \bZ_{\ge 1}$ and take corresponding elements $\alpha_{\pm,1}, \dots, \alpha_{\pm,n} \in H_{\CR}^2(\cX_\pm;\bC)$ with mirror cycles $\gamma_{\pm,1}, \dots, \gamma_{\pm,n} \in L_B^\pm$. For $2g-2+n \ge 0$, we define
$$
	\tP_{g,n}(\gamma_{\pm,1}, \dots, \gamma_{\pm,n})
$$
by the integral of $\tomega_{g,n} \big|_{\cM_\pm}$ and view it as the anti-holomorphic completion of $\chP^\pm_{g,n}(\gamma_{\pm,1}, \dots, \gamma_{\pm,n})$.

\begin{theorem}
For $g \in \bZ_{\ge 0}$, $n \in \bZ_{\ge 1}$ with $2g-2+n \ge 0$, $P^+_{g,n}$ is obtained from $P^-_{g,n}$ by taking the anti-holomorphic completion, analytic continuation, and the holomorphic limit $\eta^+ \to 0$, under the closed mirror map and the change of variables \eqref{eqn:qChange}.
\end{theorem}

For the equivariant descendant potentials, let $g \in \bZ_{\ge 0}$, $n \in \bZ_{\ge 1}$ and take corresponding elements $\cE_{\pm,1}, \dots, \cE_{\pm,n} \in K^+ _{\bT'}(\cX_\pm)$ with mirror cycles $\gamma_{\pm,1}, \dots, \gamma_{\pm,n} \in H_1(\tC_{q_\pm}, \Re(\hx) \gg 0;\bZ)$. For $2g-2+n \ge 0$, we define
$$
	\tZ_{g,n}(\gamma_{\pm,1}, \dots, \gamma_{\pm,n})
$$
by the oscillatory integral of $\tomega_{g,n} \big|_{\cM_\pm}$ along the mirror cycles and view it as the anti-holomorphic completion of $\chZ^\pm_{g,n}(\gamma_{\pm,1}, \dots, \gamma_{\pm,n})$.

\begin{theorem}
For $g \in \bZ_{\ge 0}$, $n \in \bZ_{\ge 1}$ with $2g-2+n \ge 0$, $Z^+_{g,n}$ is obtained from $Z^-_{g,n}$ by taking the anti-holomorphic completion, analytic continuation, and the holomorphic limit $\eta^+ \to 0$, under the closed mirror map and the change of variables \eqref{eqn:qChange}.
\end{theorem}

For the open potentials, let $g \in \bZ_{\ge 0}$, $n \in \bZ_{\ge 1}$ and take corresponding open phases $\bfeta_{\pm,1}, \dots, \bfeta_{\pm,n} \in J_{\Sigma(\cX_\pm)}^\varphi$. For $2g-2+n \ge 0$, we define
$$
	\tF_{g,n}(\hX_{\pm,1}, \dots, \hX_{\pm,n})
$$
from $\tomega_{g,n} \big|_{\cM_\pm}$ in the same way as in Section \ref{sec:BmodelFgn} and view it as the anti-holomorphic completion of $\chF^\pm_{g,n}(\hX_{\pm,1}, \dots, \hX_{\pm,n})$.

\begin{theorem}\label{thm:OpenCTCbyCompletion}
For $g \in \bZ_{\ge 0}$, $n \in \bZ_{\ge 1}$ with $2g-2+n \ge 0$, $F^+_{g,n}$ is obtained from $F^-_{g,n}$ by taking the anti-holomorphic completion, analytic continuation, and the holomorphic limit $\eta^+ \to 0$, under the open-closed mirror map and the change of variables \eqref{eqn:qChange}, \eqref{eqn:hXchange}.
\end{theorem}

\subsection{Extended holomorphic anomaly equations}\label{sec:HAEResults}
We continue the setup of Section \ref{sec:completion}. As studied in \cite{EOM07}, the modular invariant, non-holomorphic $\tomega_{g,n}$ and $\tF_g$ satisfy the holomorphic anomaly equations. 
We first set up the following geometric framework in order to state the equations.

Let $\cM_0$ be defined as in Section 
\ref{sec:universalMzero}.
In this subsection, we view $M:=\cM_0$ as a complex manifold of dimension $\fp$.
Following \cite{Griffiths-Harris}, 
we define sheaves 
$\cO_M$, $\Omega_M^p$,
$C_M^\infty$, 
$\cA_M^p$, and 
$\cA_M^{p,q}$ on $M$ by
\begin{eqnarray*}
\cO_M(U)&=& \text{holomorphic functions on $U$,}\\
\Omega^p_M(U) &=& \text{holomorphic $p$-forms
on $U$,}\\
C^\infty_M(U)&=& \text{$C^\infty$ $\bC$-valued functions on $U$,}\\
\cA^p_M(U)&=& \text{$C^\infty$ $\bC$-valued $p$-forms on $U$,}\\
\cA^{p,q}_M(U) &=& \text{$C^\infty$ forms of type $(p,q)$ on $U$.}
\end{eqnarray*}
Then
$$
\tF_g\in \Gamma\big(M,C^\infty_M\big), 
\quad \tomega_{g,n} \in \Gamma\big(M, C^\infty_M\otimes_{\cO_M} \cV^{\otimes n}_{6g-4+2n}\big),
$$
where $\cV^{\otimes n}_k$ is defined in Section \ref{sec:B-model-D-modules}.

For any $n\in \bZ_{\geq 0}$, the connection 
$$
D: \cV^{\otimes n}_\infty \lra \Omega^1_M \otimes_{\cO_M}\cV^{\otimes n}_\infty
$$
on the sheaf $\cV^{\otimes n}_\infty$ of
$\cO_M$-modules extends to a connection
$$
D: C^\infty_M\otimes_{\cO_M} \cV_\infty^{\otimes n}
\lra \cA_M^1\otimes_{\cO_M}\cV_\infty^{\otimes n}
$$
on the sheaf $C^\infty_M\otimes_{\cO_M}\cV^{\otimes n}_\infty$
of $C^\infty_M$-modules by 
$$
D(fs) = df\otimes s + fDs
\qquad f\in C^\infty_M, \  s\in \cV^{\otimes n}_\infty.
$$
Then 
$$
D( C^\infty_M\otimes_{\cO_M}\cV^{\otimes n}_k)
\subset \cA^1_M \otimes_{\cO_M}\cV^{\otimes n}_{k+2}. $$
We may write 
$$
D=D'+D''
$$
where $D'$ and $D''$ are
the $(1,0)$-part and the $(0,1)$-part of $D$, respectively:
$$
D': C^\infty_M\otimes_{\cO_M} \cV_\infty^{\otimes n}
\lra \cA^{1,0}_M\otimes_{\cO_M}\cV_\infty^{\otimes n},\quad
D'': C^\infty_M\otimes_{\cO_M} \cV_\infty^{\otimes n}
\lra \cA^{0,1}_M\otimes_{\cO_M}\cV_\infty^{\otimes n}.
$$

Let $T^{\bC}_M=T^{1,0}M\oplus T^{0,1}M$ be the complexified tangent bundle of $M$. 
Recall that the Hodge bundle
$\bE_M$ is a rank-$\fg$ holomorphic vector bundle over
$M$ whose fiber over $q\in M$ is $\bE_q= H^0(\Cbar_q, \Omega_{\Cbar_q})$.  

Consider the cycles $\tA_i$, $\tB_i$. For $i = \fg+1, \dots, \fp$, let $\tA_i= A_{0,i}$, $\tB_i= B_{0,i}$ be chosen as in Section \ref{sec:CycleConvention} and Section \ref{sec:completion} (and parallel transported to the phase $\cX$). For $i = 1, \dots, \fp$, 
define local holomorphic coordinates
$$
	\tilde{t}_i = \frac{1}{2\pi\sqrt{-1}}\int_{\tA_i}\Phi.
$$
Then $T^{1,0}M$ contains a rank-$\fg$ subbundle $T^c_M$ which is isomorphic to $\bE_M$. For each $q\in M$, we have the following
$\bC$-linear isomorphism:
$$
(T^c_M)_q \lra \bE_q, \quad
\frac{\partial}{\partial \tilde{t}_i} \longmapsto 
\omega_i=\frac{\partial \Phi}{\partial \tilde{t}_i},
\quad i=1,\ldots, \fg. 
$$
Taking the dual of the injective
vector bundle map 
$\bE_M\cong T_M^c\lra T^{1,0}M$, we obtain a surjective vector bundle map
\begin{equation}\label{eqn:Hodge-dual}
(T^{1,0}M)^\vee \lra \bE_M^\vee.
\end{equation}

Given a $C^\infty$ complex vector bundle $E$ over $M$, let
$A^p(E)$ and $A^{p,q}(E)$ denote
the spaces of $E$-valued $p$-forms and $(p,q)$-forms, respectively. Then we have
$$
D': A^0(V_k^{\otimes n}) \lra A^{1,0}(V_{k+2}^{\otimes n}) =
A^0((T^{1,0}M)^\vee\otimes V_{k+2}^{\otimes n})
$$
The map \eqref{eqn:Hodge-dual} induces
$$
P_c: A^0((T^{1,0}M)^\vee\otimes V_{k+2}^{\otimes n})
\lra A^0\left(\bE_M^\vee \otimes V_{k+2}^{\otimes n}\right).
$$
Define
$$
D'_c:= P_c\circ D':
A^0(V_k)\lra A^0(\bE_M^\vee\otimes V_{k+2}^{\otimes n}).  
$$
For $i=1,\ldots, \fp$, let
$$
e_i =\frac{\partial}{\partial \tilde{t}_i},\quad
e^i = d\tilde{t}_i, \quad
\partial_i s=D_{e_i}s
\quad (s\in \cV_k^{\otimes n}). 
$$
Then for any $s\in A^0(V_k^{\otimes n})$, 
$$
D' s = \sum_{i=1}^{\fp}
\partial_i s \otimes e^i
\in A^{1,0}(V_{k+2}^{\otimes n}), \quad
D'_c s = \sum_{i=1}^{\fg}
\partial_i s \otimes e^i \in A^0(\bE^\vee_M \otimes V_{k+2}^{\otimes n}). 
$$


The \emph{Hodge metric} $g$ is a (non-flat) Hermitian metric on $\bE_M$ defined as follows. Given 
$$
a, b\in \bE_q=H^0(\Cbar_q, \Omega_{\Cbar_q}), 
$$
define
$$
\langle a,b\rangle_q:=
\frac{\sqrt{-1}}{2\pi}\int_{\Cbar_q} a\wedge \bar{b}.
$$
Let $\{a_i, b_i\}_{i=1}^{\fg}$ be an integral basis
of $H^1(\Cbar_q;\bZ)$ characterized by 
$$
\int_{\tA_i}a_j =\delta_{i,j} =\int_{\tB_i}b_j, 
\quad \int_{\tA_i} b_j = 0 = \int_{\tB_i}a_j
$$
where $i,j=1\ldots, \fg$. Then for $i=1,\ldots,\fg$, 
$$
\omega_i = 2\pi\sqrt{-1} \left(a_i + \sum_{k=1}^{\fg}\tau^0_{ik}b_k \right).
$$ 
Let
$$
g_{i\bar{j}}:= 
\langle e_i, e_j \rangle
= \langle \omega_i, \omega_j\rangle
= 2\pi \sqrt{-1} \sum_{k,\ell=1}^{\fg}\int_{\Cbar_q}(a_i +\tau^0_{ik}b_k)
\wedge(a_j+\bar{\tau}^0_{jl} b_l) 
= 2\pi\sqrt{-1}( \bar{\tau}^0_{ij}-\tau^0_{ij}) 
$$
Then $g=(g_{i\bar{j}}) = 2\pi\sqrt{-1}(\bar{\tau}^0-\tau^0)$ and we have 
$$
g^{-1} =
\frac{1}{2\pi\sqrt{-1}}\tilde{\kappa}. 
$$

Let $\nabla$ be the Chern connection on the Hermitian vector bundle 
$(T^c_M\cong \bE_M, g)$, and let
$$
\nabla_i = \nabla_{e_i},\quad
i=1,\ldots, \fp.
$$
For any 
$i\in \{1,\ldots, \fp\}$ and 
$j, \ell\in \{1,\ldots, \fg\}$, 
$$
\nabla_i e_j 
=\sum_{\ell=1}^{\fg}\Gamma_{ij}^{\ell}e_\ell. 
$$
where
$$
\Gamma_{ij}^\ell = 
{\sum_{k=1}^{\fg}g^{\ell \bar{m}}\frac{\partial g_{\bar{m}j}}{\partial \tilde{t}_i}.}
$$
This induces a connection on the dual holomorphic vector bundle
$(T^c_M)^\vee\cong\bE_M^\vee$. More explicitly, 
$$
(\nabla_{e_i} e^\ell)(e_j)  = e_i (e^\ell(e_j)) - e^\ell(\nabla_{e_i}e_j)
= e_i (\delta_{i,j}) -\Gamma_{ij}^\ell = -\Gamma_{ij}^\ell.  
$$
So 
$$
\nabla_i e^\ell = \nabla_{e_i}e^\ell = - \sum_{j=1}^{\fg}\Gamma_{ij}^\ell e^j,
$$
$$
\nabla e^\ell =-\sum_{i=1}^{\fp}\sum_{j=1}^{\fg}\Gamma_{ij}^\ell e^j. 
$$
The connection 
$\nabla$ on $\bE^\vee_M$ and the connection $D$ on $V_\infty$ induces a connection 
$$
D: A^0( ( \bE_M^\vee)^{\otimes s} 
\otimes V_\infty^{\otimes n})
\lra A^1( (\bE_M^\vee)^{\otimes s} 
\otimes V_\infty^{\otimes n})
$$
for any $s, n\in \bZ_{\geq 0}$.
More explicitly, on an open set $U\subset M$, an element
$\phi \in A^0((\bE_M^\vee)^{\otimes s}\otimes V_k^{\otimes n})$ is of the form 
$$
\phi = \sum_{j_1,\ldots, j_s=1}^{\fg} e^{j_1}\otimes 
\cdots \otimes e^{j_s} \otimes \phi_{j_1 \cdots j_s}
$$
where $(e^1,\ldots, e^{\fg})$
is a holomorphic frame of 
$\bE_M^\vee|_U\cong (T_M^c)^\vee|_U$, and $\phi_{j_1\cdots j_s} \in \Gamma\left(U, C^\infty_M\otimes_{\cO_M} \cV_k^{\otimes n}\right)$
are $C^\infty$ sections of 
$V_k^{\otimes n}|_U$. 
Then
\[
D\phi = \sum_{i=1}^{\fp}
\sum_{j_1,\ldots, j_s=1}^{\fg}
\left( d\tilde{t}_i \otimes e^{j_1}\otimes \cdots \otimes e^{j_s}
\otimes D_i \phi_{j_1\cdots j_s}
+ d\bar{\tilde{t}}_i \otimes e^{j_1}\otimes \cdots \otimes e^{j_s} \otimes D_{\bar{i}}
\phi_{j_1 \cdots j_s}\right)
\]
where 
$$
D_i \phi_{j_1\cdots j_s}
=\partial_i \phi_{j_1\cdots j_s} 
-\sum_{\beta=1}^s \Gamma^\ell_{i \, j_\beta}\phi_{j_1\cdots j_{\beta-1}\, \ell \, j_{\beta+1}\cdots j_s}
$$ 
and
$$
D_{\bar{i}} \phi_{j_1\cdots j_s}
=\partial_{\bar{i}} \phi_{j_1 \cdots j_s}
= \frac{\partial}{\partial \bar{\tilde{t}}_i}\left(\phi_{j_1\cdots j_s}\right).
$$

If $s\in A^0(V_k^{\otimes n})$ then 
$$
D_c's =\sum_{j=1}^{\fg} e^j\otimes \partial_j s \in A^0((T_M^c)^\vee\otimes V_{k+2}^{\otimes n})
$$
and for any $i\in \{1,\ldots, \fp\}$
$$
D_i D'_c s = \sum_{j=1}^{\fg}
e^j\otimes D_i D_j s 
$$
where
$$
D_i D_j s
=\partial_i \partial_j s 
-\sum_{j=1}^{\fg} \Gamma_{ij}^\ell \partial_j s \in A^0(V^{\otimes n}_{k+4}). 
$$
Let
$$
D'_cD'_cs =\sum_{i,j=1}^{\fg}
e^i\otimes e^j \otimes D_iD_j s 
\in A^0\left( (T^c_M)^\vee\otimes (T^c_M)^\vee \otimes V_{k+2}^{\otimes n}\right).
$$

Define
$$
C := \sum_{k=1}^{\fp}
\sum_{i,j=1}^{\fg}
C^{ij}_{\bar{k}}
d \bar{\tilde{t_k}}
\otimes e_i \otimes e_j 
\in A^{0,1}(T^c_M\otimes T^c_M).
$$
where  
\begin{equation}\label{eqn:Cijk}
	C^{ij}_{\bar{k}} = - 
\sum_{m,n=1}^{\fg} g^{i\bar{m}}\frac{\partial^3 \bar{\tF}_0}{\partial\bar{\tilde{t}}_{m}\partial\bar{\tilde{t}}_{n}\partial\bar{\tilde{t}}_{k}} g^{j\bar{n}}.
\end{equation}

\begin{remark}
When $\fg=1$, denoting $\epsilon=\tilde{t}_1$,
we have $g^{1\bar{1}} = \frac{1}{2\pi\sqrt{-1}}\tilde{\kappa}$, so 
the right hand side of \eqref{eqn:Cijk}
specializes to 
$$
-\,\frac{1}{(2\mathrm{i}\pi)^2 }
\kappa \frac{\partial^3\bar{F}^{(0)}}{\partial \bar{\epsilon}^3}\kappa
$$
in \cite[Equation (4.9)]{EOM07}. 
\end{remark}
Using the natural pairing
between $T^c_M$ and $(T^c_M)^\vee$, we obtain
$$
C\diamond
\bigg(D'_c D'_c \tilde{\omega}_{g-1,n}(p_1,\ldots, p_n)
+\sum'_{\substack{g_1+g_2=g\\ I\cup J=\{1,\ldots, n\}}} D'_c \tilde{\omega}_{g_1,|I|}(p_I)
\otimes D'_c\tilde{\omega}_{g_2, |J|}(p_J)\bigg)
\in A^{0,1}(V_{6g-4+2n}^{\otimes n}).
$$
In the rest of the paper, we use Einstein summation convention. 
The following holomorphic anomaly equation follows from the computation of \cite{EOM07}:
\begin{equation}\label{eqn:HAE}
	\partial_{\bar{k}}\tomega_{g,n}(p_1,\dots,p_n)=\frac{1}{2}C^{ij}_{\bar{k}}\left(D_iD_j\tomega_{g-1,n}+\sum^{'}_{\substack{g_1+g_2=g \\ I\sqcup J=\{1,\dots,n\}}}D_i\tomega_{g_1,|I|}(p_I)D_j\tomega_{g_2,|J|}(p_J)\right)
\end{equation}
where $g,n \in \bZ_{\ge 0}$ with $2g-2+n > 0$ and the sum $\sum^{'}$ excludes the cases $(g_1,|I|)=(0,0),(g_2,|J|)=(0,0)$.
In our notation, \eqref{eqn:HAE}
can be rewritten as
\begin{equation} \label{eqn:HAE-coordinate-free}
D''\tilde{\omega}_{g,n}(p_1,\ldots,p_n)
=\frac{1}{2} C\diamond
\bigg(D'_c D'_c \tilde{\omega}_{g-1,n}
+\sum'_{\substack{g_1+g_2=g\\ I\cup J=\{1,\ldots, n\}}} D'_c \tilde{\omega}_{g_1,|I|}(p_I)
\otimes D'_c\tilde{\omega}_{g_2, |J|}(p_J)\bigg)
\end{equation}


In particular, in the case $n=0$, Equation \eqref{eqn:HAE} becomes the following the holomorphic anomaly equations for the free energies.

\begin{theorem}[\cite{EOM07}]\label{thm:ClosedHAE}
For $g \in \bZ_{\ge 2}$, we have
$$
	\partial_{\bar{k}}\tF_g=\frac{1}{2}C^{ij}_{\bar{k}}\left(D_iD_j\tF_{g-1}+\sum_{\substack{g_1+g_2=g\\ g_1,g_2\geq 1}}D_i\tF_{g_1}D_j\tF_{g_2}\right).
$$
\end{theorem}



We now use \eqref{eqn:HAE} to study the cases of the primary, descendant, and open potentials. Let $U$ be a simply-connected open subset of $M$. Let $\cR$ be the flat vector bundle over $M$ whose fiber over $q\in M$ is $R_1(C_q;\bC)$. Let $g \in \bZ_{\ge 0}$, $n \in \bZ_{\ge 1}$ with $2g-2+n \ge 0$. Let $\gamma_1,\dots,\gamma_n \in\Gamma(U,\cR|_{U})$ be flat sections of $\cR|_U$ and
$$
	\tP_{g,n}(\gamma_1, \dots, \gamma_n) \in  \Gamma(U,C^\infty_M)
$$
be the primary potential, where the definition is extended to the case $(g,n) = (0,2)$. By taking integration on the two sides of \eqref{eqn:HAE}, we obtain the following holomorphic anomaly equations with primary insertions.

\begin{theorem}\label{thm:PrimaryEHAE}
We have
\begin{equation}\label{eqn:HAE-B}
	\partial_{\bar{k}}\tP_{g,n}(\gamma) = \frac{1}{2}C^{ij}_{\bar{k}}\left(D_iD_j\tP_{g-1,n}(\gamma) + \sum^{'}_{\substack{g_1+g_2=g\\I\sqcup J=\{1,\dots,n\}}} D_i\tP_{g_1,|I|}(\gamma_I) D_j\tP_{g_2,|J|}(\gamma_J)\right)
\end{equation}
where $\gamma = (\gamma_1, \dots, \gamma_n)$, $\gamma_I = (\gamma_i: i \in I)$, and $\gamma_J = (\gamma_j: j \in J)$.
\end{theorem}

Here, the derivatives of $\tP_{0,1}$ may be defined in a way similar to \eqref{eqn:P01Derivative}. In particular, when $(\gamma_1,\dots,\gamma_n)=(\tB_{i_1},\dots,\tB_{i_n})$ for $i_1, \dots, i_n \in \{1, \dots, \fp\}$, we can use special geometry to rewrite \eqref{eqn:HAE-B} as
$$
	\partial_{\bar{k}}\frac{\partial^n \tF_g}{\partial_{\tilde{t}_{i_1}}\dots\partial_{\tilde{t}_{i_n}}}=\frac{1}{2}C^{ij}_{\bar{k}}\left( D_iD_j\frac{\partial^n \tF_{g-1}}{\partial_{\tilde{t}_{i_1}}\dots\partial_{\tilde{t}_{i_n}}}+\sum^{'}_{\substack{g_1+g_2=g\\I\sqcup J=\{1,\dots,n\}}}D_i\frac{\partial^{|I|} \tF_{g_1}}{\partial_{\tilde{t}_{I}}}D_j\frac{\partial^{|J|} \tF_{g_2}}{\partial_{\tilde{t}_{J}}}\right)
$$
where $\partial_{\tilde{t}_{I}}\coloneqq \prod_{k\in I}\partial_{\tilde{t}_{i_k}}$ and similarly for $\partial_{\tilde{t}_{J}}$. 

Now consider the case of descendant potentials. Let $\cT_{\bZ}$ be the bundle of lattices over $M$ whose fiber over $q\in M$ is $H_1(\tC_q, \Re(\hx) \gg 0;\bZ)$. Let $g \in \bZ_{\ge 0}$, $n \in \bZ_{\ge 1}$ with $2g-2+n \ge 0$. Let $\gamma_1,\dots,\gamma_n\in\Gamma(U,\cT_{\bZ}|_{U})$ and
$$
	\tZ_{g,n}(\gamma_1, \dots, \gamma_n) \in  \Gamma(U,C^\infty_M)\formal{\tfrac{u_1}{z}, \tfrac{u_2}{z}}
$$
be the equivariant descendant potential. By taking integration on the two sides of \eqref{eqn:HAE}, we obtain the following holomorphic anomaly equations with equivariant descendant insertions.

\begin{theorem}\label{thm:DescendantEHAE}
We have
$$
	\partial_{\bar{k}}\tZ_{g,n}(\gamma) = \frac{1}{2}C^{ij}_{\bar{k}}\left(D_iD_j\tZ_{g-1,n}(\gamma) + \sum^{'}_{\substack{g_1+g_2=g\\ I\sqcup J=\{1,\dots,n\}}} D_i\tZ_{g_1,|I|}(\gamma_I) D_j\tZ_{g_2,|J|}(\gamma_J)\right)
$$
where $\gamma = (\gamma_1, \dots, \gamma_n)$, $\gamma_I = (\gamma_i: i \in I)$, and $\gamma_J = (\gamma_j: j \in J)$.
\end{theorem}

Finally, consider the case of open potentials. Let $g \in \bZ_{\ge 0}$, $n \in \bZ_{\ge 1}$ with $2g-2+n \ge 0$. Let $\vec\bfeta=(\bfeta_1,\dots,\bfeta_n)\in J_{\Sigma(\cX)}^n $ be a vector of open phases and $\hX_1, \dots, \hX_n$ be the corresponding B-model open moduli parameters. Let 
$$
	\tF_{g,n}(\hX_1, \dots, \hX_n)
$$
be defined from $\tomega_{g,n}$ on $C_q$ in the same way as in Section \ref{sec:BmodelFgn}. Recall the punctured disk or annulus $A_i$ in the $\hX_i$-plane, and let $\cU_{\vec\bfeta}$ denote the trivial family over $U \subset \cM_0$ whose fiber is $\prod_{i=1}^n A_i$. Then we have $\tF_{g,n}(\hX_1, \dots, \hX_n) \in \Gamma(\cU_{\vec\bfeta},C^\infty_{\cU_{\vec\bfeta}})$. 
Then \eqref{eqn:HAE} implies the following extended holomorphic anomaly equations for the open potentials.

\begin{theorem}\label{thm:OpenEHAE}
We have
$$	
	\partial_{\bar{k}}\tF_{g,n}(\hX)=\frac{1}{2}C^{ij}_{\bar{k}}\left(D_iD_j\tF_{g-1,n}(\hX)+\sum^{'}_{\substack{g_1+g_2=g\\I\sqcup J=\{1,\dots,n\}}}D_i\tF_{g_1,|I|}(\hX_I)D_j\tF_{g_2,|J|}(\hX_J)\right).
$$
where $\hX = (\hX_1, \dots, \hX_n)$, $\hX_I = (\hX_i: i \in I)$, and $\hX_J = (\hX_j: j \in J)$.
\end{theorem}





\color{black}
\printbibliography

@article{CCT20,
  title={Effective categorical enumerative invariants {I}: {S}tring vertices},
  author={C\v{a}ld\v{a}raru, Andrei and Costello, Kevin and Tu, Junwu},
  archiveprefix = {arXiv},
  eprint = {2009.06673},
  year={2020}
}

@book {Griffiths-Harris,
    AUTHOR = {Griffiths, Phillip and Harris, Joseph},
     TITLE = {Principles of algebraic geometry},
    SERIES = {Wiley Classics Library},
      NOTE = {Reprint of the 1978 original},
 PUBLISHER = {John Wiley \& Sons, Inc., New York},
      YEAR = {1994},
     PAGES = {xiv+813},
      ISBN = {0-471-05059-8},
   MRCLASS = {14-01},
  MRNUMBER = {1288523},
       DOI = {10.1002/9781118032527},
       URL = {https://doi.org/10.1002/9781118032527},
}

@article{CT24,
  title={Effective categorical enumerative invariants},
  author={C\v{a}ld\v{a}raru, Andrei and Tu, Junwu},
  archiveprefix = {arXiv},
  eprint = {2404.01499},
  year={2024}
}

@article {Costello09,
    AUTHOR = {Costello, Kevin},
     TITLE = {The partition function of a topological field theory},
   JOURNAL = {J. Topol.},
  FJOURNAL = {Journal of Topology},
    VOLUME = {2},
      YEAR = {2009},
    NUMBER = {4},
     PAGES = {779--822},
      ISSN = {1753-8416,1753-8424},
   MRCLASS = {57R56 (14J32 18D10 18G55 53D45)},
  MRNUMBER = {2574744},
MRREVIEWER = {Domenico\ Fiorenza},
       DOI = {10.1112/jtopol/jtp030},
       URL = {https://doi.org/10.1112/jtopol/jtp030},
}

@article{ST26,
  title={B-model categorical enumerative invariants and holomorphic anomaly equations},
  author={Shen, Yefeng and Tu, Junwu},
  archiveprefix = {arXiv},
  eprint = {2606.07960},
  year={2026}
}

@article {BCY12,
    AUTHOR = {Bryan, Jim and Cadman, Charles and Young, Ben},
     TITLE = {The orbifold topological vertex},
   JOURNAL = {Adv. Math.},
  FJOURNAL = {Advances in Mathematics},
    VOLUME = {229},
      YEAR = {2012},
    NUMBER = {1},
     PAGES = {531--595},
      ISSN = {0001-8708,1090-2082},
   MRCLASS = {14N35 (14D23 14J32)},
  MRNUMBER = {2854183},
       DOI = {10.1016/j.aim.2011.09.008},
       URL = {https://doi.org/10.1016/j.aim.2011.09.008},
}

@article {CCLT14,
    AUTHOR = {Chan, Kwokwai and Cho, Cheol-Hyun and Lau, Siu-Cheong and
              Tseng, Hsian-Hua},
     TITLE = {Lagrangian {F}loer superpotentials and crepant resolutions for
              toric orbifolds},
   JOURNAL = {Comm. Math. Phys.},
  FJOURNAL = {Communications in Mathematical Physics},
    VOLUME = {328},
      YEAR = {2014},
    NUMBER = {1},
     PAGES = {83--130},
      ISSN = {0010-3616,1432-0916},
   MRCLASS = {53D20 (14M25)},
  MRNUMBER = {3196981},
       DOI = {10.1007/s00220-014-1948-6},
       URL = {https://doi.org/10.1007/s00220-014-1948-6},
}

@article {KZ15,
    AUTHOR = {Ke, Hua-Zhong and Zhou, Jian},
     TITLE = {Gauged linear sigma model for disc invariants},
   JOURNAL = {Lett. Math. Phys.},
  FJOURNAL = {Letters in Mathematical Physics},
    VOLUME = {105},
      YEAR = {2015},
    NUMBER = {1},
     PAGES = {63--88},
      ISSN = {0377-9017,1573-0530},
   MRCLASS = {14N35 (14J33)},
  MRNUMBER = {3294433},
MRREVIEWER = {Amin\ Gholampour},
       DOI = {10.1007/s11005-014-0730-1},
       URL = {https://doi.org/10.1007/s11005-014-0730-1},
}

@article {CR12,
    AUTHOR = {Cavalieri, Renzo and Ross, Dustin},
     TITLE = {Open {G}romov-{W}itten theory and the crepant resolution
              conjecture},
   JOURNAL = {Michigan Math. J.},
  FJOURNAL = {Michigan Mathematical Journal},
    VOLUME = {61},
      YEAR = {2012},
    NUMBER = {4},
     PAGES = {807--837},
      ISSN = {0026-2285,1945-2365},
   MRCLASS = {14N35 (53D45)},
  MRNUMBER = {3049291},
MRREVIEWER = {Jian\ Xun\ Hu},
       DOI = {10.1307/mmj/1353098514},
       URL = {https://doi.org/10.1307/mmj/1353098514},
}

@article {BC18,
    AUTHOR = {Brini, Andrea and Cavalieri, Renzo},
     TITLE = {Crepant resolutions and open strings {II}},
   JOURNAL = {\'Epijournal G\'eom. Alg\'ebrique},
  FJOURNAL = {\'Epijournal de G\'eom\'etrie Alg\'ebrique. EPIGA},
    VOLUME = {2},
      YEAR = {2018},
     PAGES = {Art. 4, 30},
      ISSN = {2491-6765},
   MRCLASS = {14N35 (53D45)},
  MRNUMBER = {3828058},
MRREVIEWER = {Ritwik\ Mukherjee},
       DOI = {10.46298/epiga.2018.volume2.3879},
       URL = {https://doi.org/10.46298/epiga.2018.volume2.3879},
}

@article{GYY25,
  title={Quantum cohomology of variations of {GIT} quotients and flips},
  author={Gu, Zhaoxing and Yu, Song and Yu, Tony Yue},
  archiveprefix = {arXiv},
  eprint = {2508.15770},
  year={2025}
}

@article{Iritani23,
	author = {Iritani, Hiroshi},
%	journal = {arXiv preprint arXiv:2307.13555, to appear in Kyoto J. Math.},
	title = {Quantum cohomology of blowups},
	archiveprefix = {arXiv},
    eprint = {2307.13555},
	year = {2023}}

@article {AS18,
    AUTHOR = {Acosta, Pedro and Shoemaker, Mark},
     TITLE = {Quantum cohomology of toric blowups and {L}andau-{G}inzburg
              correspondences},
   JOURNAL = {Algebr. Geom.},
  FJOURNAL = {Algebraic Geometry},
    VOLUME = {5},
      YEAR = {2018},
    NUMBER = {2},
     PAGES = {239--263},
      ISSN = {2313-1691,2214-2584},
   MRCLASS = {14N35 (14E05)},
  MRNUMBER = {3769893},
MRREVIEWER = {Howard\ Nuer},
       DOI = {10.14231/AG-2018-008},
       URL = {https://doi.org/10.14231/AG-2018-008},
}

@incollection {LLW21,
    AUTHOR = {Lee, Yuan-Pin and Lin, Hui-Wen and Wang, Chin-Lung},
     TITLE = {Quantum flips {I}: {L}ocal model},
 BOOKTITLE = {Integrability, quantization, and geometry {II}. {Q}uantum
              theories and algebraic geometry},
    SERIES = {Proc. Sympos. Pure Math.},
    VOLUME = {103.2},
     PAGES = {303--352},
 PUBLISHER = {Amer. Math. Soc., Providence, RI},
      YEAR = {2021},
      ISBN = {978-1-4704-5592-7},
   MRCLASS = {14N35},
  MRNUMBER = {4285702},
MRREVIEWER = {William\ Liu},
       DOI = {10.1090/pspum/103.2/01861},
       URL = {https://doi.org/10.1090/pspum/103.2/01861},
}

@article {LLQW16c,
    AUTHOR = {Lee, Yuan-Pin and Lin, Hui-Wen and Qu, Feng and Wang,
              Chin-Lung},
     TITLE = {Invariance of quantum rings under ordinary flops {III}: {A}
              quantum splitting principle},
   JOURNAL = {Camb. J. Math.},
  FJOURNAL = {Cambridge Journal of Mathematics},
    VOLUME = {4},
      YEAR = {2016},
    NUMBER = {3},
     PAGES = {333--401},
      ISSN = {2168-0930,2168-0949},
   MRCLASS = {14E05 (14N35 53D45 81R10)},
  MRNUMBER = {3550285},
MRREVIEWER = {Xiaobin\ Li},
       DOI = {10.4310/CJM.2016.v4.n3.a2},
       URL = {https://doi.org/10.4310/CJM.2016.v4.n3.a2},
}

@article {LLW16b,
    AUTHOR = {Lee, Yuan-Pin and Lin, Hui-Wen and Wang, Chin-Lung},
     TITLE = {Invariance of quantum rings under ordinary flops {II}: {A}
              quantum {L}eray-{H}irsch theorem},
   JOURNAL = {Algebr. Geom.},
  FJOURNAL = {Algebraic Geometry},
    VOLUME = {3},
      YEAR = {2016},
    NUMBER = {5},
     PAGES = {615--653},
      ISSN = {2313-1691,2214-2584},
   MRCLASS = {14N35 (14E30)},
  MRNUMBER = {3568339},
MRREVIEWER = {Amin\ Gholampour},
       DOI = {10.14231/AG-2016-027},
       URL = {https://doi.org/10.14231/AG-2016-027},
}

@article {LLW16a,
    AUTHOR = {Lee, Yuan-Pin and Lin, Hui-Wen and Wang, Chin-Lung},
     TITLE = {Invariance of quantum rings under ordinary flops {I}:
              {Q}uantum corrections and reduction to local models},
   JOURNAL = {Algebr. Geom.},
  FJOURNAL = {Algebraic Geometry},
    VOLUME = {3},
      YEAR = {2016},
    NUMBER = {5},
     PAGES = {578--614},
      ISSN = {2313-1691,2214-2584},
   MRCLASS = {14N35 (14E30)},
  MRNUMBER = {3568338},
MRREVIEWER = {Xiaobin\ Li},
       DOI = {10.14231/AG-2016-026},
       URL = {https://doi.org/10.14231/AG-2016-026},
}

@article {LLW10,
    AUTHOR = {Lee, Yuan-Pin and Lin, Hui-Wen and Wang, Chin-Lung},
     TITLE = {Flops, motives, and invariance of quantum rings},
   JOURNAL = {Ann. of Math. (2)},
  FJOURNAL = {Annals of Mathematics. Second Series},
    VOLUME = {172},
      YEAR = {2010},
    NUMBER = {1},
     PAGES = {243--290},
      ISSN = {0003-486X,1939-8980},
   MRCLASS = {14N35 (14C15 14E30)},
  MRNUMBER = {2680420},
MRREVIEWER = {Paul\ A.\ Hacking},
       DOI = {10.4007/annals.2010.172.243},
       URL = {https://doi.org/10.4007/annals.2010.172.243},
}

@article {ILLW12,
    AUTHOR = {Iwao, Y. and Lee, Y.-P. and Lin, H.-W. and Wang, C.-L.},
     TITLE = {Invariance of {G}romov-{W}itten theory under a simple flop},
   JOURNAL = {J. Reine Angew. Math.},
  FJOURNAL = {Journal f\"ur die Reine und Angewandte Mathematik. [Crelle's
              Journal]},
    VOLUME = {663},
      YEAR = {2012},
     PAGES = {67--90},
      ISSN = {0075-4102,1435-5345},
   MRCLASS = {14N35},
  MRNUMBER = {2889709},
MRREVIEWER = {Amin\ Gholampour},
       DOI = {10.1515/CRELLE.2011.097},
       URL = {https://doi.org/10.1515/CRELLE.2011.097},
}

@article {GW24,
    AUTHOR = {Gonz\'alez, Eduardo and Woodward, Chris T.},
     TITLE = {A wall-crossing formula for {G}romov-{W}itten invariants under
              variation of git quotient},
   JOURNAL = {Math. Ann.},
  FJOURNAL = {Mathematische Annalen},
    VOLUME = {388},
      YEAR = {2024},
    NUMBER = {4},
     PAGES = {4135--4199},
      ISSN = {0025-5831,1432-1807},
   MRCLASS = {14N35 (14A20 14L24 81S10)},
  MRNUMBER = {4721789},
MRREVIEWER = {Mihai\ Halic},
       DOI = {10.1007/s00208-023-02622-w},
       URL = {https://doi.org/10.1007/s00208-023-02622-w},
}

@article {CCIT09,
    AUTHOR = {Coates, Tom and Corti, Alessio and Iritani, Hiroshi and Tseng,
              Hsian-Hua},
     TITLE = {Computing genus-zero twisted {G}romov-{W}itten invariants},
   JOURNAL = {Duke Math. J.},
  FJOURNAL = {Duke Mathematical Journal},
    VOLUME = {147},
      YEAR = {2009},
    NUMBER = {3},
     PAGES = {377--438},
      ISSN = {0012-7094,1547-7398},
   MRCLASS = {14N35 (53D45 57R18)},
  MRNUMBER = {2510741},
MRREVIEWER = {Yunfeng\ Jiang},
       DOI = {10.1215/00127094-2009-015},
       URL = {https://doi.org/10.1215/00127094-2009-015},
}

@article {Coates09,
    AUTHOR = {Coates, Tom},
     TITLE = {On the crepant resolution conjecture in the local case},
   JOURNAL = {Comm. Math. Phys.},
  FJOURNAL = {Communications in Mathematical Physics},
    VOLUME = {287},
      YEAR = {2009},
    NUMBER = {3},
     PAGES = {1071--1108},
      ISSN = {0010-3616,1432-0916},
   MRCLASS = {14N35 (14E15 14J33)},
  MRNUMBER = {2486673},
MRREVIEWER = {Fabio\ Perroni},
       DOI = {10.1007/s00220-008-0715-y},
       URL = {https://doi.org/10.1007/s00220-008-0715-y},
}

@article {BG09b,
    AUTHOR = {Bryan, Jim and Gholampour, Amin},
     TITLE = {The quantum {M}c{K}ay correspondence for polyhedral
              singularities},
   JOURNAL = {Invent. Math.},
  FJOURNAL = {Inventiones Mathematicae},
    VOLUME = {178},
      YEAR = {2009},
    NUMBER = {3},
     PAGES = {655--681},
      ISSN = {0020-9910,1432-1297},
   MRCLASS = {14E16 (14B05 14N35)},
  MRNUMBER = {2551767},
       DOI = {10.1007/s00222-009-0212-8},
       URL = {https://doi.org/10.1007/s00222-009-0212-8},
}

@article {BG09a,
    AUTHOR = {Bryan, Jim and Gholampour, Amin},
     TITLE = {Hurwitz-{H}odge integrals, the {$E_6$} and {$D_4$} root
              systems, and the crepant resolution conjecture},
   JOURNAL = {Adv. Math.},
  FJOURNAL = {Advances in Mathematics},
    VOLUME = {221},
      YEAR = {2009},
    NUMBER = {4},
     PAGES = {1047--1068},
      ISSN = {0001-8708,1090-2082},
   MRCLASS = {14H10 (14D20 14E15 14N35)},
  MRNUMBER = {2518631},
MRREVIEWER = {Hsian-Hua\ Tseng},
       DOI = {10.1016/j.aim.2009.02.004},
       URL = {https://doi.org/10.1016/j.aim.2009.02.004},
}

@article {KL18,
    AUTHOR = {Kim, Bumsig and Lho, Hyenho},
     TITLE = {Mirror theorem for elliptic quasimap invariants},
   JOURNAL = {Geom. Topol.},
  FJOURNAL = {Geometry \& Topology},
    VOLUME = {22},
      YEAR = {2018},
    NUMBER = {3},
     PAGES = {1459--1481},
      ISSN = {1465-3060,1364-0380},
   MRCLASS = {14N35 (14D23)},
  MRNUMBER = {3780438},
MRREVIEWER = {Amin\ Gholampour},
       DOI = {10.2140/gt.2018.22.1459},
       URL = {https://doi.org/10.2140/gt.2018.22.1459},
}

@article {HKR08,
    AUTHOR = {Haghighat, Babak and Klemm, Albrecht and Rauch, Marco},
     TITLE = {Integrability of the holomorphic anomaly equations},
   JOURNAL = {J. High Energy Phys.},
  FJOURNAL = {Journal of High Energy Physics. A SISSA Journal},
      YEAR = {2008},
    NUMBER = {10},
     PAGES = {097, 37},
      ISSN = {1126-6708,1029-8479},
   MRCLASS = {81T50 (81T30 81T45)},
  MRNUMBER = {2452948},
       DOI = {10.1088/1126-6708/2008/10/097},
       URL = {https://doi.org/10.1088/1126-6708/2008/10/097},
}

@article {RZZ23,
    AUTHOR = {Ruan, Yongbin and Zhang, Yingchun and Zhou, Jie},
     TITLE = {Genus two {S}iegel quasi-modular forms and {G}romov-{W}itten
              theory of toric {C}alabi-{Y}au threefolds},
   JOURNAL = {Comm. Math. Phys.},
  FJOURNAL = {Communications in Mathematical Physics},
    VOLUME = {398},
      YEAR = {2023},
    NUMBER = {2},
     PAGES = {757--796},
      ISSN = {0010-3616,1432-0916},
   MRCLASS = {14N35 (11F46)},
  MRNUMBER = {4553981},
MRREVIEWER = {Amin\ Gholampour},
       DOI = {10.1007/s00220-022-04534-3},
       URL = {https://doi.org/10.1007/s00220-022-04534-3},
}

@article {FRZZ19,
    AUTHOR = {Fang, Bohan and Ruan, Yongbin and Zhang, Yingchun and Zhou,
              Jie},
     TITLE = {Open {G}romov-{W}itten theory of {$K_{\Bbb P^2}$}, {$K_{\Bbb
              P^1\times\Bbb P^1}$}, {$K_{W\Bbb P[1,1,2]}$}, {$K_{\Bbb F_1}$}
              and {J}acobi forms},
   JOURNAL = {Comm. Math. Phys.},
  FJOURNAL = {Communications in Mathematical Physics},
    VOLUME = {369},
      YEAR = {2019},
    NUMBER = {2},
     PAGES = {675--719},
      ISSN = {0010-3616,1432-0916},
   MRCLASS = {14N35 (11F03)},
  MRNUMBER = {3962006},
MRREVIEWER = {Cheng-Yong\ Du},
       DOI = {10.1007/s00220-019-03440-5},
       URL = {https://doi.org/10.1007/s00220-019-03440-5},
}

@article {Iritani20,
    AUTHOR = {Iritani, Hiroshi},
     TITLE = {Global mirrors and discrepant transformations for toric
              {D}eligne-{M}umford stacks},
   JOURNAL = {SIGMA Symmetry Integrability Geom. Methods Appl.},
  FJOURNAL = {SIGMA. Symmetry, Integrability and Geometry. Methods and
              Applications},
    VOLUME = {16},
      YEAR = {2020},
     PAGES = {Paper No. 032, 111},
      ISSN = {1815-0659},
   MRCLASS = {14N35 (14J33 53D45)},
  MRNUMBER = {4089512},
MRREVIEWER = {William\ Liu},
       DOI = {10.3842/SIGMA.2020.032},
       URL = {https://doi.org/10.3842/SIGMA.2020.032},
}

@article{Lei24b,
	author = {Lei, Patrick},
	archiveprefix = {arXiv},
	eprint = {2412.06527},
	title = {Higher-genus {G}romov-{W}itten theory of one-parameter {C}alabi-{Y}au threefolds {II}: {F}eynman rule and anomaly equations},
	year = {2024}
}

@article{Lei24a,
	author = {Lei, Patrick},
	archiveprefix = {arXiv},
	eprint = {2409.11659},
	title = {Higher-genus {G}romov-{W}itten theory of one-parameter {C}alabi-{Y}au threefolds {I}: {P}olynomiality},
	year = {2024}
}

@article {LP19-formal,
    AUTHOR = {Lho, Hyenho and Pandharipande, Rahul},
     TITLE = {Holomorphic anomaly equations for the formal quintic},
   JOURNAL = {Peking Math. J.},
  FJOURNAL = {Peking Mathematical Journal},
    VOLUME = {2},
      YEAR = {2019},
    NUMBER = {1},
     PAGES = {1--40},
      ISSN = {2096-6075,2524-7182},
   MRCLASS = {14N35},
  MRNUMBER = {4059998},
MRREVIEWER = {Siu-Cheong\ Lau},
       DOI = {10.1007/s42543-018-0008-0},
       URL = {https://doi.org/10.1007/s42543-018-0008-0},
}

@article{GJR18,
	author = {Guo, Shuai and Janda, Felix and Ruan, Yongbin},
	archiveprefix = {arXiv},
	eprint = {1812.11908},
	title = {Structure of higher genus {G}romov-{W}itten invariants of quintic 3-folds},
	year = {2018}
}

@article {CGL21,
    AUTHOR = {Chang, Huai-Liang and Guo, Shuai and Li, Jun},
     TITLE = {Polynomial structure of {G}romov-{W}itten potential of quintic
              {$3$}-folds},
   JOURNAL = {Ann. of Math. (2)},
  FJOURNAL = {Annals of Mathematics. Second Series},
    VOLUME = {194},
      YEAR = {2021},
    NUMBER = {3},
     PAGES = {585--645},
      ISSN = {0003-486X,1939-8980},
   MRCLASS = {14N35 (14D21 14J33)},
  MRNUMBER = {4334973},
MRREVIEWER = {William\ Liu},
       DOI = {10.4007/annals.2021.194.3.1},
       URL = {https://doi.org/10.4007/annals.2021.194.3.1},
}

@article {CGL26,
    AUTHOR = {Chang, Huai-Liang and Guo, Shuai and Li, Jun},
     TITLE = {B{COV} {F}eynman rule of the quintic threefold},
   JOURNAL = {Duke Math. J.},
  FJOURNAL = {Duke Mathematical Journal},
    VOLUME = {175},
      YEAR = {2026},
    NUMBER = {4},
     PAGES = {607--675},
      ISSN = {0012-7094,1547-7398},
   MRCLASS = {14N35 (53)},
  MRNUMBER = {5053584},
       DOI = {10.1215/00127094-2025-0038},
       URL = {https://doi.org/10.1215/00127094-2025-0038},
}

@incollection {HKQ09,
    AUTHOR = {Huang, M.-x. and Klemm, A. and Quackenbush, S.},
     TITLE = {Topological string theory on compact {C}alabi-{Y}au:
              modularity and boundary conditions},
 BOOKTITLE = {Homological mirror symmetry},
    SERIES = {Lecture Notes in Phys.},
    VOLUME = {757},
     PAGES = {45--102},
 PUBLISHER = {Springer, Berlin},
      YEAR = {2009},
      ISBN = {978-3-540-86374-8},
   MRCLASS = {81T45 (11F23 14J33 32Q25)},
  MRNUMBER = {2596635},
MRREVIEWER = {Yukiko\ Konishi},
}

@article {HK07,
    AUTHOR = {Huang, Min-xin and Klemm, Albrecht},
     TITLE = {Holomorphic anomaly in gauge theories and matrix models},
   JOURNAL = {J. High Energy Phys.},
  FJOURNAL = {Journal of High Energy Physics. A SISSA Journal},
      YEAR = {2007},
    NUMBER = {9},
     PAGES = {054, 33},
      ISSN = {1126-6708,1029-8479},
   MRCLASS = {81T50 (81T45 81T60)},
  MRNUMBER = {2342377},
MRREVIEWER = {Johannes\ Walcher},
       DOI = {10.1088/1126-6708/2007/09/054},
       URL = {https://doi.org/10.1088/1126-6708/2007/09/054},
}

@article {ASYZ14,
    AUTHOR = {Alim, Murad and Scheidegger, Emanuel and Yau, Shing-Tung and
              Zhou, Jie},
     TITLE = {Special polynomial rings, quasi modular forms and duality of
              topological strings},
   JOURNAL = {Adv. Theor. Math. Phys.},
  FJOURNAL = {Advances in Theoretical and Mathematical Physics},
    VOLUME = {18},
      YEAR = {2014},
    NUMBER = {2},
     PAGES = {401--467},
      ISSN = {1095-0761,1095-0753},
   MRCLASS = {81T30 (81R10 81T13)},
  MRNUMBER = {3273318},
MRREVIEWER = {Hsian-Hua\ Tseng},
       DOI = {10.4310/atmp.2014.v18.n2.a4},
       URL = {https://doi.org/10.4310/atmp.2014.v18.n2.a4},
}

@article {KM07,
    AUTHOR = {Konishi, Yukiko and Minabe, Satoshi},
     TITLE = {On solutions to {W}alcher's extended holomorphic anomaly
              equation},
   JOURNAL = {Commun. Number Theory Phys.},
  FJOURNAL = {Communications in Number Theory and Physics},
    VOLUME = {1},
      YEAR = {2007},
    NUMBER = {3},
     PAGES = {579--603},
      ISSN = {1931-4523,1931-4531},
   MRCLASS = {81T50 (32Q25 81T30 81T45)},
  MRNUMBER = {2385247},
MRREVIEWER = {Marcel\ L.\ Vonk},
       DOI = {10.4310/CNTP.2007.v1.n3.a5},
       URL = {https://doi.org/10.4310/CNTP.2007.v1.n3.a5},
}

@article {COY07,
    AUTHOR = {Cook, Paul L. H. and Ooguri, Hirosi and Yang, Jie},
     TITLE = {Comments on the holomorphic anomaly in open topological string
              theory},
   JOURNAL = {Phys. Lett. B},
  FJOURNAL = {Physics Letters. B. Particle Physics, Nuclear Physics and
              Cosmology},
    VOLUME = {653},
      YEAR = {2007},
    NUMBER = {2-4},
     PAGES = {335--337},
      ISSN = {0370-2693,1873-2445},
   MRCLASS = {81T45 (81T30)},
  MRNUMBER = {2405119},
       DOI = {10.1016/j.physletb.2007.08.006},
       URL = {https://doi.org/10.1016/j.physletb.2007.08.006},
}

@article {AL07,
    AUTHOR = {Alim, Murad and L\"ange, Jean Dominique},
     TITLE = {Polynomial structure of the (open) topological string
              partition function},
   JOURNAL = {J. High Energy Phys.},
  FJOURNAL = {Journal of High Energy Physics. A SISSA Journal},
      YEAR = {2007},
    NUMBER = {10},
     PAGES = {045, 13},
      ISSN = {1126-6708,1029-8479},
   MRCLASS = {81T45 (14J32 14N35 81T30 81T50)},
  MRNUMBER = {2357933},
MRREVIEWER = {Yukiko\ Konishi},
       DOI = {10.1088/1126-6708/2007/10/045},
       URL = {https://doi.org/10.1088/1126-6708/2007/10/045},
}

@article {Walcher09,
    AUTHOR = {Walcher, Johannes},
     TITLE = {Extended holomorphic anomaly and loop amplitudes in open
              topological string},
   JOURNAL = {Nuclear Phys. B},
  FJOURNAL = {Nuclear Physics. B. Theoretical, Phenomenological, and
              Experimental High Energy Physics. Quantum Field Theory and
              Statistical Systems},
    VOLUME = {817},
      YEAR = {2009},
    NUMBER = {3},
     PAGES = {167--207},
      ISSN = {0550-3213,1873-1562},
   MRCLASS = {14J33 (14J32 14N35 81T45 81T50)},
  MRNUMBER = {2522663},
MRREVIEWER = {Jake\ Philip\ Solomon},
       DOI = {10.1016/j.nuclphysb.2009.02.006},
       URL = {https://doi.org/10.1016/j.nuclphysb.2009.02.006},
}

@article{Kawamata02,
	author = {Kawamata, Yujiro},
	fjournal = {Journal of Differential Geometry},
	issn = {0022-040X},
	journal = {J. Differential Geom.},
	mrclass = {14F05 (14E05 14E30 18E30)},
	mrnumber = {1949787},
	mrreviewer = {Ana Jerem\'{\i}as L\'{o}pez},
	number = {1},
	pages = {147--171},
	title = {{$D$}-equivalence and {$K$}-equivalence},
	url = {http://projecteuclid.org/euclid.jdg/1090351323},
	volume = {61},
	year = {2002}}

@article {BH06b,
    AUTHOR = {Borisov, Lev A. and Horja, R. Paul},
     TITLE = {Mellin-{B}arnes integrals as {F}ourier-{M}ukai transforms},
   JOURNAL = {Adv. Math.},
  FJOURNAL = {Advances in Mathematics},
    VOLUME = {207},
      YEAR = {2006},
    NUMBER = {2},
     PAGES = {876--927},
      ISSN = {0001-8708,1090-2082},
   MRCLASS = {14J32 (14C15 14C35 14M25 19E08 33C70)},
  MRNUMBER = {2271990},
MRREVIEWER = {Justin\ Sawon},
       DOI = {10.1016/j.aim.2006.01.011},
       URL = {https://doi.org/10.1016/j.aim.2006.01.011},
}

@article {Shoemaker21,
    AUTHOR = {Shoemaker, Mark},
     TITLE = {Narrow quantum {$D$}-modules and quantum {S}erre duality},
   JOURNAL = {Ann. Inst. Fourier (Grenoble)},
  FJOURNAL = {Universit\'e{} de Grenoble. Annales de l'Institut Fourier},
    VOLUME = {71},
      YEAR = {2021},
    NUMBER = {3},
     PAGES = {1135--1183},
      ISSN = {0373-0956,1777-5310},
   MRCLASS = {14N35 (14F10 53D45)},
  MRNUMBER = {4398222},
MRREVIEWER = {Hsian-Hua\ Tseng},
       DOI = {10.5802/aif.3419},
       URL = {https://doi.org/10.5802/aif.3419},
}

@article {LPS16,
    AUTHOR = {Lee, Yuan-Pin and Priddis, Nathan and Shoemaker, Mark},
     TITLE = {A proof of the {L}andau-{G}inzburg/{C}alabi-{Y}au
              correspondence via the crepant transformation conjecture},
   JOURNAL = {Ann. Sci. \'Ec. Norm. Sup\'er. (4)},
  FJOURNAL = {Annales Scientifiques de l'\'Ecole Normale Sup\'erieure.
              Quatri\`eme S\'erie},
    VOLUME = {49},
      YEAR = {2016},
    NUMBER = {6},
     PAGES = {1403--1443},
      ISSN = {0012-9593,1873-2151},
   MRCLASS = {14N35 (14J33 53D45)},
  MRNUMBER = {3592361},
MRREVIEWER = {Felix\ Janda},
       DOI = {10.24033/asens.2312},
       URL = {https://doi.org/10.24033/asens.2312},
}

@article{Wang98,
	author = {Wang, Chin-Lung},
	fjournal = {Journal of Differential Geometry},
	issn = {0022-040X},
	journal = {J. Differential Geom.},
	mrclass = {14E05 (14E30 14F42 14G99)},
	mrnumber = {1678489},
	mrreviewer = {Alessio Corti},
	number = {1},
	pages = {129--146},
	title = {On the topology of birational minimal models},
	url = {http://projecteuclid.org/euclid.jdg/1214510049},
	volume = {50},
	year = {1998}}

@article {FJR18,
    AUTHOR = {Fan, Huijun and Jarvis, Tyler J. and Ruan, Yongbin},
     TITLE = {A mathematical theory of the gauged linear sigma model},
   JOURNAL = {Geom. Topol.},
  FJOURNAL = {Geometry \& Topology},
    VOLUME = {22},
      YEAR = {2018},
    NUMBER = {1},
     PAGES = {235--303},
      ISSN = {1465-3060,1364-0380},
   MRCLASS = {14N35 (14D23 14J32 14L24 53D45 81T40 81T60)},
  MRNUMBER = {3720344},
MRREVIEWER = {Hsian-Hua\ Tseng},
       DOI = {10.2140/gt.2018.22.235},
       URL = {https://doi.org/10.2140/gt.2018.22.235},
}

@article{DH98,
	AUTHOR = {Dolgachev, Igor V. and Hu, Yi},
     TITLE = {Variation of geometric invariant theory quotients},
      NOTE = {With an appendix by Nicolas Ressayre},
   JOURNAL = {Inst. Hautes \'Etudes Sci. Publ. Math.},
  FJOURNAL = {Institut des Hautes \'Etudes Scientifiques. Publications
              Math\'ematiques},
    NUMBER = {87},
      YEAR = {1998},
     PAGES = {5--56},
      ISSN = {0073-8301,1618-1913},
   MRCLASS = {14L24},
  MRNUMBER = {1659282},
MRREVIEWER = {P.\ E.\ Newstead},
       URL = {http://www.numdam.org/item?id=PMIHES_1998__87__5_0},
}

@article{Thaddeus96,
	AUTHOR = {Thaddeus, Michael},
     TITLE = {Geometric invariant theory and flips},
   JOURNAL = {J. Amer. Math. Soc.},
  FJOURNAL = {Journal of the American Mathematical Society},
    VOLUME = {9},
      YEAR = {1996},
    NUMBER = {3},
     PAGES = {691--723},
      ISSN = {0894-0347,1088-6834},
   MRCLASS = {14D25 (14L30)},
  MRNUMBER = {1333296},
MRREVIEWER = {I.\ Dolgachev},
       DOI = {10.1090/S0894-0347-96-00204-4},
       URL = {https://doi.org/10.1090/S0894-0347-96-00204-4},
}

@article{CI21,
	author = {Coates, Tom and Iritani, Hiroshi},
	doi = {10.1215/21562261-2021-0010},
	fjournal = {Kyoto Journal of Mathematics},
	issn = {2156-2261},
	journal = {Kyoto J. Math.},
	mrclass = {14N35 (53D45 53D50)},
	mrnumber = {4301054},
	mrreviewer = {Hsian-Hua Tseng},
	number = {3},
	pages = {543--706},
	title = {Gromov-{W}itten invariants of local {$\Bbb P^2$} and modular forms},
	url = {https://doi.org/10.1215/21562261-2021-0010},
	volume = {61},
	year = {2021}}

@article{KM10,
	author = {Konishi, Yukiko and Minabe, Satoshi},
	fjournal = {Advances in Theoretical and Mathematical Physics},
	issn = {1095-0761},
	journal = {Adv. Theor. Math. Phys.},
	mrclass = {14J33 (14C30 32G20)},
	mrnumber = {2821394},
	mrreviewer = {Christian Schnell},
	number = {4},
	pages = {1089--1145},
	title = {Local {B}-model and mixed {H}odge structure},
	volume = {14},
	year = {2010}}

@incollection{Stienstra98,
	author = {Stienstra, Jan},
	booktitle = {Integrable systems and algebraic geometry ({K}obe/{K}yoto, 1997)},
	mrclass = {14D05 (14J32 14M25 14N35 33C20)},
	mrnumber = {1672077},
	mrreviewer = {Bruce Hunt},
	pages = {412--452},
	publisher = {World Sci. Publ., River Edge, NJ},
	title = {Resonant hypergeometric systems and mirror symmetry},
	year = {1998}}

@article{KKP08,
	author = {Katzarkov, Ludmil and Kontsevich, Maxim and Pantev, Tony},
	journal = {Proc. Symp. Pure Math.},
	pages = {87--174},
	title = {{Hodge theoretic aspects of mirror symmetry}},
	volume = {78},
	year = {2008}}

@article{Fang20,
	author = {Fang, Bohan},
	issn = {1088-6850},
	journal = {Transactions of the American Mathematical Society},
	labelalpha = {Fang},
	month = mar,
	number = {6},
	pages = {3829--3851},
	publisher = {American Mathematical Society (AMS)},
	title = {Central charges of T-dual branes for toric varieties},
	volume = {373},
	year = {2020}}

@article{FLZ17,
	author = {Fang, Bohan and Liu, Chiu-Chu Melissa and Zong, Zhengyu},
	fjournal = {Geometry \& Topology},
	issn = {1465-3060},
	journal = {Geom. Topol.},
	mrclass = {14N35 (14J33)},
	mrnumber = {3654104},
	mrreviewer = {Howard Nuer},
	number = {4},
	pages = {2049--2092},
	title = {The {E}ynard-{O}rantin recursion and equivariant mirror symmetry for the projective line},
	volume = {21},
	year = {2017}}

@article{flz2020remodeling,
	author = {Fang, Bohan and Liu, Chiu-Chu Melissa and Zong, Zhengyu},
	fjournal = {Journal of the American Mathematical Society},
	issn = {0894-0347},
	journal = {J. Amer. Math. Soc.},
	mrclass = {14N35 (14J33)},
	mrnumber = {4066474},
	number = {1},
	pages = {135--222},
	title = {On the remodeling conjecture for toric {C}alabi-{Y}au 3-orbifolds},
	volume = {33},
	year = {2020}}

@article{flz2020affine,
	author = {Fang, Bohan and Liu, Chiu-Chu Melissa and Zong, Zhengyu},
	fjournal = {Algebraic Geometry},
	issn = {2313-1691},
	journal = {Algebr. Geom.},
	mrclass = {14N35 (14J33)},
	mrnumber = {4061327},
	number = {2},
	pages = {192--239},
	title = {All-genus open-closed mirror symmetry for affine toric {C}alabi-{Y}au 3-orbifolds},
	volume = {7},
	year = {2020}}

@article{BH15,
	author = {Lev A. Borisov and R. Paul Horja},
	issn = {0001-8708},
	journal = {Adv. Math.},
	pages = {153-187},
	title = {Applications of homological mirror symmetry to hypergeometric systems: Duality conjectures},
	volume = {271},
	year = {2015}}

@incollection{Hosono06,
	author = {Hosono, Shinobu},
	booktitle = {Mirror symmetry. {V}},
	mrclass = {14J32 (14D05 14D07 32Q25 33C20)},
	mrnumber = {2282969},
	mrreviewer = {Michele Rossi},
	pages = {405--439},
	publisher = {Amer. Math. Soc., Providence, RI},
	series = {AMS/IP Stud. Adv. Math.},
	title = {Central charges, symplectic forms, and hypergeometric series in local mirror symmetry},
	volume = {38},
	year = {2006}}

@article{Iritani09,
	author = {Iritani, Hiroshi},
	fjournal = {Advances in Mathematics},
	issn = {0001-8708},
	journal = {Adv. Math.},
	mrclass = {53D37 (14J33 14N35 53D45)},
	mrnumber = {2553377},
	mrreviewer = {Hsian-Hua Tseng},
	number = {3},
	pages = {1016--1079},
	title = {An integral structure in quantum cohomology and mirror symmetry for toric orbifolds},
	volume = {222},
	year = {2009}}

@article{GJR17,
	author = {Shuai Guo and Felix Janda and Yongbin Ruan},
	archiveprefix = {arXiv},
	eprint = {1709.07392},
	title = {A mirror theorem for genus two {G}romov-{W}itten invariants of quintic threefolds},
	year = {2017}
}

@article{Eynard11,
	archiveprefix = {arXiv},
	author = {B. Eynard},
	date-modified = {2025-04-17 17:27:18 +0800},
	eprint = {1104.0176},
	% primaryclass = {math-ph},
	title = {Intersection numbers of spectral curves},
	year = {2011},
	bdsk-url-1 = {https://arxiv.org/abs/1104.0176}}

@article{Li11,
	author = {Li, Si},
	archiveprefix = {arXiv},
	eprint = {1112.4063},
	title = {{BCOV} theory on the elliptic curve and higher genus mirror symmetry},
	year = {2011}
}

@article{CL12,
	author = {Costello, Kevin J. and Li, Si},
	archiveprefix = {arXiv},
	eprint = {1201.4501},
	title = {Quantum {BCOV} theory on {C}alabi-{Y}au manifolds and the higher genus {B}-model},
	year = {2012}}

@phdthesis{Zong15,
	author = {Zong, Zhengyu},
	school = {Columbia University},	
	title = {Equivariant {G}romov-{W}itten theory of {GKM} orbifolds},
	year = {2015}
}

@article{Zinger09,
	author = {Zinger, Aleksey},
	fjournal = {Journal of the American Mathematical Society},
	issn = {0894-0347},
	journal = {J. Amer. Math. Soc.},
	mrclass = {14N35 (14J32 14J33 33C90 53D45)},
	mrnumber = {2505298},
	mrreviewer = {Hsian-Hua Tseng},
	number = {3},
	pages = {691--737},
	title = {The reduced genus 1 {G}romov-{W}itten invariants of {C}alabi-{Y}au hypersurfaces},
	volume = {22},
	year = {2009}}

@article{Zhu15,
	author = {Zhu, Shengmao},
	fjournal = {Mathematical Research Letters},
	issn = {1073-2780},
	journal = {Math. Res. Lett.},
	mrclass = {81T20 (14H81)},
	mrnumber = {3342249},
	number = {2},
	pages = {633--643},
	title = {On a proof of the {B}ouchard-{S}ulkowski conjecture},
	volume = {22},
	year = {2015}}

@article{YY04,
	author = {Yamaguchi, Satoshi and Yau, Shing-Tung},
	fjournal = {Journal of High Energy Physics. A SISSA Journal},
	issn = {1126-6708},
	journal = {J. High Energy Phys.},
	mrclass = {14N35 (14J32 14J81 81T45)},
	mrnumber = {2095047},
	mrreviewer = {Yukiko Konishi},
	number = {7},
	pages = {047, 20},
	title = {Topological string partition functions as polynomials},
	year = {2004}}

@article{Teleman12,
	author = {Teleman, Constantin},
	fjournal = {Inventiones Mathematicae},
	issn = {0020-9910},
	journal = {Invent. Math.},
	mrclass = {57R56 (18D10 53D45)},
	mrnumber = {2917177},
	mrreviewer = {Julia Bergner},
	number = {3},
	pages = {525--588},
	title = {The structure of 2{D} semi-simple field theories},
	volume = {188},
	year = {2012}}

@incollection{Ruan06,
	author = {Ruan, Yongbin},
	booktitle = {Gromov-{W}itten theory of spin curves and orbifolds},
	mrclass = {14N35 (14C05)},
	mrnumber = {2234886},
	mrreviewer = {Gianni Ciolli},
	pages = {117--126},
	publisher = {Amer. Math. Soc., Providence, RI},
	series = {Contemp. Math.},
	title = {The cohomology ring of crepant resolutions of orbifolds},
	volume = {403},
	year = {2006}}

@incollection{Ruan02,
	author = {Ruan, Yongbin},
	booktitle = {Symposium in {H}onor of {C}. {H}. {C}lemens ({S}alt {L}ake {C}ity, {UT}, 2000)},
	mrclass = {32S45 (14N35 19M05 32J81 81T30)},
	mrnumber = {1941583},
	mrreviewer = {Anatoly Libgober},
	pages = {187--233},
	publisher = {Amer. Math. Soc., Providence, RI},
	series = {Contemp. Math.},
	title = {Stringy geometry and topology of orbifolds},
	volume = {312},
	year = {2002}}

@article{Ross15,
	author = {Ross, Dustin},
	fjournal = {Communications in Mathematical Physics},
	issn = {0010-3616},
	journal = {Comm. Math. Phys.},
	mrclass = {53D45 (14N35)},
	mrnumber = {3397033},
	mrreviewer = {Sergiy Koshkin},
	number = {2},
	pages = {851--864},
	title = {On the {G}romov-{W}itten/{D}onaldson-{T}homas correspondence and {R}uan's conjecture for {C}alabi-{Y}au 3-orbifolds},
	volume = {340},
	year = {2015}}

@article{RZ15,
	author = {Ross, Dustin and Zong, Zhengyu},
	fjournal = {Advances in Mathematics},
	issn = {0001-8708},
	journal = {Adv. Math.},
	mrclass = {14N35},
	mrnumber = {3406532},
	mrreviewer = {Babak Haghighat},
	pages = {1448--1486},
	title = {Cyclic {H}odge integrals and loop {S}chur functions},
	volume = {285},
	year = {2015}}

@article{RZ13,
	author = {Ross, Dustin and Zong, Zhengyu},
	fjournal = {Geometry \& Topology},
	issn = {1465-3060},
	journal = {Geom. Topol.},
	mrclass = {14N35 (05E05 53D45)},
	mrnumber = {3190303},
	mrreviewer = {Jian Xun Hu},
	number = {5},
	pages = {2935--2976},
	title = {The gerby {G}opakumar-{M}ari\~{n}o-{V}afa formula},
	volume = {17},
	year = {2013}}

@article {MOOP11,
    AUTHOR = {Maulik, D. and Oblomkov, A. and Okounkov, A. and
              Pandharipande, R.},
     TITLE = {Gromov-{W}itten/{D}onaldson-{T}homas correspondence for toric
              3-folds},
   JOURNAL = {Invent. Math.},
  FJOURNAL = {Inventiones Mathematicae},
    VOLUME = {186},
      YEAR = {2011},
    NUMBER = {2},
     PAGES = {435--479},
      ISSN = {0020-9910,1432-1297},
   MRCLASS = {14N35 (14M25)},
  MRNUMBER = {2845622},
MRREVIEWER = {Hsian-Hua\ Tseng},
       DOI = {10.1007/s00222-011-0322-y},
       URL = {https://doi.org/10.1007/s00222-011-0322-y},
}

@article{MNOP06b,
	author = {Maulik, D. and Nekrasov, N. and Okounkov, A. and Pandharipande, R.},
	fjournal = {Compositio Mathematica},
	issn = {0010-437X},
	journal = {Compos. Math.},
	mrclass = {14N35 (14C05)},
	mrnumber = {2264665},
	mrreviewer = {Hsian-Hua Tseng},
	number = {5},
	pages = {1286--1304},
	title = {Gromov-{W}itten theory and {D}onaldson-{T}homas theory. {II}},
	volume = {142},
	year = {2006}}

@article{MNOP06,
	author = {Maulik, D. and Nekrasov, N. and Okounkov, A. and Pandharipande, R.},
	fjournal = {Compositio Mathematica},
	issn = {0010-437X},
	journal = {Compos. Math.},
	mrclass = {14N35 (14J32)},
	mrnumber = {2264664},
	mrreviewer = {Hsian-Hua Tseng},
	number = {5},
	pages = {1263--1285},
	title = {Gromov-{W}itten theory and {D}onaldson-{T}homas theory. {I}},
	volume = {142},
	year = {2006}}

@article{Marino08,
	author = {Mari\~{n}o, Marcos},
	fjournal = {Journal of High Energy Physics. A SISSA Journal},
	issn = {1126-6708},
	journal = {J. High Energy Phys.},
	mrclass = {81T45 (14N35 81T30)},
	mrnumber = {2391060},
	mrreviewer = {Vincent Bouchard},
	number = {3},
	pages = {060, 34},
	title = {Open string amplitudes and large order behavior in topological string theory},
	year = {2008}}

@incollection{LLY99,
	author = {Lian, Bong H. and Liu, Kefeng and Yau, Shing-Tung},
	fjournal = {Asian Journal of Mathematics},
	issn = {1093-6106},
	journal = {Asian J. Math.},
	mrclass = {14N10 (14D20 14J32)},
	mrnumber = {1701925},
	mrreviewer = {Andreas Gathmann},
	note = {Sir Michael Atiyah: a great mathematician of the twentieth century},
	number = {1},
	pages = {109--146},
	title = {Mirror principle. {II}},
	volume = {3},
	year = {1999}}

@article{LLY97,
	author = {Lian, Bong H. and Liu, Kefeng and Yau, Shing-Tung},
	fjournal = {Asian Journal of Mathematics},
	issn = {1093-6106},
	journal = {Asian J. Math.},
	mrclass = {14N10 (14D20 14J32)},
	mrnumber = {1621573},
	mrreviewer = {Andreas Gathmann},
	number = {4},
	pages = {729--763},
	title = {Mirror principle. {I}},
	volume = {1},
	year = {1997}}

@incollection {Givental04,
    AUTHOR = {Givental, Alexander B.},
     TITLE = {Symplectic geometry of {F}robenius structures},
 BOOKTITLE = {Frobenius manifolds},
    SERIES = {Aspects Math.},
    VOLUME = {E36},
     PAGES = {91--112},
 PUBLISHER = {Friedr. Vieweg, Wiesbaden},
      YEAR = {2004},
      ISBN = {3-528-03206-5},
   MRCLASS = {53D45 (14N35)},
  MRNUMBER = {2115767},
MRREVIEWER = {Ian\ A. B. Strachan},
}

@incollection{Givental01b,
	author = {Givental, Alexander B.},
	fjournal = {Moscow Mathematical Journal},
	issn = {1609-3321},
	journal = {Mosc. Math. J.},
	mrclass = {53D45 (14N35)},
	mrnumber = {1901075},
	mrreviewer = {Domenico Fiorenza},
	note = {Dedicated to the memory of I. G. Petrovskii on the occasion of his 100th anniversary},
	number = {4},
	pages = {551--568, 645},
	title = {Gromov-{W}itten invariants and quantization of quadratic {H}amiltonians},
	volume = {1},
	year = {2001}}

@article{Givental01,
	author = {Givental, Alexander B.},
	fjournal = {International Mathematics Research Notices},
	issn = {1073-7928},
	journal = {Internat. Math. Res. Notices},
	mrclass = {53D45 (14N35)},
	mrnumber = {1866444},
	mrreviewer = {Gilberto Bini},
	number = {23},
	pages = {1265--1286},
	title = {Semisimple {F}robenius structures at higher genus},
	year = {2001}}

@book{Fay73,
	author = {Fay, John D.},
	mrclass = {30A48 (14H15)},
	mrnumber = {335789},
	mrreviewer = {H. M. Farkas},
	pages = {iv+137},
	publisher = {Springer-Verlag, Berlin-New York},
	series = {Lecture Notes in Mathematics, Vol. 352},
	title = {Theta functions on {R}iemann surfaces},
	year = {1973}}

@article {Fay77,
    AUTHOR = {Fay, John D.},
     TITLE = {Fourier coefficients of the resolvent for a {F}uchsian group},
   JOURNAL = {J. Reine Angew. Math.},
  FJOURNAL = {Journal f\"ur die Reine und Angewandte Mathematik. [Crelle's
              Journal]},
    VOLUME = {293/294},
      YEAR = {1977},
     PAGES = {143--203},
      ISSN = {0075-4102,1435-5345},
   MRCLASS = {10D15},
  MRNUMBER = {506038},
MRREVIEWER = {Marvin\ I.\ Knopp},
       DOI = {10.1515/crll.1977.293-294.143},
       URL = {https://doi.org/10.1515/crll.1977.293-294.143},
}

@book {BS53,
    AUTHOR = {Bergman, Stefan and Schiffer, M.},
     TITLE = {Kernel functions and elliptic differential equations in
              mathematical physics},
 PUBLISHER = {Academic Press, Inc., New York},
      YEAR = {1953},
     PAGES = {xiii+432},
   MRCLASS = {36.0X},
  MRNUMBER = {54140},
MRREVIEWER = {P.\ R.\ Garabedian},
}

@article {Bertola03,
    AUTHOR = {Bertola, M.},
     TITLE = {Free energy of the two-matrix model/d{T}oda tau-function},
   JOURNAL = {Nuclear Phys. B},
  FJOURNAL = {Nuclear Physics. B. Theoretical, Phenomenological, and
              Experimental High Energy Physics. Quantum Field Theory and
              Statistical Systems},
    VOLUME = {669},
      YEAR = {2003},
    NUMBER = {3},
     PAGES = {435--461},
      ISSN = {0550-3213,1873-1562},
   MRCLASS = {81R12 (37K60 81T10)},
  MRNUMBER = {2003362},
       DOI = {10.1016/j.nuclphysb.2003.07.029},
       URL = {https://doi.org/10.1016/j.nuclphysb.2003.07.029},
}

@article {Bertola06,
    AUTHOR = {Bertola, M.},
     TITLE = {Two-matrix model with semiclassical potentials and extended
              {W}hitham hierarchy},
   JOURNAL = {J. Phys. A},
  FJOURNAL = {Journal of Physics. A. Mathematical and General},
    VOLUME = {39},
      YEAR = {2006},
    NUMBER = {28},
     PAGES = {8823--8855},
      ISSN = {0305-4470,1751-8121},
   MRCLASS = {81R12 (14H70 37K20)},
  MRNUMBER = {2240461},
MRREVIEWER = {Arno\ B. J. Kuijlaars},
       DOI = {10.1088/0305-4470/39/28/S05},
       URL = {https://doi.org/10.1088/0305-4470/39/28/S05},
}

@article {Krichever94,
    AUTHOR = {Krichever, Igor Moiseevich},
     TITLE = {The {$\tau$}-function of the universal {W}hitham hierarchy,
              matrix models and topological field theories},
   JOURNAL = {Comm. Pure Appl. Math.},
  FJOURNAL = {Communications on Pure and Applied Mathematics},
    VOLUME = {47},
      YEAR = {1994},
    NUMBER = {4},
     PAGES = {437--475},
      ISSN = {0010-3640,1097-0312},
   MRCLASS = {58F07 (81T40)},
  MRNUMBER = {1272384},
MRREVIEWER = {Anatoliy\ Prykarpatsky},
       DOI = {10.1002/cpa.3160470403},
       URL = {https://doi.org/10.1002/cpa.3160470403},
}

@article{EOM07,
	author = {Eynard, Bertrand and Orantin, Nicolas and Mari\~{n}o, Marcos},
	fjournal = {Journal of High Energy Physics. A SISSA Journal},
	issn = {1126-6708},
	journal = {J. High Energy Phys.},
	mrclass = {81T45 (81T30)},
	mrnumber = {2326593},
	mrreviewer = {Johannes Walcher},
	number = {6},
	pages = {058, 20},
	title = {Holomorphic anomaly and matrix models},
	year = {2007}}

@article{EO07,
	author = {Eynard, B. and Orantin, N.},
	fjournal = {Communications in Number Theory and Physics},
	issn = {1931-4523},
	journal = {Commun. Number Theory Phys.},
	mrclass = {14H15 (14N35 32A27 37K10 37K20 81T45)},
	mrnumber = {2346575},
	mrreviewer = {Vincent Bouchard},
	number = {2},
	pages = {347--452},
	title = {Invariants of algebraic curves and topological expansion},
	volume = {1},
	year = {2007}}

@article{EO15,
	author = {Eynard, B. and Orantin, N.},
	fjournal = {Communications in Mathematical Physics},
	issn = {0010-3616},
	journal = {Comm. Math. Phys.},
	mrclass = {14N35 (14J33 53D45 81R05 81R10)},
	mrnumber = {3339157},
	mrreviewer = {Sergiy Koshkin},
	number = {2},
	pages = {483--567},
	title = {Computation of open {G}romov-{W}itten invariants for toric {C}alabi-{Y}au 3-folds by topological recursion, a proof of the {BKMP} conjecture},
	volume = {337},
	year = {2015}}

@article{DOSS14,
	author = {Dunin-Barkowski, P. and Orantin, N. and Shadrin, S. and Spitz, L.},
	fjournal = {Communications in Mathematical Physics},
	issn = {0010-3616},
	journal = {Comm. Math. Phys.},
	mrclass = {81T45 (14N35 53D45)},
	mrnumber = {3199996},
	mrreviewer = {Wan Keng Cheong},
	number = {2},
	pages = {669--700},
	title = {Identification of the {G}ivental formula with the spectral curve topological recursion procedure},
	volume = {328},
	year = {2014}}

@article{CI18,
	author = {Coates, Tom and Iritani, Hiroshi},
	fjournal = {Kyoto Journal of Mathematics},
	issn = {2156-2261},
	journal = {Kyoto J. Math.},
	mrclass = {14N35 (53D45 53D50)},
	mrnumber = {3880240},
	mrreviewer = {Sergiy Koshkin},
	number = {4},
	pages = {695--864},
	title = {A {F}ock sheaf for {G}ivental quantization},
	volume = {58},
	year = {2018}}

@incollection{Chen18,
	author = {Chen, Lin},
	booktitle = {Topological recursion and its influence in analysis, geometry, and topology},
	mrclass = {14N35 (14H10)},
	mrnumber = {3840131},
	mrreviewer = {Sergiy Koshkin},
	pages = {83--102},
	publisher = {Amer. Math. Soc., Providence, RI},
	series = {Proc. Sympos. Pure Math.},
	title = {Bouchard-{K}lemm-{M}arino-{P}asquetti conjecture for {$\Bbb C^3$}},
	volume = {100},
	year = {2018}}

@article{CGLZ20,
	author = {Chang, Huai-Liang and Guo, Shuai and Li, Wei-Ping and Zhou, Jie},
	fjournal = {International Mathematics Research Notices. IMRN},
	issn = {1073-7928},
	journal = {Int. Math. Res. Not. IMRN},
	mrclass = {14N35 (05E14 33C80)},
	mrnumber = {4165907},
	mrreviewer = {Luca Battistella},
	number = {19},
	pages = {6347--6390},
	title = {Genus-one {G}romov-{W}itten invariants of quintic three-folds via {MSP} localization},
	year = {2020}}

@article{CdGP91,
	author = {Candelas, Philip and de la Ossa, Xenia C. and Green, Paul S. and Parkes, Linda},
	fjournal = {Nuclear Physics. B. Theoretical, Phenomenological, and Experimental High Energy Physics. Quantum Field Theory and Statistical Systems},
	issn = {0550-3213},
	journal = {Nuclear Phys. B},
	mrclass = {32G20 (14J15 14J30 32G05 32G81 81T30 81T40)},
	mrnumber = {1115626},
	mrreviewer = {Bruce Hunt},
	number = {1},
	pages = {21--74},
	title = {A pair of {C}alabi-{Y}au manifolds as an exactly soluble superconformal theory},
	volume = {359},
	year = {1991}}

@article{BKMP10,
	author = {Bouchard, Vincent and Klemm, Albrecht and Mari\~{n}o, Marcos and Pasquetti, Sara},
	fjournal = {Communications in Mathematical Physics},
	issn = {0010-3616},
	journal = {Comm. Math. Phys.},
	mrclass = {81T45 (11F23 14N35 81T30)},
	mrnumber = {2628817},
	mrreviewer = {Brad Safnuk},
	number = {3},
	pages = {589--623},
	title = {Topological open strings on orbifolds},
	volume = {296},
	year = {2010}}

@article{BKMP09,
	author = {Bouchard, Vincent and Klemm, Albrecht and Mari\~{n}o, Marcos and Pasquetti, Sara},
	fjournal = {Communications in Mathematical Physics},
	issn = {0010-3616},
	journal = {Comm. Math. Phys.},
	mrclass = {81T45 (32G81 32Q25 81T30)},
	mrnumber = {2480744},
	mrreviewer = {Johannes Walcher},
	number = {1},
	pages = {117--178},
	title = {Remodeling the {B}-model},
	volume = {287},
	year = {2009}}

@article{BCMS13,
	author = {Bouchard, Vincent and Catuneanu, Andrei and Marchal, Olivier and Su\l kowski, Piotr},
	fjournal = {Letters in Mathematical Physics},
	issn = {0377-9017},
	journal = {Lett. Math. Phys.},
	mrclass = {14N35 (14J33 14J81)},
	mrnumber = {3004817},
	mrreviewer = {Siu-Cheong Lau},
	number = {1},
	pages = {59--77},
	title = {The remodeling conjecture and the {F}aber-{P}andharipande formula},
	volume = {103},
	year = {2013}}

@article{BCOV94,
	author = {Bershadsky, M. and Cecotti, S. and Ooguri, H. and Vafa, C.},
	fjournal = {Communications in Mathematical Physics},
	issn = {0010-3616},
	journal = {Comm. Math. Phys.},
	mrclass = {32G81 (14J32 14N10 32J81 58G26 81T30 81T40)},
	mrnumber = {1301851},
	mrreviewer = {Bruce Hunt},
	number = {2},
	pages = {311--427},
	title = {Kodaira-{S}pencer theory of gravity and exact results for quantum string amplitudes},
	volume = {165},
	year = {1994}}

@article{BCOV93,
	author = {Bershadsky, M. and Cecotti, S. and Ooguri, H. and Vafa, C.},
	fjournal = {Nuclear Physics. B. Theoretical, Phenomenological, and Experimental High Energy Physics. Quantum Field Theory and Statistical Systems},
	issn = {0550-3213},
	journal = {Nuclear Phys. B},
	mrclass = {81T50 (14N10 32J81 81T30 81T40 81T70)},
	mrnumber = {1240687},
	mrreviewer = {Bruce Hunt},
	number = {2-3},
	pages = {279--304},
	title = {Holomorphic anomalies in topological field theories},
	volume = {405},
	year = {1993}}

@article{AKMV05,
	author = {Aganagic, Mina and Klemm, Albrecht and Mari\~{n}o, Marcos and Vafa, Cumrun},
	fjournal = {Communications in Mathematical Physics},
	issn = {0010-3616},
	journal = {Comm. Math. Phys.},
	mrclass = {81T45 (14N35 81T30)},
	mrnumber = {2117633},
	mrreviewer = {Chiu-Chu Melissa Liu},
	number = {2},
	pages = {425--478},
	title = {The topological vertex},
	volume = {254},
	year = {2005}}

@article{ABK08,
	author = {Aganagic, Mina and Bouchard, Vincent and Klemm, Albrecht},
	fjournal = {Communications in Mathematical Physics},
	issn = {0010-3616},
	journal = {Comm. Math. Phys.},
	mrclass = {81T45 (11F23 11Z05 32G20 32Q25 81T30)},
	mrnumber = {2365453},
	mrreviewer = {Marcel L. Vonk},
	number = {3},
	pages = {771--819},
	title = {Topological strings and (almost) modular forms},
	volume = {277},
	year = {2008}}

@article{CLT13,
	author = {Chan, Kwokwai and Lau, Siu-Cheong and Tseng, Hsian-Hua},
	fjournal = {Advances in Mathematics},
	issn = {0001-8708},
	journal = {Adv. Math.},
	mrclass = {14N35 (14J33 53D12 53D37)},
	mrnumber = {3077883},
	mrreviewer = {Amin Gholampour},
	pages = {605--625},
	title = {Enumerative meaning of mirror maps for toric {C}alabi-{Y}au manifolds},
	volume = {244},
	year = {2013}}

@article{Batyrev93,
	author = {Batyrev, Victor V.},
	fjournal = {Duke Mathematical Journal},
	issn = {0012-7094},
	journal = {Duke Math. J.},
	mrclass = {14M25 (14D07 14F40 14J45 32J25)},
	mrnumber = {1203231},
	mrreviewer = {Richard M. Hain},
	number = {2},
	pages = {349--409},
	title = {Variations of the mixed {H}odge structure of affine hypersurfaces in algebraic tori},
	volume = {69},
	year = {1993}}

@article{GKZ89,
	author = {Gelfand, I. M. and Kapranov, M. M. and Zelevinsky, A. V.},
	fjournal = {Akademiya Nauk SSSR. Funktsional\cprime ny\u{\i} Analiz i ego Prilozheniya},
	issn = {0374-1990},
	journal = {Funktsional. Anal. i Prilozhen.},
	mrclass = {22E30 (14L32 32C42 33A30 58G07)},
	mrnumber = {1011353},
	mrreviewer = {A. Verona},
	number = {2},
	pages = {12--26},
	title = {Hypergeometric functions and toric varieties},
	volume = {23},
	year = {1989}}

@article{HV00,
	author = {Kentaro Hori and Cumrun Vafa},
	archiveprefix = {arXiv},
	eprint = {hep-th/0002222},
	journal = {HUTP-00/A005},
	title = {Mirror symmetry},
	year = {2000}
}

@article{Zhou08, 
author = {Zhou, Jian},
	archiveprefix = {arXiv},
	eprint = {0811.2023},
	title = {Crepant resolution conjecture in all genera for type {A} singularities},
	year = {2008}}

@article{Ross14,
	author = {Ross, Dustin},
	fjournal = {Transactions of the American Mathematical Society},
	issn = {0002-9947},
	journal = {Trans. Amer. Math. Soc.},
	number = {3},
	pages = {1587--1620},
	title = {Localization and gluing of orbifold amplitudes: the {G}romov-{W}itten orbifold vertex},
	volume = {366},
	year = {2014}}

@incollection{Liu13,
	author = {Liu, Chiu-Chu Melissa},
	booktitle = {Handbook of moduli. {V}ol. {II}},
	pages = {353--425},
	publisher = {Int. Press, Somerville, MA},
	series = {Adv. Lect. Math. (ALM)},
	title = {Localization in {G}romov-{W}itten theory and orbifold {G}romov-{W}itten theory},
	volume = {25},
	year = {2013}}

@incollection {Liu21,
    AUTHOR = {Liu, Chiu-Chu Melissa},
     TITLE = {A lecture on holomorphic anomaly equations and extended
              holomorphic anomaly equations},
 BOOKTITLE = {Singularities, mirror symmetry, and the gauged linear sigma
              model},
    SERIES = {Contemp. Math.},
    VOLUME = {763},
     PAGES = {191--203},
 PUBLISHER = {Amer. Math. Soc., Providence, RI},
      YEAR = {2021},
      ISBN = {978-1-4704-5700-6},
   MRCLASS = {53D37},
  MRNUMBER = {4221908},
MRREVIEWER = {Cheng-Yong\ Du},
       DOI = {10.1090/conm/763/15323},
       URL = {https://doi.org/10.1090/conm/763/15323},
}

@article{LLLZ09,
	author = {Li, Jun and Liu, Chiu-Chu Melissa and Liu, Kefeng and Zhou, Jian},
	fjournal = {Geometry \& Topology},
	issn = {1465-3060},
	journal = {Geom. Topol.},
	number = {1},
	pages = {527--621},
	title = {A mathematical theory of the topological vertex},
	volume = {13},
	year = {2009}}

@article{Jiang08,
	author = {Jiang, Yunfeng},
	fjournal = {Illinois Journal of Mathematics},
	issn = {0019-2082},
	journal = {Illinois J. Math.},
	mrclass = {14F40 (14A20)},
	mrnumber = {2524648},
	number = {2},
	pages = {493--514},
	title = {The orbifold cohomology ring of simplicial toric stack bundles},
	volume = {52},
	year = {2008}}

@incollection{Givental98,
	author = {Givental, Alexander},
	booktitle = {Topological field theory, primitive forms and related topics ({K}yoto, 1996)},
	mrclass = {14M25 (14J32 14N35)},
	mrnumber = {1653024},
	mrreviewer = {Charles F. Doran},
	pages = {141--175},
	publisher = {Birkh\"{a}user Boston, Boston, MA},
	series = {Progr. Math.},
	title = {A mirror theorem for toric complete intersections},
	volume = {160},
	year = {1998}}

@article{Givental96,
	author = {Givental, Alexander B.},
	fjournal = {International Mathematics Research Notices},
	issn = {1073-7928},
	journal = {Internat. Math. Res. Notices},
	mrclass = {14D07 (14D05 14J32 14N10 32G20)},
	mrnumber = {1408320},
	mrreviewer = {Claire Voisin},
	number = {13},
	pages = {613--663},
	title = {Equivariant {G}romov-{W}itten invariants},
	year = {1996}}

@book{Fulton93,
	author = {Fulton, William},
	mrclass = {14M25 (14-02 14J30)},
	mrnumber = {1234037},
	mrreviewer = {T. Oda},
	note = {The William H. Roever Lectures in Geometry},
	publisher = {Princeton University Press, Princeton, NJ},
	series = {Annals of Mathematics Studies},
	title = {Introduction to toric varieties},
	volume = {131},
	year = {1993}}

@article{FMN10,
	author = {Fantechi, Barbara and Mann, Etienne and Nironi, Fabio},
	fjournal = {Journal f\"{u}r die Reine und Angewandte Mathematik. [Crelle's Journal]},
	issn = {0075-4102},
	journal = {J. Reine Angew. Math.},
	mrclass = {14M25 (14D23)},
	mrnumber = {2774310},
	mrreviewer = {Hsian-Hua Tseng},
	pages = {201--244},
	title = {Smooth toric {D}eligne-{M}umford stacks},
	volume = {648},
	year = {2010}}

@article{FLT22,
	author = {Fang, Bohan and Liu, Chiu-Chu Melissa and Tseng, Hsian-Hua},
	fjournal = {Forum of Mathematics. Sigma},
	journal = {Forum Math. Sigma},
	mrclass = {14N35 (14J33 14M25 53D37 53D45)},
	mrnumber = {4458543},
	mrreviewer = {William Liu},
	pages = {Paper No. e58, 56},
	title = {Open-closed {G}romov-{W}itten invariants of 3-dimensional {C}alabi-{Y}au smooth toric {DM} stacks},
	volume = {10},
	year = {2022}}

@book{CLS11,
	author = {Cox, David A. and Little, John B. and Schenck, Henry K.},
	mrclass = {14M25 (05A15 05E45 52B12)},
	mrreviewer = {Ivan Arzhantsev},
	publisher = {American Mathematical Society, Providence, RI},
	series = {Graduate Studies in Mathematics},
	title = {Toric varieties},
	volume = {124},
	year = {2011}}

@article{CIJ18,
	author = {Coates, Tom and Iritani, Hiroshi and Jiang, Yunfeng},
	fjournal = {Advances in Mathematics},
	issn = {0001-8708},
	journal = {Adv. Math.},
	mrclass = {14N35 (14A20 14E16 14F06 53D45)},
	mrnumber = {3783433},
	mrreviewer = {Jie Zhou},
	pages = {1002--1087},
	title = {The crepant transformation conjecture for toric complete intersections},
	volume = {329},
	year = {2018}}

@article{CCIT15,
	author = {Coates, Tom and Corti, Alessio and Iritani, Hiroshi and Tseng, Hsian-Hua},
	fjournal = {Compositio Mathematica},
	issn = {0010-437X},
	journal = {Compos. Math.},
	mrclass = {14N35 (14A20 14J33 14M25 53D45)},
	mrnumber = {3414388},
	mrreviewer = {Ruifang Song},
	number = {10},
	pages = {1878--1912},
	title = {A mirror theorem for toric stacks},
	volume = {151},
	year = {2015}}

@article{CCK15,
	author = {Cheong, Daewoong and Ciocan-Fontanine, Ionu\c{t} and Kim, Bumsig},
	fjournal = {Mathematische Annalen},
	issn = {0025-5831},
	journal = {Math. Ann.},
	mrclass = {14D20 (14D23 14N35)},
	mrnumber = {3412343},
	mrreviewer = {Alfonso Zamora},
	number = {3-4},
	pages = {777--816},
	title = {Orbifold quasimap theory},
	volume = {363},
	year = {2015}}

@article{CR04,
	author = {Chen, Weimin and Ruan, Yongbin},
	fjournal = {Communications in Mathematical Physics},
	issn = {0010-3616},
	journal = {Comm. Math. Phys.},
	mrclass = {57R19 (53D45)},
	mrnumber = {2104605},
	mrreviewer = {Paolo Lisca},
	number = {1},
	pages = {1--31},
	title = {A new cohomology theory of orbifold},
	volume = {248},
	year = {2004}}

@article{BGP08,
	author = {Bryan, Jim and Graber, Tom and Pandharipande, Rahul},
	fjournal = {Journal of Algebraic Geometry},
	issn = {1056-3911},
	journal = {J. Algebraic Geom.},
	mrclass = {14N35 (53D45)},
	mrnumber = {2357679},
	mrreviewer = {Hsian-Hua Tseng},
	number = {1},
	pages = {1--28},
	title = {The orbifold quantum cohomology of {$\Bbb C^2/Z_3$} and {H}urwitz-{H}odge integrals},
	volume = {17},
	year = {2008}}

@article{BCS05,
	author = {Borisov, Lev A. and Chen, Linda and Smith, Gregory G.},
	fjournal = {Journal of the American Mathematical Society},
	issn = {0894-0347},
	journal = {J. Amer. Math. Soc.},
	mrclass = {14N35 (14C15 14M25)},
	mrnumber = {2114820},
	mrreviewer = {Domenico Fiorenza},
	number = {1},
	pages = {193--215},
	title = {The orbifold {C}how ring of toric {D}eligne-{M}umford stacks},
	volume = {18},
	year = {2005}}

@article{AV00,
	author = {Mina Aganagic and Cumrun Vafa},
	archivePrefix = "arXiv",
	eprint = {hep-th/0012041},
	title = {Mirror symmetry, {$D$}-branes and counting holomorphic discs},
	year = {2000}
	}

@article{CoatesIritaniTseng-crepant,
	author = {Coates, Tom and Iritani, Hiroshi and Tseng, Hsian-Hua},
	fjournal = {Geometry \& Topology},
	issn = {1465-3060,1364-0380},
	journal = {Geom. Topol.},
	mrclass = {53D45 (14J33 14N35 53D37)},
	mrnumber = {2529944},
	mrreviewer = {Yunfeng\ Jiang},
	number = {5},
	pages = {2675--2744},
	title = {Wall-crossings in toric {G}romov-{W}itten theory. {I}. {C}repant examples},
	volume = {13},
	year = {2009}}

@article{CoatesRuan13-crepant,
	author = {Coates, Tom and Ruan, Yongbin},
	fjournal = {Universit\'e{} de Grenoble. Annales de l'Institut Fourier},
	issn = {0373-0956,1777-5310},
	journal = {Ann. Inst. Fourier (Grenoble)},
	mrclass = {53D45 (14N35 83E30)},
	mrnumber = {3112518},
	mrreviewer = {Hans-Bert\ Rademacher},
	number = {2},
	pages = {431--478},
	title = {Quantum cohomology and crepant resolutions: a conjecture},
	volume = {63},
	year = {2013}}

@incollection{BryanGraber-crepant,
	author = {Bryan, Jim and Graber, Tom},
	booktitle = {Algebraic geometry---{S}eattle 2005. {P}art 1},
	isbn = {978-0-8218-4702-2},
	mrclass = {14N35 (14E15)},
	mrnumber = {2483931},
	mrreviewer = {Hsian-Hua\ Tseng},
	pages = {23--42},
	publisher = {Amer. Math. Soc., Providence, RI},
	series = {Proc. Sympos. Pure Math.},
	title = {The crepant resolution conjecture},
	volume = {80, Part 1},
	year = {2009}}

@article {Wang23,
    AUTHOR = {Wang, Xin},
     TITLE = {Finite generation and holomorphic anomaly equation for
              equivariant {G}romov-{W}itten invariants of {${K_{{\Bbb{P}^1}
              \times {\Bbb{P}^1}}}$}},
   JOURNAL = {Front. Math.},
  FJOURNAL = {Frontiers of Mathematics},
    VOLUME = {18},
      YEAR = {2023},
    NUMBER = {1},
     PAGES = {17--46},
      ISSN = {2731-8648,2731-8656},
   MRCLASS = {53D45 (53C10)},
  MRNUMBER = {4610301},
MRREVIEWER = {Pierrick\ Bousseau},
       DOI = {10.1007/s11464-021-0225-1},
       URL = {https://doi.org/10.1007/s11464-021-0225-1},
}

@article {Lho21,
    AUTHOR = {Lho, Hyenho},
     TITLE = {Gromov-{W}itten invariants of {C}alabi-{Y}au manifolds with
              two {K}\"ahler parameters},
   JOURNAL = {Int. Math. Res. Not. IMRN},
  FJOURNAL = {International Mathematics Research Notices. IMRN},
      YEAR = {2021},
    NUMBER = {10},
     PAGES = {7552--7596},
      ISSN = {1073-7928,1687-0247},
   MRCLASS = {14N35 (32Q25 81T30)},
  MRNUMBER = {4259155},
MRREVIEWER = {H\"ulya\ Arg\"uz},
       DOI = {10.1093/imrn/rnz062},
       URL = {https://doi.org/10.1093/imrn/rnz062},
}

@article {LP18,
    AUTHOR = {Lho, Hyenho and Pandharipande, Rahul},
     TITLE = {Stable quotients and the holomorphic anomaly equation},
   JOURNAL = {Adv. Math.},
  FJOURNAL = {Advances in Mathematics},
    VOLUME = {332},
      YEAR = {2018},
     PAGES = {349--402},
      ISSN = {0001-8708,1090-2082},
   MRCLASS = {14N35 (14J33)},
  MRNUMBER = {3810256},
MRREVIEWER = {Richard\ P.\ Thomas},
       DOI = {10.1016/j.aim.2018.05.020},
       URL = {https://doi.org/10.1016/j.aim.2018.05.020},
}

@article {LP19,
   AUTHOR = {Lho, Hyenho and Pandharipande, Rahul},
    TITLE = {Crepant resolution and the holomorphic anomaly equation for
             {$[\Bbb C^3/\Bbb Z_3]$}},
  JOURNAL = {Proc. Lond. Math. Soc. (3)},
 FJOURNAL = {Proceedings of the London Mathematical Society. Third Series},
   VOLUME = {119},
     YEAR = {2019},
   NUMBER = {3},
    PAGES = {781--813},
     ISSN = {0024-6115,1460-244X},
  MRCLASS = {14N35 (14H10 53D45)},
 MRNUMBER = {3960668},
MRREVIEWER = {Hsian-Hua\ Tseng},
      DOI = {10.1112/plms.12248},
      URL = {https://doi.org/10.1112/plms.12248},
}

@article {BCR19,
    AUTHOR = {Brini, Andrea and Cavalieri, Renzo and Ross, Dustin},
     TITLE = {Crepant resolutions and open strings},
   JOURNAL = {J. Reine Angew. Math.},
  FJOURNAL = {Journal f\"ur die Reine und Angewandte Mathematik. [Crelle's
              Journal]},
    VOLUME = {755},
      YEAR = {2019},
     PAGES = {191--245},
      ISSN = {0075-4102,1435-5345},
   MRCLASS = {14N35 (53D45)},
  MRNUMBER = {4015232},
MRREVIEWER = {Navid\ Nabijou},
       DOI = {10.1515/crelle-2017-0011},
       URL = {https://doi.org/10.1515/crelle-2017-0011},
}

@article{Yu-ctc,
author = {Song Yu},
title = {{The Open Crepant Transformation Conjecture for toric Calabi-Yau 3-orbifolds}},
volume = {130},
journal = {Journal of Differential Geometry},
number = {1},
publisher = {Lehigh University},
pages = {27 -- 70},
year = {2025},
doi = {10.4310/jdg/1747062764},
URL = {https://doi.org/10.4310/jdg/1747062764}
}

@article{Zhou09b,
	author = {Jian Zhou},
	archiveprefix = {arXiv},
	eprint = {0911.2343},
	title = {Local mirror symmetry for the topological vertex},
	url = {https://arxiv.org/pdf/0911.2343.pdf},
	year = {2009}
}

@article{Zhou09a,
	author = {Jian Zhou},
	archiveprefix = {arXiv},
	eprint = {0910.4320},
	title = {Local mirror symmetry for one-legged topological vertex},
	url = {https://arxiv.org/pdf/0910.4320.pdf},
	year = {2009}
}

@article{Yu25,
	author = {Song Yu},
	archivePrefix = "arXiv",
	eprint = {2507.09941},
	title = {Hodge-theoretic open/closed correspondence},
	url = {https://arxiv.org/pdf/2507.09941.pdf},
	year = {2025}}

@article{FLYZ-descendant,
	author = {Fang, Bohan and Liu, Chiu-Chu Melissa and Yu, Song and Zong, Zhengyu},
	archivePrefix = "arXiv",
	eprint = {2504.15696},
	title = {Remodeling Conjecture with descendants},
	year = {2025}}

@article{FLYZ-multi,
	author = {Fang, Bohan and Liu, Chiu-Chu Melissa and Yu, Song and Zong, Zhengyu},
	archivePrefix = "arXiv",
	eprint = {2609.12955},
	title = {All-genus open mirror symmetry for toric Calabi-Yau 3-orbifolds with multiple branes},
	year = {2026}}

@book {HTT,
    AUTHOR = {Hotta, Ryoshi and Takeuchi, Kiyoshi and Tanisaki, Toshiyuki},
     TITLE = {{$D$}-modules, perverse sheaves, and representation theory},
    SERIES = {Progress in Mathematics},
    VOLUME = {236},
   EDITION = {Japanese},
 PUBLISHER = {Birkh\"auser Boston, Inc., Boston, MA},
      YEAR = {2008},
     PAGES = {xii+407},
      ISBN = {978-0-8176-4363-8},
   MRCLASS = {32C38 (14F05 14F10 17B10)},
  MRNUMBER = {2357361},
MRREVIEWER = {Corrado\ Marastoni},
       DOI = {10.1007/978-0-8176-4523-6},
       URL = {https://doi.org/10.1007/978-0-8176-4523-6},
}

@article{LiWang2612,
	author = {Li, Si and Wang, Minghao},
	archivePrefix = "arXiv",
    title = {Quantum BCOV theory on Calabi--Yau manifolds I: The local model}, 
	eprint = {2612.36741},
	year = {2026}}

@article{LiWang,
	author = {Li, Si and Wang, Minghao},
title = {Quantum BCOV theory on Calabi--Yau manifolds II: The compact case},
year = {\relax},
note = {In preparation}
}

@article{Tu26,
	author = {Tu, Junwu},
	archivePrefix = "arXiv",
    title = {Geometry from B-model categorical enumerative invariants}, 
	eprint = {2612.31896},
	year = {2026}
}

@article{Pardon23,
	author = {Pardon, John},
	archivePrefix = "arXiv",
	title = {Universally counting curves in {C}alabi--{Y}au threefolds}, 
	eprint = {2308.02948},
	year = {2023}
}

@article{BM26,
	author = {Brini, Andrea and Ma, Jingxiang},
	archivePrefix = "arXiv",
	title = {Integral and higher-genus quantum {M}c{K}ay correspondence in type {D}}, 
	eprint = {2610.22359},
	year = {2026}
}

\end{document}